\documentclass[oneside]{amsart}

\newcommand{\hide}[1]{}

\usepackage{amssymb}
\usepackage{graphicx}
\usepackage{amsmath}

\usepackage{array} 

\newcolumntype{P}[1]{>{\centering\arraybackslash}p{#1}}
\newcolumntype{C}[1]{>{\centering\arraybackslash}S{m{#1}}}

\usepackage{cellspace}
\usepackage{mathrsfs}
\usepackage{geometry}

\usepackage{tikz-cd}

\usepackage{xcolor}

\usepackage{amsfonts,subcaption}
\usepackage{amssymb}
\usepackage{enumitem}

\usepackage[colorlinks=true,urlcolor=blue]{hyperref}

\DeclareFontFamily{U}{mathb}{\hyphenchar\font45}
\DeclareFontShape{U}{mathb}{m}{n}{ <5> <6> <7> <8> <9> <10> gen * mathb <10.95> mathb10 <12> <14.4> <17.28> <20.74> <24.88> mathb12 }{}
\DeclareSymbolFont{mathb}{U}{mathb}{m}{n}
\DeclareFontSubstitution{U}{mathb}{m}{n}
\DeclareMathSymbol{\righttoleftarrow}{3}{mathb}{"FD}
\DeclareMathSymbol{\selfmap}{3}{mathb}{"FD}

\newcommand{\rn}[1]{\text{\romannumeral#1}}%

\makeatletter
\newcommand{\setword}[2]{%
  \phantomsection
  #1\def\@currentlabel{\unexpanded{#1}}\label{#2}%
}

\makeatletter
\renewcommand*\env@matrix[1][*\c@MaxMatrixCols c]{%
  \hskip -\arraycolsep
  \let\@ifnextchar\new@ifnextchar
  \array{#1}}
\makeatother

\newcommand{\bbU}{\mathbb{U}}
\newcommand{\bbV}{\mathbb{V}}
\newcommand{\tth}{{\tilde h}}

\newcommand{\RC}{\operatorname{RC}}

\newcommand{\stab}{\operatorname{stab}}

\renewcommand{\sp}{{\ \ }}

\newcommand{\VV}{\mathbf{V}}

\newcommand{\N}{\mathbb{N}}
\newcommand{\R}{\mathbb{R}}
\newcommand{\C}{\mathbb{C}}
\newcommand{\X}{\mathbb{X}}
\renewcommand{\H}{\mathbb{H}}
\newcommand{\K}{\mathbb{K}}

\newcommand{\Ss}{\mathcal{S}}
\newcommand{\disk}{\mathbb{D}}
\newcommand{\Cc}{\widehat{{\C}}}
\newcommand{\Q}{{\mathcal Q}}
\newcommand{\Circle}{{\mathbb S}^1}

\newcommand{\ld}{\ldots}
\newcommand{\td}{\tilde}
\newcommand{\Gg}{{\mathcal G}}
\newcommand{\Ff}{{\mathcal F}}
\newcommand{\Ll}{{\mathcal L}}

\newcommand{\bG}{{\mathbf{G}}}

\newcommand{\bT}{{\mathbf{T}}}

\newcommand{\bp}{\mathbf{p}}
\newcommand{\bS}{\mathbf{S}}

\newcommand{\I}{{\mathcal I}}

\newcommand{\Rr}{\overline{\mathcal R}}
\newcommand{\Rrr}{{\mathcal R}}

\newcommand{\WtCp}{W_{3,\C}^+}

\DeclareMathOperator{\IN}{{i}}

\DeclareMathOperator{\new}{{new}}

\newcommand{\comb}{{\operatorname{comb}}}
\newcommand{\bUpsilon}{{\mathbf \Upsilon}}
\newcommand{\bUpsilonPlus}{{\bUpsilon_{\mathbb K}}}

\renewcommand{\tilde}{\widetilde}
\renewcommand{\rho}{\varrho}
\renewcommand{\phi}{\varphi}
\newcommand{\eps}{\varepsilon}
\newcommand{\beps}{\boldsymbol{\eps}}
\newcommand{\bdelta}{\boldsymbol{\delta}}
\renewcommand{\theta}{\vartheta}

\DeclareMathOperator{\inter}{int}
\DeclareMathOperator{\modulus}{mod}

\DeclareMathOperator{\cl}{cl}

\DeclareMathOperator{\hor}{\partial^h\!}
\DeclareMathOperator{\base}{\partial^{h,0}\!}
\DeclareMathOperator{\roof}{\partial^{h,1}\!}

\DeclareMathOperator{\dist}{dist}

\DeclareMathOperator{\B}{\mathfrak{B}}
\DeclareMathOperator{\tB}{\tilde{\mathfrak{B}}}%{{\mathfrak{I}}}%

\DeclareMathOperator{\Tt}{\mathcal{T}}

\DeclareMathOperator{\tI}{\tilde{\mathcal{I}}}
\newcommand{\tV}{{\widetilde V}}

\DeclareMathOperator{\Tr}{\mathbb{T}}
\newcommand{\nn}{{\mathfrak n}}
\newcommand{\nK}{\mathfrak K}

\newcommand{\Rab}{{\operatorname{Rab}}}
\DeclareMathOperator{\M}{\mathcal M}
\renewcommand{\L}{\mathcal L}
\DeclareMathOperator{\Y}{\mathbb Y}
\DeclareMathOperator{\bY}{{\bf Y}}
\DeclareMathOperator{\bX}{{\bf X}}
\DeclareMathOperator{\bH}{{\bf H}}

\DeclareMathOperator{\W}{{\mathcal W}}
\DeclareMathOperator{\Vv}{\mathcal V}

\DeclareMathOperator{\Crit}{Crit}
\DeclareMathOperator{\Cpartial}{\partial^c\!} 		%Caratheodory boundary

\DeclareMathOperator{\cov}{cov}
\DeclareMathOperator{\full}{full}

\DeclareMathOperator{\shift}{shift}

\newcommand\ovl[1]{\overline{#1}}
\newcommand{\sm}{\setminus}
\newcommand{\n}{{\new}}

\renewcommand{\ge}{\geqslant}
\renewcommand{\le}{\leqslant}

\def\ap{\emph{a priori }}
\def\Ca{Carath\'eodory }

\theoremstyle{theorem}
\newtheorem{theorem}{Theorem}[section]
\newtheorem{lemma}[theorem]{Lemma}
\newtheorem{proposition}[theorem]{Proposition}
\newtheorem{corollary}[theorem]{Corollary}
\newtheorem{WaveLmm}[theorem]{Wave Lemma}
\newtheorem{conj}[theorem]{Conjecture}

\newtheorem{remark}[theorem]{Remark}

\newtheorem{MainTheorem}{Theorem}

\newtheorem{ShortKeyTheorem}{Main Theorem}

\theoremstyle{definition}
\newtheorem{definition}[theorem]{Definition}

\everymath{\displaystyle}

\newcounter{reminder}

\newtheoremstyle{claim}% name of the style to be used
  {}% measure of space to leave above the theorem. E.g.: 3pt
  {}% measure of space to leave below the theorem. E.g.: 3pt
  {\itshape}% name of font to use in the body of the theorem
  {0pt}% measure of space to indent
  {\scshape}% name of head font
  {.}% punctuation between head and body
  { }% space after theorem head; " " = normal interword space
  {\thmname{#1}\thmnumber{ #2}\thmnote{ (#3)}}

\theoremstyle{claim}

\numberwithin{equation}{section}

\title[Near-Degenerate Regime in Transcendental Dynamics]{Near-Degenerate Regime in Transcendental Dynamics}

\author{Kostiantyn Drach}
\author{Dzmitry Dudko}

\begin{document}

\maketitle
\begin{abstract}
We develop the Near-Degenerate Regime in Transcendental Dynamics and use it to establish Yoccoz-type results for transcendental maps of finite order, without asymptotic values, and with a controlled (of uniform width) structure of the line complex. The key technical result provides a uniform geometric control, via degree-independent \emph{a priori} bounds, around postcritical sets for maps with a certain combinatorial condition satisfied in the Yoccoz case (no neutral and no infinitely renormalizable dynamics). As an application, we provide a realization theorem for postcritically finite and, for the first time in Transcendental Dynamics, for \emph{postcritically infinite} maps (so that genuinely Yoccoz-type results become available). For postcritically finite maps, the results take the form of a Transcendental Thurston Realization Theory. More precisely, we show that for Yoccoz-type entire maps, polynomial or transcendental, the geometric and combinatorial convergences are equivalent. Using dynamically meaningful approximations by polynomials, we elevate the following fundamental results from Polynomial Dynamics to the above-specified transcendental Yoccoz setting: Realization of all combinatorics, Rigidity, and the Density of Hyperbolicity. 
\end{abstract}
%

%%%%%%%%%%%%%%%%%%%%%%%%%%%%%%%%%%%%%%%%%%%%%%%%%%%%%%%%
%%%%%%%%%%%%%%%%%%%%%%%%%%%%%%%%%%%%%%%%%%%%%%%%%%%%%%%%

\setcounter{tocdepth}{1}
\tableofcontents

\newpage

\section{Introduction} In many ways, the foundational theory of quadratic polynomials developed by Douady and Hubbard in the 1980s is the beginning of modern Complex Dynamics. An essential aspect of their theory is the realization theorem: all combinatorics of the Mandelbrot set $\M$ are realized. The rigidity counterpart is known as the MLC Conjecture (local connectivity of $\M$) --- one of the central questions in Dynamical Systems guiding the development of contemporary Complex Dynamics. The MLC Conjecture is often formulated as the equivalence between $\M$ and its abstract combinatorial model $\M^\comb$, called the Douady pinched disk model.

J.-C.~Yoccoz' celebrated results on quadratic polynomials from the early 1990s are some of the most influential in Complex Dynamics. They established the MLC Conjecture for many parameters and linked the remaining cases to the Renormalization Theory --- its development in Holomorphic Dynamics was initiated in the foundational work by Sullivan (for real quadratic polynomials but with complex methods) in the late 1980s–early 1990s. In the follow-up research, the MLC conjecture and related questions concerning the “taming” of chaos witnessed some of the most remarkable breakthroughs by McMullen, Lyubich, Shishikura, Avila, and many others.  An important step in the emerged theory was the incorporation of Yoccoz maps into the renormalization framework.  We refer to~\S\ref{ss:History} for more historical background, where we also sketch the evolution of the key ideas and techniques. 

It took more than a decade to generalize Yoccoz' results to higher-degree polynomials. The generalization became possible due to the development of the machinery, now collectively known as the \emph{Near-Degenerate Regime}, to produce \ap bounds (precompactness of the first return map)  by controlling degenerations of Riemann surfaces endowed with dynamics. This machinery, inspired by the work of W. Thurston on the geometrization of 3-manifolds and postcritically finite branched coverings, was introduced in Complex Dynamics by Kahn and developed jointly with Lyubich in the mid-2000s to establish the MLC for parameters in the ``positive core-entropy'' renormalization setting. Recently, Lyubich and the second author introduced the Near-Degenerate Regime in the ``zero core-entropy'' setting (for neutral quadratic polynomials), thus sparking the second wave of the theory. 

In this paper, we introduce the Near-Degenerate Regime into Transcendental Dynamics and use it to elevate Polynomial Realization Theory to the transcendental setting. Consequently, many fundamental achievements in Polynomial Dynamics are also extended. 

Transcendental Dynamics is an active field of research that originated in the work of Fatou, with some traces going back to Euler's iteration of real exponential maps. An important feature of transcendental dynamical systems is the existence of numerous dynamical phenomena (e.g., wandering domains, wild properties of the escaping sets, etc.) that are in striking contrast to the tameness of polynomial and rational maps.  However, it has long been expected, and further popularized by Rempe and Schleicher in the late 2000s, that important tame classes of entire maps, such as the \emph{Speiser class} of finite order, should exhibit various strong rigidity features of the polynomial dynamics; see~\S\ref{ss:History} for details. The progress towards this vision has been impeded by the absence of the Transcendental Realization Theory. 

For polynomials, the Realization Theory has two stages: Thurston Theory for post-critically finite (``PCF'') maps, followed by the Elevation Argument from PCF to non-PCF combinatorics, elaborated in the work of Kiwi. In the transcendental setting, both stages require fundamental changes. And while some successful strategies were designed to partially address the transcendental realization problem for postsingularly finite (``PSF'') maps, the non-PSF combinatorics has been mostly beyond the reach of the existing techniques. We refer to \S\ref{ss:TRT} for further details regarding the Realization Theory.

The approach towards Transcendental Realization Theory presented in this paper is fundamentally different from all previous developments, and it treats both PSF and non-PSF cases simultaneously. We put entire maps, polynomial and transcendental, into infinite-dimensional \emph{loci} $\L_{\bUpsilon}$ --- families of maps that we view as an adaptation of the concept of polynomial limbs in the class (of finite order, without asymptotic values, and with a controlled line complex of uniform width). We anticipate that these loci are compact; see Conjecture~\ref{item:Q:7} in~\S\ref{ss:cnj:SpClass}. In $\L_\bUpsilon$, we focus on what we consider the most direct analogue of Yoccoz maps (no neutral and no infinitely renormalizable dynamics). Yoccoz maps $f\in \L_{\bUpsilon}$ come with their combinatorial data $f^\comb$. We put such \emph{abstract} combinatorial data $f^\comb$ in the \emph{combinatorial model} $\L^\comb_{\bUpsilon}$ of $\L_{\bUpsilon}$. Our main result identifies $\L_{\bUpsilon}$ and $\L^\comb_{\bUpsilon}$:

\begin{ShortKeyTheorem}
\label{mainthm:1:short} 
All Yoccoz combinatorics in $\L^\comb_{\bUpsilon}$ are uniquely realized in $\L_{\bUpsilon}$; the combinatorial and geometric convergences for Yoccoz maps in the class $\L_{\bUpsilon}$ are equivalent.

\smallskip
More precisely: For every $f^{\comb} \in \L_{\bUpsilon}^{\comb}$ there exists a unique $f \in \L_\bUpsilon$ with combinatorial data equal to $f^{\comb}$. For Yoccoz combinatorics $f^\comb_n, f^\comb\in \L_{\bUpsilon}^\comb$, 
\begin{equation}
\label{eq:1:mainthm:1:short} \text{ {if} } \quad f^\comb_n\ \to \ f^\comb,  \quad \text{ {then} }  \quad f_n \to f.
\end{equation}

\noindent Conversely, for Yoccoz maps  $f_n, f\in \L_{\bUpsilon}$, 
\begin{equation}
\label{eq:2:mainthm:1:short} \text{ {if} } \quad  f_n \to  f,  \quad \quad  \text{ {then} } \quad  f^\comb_n \to f^\comb.
\end{equation}
\end{ShortKeyTheorem}
\noindent Convergences in~\eqref{eq:1:mainthm:1:short} and~\eqref{eq:2:mainthm:1:short} are uniform on compact subsets of $\C$. 

As far as we know, Main Theorem~\ref{mainthm:1:short} is the first instance of Yoccoz-type results in a genuine complex transcendental family.

By design, transcendental maps in~$\L_{\bUpsilon}$ come with natural dynamically meaningful polynomial approximations obtained by ``truncating'' their combinatorial data. This is, in fact, the core mechanism in the Realization Claim encoded in Theorem~\ref{mainthm:1:short}. We stress that Main Theorem~\ref{mainthm:1:short} is an application of our key technical results: \ap bounds stated as Main Theorem~\ref{mainthm:2:short} in~\S\ref{ss:short:summary}.

In~\S\ref{ss:entire_rabbits}, we illustrate Main Theorem~\ref{mainthm:1:short} by elaborating the examples of entire Rabbits. The loci $\L_\bUpsilon$ will be described in~\S\ref{ss:short:summary}.  Main Theorem~\ref{mainthm:1:short} incorporates several fundamental consequences stated in~\S\ref{ss:intro:applic} together with a few conceptual remarks. For historical background, key conjectures, and an outline of the paper, see \S\ref{Sec:Hist}.

As mentioned, the paper focuses on Yoccoz maps in $\L_{\bUpsilon}$. However, our methods are amenable to numerous extensions. Many of these extensions are straightforward, while others present varying degrees of difficulty. We outline these directions in~\S\ref{ss:cnj:SpClass}. We hope that from now on, the higher degree-polynomial dynamics and transcendental dynamics (at least in the Speiser class with finite order of growth)  can be developed in parallel towards the full resolution of the Density of Hyperbolicity Conjecture, and beyond.

\subsection{Illustrative example: Entire Rabbits}\label{ss:entire_rabbits} 
\begin{figure}[p]
\centering
\includegraphics[width=.95\textwidth,  trim={10 10 10 10}, clip]{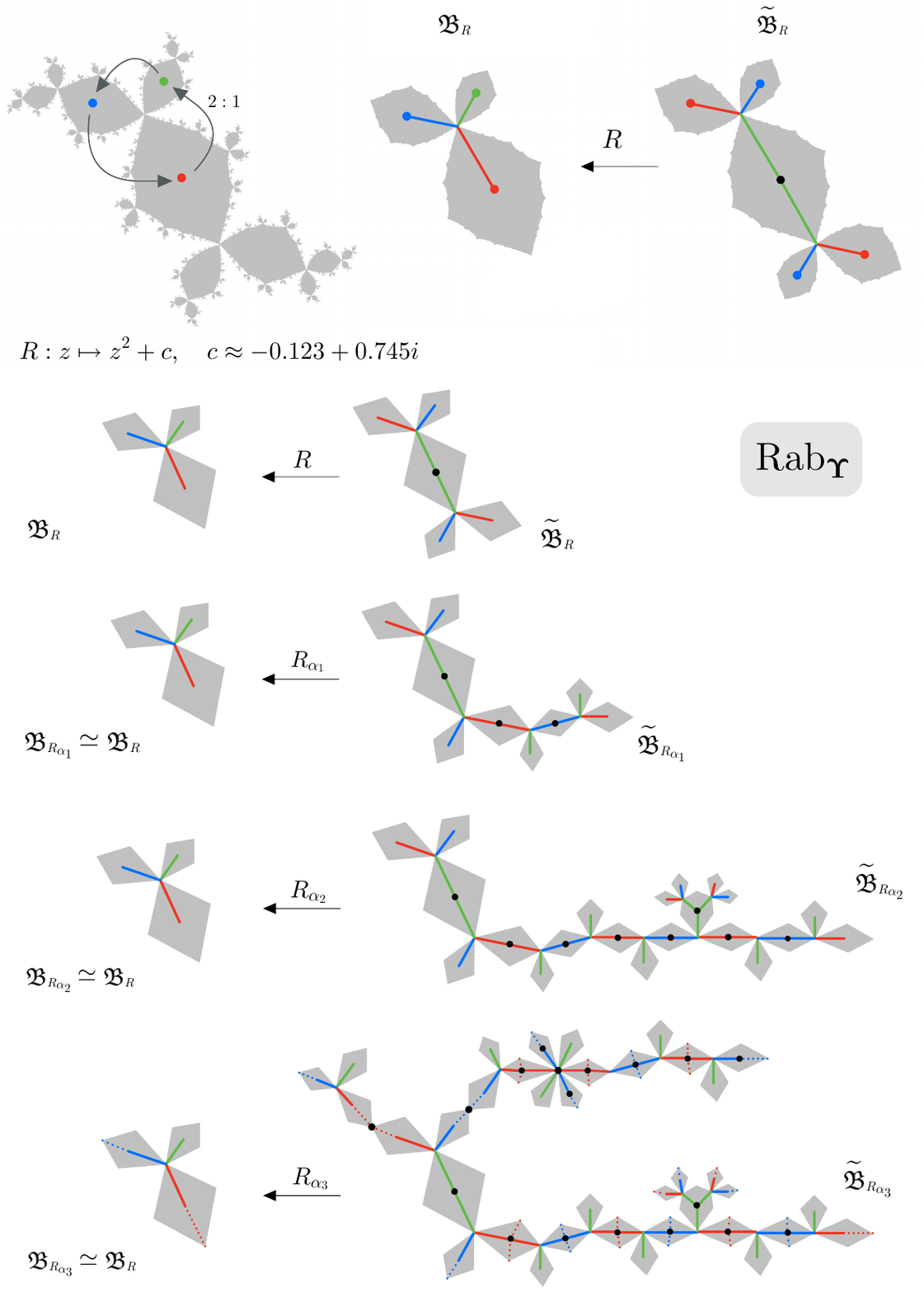}
\caption{The family of Entire Rabbits $\text{Rab}_{\bUpsilon}$. The colors of the edges in the ``skeletons'' of bushes and ivies indicate the mapping pattern of the corresponding ivy $\tB_{R_{\alpha_i}}$ onto the bush $\B_{R_{\alpha_i}} \simeq \B_{R}$. Critical points are marked with black circles.}
\label{Fig:Rabbits}
\end{figure}

As shown on  Figure~\ref{Fig:Rabbits}, we start with the Rabbit quadratic polynomial $R$. The postcritical set of $R$ is within three touching bubbles (the closures of periodic Fatou components); their union is a forward-invariant compact set, called the \emph{bush} $\B_R $ of $R$; such a name was introduced in~\cite{DLFeig}. The \emph{ivy} of $R$ is the full preimage $\tB_R := R^{-1}(\B_R)$ of $R$.

Next we want to construct a family  $\Rab_{\bUpsilon}$ of new entire Rabbit maps, transcendental or polynomial, obtained from $R$ by freezing the dynamics on the bush
\begin{equation}
\label{eq:1:ss:entire_rabbits}
\big[R_\alpha\colon \B_{R_\alpha}\selfmap\ \big]\ \simeq \ \big[R\colon \B_{R}\selfmap\ \big],\hspace{1cm} \forall R_\alpha \in \Rab_{\bUpsilon},
\end{equation}
and by ``blowing up'' the ivy, i.e., by introducing additional critical points that enlarge $\tB_{R_\alpha}\setminus \B_{R_\alpha}$ and increase the degree of the branched covering $R_\alpha\colon  \tB_{R_\alpha}\to  \B_{R_\alpha}$. Below, we will describe maps in $\Rab_\bUpsilon$ and their abstract \emph{combinatorial} counterparts $\Rab^\comb_\bUpsilon$ with a few minor ambiguities. 

Since the ivy $\tB_{R_\alpha}$ of $R_\alpha\in \Rab_{\bUpsilon}$ is a preimage of the frozen bush $\B_{R_\alpha}\simeq \B_{R}$~\eqref{eq:1:ss:entire_rabbits}, this ivy $\tB_{R_\alpha}$ is a finite or infinite union of touching bubbles organized in the form of a tree, where each bubble of $\tB_{R_\alpha}$ is mapped to a bubble of $\B_{R_\alpha}$ as a branched covering. The \emph{combinatorial data} of $R_{\alpha}$ contains 
\begin{itemize}
\item the combinatorial description of the tree of bubbles forming the ivy $\tB_{R_\alpha}$; and
\item the positions of all critical points relative to the natural Fatou coordinates of the associated bubbles obtained by lifting the B\"ottcher coordinates from $\B_{R_\alpha}$. 
\end{itemize}
Note that we allow well-understood continuous parameters in the combinatorial data, see Item~\ref{it:rem_combin} in~\S\ref{ss:short:summary}. In particular, the combinatorial data specifies the topological dynamics of $R_\alpha$ (together with the conformal dynamics in $\inter( \tB_{R_\alpha})$).

If an ivy is a finite tree of bubbles, then the Polynomial Realization Theory implies the existence of a unique polynomial realizing its combinatorial data. Main Theorem~\ref{mainthm:1:short} implies such realizations for all combinatorial data so that the associated ivies have tame control at infinity: \emph{roughly} (compare \S\ref{Sec:Density}), the tree of bubbles satisfies the $\mathbb B= (M, s, N)$ constraints: 
\begin{itemize}
\item[\setword{$(M)$}{item:M}] each bubble has degree at most $M$;
\item[\setword{$(s)$}{item:s}] the tree of bubbles goes to infinity in at most $s$ ``principal directions;'' and
\item[\setword{$(N)$}{item:N}] each bubble of an ivy is at distance at most $N$ from one of the ``principal directions''.
\end{itemize}
We refer to Figure~\ref{Fig:Counter} for the necessity of the additional assumption of combinatorial torrent resistance given in Item~\eqref{It:CTR} of Definition~\ref{Def:MUpsilon}.

In the paper, bushes are introduced as the non-escaping sets of a finite puzzle Markov map around postcritical sets; see~\S\ref{ss:intro:M} and Item~\ref{item:Bush} in~\S\ref{ss:short:summary}.

Let us comment on the main mechanism for realizing the combinatorial data $R^\text{comb}_\alpha$ with the constraint $\mathbb B$ as above. We truncate $R^\text{comb}_\alpha$ and construct a combinatorial approximation $R_{\alpha_n}^\text{comb}\to R_\alpha^\text{comb}$ so that the corresponding geometric realizations $R_{\alpha_n}$ converge (by the Main Theorem~\ref{mainthm:2:short}) to an entire map $R_\alpha$ that realizes $R^\text{comb}_\alpha$. In fact, we can embed all such entire rabbits $R_\alpha$ with the constraint $\mathbb B$ as above into $\L_{\bUpsilon}$ for an appropriate $\bUpsilon$ so that the geometric convergence of the $R_\alpha\in \L_{\bUpsilon}$ (locally on compact subsets of $\C$) is equivalent to the combinatorial convergence of their combinatorial data.

Already in this example, transcendental Rabbit entire maps are allowed to be postcritically infinite and, in fact, outside of the Speiser class. For example, we can place new additional critical points on the ivy $\tB_{R_\alpha}$ so that their images form a dense set (of critical values) in the bush $\B_{R_{\alpha}}$. 

\begin{remark}[Density of hyperbolicity in $\Rab_{\bUpsilon}$]\label{rem:Rab:DH} As a concept, the Density of Hyperbolicity is not yet well established outside of the Speiser class, as there might be several ways of specifying topology near infinity for the associated functional spaces. Main Theorem~\ref{mainthm:1:short} implies that the Density of Hyperbolicity holds with respect to the uniform convergence on compact sets of $\C$ for the maps in $\Rab_{\bUpsilon}$: they can be approximated by hyperbolic polynomials. Item~\ref{item:D} in~\S\ref{ss:intro:applic} provides a hyperbolic approximation by maps respecting the quasiconformal structure of the critical sets.
\end{remark}

\subsection{A priori bounds for maps in $\boldsymbol\L_{\bUpsilon}$}\label{ss:short:summary} In Items~\ref{item:Bush} and \ref{item:Ivy} below, we will describe infinite-dimensional loci $\L_\bUpsilon$ consisting of entire dynamical systems, polynomial or transcendental. We supply $\L_\bUpsilon$ with the topology of locally uniform convergence on compact subsets of $\C$. Transcendental maps in $\L_{\bUpsilon}$ are in the class, while polynomials in $\L_{\bUpsilon}$ provide dynamically meaningful approximations to the transcendental ones, see Main Theorem~\ref{mainthm:1:short}.

As we have mentioned above, we view $\L_\bUpsilon$ as an adaptation of the concept of polynomial limbs in the class: in Item~\ref{item:Bush} we require that the postsingular set of $f\in \L_\bUpsilon$ is bounded and is within the non-escaping set, called the bush $\B_f$, of a finite puzzle Markov map. Often, such bushes do not exist in the presence of asymptotic paths. In this paper, we require that maps in the loci $\L_\bUpsilon$ \emph{do not contain} any asymptotic values; i.e., the postsingular and postcritical sets coincide.

In Item~\ref{item:Ivy}, we require that the chosen finite puzzle Markov partition around the bush $\B_f$ lifts to a possibly infinite puzzle Markov partition around the preimage of the bush, called the \emph{ivy} $\tB_f=f^{-1}(\B_f)$. We will require that the combinatorics of this puzzle partition around the ivy satisfies constraints similar to Items~\ref{item:M},~\ref{item:s},~\ref{item:N} in the entire Rabbit example of~\S\ref{ss:entire_rabbits}. Combinatorially, maps in $\L_\bUpsilon$ arise from polynomials by developing finitely many ends in the ivy of uniform width; see Figure~\ref{Fig:EL_Upsilon'} for an illustration.

In short, $\bUpsilon$ fixes the combinatorial choice of the initial puzzle Markov partition and the combinatorial constraints of the structure of the ivy; see~\S\ref{ss:intro:M} for details. By Definition~\ref{Def:MUpsilon}, an entire map $f$ is in the \emph{locus $\L_{\bUpsilon}$} if:
\begin{itemize}
\item[\setword{($\B$)}{item:Bush}] The postcritical set $P_f$ of $f$ is bounded and admits a finite puzzle Markov partition $\Y^1_{B,f}$ around it. The combinatorics of $\Y^1_{B,f}\simeq: \Y^1_{B}$ is frozen and is encoded in $\bUpsilon$. The non-escaping set of $f\mid \Y^1_{B,f}$ is called the \emph{bush} $\B_f\supset P_f$ of $f$; see Figures~\ref{Fig:DfnBush} and~\ref{Fig:RealBush} for illustrations.
\item[\setword{$(\tB)$}{item:Ivy}] The full preimage $\Y^1_{f} := f^{-1}\circ f\big(\Y^1_{B,f}\big)$ of $f\big(\Y^1_{B,f}\big)=:\Y^0_f$ can have at most finitely many tame ends, where the tameness is also encoded in $\bUpsilon$: the skeleton of $\Y^1_{f}$ has at most finitely many ends of ``uniform width'' and has vertices of uniformly bounded degrees.
\end{itemize}

All critical points of $f\in \L_\bUpsilon$ are in its ivy $\tB_f$. Given $T\in \N$, we set 
\begin{equation}
\tB_{\le T, f}:= \tB_f\cap \Y^1_{\le T,f}
\end{equation} to be the \emph{truncation} of $\tB_f$, where $\Y^1_{\le T, f}$ consists of puzzle pieces in $\Y^1_f$ that are at the combinatorial distance at most $T$ from $\Y^1_{B,f}$ with respect to the graph metric on the skeleton of $\Y^1_f$; see Figure~\ref{Fig:EL_Upsilon'}.

The key result of the paper introduces certain \emph{a priori} bounds to quasiconformally control $\tB_{\le T, f}$; for \emph{Yoccoz combinatorics} (i.e., no infinitely renormalizable critical points, no neutral periodic cycles) the \emph{a priori} bounds can be stated as follows:

\begin{ShortKeyTheorem}[Theorems~\ref{thm:key} and~\ref{thm:key:2}]
\label{mainthm:2:short}
 If two Yoccoz maps $f,g\in \L_{\bUpsilon}$ have combinatorially equivalent truncated ivies $\tB_{\le T, f}, \tB_{\le T, g}$, then there is a quasiconformal homeomorphism 
\[
h_T\colon \C\to \C,\hspace{1cm} h_T\Big(\tB_{\le T, f}\Big)=\tB_{\le T, g}
\]
that is equivariant on $\tB_{\le T, f}$ and such that the dilatation of $h_T$ is independent of $T$ (it depends only on $\bUpsilon$ and is uniform over combinatorial neighborhoods; see Item~\ref{item:L_Yoccoz:2} of Theorem~\ref{thm:key:2}).
\end{ShortKeyTheorem}

Since we exclude neutral periodic cycles, every critical point is either in the Julia set or in the basin of an attracting periodic point in the Fatou set. By \emph{Combinatorial Data of a Yoccoz map $f\in \L_\bUpsilon$}, we mean:
\begin{itemize}
\item[\setword{($F$)}{item:Fat}] \emph{Fatou data:} Fatou classes of attracting cycles; and
\item[\setword{($J$)}{item:Jul}] \emph{Julia data:} landing patterns of periodic pre-periodic external and internal rays.
\end{itemize}
In short,~\ref{item:Jul}  encodes the combinatorial structure of bushes and ivies, while~\ref{item:Fat} encodes the Fatou positions of critical points in the attracting basins.  In \S\ref{SSec:Comb}, Item~\ref{item:Jul} is stated in terms of puzzle partitions refining $\Y^1_{f}, \Y^0_f$ so that their combinatorics  on bushes (encoded by $\Y^1_{\le 0, f}, \Y^0_f$) is frozen within the locus $\L_\bUpsilon$. In the Yoccoz case, this naturally leads to the notions of combinatorial equivalence and convergence, as well as to the combinatorial counterpart $\L^\comb_\bUpsilon$ of $\L_\bUpsilon$. In the paper, we specify $\L^\comb_\bUpsilon$ only in the Yoccoz case as a collection of abstract combinatorial data encoding~\ref{item:Jul} and~\ref{item:Fat}. In~\S\ref{ss:cnj:SpClass}, we conjecture that the notion $\L^\comb_\bUpsilon$ can be extended to non-Yoccoz cases so that Main Theorem~\ref{mainthm:1:short} still holds in an appropriate sense.

\subsection{Applications of the main results}\label{ss:intro:applic}

As we have mentioned, Main Theorem~\ref{mainthm:1:short} yields various fundamental consequences. We list them below as Items~\ref{item:A}--\ref{item:D}; these items will be proved as Theorems~\ref{thm:Approx}, ~\ref{thm:main:A},~\ref{thm:main:C},~\ref{thm:main:B}, and~\ref{thm:main:D} in~\S\ref{Sec:Approximation}, \S\ref{Sec:Thurston}, and \S\ref{Sec:Density}.

\begin{enumerate}[label=\text{(\Alph*)},font=\normalfont,leftmargin=*]
\item \label{item:Appr} {\it Approximation Theorem}: for every transcendental Yoccoz-type $f^\comb\in \L_{\bUpsilon}^\comb$ and every polynomial sequence $f_n^\comb \in  \L_{\bUpsilon}^\comb$ exhausting $f^\comb$, complex polynomials $f_n$ converge to a transcendental map $f$ realizing $f^\comb$ in a dynamically meaningful way.
\item 
\label{item:A}
{\it Realization Theorem}: for every $\bUpsilon$, all Yoccoz-type combinatorics are realized in $\L_{\bUpsilon}$.
\end{enumerate}

\begin{enumerate}[label=\text{(\Alph*)},font=\normalfont,leftmargin=*, start=3]
\label{item:C}
\item {\it Parameter and Dynamical Rigidity}: Yoccoz maps in $\L_{\bUpsilon}$ are conformally rigid. Their bushes are compact, connected, and locally connected.
\item 
\label{item:B}
{\it Thurston Realization Theorem}: a topological branched covering $f\colon (\R^2,A)\selfmap$ with finitely many ``tame ends'' in its line complex (again, asymptotic values are excluded) is geometrically realized as $f\simeq \hat f\colon (\C,\widehat A)\selfmap$ if and only if $f$ admits no Levy cycles.
\item\label{item:D}
{\it Density of Hyperbolicity}: Every Yoccoz-type map $f\in \L_{\bUpsilon}$ can be approximated by subhyperbolic maps $f_n\in \L_{\bUpsilon}$ locally uniformly on compact subsets of $\C$. Moreover,
\begin{itemize}
\item  If $f$ is in the Speiser class $\mathcal S$, then $f_n$ and $f$ can be assumed to be quasiconformally equivalent in the sense of Eremenko and Lyubich.

\item For a general $f$, the approximation $f_n$ of $f$ can be chosen to respect the quasiconformal structure of the critical set of $f$ as in Statement~\eqref{item:5:main:D} of Theorem~\ref{thm:main:D}.
\end{itemize}
Subhyperbolic approximations can be replaced by hyperbolic ones by considering maps outside of $\L_{\bUpsilon}$, see Theorem~\ref{thm:main:D}. 
\end{enumerate}

\vspace{0.1cm}

\noindent {\bf Remarks:}

\vspace{0.1cm}

\begin{enumerate}[label=\text{(\arabic*)},font=\normalfont,leftmargin=*]
\item Items~\ref{item:Appr},~\ref{item:A},~\ref{item:B},~\ref{item:D} rely in an essential way on the \ap bounds in Main Theorem~\ref{mainthm:2:short}.
\item Item~\ref{item:C} is an application of the rigidity results in \cite{CDKvS} and \cite{LasseActa} and does not require Theorem~\ref{mainthm:2:short}. We note that the Near-Degenerate Regime (introduced in~\cite{KL09, KLUnicr}) is used in~\cite{CDKvS}. 

\item \label{it:rem_combin} In its strictest sense, \emph{combinatorics} refers to discrete structures (e.g., graphs). Often the concept of combinatorics is extended to include continuous parameters (e.g., weighted graphs). In the paper, we allow \emph{combinatorial data} to contain well-understood continuous parameters such as positions of critical values in the Fatou components relative to their natural coordinates.

\item 
\label{It:Kiwi} It has been somewhat of a folklore that Thurston realization can be elevated to non-PCF polynomials via approximations by finite combinatorics (e.g., PCF polynomials). A convenient framework for such elevation (in terms of rational laminations) was designed in the work of Kiwi~\cite{Kiwi}; see~\S\ref{ss:TRT} for details.

\item In fact, the \ap bounds in Main Theorem~\ref{mainthm:2:short} can be applied to extend the Kiwi's framework in Item~\ref{It:Kiwi} beyond the Yoccoz case. This is beyond the scope of the current paper and can be a subject for future investigations; cf,~\S\ref{sss:beyond.Yoccoz}.

\item As far as we know, before Item~\ref{item:A} there have been no transcendental parameter families where the realization of Yoccoz maps was achieved with control on the postsingular set; see~\S\ref{ss:TRT} for details.

\item Devaney, Goldberg, and Hubbard put forward a program to dynamically relate transcendental maps to their polynomial approximations \cite{BDH+, DGH}. Such a dynamical approximation is available for postsingularly finite entire maps~\cite{KolyaBernhardMala}. The definition of $\L_{\bUpsilon}$ is in part motivated by this program: Main Theorem~\ref{mainthm:1:short} incorporates such approximations for Yoccoz maps.

\item\label{main.rem:8} In the paper, we define $f^\comb$ only in the Yoccoz case; see~\S\ref{Sec:CombClass}. We leave the definition open for non-Yoccoz combinatorics; see~\S\ref{ss:cnj:SpClass} as well as Conjectures~\ref{conj:L_bUpsl:Tt:rigid} and \ref{conj:full:L_b}. Similarly, we will not define $\L_\bUpsilon^\comb$ in full but \emph{only specify} its Yoccoz part so that Theorem~\ref{mainthm:1:short} holds; see also Items~\ref{item:Fat} and ~\ref{item:Jul} after Theorem~\ref{mainthm:2:short}. In fact, we define the Yoccoz maps in $\L_\bUpsilon^\comb$ as the ones contained in the ``combinatorial closure'' of subhyperbolic polynomials in $\L_\bUpsilon$ (the former are well-understood); see the beginning of \S\ref{Sec:CombClass} and references therein.
\end{enumerate}

\subsection*{AI Statement.} AI tools were not used for writing this paper beyond language correction and light polishing in a few places. No generative AI tools were used to produce any mathematical ideas or proofs. No Figures were produced by AI tools. 

A preliminary version of this paper became available and was distributed in Fall 2025. It contained a complete proof of Theorem~\ref{mainthm:2:short}, the main \emph{a priori} bounds, and outlines of the applications.

To the best of our knowledge, as of early December 2026, LLMs have not yet had a significant impact on the renormalization theory in 1-D Complex Dynamics (dealing with postcritically infinite maps), the paper's subject.

On November 20, 2026, S. van Strien~\cite{vSComplex} announced that the proof of the Transcendental Thurston Realization Theorem for \emph{all} complex postsingularly finite entire maps was found with AI assistance. Soon after, an extension of the theorem to \emph{all} postsingularly finite meromorphic maps, also found with AI assistance, was announced in~\cite{BDPR}. A formal verification of the results in \cite{BDPR} in Lean was subsequently announced in~\cite{LasseLean}.

\subsection*{Acknowledgment} The results of the paper were announced in August 2025 by the second author (DKO Workshop and Summer School on Transcendental Thurston Theory, The University of Manchester, August 26-29) and in October 2025 by the first author (Quasiworld Pacific Seminar).% A preliminary version of this paper was distributed in Fall 2025.

We thank Misha Lyubich and Lasse Rempe for some useful comments and feedback on the earlier versions of the paper.

The first author is partially supported by Agencia Estatal de Investigaci\'on grants PID2023-147252NB-I00, CNS2025-166633, Maria de Maeztu Excellence Grant CEX2020-001084-M, and by Ag\`encia de Gesti\'o d'Ajuts Universitaris i de Recerca (AGAUR) of the Generalitat de Catalunya grant number 2025 SGR 00322. He also wishes to warmly thank the members of the Institute for Mathematical Sciences at Stony Brook for the hospitality during many enjoyable visits when this paper was written. The second author was partially supported by the Simons Fellows grant and by the NSF grants DMS 2055532 and DMS 2246485.

%%%%%%%%%%%%
\section{Historical Remarks, Conjectures, and Outline}
\label{Sec:Hist}
%%%%%%%%%%%%

In~\S\ref{ss:History},~\S\ref{ss:History:TD}, and~\S\ref{ss:TRT}, we give some historical background on key developments in Complex Dynamics directly related to the current paper. In~\S\ref{ss:cnj:SpClass}, we recall fundamental questions and conjectures from Polynomial Dynamics and argue that they naturally extend to loci $\L_\bUpsilon$, see Item~\ref{item:Q:7}, and beyond. In~\S\ref{ss:intro:outline} we outline the \emph{Feedback Loop}, shown in Figure~\ref{Fig:Degeneration}, --- our leading mechanism for establishing \ap bounds (Main Theorem~\ref{mainthm:2:short}) in the Near-Degenerate Regime.

\subsection{Comments about Polynomial Dynamics}
\label{ss:History}

Various ideas in Complex Dynamics emerged from studying the Logistic Family
\begin{equation}
\label{eq:LoggFam} x \ \mapsto \ \lambda x(1-x) ,\hspace{1cm} x\in [0,1],\sp  \lambda \in [0,4]
\end{equation}
in an attempt to understand the \emph{chaos} phenomenon (e.g., Ulam, Neumann in the 1940s, Lorenz, Myrberg, Sharkovsky in the 1960s, Misiurewicz, Guckenheimer in the 1970s). The Combinatorial Theory of the  Logistic Family was designed by Milnor and Thurston in the late 1970s. Consequently, it has been shown that all combinatorics (in terms of kneading sequences) in~\eqref{eq:LoggFam}  are realized. 

One of the turning points in Dynamical Systems was the discovery of period-doubling universality in the mid 1970s by Feigenbaum~\cite{F1,F2} and, independently, by Tresser and Collet~\cite{CT,TC}. The first computer-assisted proof of this universality was presented by Lanford~\cite{Lan} in the early 1980s. A computer-free proof, with numerous extensions to other cases, has only been achieved with the use of \emph{complex} methods.

In the 1980s, Douady and Hubbard developed the foundational theory of quadratic polynomials and the Mandelbrot set $\M$ --- the complexification of the Logistic  Family~\eqref{eq:LoggFam}. In particular, they provided a complete combinatorial description of $\M$ and its small copies, and showed that all combinatorics are realized. Uniqueness of the realization is equivalent to the MLC Conjecture --- a natural conjecture put forward by Douady and Hubbard that has been guiding the development of Complex Dynamics ever since.  

Using the framework of the Douady--Hubbard quadratic-like families, Sullivan initiated (in the late 1980s -- beginning of the 1990s) the development of complex Renormalization Theory for the Logistic Family~\eqref{eq:LoggFam} \cite{Sullivan}. The importance of this new theory was amplified when Yoccoz (in the early 1990s,~\cite{HY}) established the MLC at all non-infinitely quadratic-like renormalizable parameters of $\M$.  In the follow-up research, a complete renormalization theory has been developed for the Logistic Family~\eqref{eq:LoggFam} \cite{McM2,McM3,LyuMilnor,  LyuActa,GS} culminating in the ``regular vs stochastic'' dichotomy \cite{LyuRegSt}; i.e., the Logistic Family became the first natural family outside of the hyperbolic setting for which chaos was well understood. Later, the dichotomy was refined into ``regular vs Collet--Eckmann'' in \cite{AM}. We recall that the classical ergodic theory for hyperbolic maps (e.g., SRB measures) emerged in the 1970s.

In parallel, the foundations of parabolic and Siegel renormalization were established in \cite{McMSiegel, Shi:ann}. Consequently, a meta-principle has been accepted that the MLC should follow from appropriate forms of \ap bounds; see~\cite[\S1.5]{DL_Uniform} for details. We also refer to \cite[Section 1]{CDKvS}, \cite{FvS}, \cite{LyuBook} (notes after chapters), and \cite[Chapter VI]{RealBook} for more details regarding historical background.

In the 2000s, various deep results for the Logistic Family were extended to more general classes of real analytic maps \cite{ALdM, C, KSS,KSS-density}. Such important extensions were possible thanks to \emph{real bounds}; see \cite{RealBook, CvS} for more background on real bounds and references therein.

An important step in the development of the theories mentioned above was the incorporation of Yoccoz puzzle techniques into the renormalization framework by means of principal nests~\cite{LyuActa}. This point of view has been instrumental in extending Yoccoz results to \emph{higher-degree complex} polynomials~\cite{KLUnicr, AKLS,KvS09,CDKvS}. Such an extension became possible only with the development of the Near-Degenerate Regime~\cite{KL09}. Unlike the degree two case, there are non-trivial renormalization limits (of generalized polynomial-like type) for higher degree polynomials of Fibonacci type. Such renormalization limits imply that the moduli of annuli in the principal nests \emph{do not} grow --- this obstructs the original Yoccoz argument based on the Gr\"otzsch inequality. Fibonacci renormalization has been intensively studied in the framework of Real Dynamics \cite{LM, LyuActa,Sm1,Sm2,Sm3}.

 Recently, the  Near-Degenerate Regime has been introduced in Neutral Dynamics~\cite{DL_Uniform} which is a subject with its own rich history \cite[\S1.3]{DL_Uniform}. Remarkable breakthroughs in neutral complex dynamics emerged with the development of the Inou--Shishikura near-parabolic renormalization theory in the mid-2000s~\cite {IS}. One spectacular application of this theory was the construction of Julia sets of positive area~\cite{BC,AL-posmeas}. 
 
 \subsection{Comments about Transcendental Dynamics} \label{ss:History:TD} 
It has long been observed that dynamics near neutral periodic points is strikingly similar to Transcendental Dynamics. For instance, the Julia sets at Cremer points look similar to “Cantor bouquets” --- the Julia sets of certain exponential maps~\cite{DG}. This was a guiding idea for Shishikura’s seminal work~\cite{Shi:ann}. The similarity between Neutral and Transcendental dynamics was broadly advertised in numerous talks by Shishikura, Epstein, Rempe, and others. The connection became explicit with the development of pacman (i.e., near-Siegel) Renormalization Theory~\cite{DLS};  see~\cite[\S1.4]{DL_GAFA} for an overview.

 Transcendental Dynamics has many similarities as well as many striking differences with Rational Dynamics. Examples of similarities include the Fatou--Julia decomposition of the dynamical plane going back to Fatou. On the other hand, already the basic classification of the connected components of the Fatou set differs in the transcendental setting. The first examples of what are now known as Baker domains were constructed by Fatou. (Baker showed that all such domains are simply connected for entire maps.)  Examples of wandering Fatou components were constructed by Baker in the 1970s \cite{BakWD1, BakWD2}. With the introduction of Approximation Theory in the 1980s, many more examples of wandering and Baker domains were constructed~\cite{ELKharkiv, ELApprox}. See also~\cite{He}. In the Eremenko--Lyubich class (i.e., when the singular set is bounded), wandering domains were constructed by Bishop in the 2010s using new quasiconformal folding techniques \cite{Bi} (see also \cite{MS}).

For rational maps, the Fatou--Julia problem on the non-existence of wandering domains had been open until the celebrated work by Sullivan~\cite{Sull:no:wand} in the mid 1980s. The result is now considered an entry point of Ahlfors' quasiconformal theory into complex dynamics. In the 1980s, various quasiconformal techniques were introduced in the transcendental setting in a seminal work by \cite{ELParamSpace}. In particular, they proved a transcendental version of the no-wandering theorem in the Speiser class (i.e., when the singular set is finite). See also an independent work by Goldberg--Keen \cite{GK} and the recent results \cite{DPU, PRW, Ye} on the non-existence of bounded orbit wandering domains for entire and meromorphic maps (their methods also give an alternative proof of the non-existence of wandering domains in the Speiser class).  

One of the fundamental differences between transcendental entire and polynomial settings is the nature of the escaping set. For polynomials, the escaping set is open and is naturally foliated by external rays and equipotentials. This forms a foundation for numerous deep results in Polynomial Dynamics as discussed above. For transcendental entire maps, the escaping set is never open. Motivated by the work of Eremenko and Lyubich \cite{Erem, ELSurvey}, and Devaney and Krych \cite{DK}, a program emerged to understand various structures within such non-open escaping sets. 

We refer the reader to the surveys \cite{SchTD, Six, BRSurvey} for more details and references regarding recent developments and aspects in Transcendental Dynamics. 

As it was mentioned above, a longstanding expectation is that important tame classes of entire maps can be understood with precision comparable to the polynomial case. Important results supporting this vision include the existence of curves in the escaping sets of finite-order maps \cite{RRRS}, the rigidity of the escaping dynamics \cite{LasseActa}, the landing theorem in the postsingularly bounded case \cite{AnnaLasse} (see also \cite{BenL}), various combinatorial and geometric results in the exponential family (see, e.g., \cite{BDH+, BR, Be, BeRigidity, DFJ, RS, RS2, SchExp} and references therein, as well as the surveys mentioned above). A primary bottleneck towards this vision has been the absence of sufficiently general Transcendental Realization Theory; its current status will be discussed in~\S\ref{ss:TRT}.

%%%%%%%%%%%%%%%%%%%%%%%%%%%%%%%%%%%%%%%%%%%%%%%%%%%%%%%%
%%%%%%%%%%%%%%%%%%%%%%%%%%%%%%%%%%%%%%%%%%%%%%%%%%%%%%%%

\subsection{Comments about Realization Theory} \label{ss:TRT} The realization of complex polynomials can be achieved in \emph{two stages}: first, by realizing postcritically finite (PCF) polynomials, and second, by approximating non-PCF polynomials with PCF maps. 

The first stage is achieved by Thurston realization theorem~\cite{DH:Thurst}, one of the cornerstones of Complex Dynamics. It provides a criterion to realize PCF branched coverings of the sphere as PCF rational maps. In the case of PCF topological polynomials, the realization condition is easy to check: obstructions can only be degenerate Levy cycles. 

Thurston's theorem on the realization of PCF maps is a geometrization-type result; its statement and proof (based on iteration on Teichm\"uller space) are related to geometrization of $3$-manifolds and surface automorphisms; see \cite{McM3, Kap, Bill, ThOverview}.

It has been somewhat of a folklore that Thurston realization can be elevated to non-PCF polynomials via approximations by finite combinatorics (e.g., PCF polynomials). (The case of the Mandelbrot set is classical and is a part of the foundational theory of the Mandelbrot set developed by Douady and Hubbard in the 1980s.) In the multicritical case,  the foundation of the realization theory (in terms of rational laminations) was laid in the work of Kiwi~\cite{Kiwi}. Thanks to the rigidity results \cite{HY, KLUnicr, AKLS, KSS, KvS09}, the case of Yoccoz polynomials is now complete.

The finiteness of the degree plays a crucial role in Thurston's original proof of the realization result for PCF branched covers of the sphere. For instance, it is used to show the equivalence of divergence in the Moduli and Teichm\"uller spaces. The first big success towards the extension of Thurston's realization theory to the postsingularly finite (PSF) transcendental setting was achieved by Hubbard, Schleicher, and Shishikura~\cite{HSS} in the case of PSF exponential maps (one asymptotic tract, no critical points). They introduced a novel argument based on the analysis of rescaled limits of quadratic differentials. It took more than a decade to extend their approach. Next substantial progress was achieved for the error families of maps 
\begin{equation*}
\label{eq:error:maps}  E_{p}(z) \ =\ \int_0^z e^{p(\xi)} d\xi,\hspace{2cm}  \text{$p(\xi)\ $ is a polynomial,} 
\end{equation*}
(finitely many asymptotic tracts, no critical points) by Shemyakov in his PhD thesis~\cite{Sh}. A key mechanism relies on justifying that any rescaled limit of  $(E_{p_n})_n$ (together with corresponding quadratic differentials) is again a map $E_{p_\infty}$ in the same family.

Recently, Schleicher has announced a significant development of Transcendental Thurston Theory for structurally finite maps
\begin{equation*}
\label{eq:error:maps}  E_{p,r}(z) \ =\ \int_0^z r(\xi) e^{p(\xi)} d\xi,\hspace{1cm}  \text{$p(\xi)\ $ is a polynomial, $\ r(\xi)\ $ is rational} 
\end{equation*}
(finitely many asymptotic tracts and critical points) by combining and extending ideas from~\cite{DH:Thurst, HSS, Sh}, see details in his conference presentations \cite{SchTTT}. 

As we have already mentioned, the realization of non-PSF combinatorics has been mostly beyond the reach of the existing techniques. Unlike the polynomial case, the orbits of singular values of a transcendental map can oscillate between infinity and a compact subset of $\C$. In such an oscillating regime, no version of the Douady--Hubbard landing theorem is available beyond dimension-one slices. This is one of the obstacles to the realization of non-PSF combinatorics as sequential limits of PSF approximating sequences. Even more: the approximating sequence may potentially diverge to infinity. 

 For the exponential family, an alternative approach was designed by Rempe and Schleicher \cite{RS, RS2, RS3} (see also the work of Benini \cite{BeRigidity}). They first realized parameter rays (where singular orbits escape) and then justified the correct structure of wakes in the parameter space. Within parameter wakes, the associated dynamic rays move holomorphically by the $\lambda$-lemma of Ma\~n\'e--Sad--Sullivan and Lyubich. This implies the realization of non-PSF landing patterns without explicit control of the corresponding dynamical planes. Such a recipe is available only for one-dimensional spaces (see, e.g., \cite{SchCos}). Recently, Bogdanov \cite{Bo} established various realization results for compositions of the exponential map with polynomials via an iteration in the infinite-dimensional Teichm\"uller space.

 The realization of real transcendental combinatorics (both PSF and non-PSF) has been announced by van Strien~\cite{vS}. The realization of transcendental PSF maps with $4$ postsingular points was proved in a recent work by Prochorov \cite{Kolya}. Also, in \cite{KolyaBernhardMala}, dynamically meaningful polynomial PCF approximations were constructed for holomorphic PSF transcendental maps. 

Finally, we note that Dylan Thurston \cite{Dylan} developed an alternative approach to realizing PCF combinatorics for rational maps with the non-empty Fatou set, based on conformally realizing the dynamics in a neighborhood of the Julia set.

%%%%%%%%%%%%%%%%%%%%%%%%%%%%%%%%%%%%%%%%%%%%%%%%%%%%%%%%%%%%%%%%%%%%%%%%%
\subsection{Questions and Conjectures}\label{ss:cnj:SpClass} 
%%%%%%%%%%%%%%%%%%%%%%%%%%%%%%%%%%%%%%%%%%%%%%%%%%%%%%%%%%%%%%%%%%%%%%%%%

Below we first recall main questions and conjectures for Polynomial Dynamics (Items~\ref{item:Q:1} -- \ref{item:Q:6}) and then discuss their extensions to the transcendental setting of $\L_\bUpsilon$ (Item~\ref{item:Q:7}), Speiser Class (Items~\ref{item:Q:8} and~\ref{item:Q:9}), and beyond (Item~\ref{item:Q:10}).

Recall that the MLC conjecture states the equivalence of the Mandelbrot set $\M$ and its combinatorial model $\M^\comb$. Let us denote by $\M_{z^d+\dots}$ the connectedness locus of degree $d\ge 2$ polynomials, where $\M_{z^2+c}\equiv \M$. There are well-known challenges to rigorously defining an abstract combinatorial model $\M^\comb_{z^d+\dots}$ for $d\ge 3$ beyond Yoccoz combinatorics.

First, landing patterns of periodic and pre-periodic rays (Item~\ref{item:Jul} in~\S\ref{ss:short:summary}) do not always distinguish neutral and infinitely renormalizable dynamics. For instance, a critical point can travel through a non-recurrent non-locally connected part of the Julia set; this would embed that non-locally connected part into the parameter plane. See a cubic example by  Inou in~\cite{I:exm} for a much more sophisticated mechanism. Despite this, the following natural refinement of the Density of  Hyperbolicity conjecture is widely expected:

\begin{itemize}
\item[\setword{(\rn{1})}{item:Q:1}] \emph{NILF Conjecture:} a polynomial Julia set has \emph{No} (non-trivial) \emph{Invariant Line Field}. 
\end{itemize}
It has also been the folklore conjecture:
\begin{itemize}
\item[\setword{(\rn{2})}{item:Q:2}] \emph{Topological Rigidity:} if two polynomials are topologically conjugate, then they are qc conjugate.
\end{itemize}
Items~\ref{item:Q:1} and~\ref{item:Q:2} would provide at least one recipe to define $\M_{z^d+\dots}^\comb$ \emph{as a set} (without topology) by including topological conjugacy classes of (some of) non-Yoccoz Julia sets. Thus it is natural to ask:

\begin{itemize}
\item[\setword{(\rn{3})}{item:Q:3}] Can a faithful combinatorial model $\M_{z^d+\dots}^\comb$ be constructed by introducing dynamically meaningful parameters (e.g., positions of critical points within non-locally connected parts of the Julia sets if they exist) in addition to Items~\ref{item:Jul} and~\ref{item:Fat} in~\S\ref{ss:short:summary}?
\end{itemize}

Another fundamental challenge is defining the abstract topology on $\M_{z^d+\dots}^\comb$ so that it becomes homeomorphic to $\M_{z^d+\dots}$. This challenge is closely related to the discontinuity of the Douady-Hubbard straightening map in higher degrees. All known examples arise from parabolic multicritical enrichment. Parabolic attracting basins are exactly where the continuity of the filled Julia set fails; it seems that at least two critical points are required for the parameter impact of the discontinuity of the filled Julia set:
\begin{itemize}
\item[\setword{(\rn{4})}{item:Q:4}] Is the Douady-Hubbard straightening map continuous away from multicritical parabolic parameters?
\end{itemize}
Therefore, one can hope for an abstract definition of the topology on $\M_{z^d+\dots}$ away from multicritical parabolic parameters. To bypass the multicritical parabolic obstacle, it is natural to enhance parabolic basins with towers of Lavaurs maps. During the straightening construction, Lavaurs maps should be used to bring the complex structure into the parabolic basins.  

\begin{itemize}
\item[\setword{(\rn{5})}{item:Q:5}] 
Is the enhanced Douady-Hubbard straightening map always continuous on towers of Lavaurs maps? Is it sufficient to consider partial towers of Lavaurs maps so that the last maps in the towers separate critical points?
\end{itemize}

It is conceivable that problems and questions in~\ref{item:Q:1} -- \ref{item:Q:5} can be (partially) resolved only with developing \ap bounds for the associated renormalizations:

\begin{itemize}
\item[\setword{(\rn{6})}{item:Q:6}]
\emph{Conjecturally,} appropriate \ap bounds exist for all maps in $\M_{z^d+\dots}$. These \ap bounds should provide a foundation to resolve problems and questions in~\ref{item:Q:1} -- \ref{item:Q:5}.
\end{itemize}

Problems in~\ref{item:Q:1} -- \ref{item:Q:5} have naturally extensions to the loci $\L_{\bUpsilon}$ and beyond. To provide more details, let us fix $\bUpsilon$; i.e., we fix a marked Markov partition for bushes and the combinatorial bound on the structure of the ivies. Then there is a certain degree $d\gg 1$ so that all bushes in $\L_\bUpsilon$ are (combinatorially) represented in $\M_{z^d+\dots}$. We write $d\succeq \bUpsilon$ and say that $d$ \emph{bounds} $\bUpsilon$. Then, with appropriate markings, $\L^d_{\bUpsilon}:= \L_\bUpsilon\cap \M_{z^d+\dots}$ can be viewed as a well-defined limb in $\M_{z^d+\dots}$. All maps in $\L_\bUpsilon$ should arise from $\L^d_{\bUpsilon}$ by blowing up ivies (i.e., adding critical points to ivies); compare to~\S\ref{ss:entire_rabbits}.

\begin{itemize}
\item[\setword{(\rn{7})}{item:Q:7}] Conjecture~\ref{conj:full:L_b} below implies that all loci $\L_\bUpsilon$ are compact (i.e., well-defined) with respect to uniform convergence on compact subsets of $\C$. Consider a sufficiently big $d\succeq \bUpsilon$ bounding $\bUpsilon$. Then Conjecture~\ref{conj:full:L_b} should eventually follow from appropriate \ap bounds (see Item~\ref{item:Q:6}) for $\M_{z^d+\dots}$ that imply the Torrent Rigidity for maps in $\L_{\bUpsilon}^d\subset \M_{z^d+\dots}$. \\\emph{Conjecturally,} problems and questions in Items~\ref{item:Q:1} -- \ref{item:Q:5} should have the same resolution for $\L_\bUpsilon, \L^\comb_\bUpsilon$ as for $\M_{z^d+\dots}, \M_{z^d+\dots}^\comb$.
\end{itemize}

Let us now discuss how loci $\L_\bUpsilon$ can be used in describing Speiser classes, still without asymptotic values. Consider such a finite dimensional class $\Ss^{\alpha}$ (e.g., $z\mapsto \lambda \sin z$) with tame behavior at the infinity (e.g., Items~\ref{item:M}, ~\ref{item:s},~\ref{item:N} in ~\S\ref{ss:entire_rabbits}). Consider $\L_{\bUpsilon}$ such that all bushes from $\L_{\bUpsilon}$ are represented in $S^\alpha$, and the tameness at infinity for $\bUpsilon$ and $S^\alpha$ is compatible.  We write $\alpha\succeq \bUpsilon$ and view $\L^\alpha_{\bUpsilon}:= \L_{\bUpsilon}\cap \Ss^\alpha$ as a \emph{rational limb} in $\Ss^\alpha$. Let us denote by $\M^\alpha\subset S^\alpha$ the set of maps in $\Ss^\alpha$ with bounded postsingular orbit. Unlike the polynomial case, we should expect that  $\M^\alpha$ is dense in $S^\alpha$. Because of various transcendental subtleties (e.g., unbounded attracting basins), many maps in $\M^\alpha$ are not in any rational limb. The setting of this paper can be adjusted to accommodate some but not all ``transcendental'' patterns.
\begin{itemize}
\item[\setword{(\rn{8})}{item:Q:8}] Can ``appropriate versions'' of $\L^\alpha_{\bUpsilon}$ be developed so that all maps in $\M^\alpha$  belong to at least one (generalized) limb? Do maps in $\M^\alpha$ provide a ``dynamically meaningful'' approximation to all maps in $\Ss^\alpha$?
\end{itemize}

To fully address questions in Item~\ref{item:Q:8}, one should develop techniques beyond the Feedback Loop discussed in~\S\ref{ss:intro:outline}. Let us state one possible version of~\ap bounds towards Item~\ref{item:Q:8}.

\begin{itemize}
\item[\setword{(\rn{9})}{item:Q:9}] 
For every Speiser class $\Ss^\alpha$ as above and every $f\in \Ss^\alpha$, does there exist a bound $K = K(f, \alpha)$ depending continuously on $f$ in $\Ss^\alpha$ such that the following holds? 

\begin{enumerate}[label=\text{($\rn{9}_{\arabic*}$)},font=\normalfont,leftmargin=*] 
\item\label{item:1:MC} There is a polynomial approximation $p_n\to f$ uniformly on compact subsets such that for every $n$ there is a $K$-qc map $h_n\colon \C\to \C$ between the dynamical planes of $f$ and $p_n$ so that $h_n$ is equivariant on the singular orbits of $f\mid \disk (n)$ and $p_n\mid h_n(\disk(n))$ until they escape $\disk (n)$ resp $h_n(\disk(n))$.

\item\label{item:2:MC} The sequence $p_n$ in Item~\ref{item:1:MC}  can be constructed in the dynamically natural way so that the limit operation $f=\lim_{n\to \infty} p_n$ leads to a satisfactory control of the dynamics of~$f$.
\end{enumerate}
\end{itemize}
Since~\ref{item:1:MC} concerns \emph{partial} singular orbits, a version of~\ref{item:Q:9} can also be asked for families with asymptotic values (e.g., $z\mapsto \lambda e^z$).

We recall (see~\S\ref{ss:History} and~\cite[\S1.4]{DL_GAFA}) that limiting Transcendental Dynamics naturally arises on the unstable manifolds of various (conjecturally, \emph{all}) polynomial renormalization schemes. Such dynamics on unstable manifolds can also be regarded as polynomial approximation; for example, for the classical Feigenbaum quadratic polynomial $p_\star(z)=z^2+c_\star$, the polynomial approximation takes the form
\begin{equation}
p_\star(z) \sp \leadsto \sp \sp   P^{t}_\star\ :=\ \lim_{n\to \infty}\left[p_{\star}^{2^n t}(z)\right]^{\text{rescaled}_n}\sp :\sp U_{t}\ \overset{\infty:1}{\longrightarrow} \ \C,
\end{equation}
where ``$\text{rescaled}_n$'' is the dynamical scaling $z\mapsto \mu_\star^n z$ at the critical point, $t=\frac{a}{2^m}$ is any dyadic number, and $U_{t}\ \overset{\infty:1}{\longrightarrow} \ \C$ is a $\sigma$-proper map from a dense subset $U_t$ of $\C$.

\begin{itemize}
\item[\setword{(\rn{10})}{item:Q:10}] What are natural general settings for the interplay between Polynomial and Transcendental Dynamics? 
\end{itemize}

\begin{figure}[t]
\centering
\includegraphics[width=1.1\textwidth, trim={30 40 30 30}, clip]{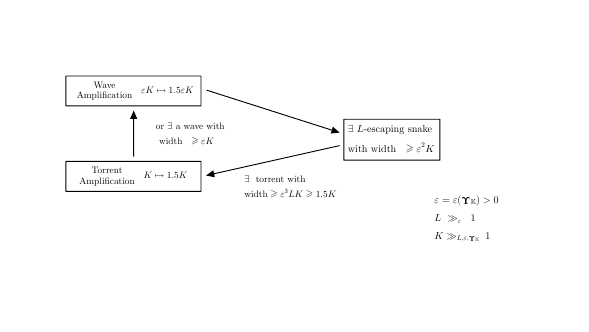}
\caption{The Feedback Loop between Waves, Torrents, and $L$-Escaping Snakes as the main degeneration parameters; see explanation in~\S\ref{ss:intro:outline}. Note that the Torrent and Wave boxes contain their own amplification sub-loops.}
\label{Fig:Degeneration}
\end{figure}

\subsection{Outline of the main Argument}\label{ss:intro:outline} It follows from the definition of a bush $\B_f$ and ivy $\tB_f$ that we have the following \emph{partial self-covering map} (i.e., a covering map from a smaller to a bigger domain):
\begin{equation}
\label{eq:part-self-cover}
f\colon \C\setminus \tB_f \longrightarrow \C\setminus \B_f \hspace{1cm}\text{ with }\sp\sp \C\setminus \tB_f \subset \C\setminus \B_f.
\end{equation}
Our central goal is preventing degeneration of the geometry of~\eqref{eq:part-self-cover}. We introduce three types of degeneration of~\eqref{eq:part-self-cover}, called \emph{waves, torrents,} and \emph{escaping snakes}. Most of the analysis in our paper is dedicated to justifying the \emph{Feedback Loop} between these parameters shown in Figure~\ref{Fig:Degeneration}.  This Feedback Loop implies that if one of the degeneration parameters is beyond a certain \emph{uniform} threshold $K\gg_{L,\varepsilon, \bUpsilon^+} \ 1$, then employing a variant of Kahn's principle ``If the life is bad now, then it was even worse yesterday,''
we can amplify degeneration following the loop; this will eventually contradict some initial \emph{non-uniform} geometric control of~\eqref{eq:part-self-cover}. 

The analysis of escaping snakes, waves, and torrents is presented in \S\ref{s:EscSnakes}, \S\ref{s:Waves}, and  \S\ref{s:Break ofTorrent} respectively; the final outcome is stated as Theorem~\ref{Thm:BoundsLevelN} in \S\ref{s:proof:bounds}. After Theorem~\ref{Thm:BoundsLevelN}, all subsequent analysis is done in the \emph{a posteriori} setting: resulting \emph{geometric bounds} are obtained without explicit dependence, unlike the linear dependence in the Feedback Loop. 

Let us provide some technical details. The source of the degree-independence in Main Theorem~\ref{mainthm:2:short} is the \emph{Abelian Covering Lemmas} stated in Appendix~\ref{s:Appendix:A}. These lemmas provide control of the geometry of the partial self-covering~\eqref{eq:part-self-cover} on scales shallower than that of $\B_f$. In particular, there is a precise \emph{Log-Rule} evaluating widths of wide families in $\C\setminus \tB_f$ on scales shallower than that of $\B_f$. Consequently, on scales shallower than $ \ B_f$, the ivy $\tB_f$ is essentially a tree controlled by the Log-Rule.   

Most of our analysis in the paper is dedicated to merging the control from the Abelian Covering Lemmas with the renormalization-type techniques dealing with the scales \emph{deeper} than that of $\B_f$. To achieve such a merging consolidation, we introduce three key degeneration parameters. All degeneration parameters are widths of certain laminations connecting combinatorially separated parts of the boundaries of bushes or ivies.
 Roughly speaking,
\begin{itemize}
\item[($\Vv$)] \emph{waves} are laminations in $\C\setminus \B_f$ above combinatorially substantial parts of $\partial^c \B_f$; their natural habitat is the scale of $\B_f$;
\item[($\Ss$)] \emph{escaping snakes} are laminations in $\C\setminus \B_f$ escaping from $\B_f$ and hitting $\tB_{\ge L, f}$ for a fixed big $L\gg 1$; they submerge in $\tB_{\le L, f}$ in a snake-like pattern; their natural habitat are the scales shallower than that of $\B_f$;
\item[($\Tt$)] \emph{torrents} are localized laminations that may travel through $\B_f$;  their natural habitat are the scales deeper than that of $\B_f$. 
\end{itemize}

Let us now elaborate on the mechanism behind the Feedback Loop shown in Figure~\ref{Fig:Degeneration}. We remark that the Torrent and Wave boxes contain their own amplification sub-loops.

Assume we have a wide wave $\Vv$ in $\C\setminus \B_f$ above a combinatorially substantial part of $\partial^c \B_f$. Such a lamination can be restricted to $\C\setminus \tB_f$ and pushed-forward under the covering $f\colon \C\setminus \tB_f \longrightarrow \C\setminus \B_f$. There are two cases:
\begin{enumerate}[label=\text{($\Vv_{\arabic*}$)},font=\normalfont]
\item\label{case:Vv1} either most of the curves in $\Vv$ do not hit $\tB_{\ge L, f}$;
\item\label{case:Vv2} or a small portion of $\Vv$ escapes and hits to $\tB_{\ge L, f}$.
\end{enumerate}
Case~\ref{case:Vv1} forms the \emph{Wave Amplification Sub-loop}: by applying restrictions and pushforwards, we obtain a wider wave $\Vv^{\new}$ of the same nature after finitely many iterates. The idea is similar to the Wave Lemma in~\cite{DLFeig}. Since passing to an iterate of~\eqref{eq:part-self-cover} (as it has been implemented in~\cite{DLFeig} in their setting) represents a substantial challenge (i.e., an iterate $f^k$ for $k\ge 2$ is of infinite order with infinitely many ends at infinity), we introduce a new notion of \emph{systems of waves} and run the amplification argument in this setting if Case~\ref{case:Vv1} persists. 

If Case~\ref{case:Vv2} occurs at any time during this iterative process, then we exit the amplification sub-loop of the Wave Lemma, and we obtain an escaping snake $\Ss$ whose width is at least $\varepsilon$ of the initial width of the starting wave.

It follows from the Abelian Covering Lemmas that an $L$-escaping snake $\Ss$ submerges roughly $L$-times a snake-like pattern into $\tB_{< L, f}$ before hitting $\tB_{\ge L, f}$. Therefore, $\tB_{< L, f}$ cuts the lamination $\Ss$ in roughly $L$ laminations overflowed by $\Ss$; at least one of these new sub-lamination $\widetilde \Tt$ is much wider (in terms of $L$) than $\Ss$. We emphasize that this is the global amplification in the Feedback Loop on Figure~\ref{Fig:Degeneration}: the amplification coming from the $L$ factor dominates the $\varepsilon^2$-factor appearing during the exit from the Wave and Torrent amplification sub-loops. 

To $\widetilde \Tt$ as above, we apply the pushforward, and regard its image $\Tt$ as a torrent of $\B_f$. Unlike $\Vv$ and $\Ss$, such a torrent $\Tt$ is much more delicate to deal with as it can submerge into the bush $\B_f$. 

In Definition~\ref {Def:TBS}, we will introduce a notion of \emph{Torrent Breaking Systems}. Theorem~\ref{Thm:TBSExists} constructs Torrent Breaking Systems for Yoccoz maps in $\L_{\bUpsilon}$. We employ such combinatorial preparation in~\S\ref{s:Break ofTorrent} to provide an iterative procedure that 
\begin{enumerate}[label=\text{($\Tt_{\arabic*}$)},font=\normalfont]
\item\label{case:Tt1} either finds a wider torrent $\Tt^{\new}$ from a given $\Tt$; 
\item\label{case:Tt2} or detects a wave with width of at least $\varepsilon$ of the width of $\Tt$.
\end{enumerate}
 Cases~\ref{case:Tt1} and~\ref{case:Tt2} are somewhat similar to Cases~\ref{case:Vv1} and~\ref{case:Vv2} above. In particular,  Case~\ref{case:Tt1} forms the \emph{Torrent Amplification Sub-loop}. This completes the technical outline.

  In fact, we will construct torrent-breaking systems for all maps away from the zero-entropy \emph{Molecule Regime} (roughly, away from infinitely renormalizable maps of satellite and neutral type). All maps possessing torrent-breaking systems are referred to as \emph{Torrent Rigid maps}.
 
 \begin{conj}[All maps in $\L_\bUpsilon$ are torrent rigid]\label{conj:L_bUpsl:Tt:rigid} By extending the notion of torrent-breaking systems, all maps in $\L_{\bUpsilon}$ possess a mechanism to break a torrent similar to~\ref{case:Tt1} and~\ref{case:Tt2}.
 \end{conj}

\begin{conj}[Theorem~\ref{mainthm:2:short} for all maps in $\L_\bUpsilon$] \label{conj:full:L_b} Assuming Conjecture~\ref{conj:L_bUpsl:Tt:rigid} is accomplished, the Feedback Loop Argument (Figure~\ref{Fig:Degeneration}) is applicable to all maps in $\L_\bUpsilon$ yielding a version of the Main Theorem~\ref{mainthm:2:short} in the full generality for $\L_\bUpsilon$.
\end{conj}

We anticipate that it is sufficient to establish the Torrent Rigidity required in Conjecture~\ref{conj:full:L_b} only for polynomials with a fixed degree $d\ \gg_\bUpsilon\ 1$, see Item~\ref{item:Q:7} in~\S\ref{ss:cnj:SpClass}.

%%%%%%%%%%%%%%%%%%%%%%%%%%%%%%%%%%%%%%%%%%%%%%%%%%%%%%%
%%%%%%%%%%%%%%%%%%%%%%%%%%%%%%%%%%%%%%%%%%%%%%%%%%%%%%%
\section{Loci $\L_\bUpsilon$ and preliminaries}\label{s:Prepar}
%%%%%%%%%%%%%%%%%%%%%%%%%%%%%%%%%%%%%%%%%%%%%%%%%%%%%%%%
%%%%%%%%%%%%%%%%%%%%%%%%%%%%%%%%%%%%%%%%%%%%%%%%%%%%%%%%

In this section, unless otherwise stated, $f \colon \C \to \C$ is an entire function without asymptotic values and with \emph{bounded} postcritical set $P_f$ defined as
\[
P_f := \overline{\{f^n(c) : n \ge 1, c \in C_f\}},
\]
where $C_f \subset \C$ is the set of all critical points of $f$.

\begin{itemize}
\item
In \S\ref{ss:intro:M2} we introduce and discuss an abstract concept of \emph{puzzle Markov maps} $f \colon \bbU \to \bbV$, $\bbU \subset \bbV$. These locally defined piecewise branched covering maps extend the concept of polynomial-like maps (generalized polynomial-like maps and box mappings). The non-escaping set of $f \colon \bbU \to \bbV$ is called the \emph{bush}.

\item
In \S\ref{SSec:InitialMarkov}, we assume that $f$ possesses a finite forward-invariant collection $\Rr$ of \emph{rays} co-landing at repelling periodic or pre-periodic points in pairs. With these rays, we define \emph{(untruncated) puzzle pieces} $\bY^n_f$ at depth $n \ge 0$ as closures of connected components of $\C \sm f^{-n}(\Rr)$. The puzzle pieces of depth $0$ and $1$ containing the postcritical set $P_f$ give rise to a puzzle Markov map $f \colon \Y^1_{B,f} \to \Y^0_f$, $P_f \subset \Y^1_{B,f} \subset \Y^0_f$ associated to $f$ and to the choice of $\Rr$.

\item
In \S \ref{SSec:Bush}, we use the puzzle Markov map $f \colon \Y^1_{B,f} \to \Y^0_f$ to define the \emph{bush} $\B_f$ of $f$. The construction of the bush is adapted and independent of possible extensions of $\Rr$ to a larger forward-invariant set $\Rr'$ of rays. The bush $\B_f$ is a forward-invariant continuum with $\B_f \supset P_f$. Its full preimage $\tB_f = f^{-1}(\B_f) \supset \B_f$ (can be unbounded) is called an \emph{ivy}. Further, in \S \ref{SSec:Special} we identify cut points on the bushes and ivies to mark some combinatorially relevant pieces (e.g., points where the components of $\tB_f \sm \B_f$ are attached to the bush).

\item
We combine our discussions from the previous subsections to give a formal definition of the loci $\L_\bUpsilon$ in \S \ref{ss:intro:M}. Maps in $\L_\bUpsilon$ are defined as those entire maps (no asymptotic values and the bounded postcritical set) possessing a finite puzzle Markov map around their postcritical set and such that the full preimage of the skeleton of the initial finite Markov partition (associated to the Markov map) is a tree with finitely many tame ends of uniform width.

\item
In \S\ref{ssec:YoccozDef}, we define \emph{Yoccoz-type entire maps} in our loci $\L_\bUpsilon$ as maps without neutral periodic cycles that are at most finitely many times renormalizable (in the sense of Douady and Hubbard). This definition mimics the classical definition of Yoccoz polynomials. 
\end{itemize}

%%%%%%%%%%%%%%%%%%%%%%%%%%%%%%%%%%%%%%%%%%%%%%%%%%%%%%%
\subsection{Markov maps} \label{ss:intro:M2}
%%%%%%%%%%%%%%%%%%%%%%%%%%%%%%%%%%%%%%%%%%%%%%%%%%%%%%%

Let $\bbV, \bbU \subset \C$ be a pair of closed Jordan disks, each of which is partitioned into finitely many closed Jordan disks $\bbV = \bigcup V_i$ and $\bbU = \bigcup U_i$. The disks $V_i$'s and $U_i$'s are called \emph{puzzle pieces of depth $0$} and \emph{depth $1$}, respectively. Furthermore, we assume that the boundary of each puzzle piece $V_i$ is composed of two types of components, the \emph{external boundary} $\partial^{ext} V_i \neq \emptyset$ and the \emph{ray boundary} $\partial^{ray} V_i \neq \emptyset$, $\partial V_i = \partial^{ext} V_i \cup \partial^{ray} V_i$, and these components alternate along the boundary of $V_i$. Any two puzzle pieces of depth $0$ are either disjoint or intersect only along the ray boundary. The same assumptions are made for the puzzle pieces of depth $1$. Finally, we assume that the puzzle partitions $\bbU$ and $\bbV$ obey the \emph{Markov property}: 
\[
\text{for every } U_i \text{ and } V_j, \text{ either } \inter U_i \cap \inter V_j = \emptyset, \text{ or } U_i \subseteq V_j.
\]
We will denote this property as $\bbU \subseteq \bbV$.

\begin{figure}[t]
\centering

% Row 1
\noindent
\begin{minipage}[t]{0.18\textwidth}
\centering
\textbf{Connectedness locus}
\end{minipage}
\hfill
\begin{minipage}[t]{0.39\textwidth}
\centering
$\M_{z^2+c}$ and $\M_{z^d+\cdots}$
\end{minipage}
\hfill
\begin{minipage}[t]{0.39\textwidth}
\centering
$\L_{\bUpsilon}$
\end{minipage}

\vspace{0.2cm}

\par\smallskip
\hrule
\smallskip
\vspace{0.2cm}
% Row 2
\noindent
\begin{minipage}[t]{0.18\textwidth}
\centering

\vspace{0.2cm}

\textbf{Structure around the postcritical set}
\end{minipage}
\hfill
\begin{minipage}[t]{0.39\textwidth}
\centering
Polynomial-like map

\medskip
$f\colon U\to V,\qquad U\Subset V$

\medskip
(up to natural equivalence of domains)
\end{minipage}
\hfill
\begin{minipage}[t]{0.39\textwidth}
\centering
Piecewise Markov map

\medskip
$f\colon \bbU\to\bbV,\qquad \bbU\subseteq\bbV$

\medskip
(up to natural equivalence of domains)
\end{minipage}

\vspace{0.2cm}

\par\smallskip
\hrule
\smallskip
\vspace{0.2cm}

% Row 3
\noindent
\begin{minipage}[t]{0.18\textwidth}
\centering
\textbf{Mapping type}
\end{minipage}
\hfill
\begin{minipage}[t]{0.39\textwidth}
\centering
Branched covering
\end{minipage}
\hfill
\begin{minipage}[t]{0.39\textwidth}
\centering
Piecewise branched covering
\end{minipage}

\vspace{0.2cm}

\par\smallskip
\hrule
\smallskip
\vspace{0.2cm}

% Row 4
\noindent
\begin{minipage}[t]{0.18\textwidth}
\centering
\textbf{Non-escaping set under $f$}
\end{minipage}
\hfill
\begin{minipage}[t]{0.39\textwidth}
\centering
The small filled Julia set $K_f$

\medskip
(a forward invariant continuum with
$P_f\subset K_f$)
\end{minipage}
\hfill
\begin{minipage}[t]{0.39\textwidth}
\centering
The bush $\B_f$

\medskip
(a forward invariant continuum with
$P_f\subset \B_f$)
\end{minipage}

\vspace{0.2cm}

\par\smallskip
\hrule
\smallskip

% Row 5
\noindent
\begin{minipage}[ht]{0.18\textwidth}
\centering

\vspace{-3.9cm}

\textbf{Schematic illustration}
\end{minipage}
\hfill
\begin{minipage}[t]{0.39\textwidth}
\centering
\includegraphics[
    width=0.95\linewidth,
    trim={10 10 10 10},
    clip
]{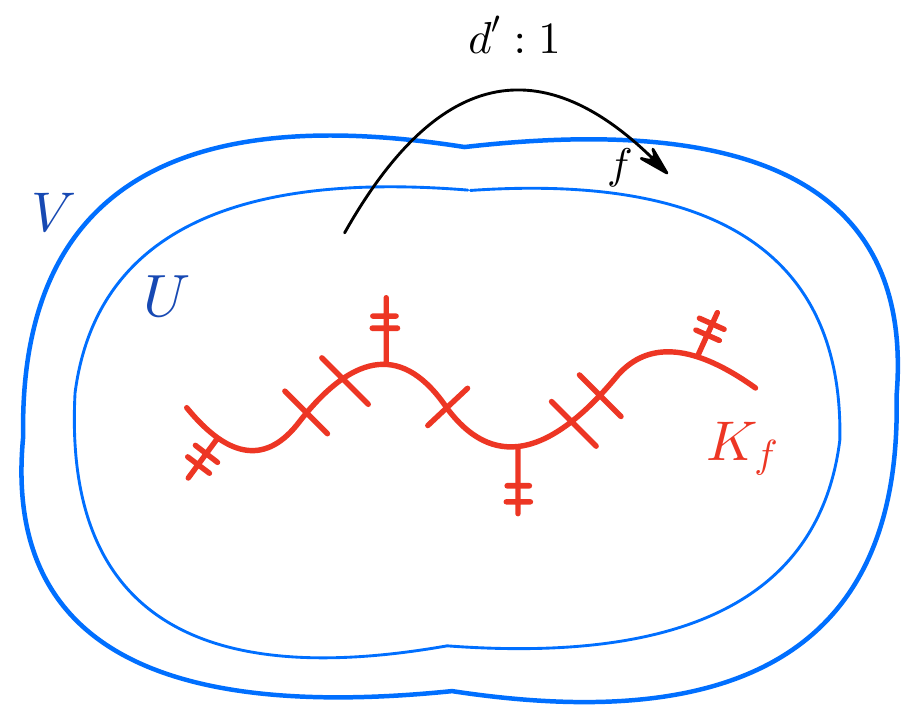}
\end{minipage}
\hfill
\begin{minipage}[t]{0.39\textwidth}
\centering
\includegraphics[
    width=0.95\linewidth,
    trim={10 0 0 0},
    clip
]{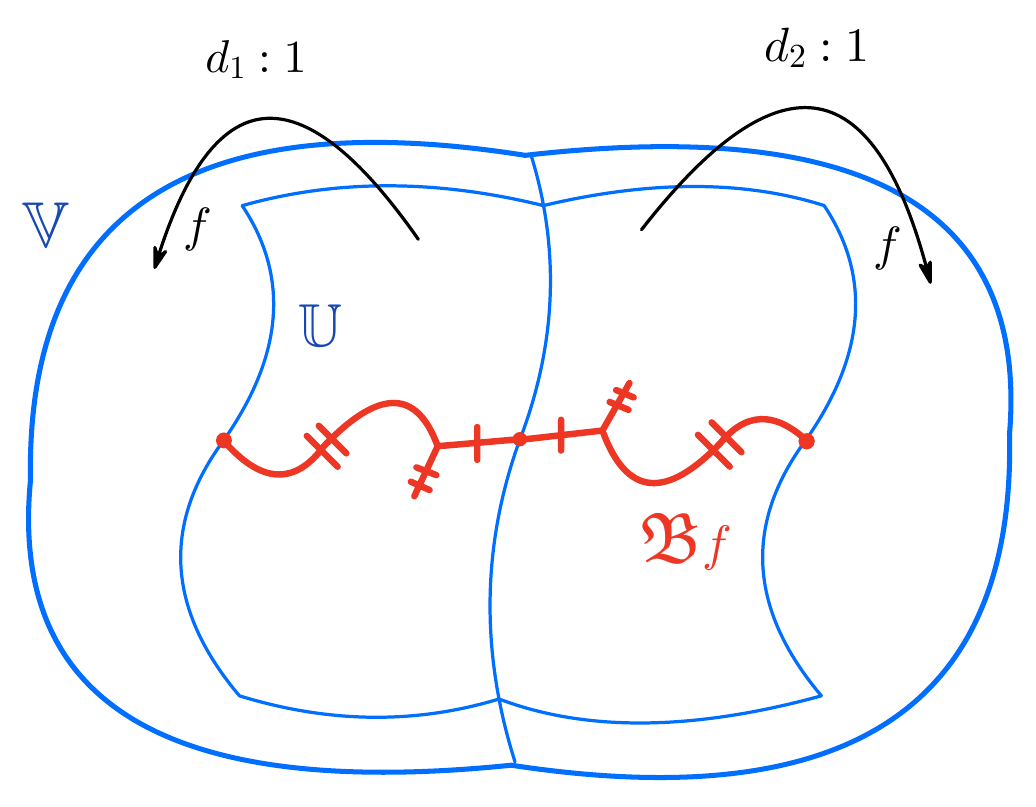}
\end{minipage}

\caption{The analogy between the connectedness loci
$\M_{z^d+\cdots}$ and $\L_{\bUpsilon}$.}
\label{Fig:Comparison}

\end{figure}

A mapping $f \colon \bbU \to \bbV$ is called a \emph{Markov map} if for each $i$, $f|U_i$ is a branched covering over some $V_{j(i)}$. In this way, a Markov map has the structure of a piecewise branched covering and generalizes the concept of a polynomial-like map (see Figure~\ref{Fig:Comparison}).

For a Markov map $f \colon \bbU \to \bbV$ we can define the non-escaping set, which we call \emph{the bush of $f$} and denote by $\B_f$. Thus, $\B_f$ is compact and forward invariant (see also Figure~\ref{Fig:DfnBush}).

Two Markov maps $f \colon \bbU \to \bbV$ and $f \colon \widetilde \bbU \to \widetilde \bbV$ with the same bush $\B_f$ are \emph{naturally domain equivalent} if full boundaries $\partial \bbU, \partial \bbV$ are homotopic to  $\partial \widetilde \bbU, \partial\widetilde \bbV$ relative $\B_f$. In this way, we can think of Markov maps with a given bush as \emph{marked maps}: fixing a choice of puzzle partition $(\bbU, \bbV)$, any other choice is naturally marked by angles in $\partial^{ray} \bbU$.

For each Markov map $f \colon \bbU \to \bbV$, we can define its \emph{skeleton} as follows. Pick a point $v_i$, called a \emph{vertex of level $0$}, in the interior of each $V_i \in \bbV$; for every two intersecting puzzle pieces $V_i, V_j$ of depth $0$, and for every connected component $I$ of $\partial V_i \cap \partial V_j$ (which is a piece of the ray boundary), choose a curve connecting $v_i$ and $v_j$ through a point in $I$ that is otherwise disjoint from $\partial V_i \cup \partial V_j$ and other edges; we call this curve \emph{an edge of level $0$}. The collection of vertices and edges of level $0$ defines a graph called the \emph{skeleton $\Tr^0$} of $\bbV$. In this way, $\Tr^0$ is contained in $\bbV$ and is a tree, where the latter property follows from our assumptions on how puzzle pieces fit together. Similarly, we define the skeleton $\Tr^1_B$ of $\bbU^1$. By the Markov property, we can choose the edges so that $\Tr^1_B \subset \Tr^0$. Furthermore, $f$ naturally induces a tree map $\phi \colon \Tr^1_B \to \Tr^0$ on the skeleton trees. This map defines the \emph{symbolic dynamics} of the Markov map $f$. Note that two domain-equivalent Markov maps have the same combinatorics.

%%%%%%%%%%%%%%%%%%%%%%%%%%%%%%%%%%%%%%%%%%%%%%%%%
\subsection{Construction of Markov maps from rays and puzzles}
\label{SSec:InitialMarkov}
%%%%%%%%%%%%%%%%%%%%%%%%%%%%%%%%%%%%%%%%%%%%%%%%%

Assume that $f$ possesses a finite union $\Rr$ of rays together with their landing points. We further assume that $\Rr$ is forward invariant (i.e., $f(\Rr) \subset \Rr$) and \emph{co-landing}, i.e., for each ray $\gamma \subset \Rr$ there exists at least one ray $\gamma' \subset \Rr$ such that $\gamma$ and $\gamma'$ land together. In this way, the set $\Rr$ divides the complex plane into at least two connected components. 

Additionally, we assume that the landing points of the rays in $\Rr$ are repelling periodic points and possibly their iterated preimages.

We fix $\Rr$ and use it to define puzzle pieces. We adopt a slightly unconventional definition of a puzzle piece.

\begin{definition}[Puzzle piece]
An \emph{(untruncated) puzzle piece} of depth $n \ge 0$ is the closure of a connected component of $\C \sm \left(f^{-n}(\Rr)\right)$. The untruncated partition of depth $n$ is denoted $\bY^n_f$; it depends on the choice of $\Rr$.
\end{definition}

In this way, each puzzle piece $Y=Y^n \in \bY^n_f$ is an unbounded, closed, simply connected domain in $\C$. Each connected component of $\partial Y$ is the union of exactly two co-landing external rays. 

A finite union $Q$ of puzzle pieces will be called a \emph{puzzle strip} if $\partial Q$ has exactly two connected components. 

Since $\Rr$ was chosen to be forward invariant, each puzzle piece $Y$ is a \emph{nice set}, i.e., $f^i(\partial Y) \cap \inter Y= \emptyset$ for all $i \ge 0$. Furthermore, every puzzle piece intersects $J_f$, every two puzzle pieces $Y$ and $Y'$ are either nested or disjoint (in the former case, if $Y \subset Y'$, then the depth of $Y'$ is larger than the depth of $Y$), and the image of a puzzle piece of depth $n$ is a puzzle piece of depth $n-1$. The system of puzzle pieces gives rise to a \emph{Markov system} around $J_f$: for every $n \ge 0$, the puzzle pieces of depth $n$ tile $\C$ and their interiors are disjoint. 

We will write $f \colon \bY_f^{n+1} \to \bY_f^n$ to denote the piecewise covering, i.e., the collection of covering maps $f \colon Y^{n+1}_j \to Y^n_i$.

For a set $A \subset \C$ and $n \ge 0$, we denote by $\bY_f^n(A) := \bigcup_{Y_i^n \cap A \neq \emptyset} Y_i^n$ the union of puzzle pieces of depth $n$ that intersect $A$.

For the Markov system, we can define the \emph{skeleton (of the partition) of level $n$} as a finite bipartite graph $\Tr^n$ embedded into $\C$ in the following way. For each $Y^n_i \in \bY_f^n$, choose a point $x_i^n \in Y^n_i$. For each of the landing points of rays in $f^{-n}(\Rr)$ in $\partial Y^n_i$, choose a simple curve connecting this landing point to $x_i^n$ within $\inter(Y^n_i)$. These curves can be chosen to be disjoint within each $\inter(Y^n_i)$ (except at the endpoints). The set of all $x_i^n$ and all the landing points of rays $f^{-n}(\Rr)$ constitutes the vertex set of $\Tr^n$, while all chosen connecting curves constitute the edge set of $\Tr^n$. Clearly, the choice of $\Tr^n$ is not unique, but all different skeletons of level $n$ are isotopic relative to the set of landing points in $f^{-n}(\Rr)$.

\begin{lemma}[Skeleton is a tree]
If every ray in $\Rr$ has a co-landing ray in $\Rr$, then for each $n \ge 0$, the skeleton $\Tr^n$ is a tree with leaves corresponding to puzzle pieces. 
\end{lemma}

\begin{proof}
The skeleton $\Tr^n$ cannot have cycles because otherwise such a cycle would bound an open region $D \subset \C$ with at least one co-landing point of rays from $f^{-n}(\Rr)$ on its boundary $\partial D$. Call such a point $a$. At least one of the rays landing at $a$ must intersect $D$ and thus, must intersect its boundary $\partial D$ at some point $b \neq a$. This is clearly impossible by construction: the rays from $f^{-n}(\Rr)$ cannot intersect edges or vertices of $\Tr^n$ except at their landing points.  
\end{proof}

Let $B \supseteq P_f$ be a compact, forward invariant set. Define $\bY^n_{B,f}$ to be the \emph{connected hull of $\bY^n_f(B)$}, i.e., combinatorially the smallest union of puzzle pieces from $\bY^n_f$ so that the resulting set is connected and contains $B$. Since the skeleton $\Tr^n$ of $\bY^n_f$ is a tree, the connected hull is well-defined, as there is no ambiguity in choosing the puzzle pieces to ``fill in the gaps" between the puzzle pieces in $\bY^n_f(B)$. We call $\bY_{B,f}^n$ \emph{the base of the partition at depth $n$}. Set $\Tr^n_B := \Tr^n \cap \bY_{B,f}^n$; by construction, $\Tr^n_B \subset \Tr^n$. 

If the rays in $\Rr$ and the set $B$ are chosen so that $\bY_{B,f}^1$ contains at most finitely many critical points, then the piecewise covering $f \colon \bY^1_{B,f} \to \bY_f^0$ is of finite degree. We will use this piecewise covering in the next subsection to construct a useful forward-invariant continuum called the \emph{bush}.

We choose a truncation $\Y_f^0$ of $\bY^0_f$ so that each truncated puzzle piece is a topological disk and $B \subset \Y^0_f$. We can lift this truncation to generate truncated puzzle pieces $\Y_f^1$ of depth $1$. Similarly, we define $\Y_f^n$ as the lift under $f^n$ of $\Y^0_f$, $\Y^n_f(B)$ as the set of puzzle pieces in $\Y^n_f$ intersecting $B$, and $\Y^n_{B,f}$ as the connected hull of $\Y^n_f(B)$.

Note that we do not require (truncated) puzzle pieces to obey the Markov property: compare Figure~\ref{Fig:EL_Upsilon'}, where some of the truncated puzzle pieces of depths $0$ and $1$ intersect.

However, we choose the truncation in such a way that $f \colon \Y^1_{B,f} \to \Y^0_f$ is a Markov map in the sense of \S \ref{ss:intro:M2}.

%%%%%%%%%%%%%%%%%%%%%%%%%%%%%%%%%%%%%%%%%%%%%%%%%%%%%%%%%%

\begin{figure}[t]
\makebox[\textwidth][c]{\includegraphics[scale=2.3, trim={20 40 30 25}, clip]{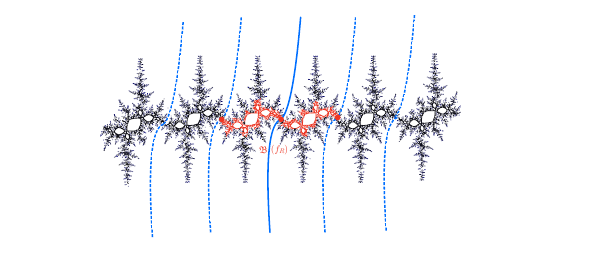}}
\caption{The bush $\B(f_R)$ of the transcendental Rabbit map $f_R$ in the cosine family is depicted in red; compare with Figure~\ref{Fig:DfnBush}.}
\label{Fig:RealBush}
\end{figure}

\subsection{Pre-bush and bush}
\label{SSec:Bush}

By the discussion in \S \ref{SSec:InitialMarkov}, we have a piecewise covering map $f \colon \Y^1_{B,f} \to \Y^0_f$, where $B$ is a compact forward-invariant set with $B \supseteq P_f$. Also, there is a natural inclusion $\iota \colon \Y_{B,f}^1 \hookrightarrow \Y_{B,f}^0 \subset \Y_f^0$.

We define a \emph{pre-bush} $\mathfrak A(B, \Rr)$ as the non-escaping set under the piecewise covering $f \colon \Y^1_{B,f} \to \Y^0_f$. As it is indicated, the pre-bush $\mathfrak A(B, \Rr)$ depends on the choice of the co-landing rays $\Rr$ and the forward-invariant set $B$. 

\begin{lemma}[Pre-bush is a forward-invariant continuum]
\label{Lem:Cont}
We have that $f(\Y^n_{B,f}) \subset \Y^{n-1}_{B,f}$. In particular,
\[
\mathfrak A(B, \Rr) = \bigcap_{n \ge 0} \Y^n_{B,f},
\]
and thus the pre-bush $\mathfrak A(B, \Rr)$ is a forward-invariant continuum.
\end{lemma}

\begin{proof}
By construction, $\Y^n_{B,f}$ is the connected hull of $B \supseteq P_f$. If $Y^n_i \in \Y^n_{B,f}$ contains a critical or postcritical point, then $f(Y^n_{B,f}) \in \Y^{n-1}_f$ intersects $P_f$, and thus is contained in $\Y^{n-1}_{B,f}$. 

We call a collection of puzzle pieces a \emph{chain} if they can be numbered so that two puzzle pieces touch if and only if they have consecutive indices.

Let $c \subset \Tr^n_B$ be a path in the skeleton of level $n$ connecting a pair of puzzle pieces $Y^{n}_{i_0}, Y^{n}_{i_{k+1}} \in \Y^n_{B,f}$ that intersect $C_f \cup B$, and such that all other puzzle pieces $Y^{n}_{i_1}, \ldots, Y^n_{i_k}$ along $c$ are disjoint from $C_f \cup B$. Then $f$ restricted to $\bigcup_{t = 1}^k Y^{n}_{i_t}$ is univalent, and hence it maps this chain of puzzle pieces injectively over a chain $C'$ of touching puzzle pieces connecting $P_0:=f(Y^n_{i_0})$ and $P_{k+1}:=f(Y^n_{i_{k+1}})$. The chain $C'$ corresponds to the path $c' \subset \Tr^{n-1}$.  Note that the puzzle pieces $P_0$ and $P_{k+1}$ cannot coincide because otherwise the path $c'$ would make a loop, contradicting the fact that $\Tr^{n-1}$ is a tree. Hence, $C'$ connects the puzzle pieces $P_0, P_{k+1} \subset \Y^{n-1}_{B,f}$, and thus $C' \in \Y^{n-1}_{B,f}$ because $\Y^{n-1}_{B,f}$ is connected and $\Tr^{n-1}$ is a tree. Going over all possible paths $c \subset \Tr^n_B$, we conclude that $f(\Y^{n}_{B,f}) \subset \Y^{n-1}_{B,f}$. In particular, 
\[
\mathfrak A(B, \Rr) = \bigcap_{n \ge 0} \Y^n_{B,f}
\]
is closed and connected.

Since the puzzle pieces in $\Y^n_{B,f}$ are compact, we conclude that $\mathfrak A(B, \Rr)$ is a continuum. It is forward-invariant by construction.
\end{proof}

Note that by the proof of Lemma~\ref{Lem:Cont}, we obtain that for the untruncated puzzle pieces, 
\[
\mathfrak A(B, \Rr) = \bigcap_{n \ge 0} \bY^n_{B,f}.
\]

\begin{definition}[Bush]
For a forward invariant set of co-landing rays $\Rr' \supseteq \Rr$, the \emph{bush} of $f$ is defined as the following set
\[
\B_f := \mathfrak A\left(\mathfrak A(P_f, \Rr), \Rr' \right).
\]
\end{definition}

Note that the definition above makes sense: by Lemma~\ref{Lem:Cont}, the pre-bush $\mathfrak A(P_f, \Rr)$ is a compact, forward-invariant set. Furthermore:

\begin{lemma}[Independence under addition of rays]
\label{Lem:Addition}
The bush $\B_f$ does not depend on the choice of the extension $\Rr'$ of $\Rr$.
\end{lemma}

\begin{proof}
This lemma follows from the obvious inclusion
\[
\mathfrak A(B,\Rr') \subseteq \mathfrak A(B,\Rr). 
\]
Thus, for $B := \mathfrak A(P_f, \Rr)$,
\[
\mathfrak A(P_f, \Rr) \subseteq \mathfrak A(\mathfrak A(\Rr, P_f),\Rr') \subseteq \mathfrak A(\mathfrak A(\Rr, P_f),\Rr) = \mathfrak A(P_f,\Rr),
\]
where the first inclusion follows because $\mathfrak A(\Rr, B) \supseteq B$ for every forward invariant $B$.
\end{proof}

Note that $P_f \subset \B_f$ by construction, but the bush $\B_f$ itself depends on the choice of the rays $\Rr$. 

Since $f \colon \C \sm f^{-1}(\B_f) \to \C \sm \B_f$ is a covering (of finite or infinite degree), the full preimage $f^{-1}(\B_f)$ must be connected. We will denote the full preimage of the bush as $\tilde \B_f := f^{-1}(\B_f)$, and we will call it an \emph{ivy}. Note that $\tB_f \supseteq \B_f$.

%%%%%%%%%%%%%%%%%%%%%%%%%%%%%%%%%%%%%%%%%%%%%%%%%%
\subsection{Vertices on the bush and the ivy, and cut points}
\label{SSec:Special}
%%%%%%%%%%%%%%%%%%%%%%%%%%%%%%%%%%%%%%%%%%%%%%%%%%

Let $V^0 \subset \B_f$ be the set of landing points of the rays in $\Rr$; by the choice of $\Rr$, this set of points is forward-invariant $f(V^0) \subseteq V^0$. Note, however, that this set might not be saturated in the sense that $f^{-1}\big(f(V^0)\big) \cap \B_f$ might be different from $V^0$. 

Define the \emph{vertices of level $1$} as the following sets (subsets of the preimage of the bush, and of the bush itself):
\[
\tV^1 := f^{-1}\big(V^0\big) \subset \tB_f \quad \text{ and }\quad V^1 := \tV^1 \cap \B_f \subset \B_f. 
\]
The first set can be unbounded (if $f$ is transcendental), whereas the second set is always finite. Similarly, we define \emph{vertices of level $n > 1$} as
\[
\tV^n := f^{-n}(V^0) \subset \tB_f \quad \text{ and }\quad V^n := \tV^n \cap \B_f \subset \B_f. 
\]
Clearly, $\tV^{n} = f(\tV^{n+1}) \subset \tV^{n+1}$, i.e., each $\tV^n$ is forward invariant. It is immediate that $V^{n} \subset V^{n+1}$. Furthermore, since $f(\B_f) \subseteq \B_f$, we obtain that $f(V^{n}) \subset \B_f$. By construction, $f(V^{n}) \subset \tV^{n-1}$. Hence, $f(V^{n}) \subset V^{n-1}$ and thus each $V^{n}$ is also forward invariant ($f(V^{n}) \subset V^{n}$).

By construction, the vertices $\tV^n, V^n$ of level $n \ge 0$ on $\tB_f$, respectively $\B_f$, are exactly the intersection of the puzzle pieces in $\bY^n_f$ with $\tB_f$, respectively $\B_f$.

Let us define the \emph{cut points (of level $1$)} as the intersection points of $\B_f$ and $\cl (\tB_f \sm \B_f)$. We denote the set of cut points of level $1$ as $\VV^1$. In Figure~\ref{Fig:RealBush}, the cut points are the leftmost and the rightmost red points. By construction, $\VV^1 \subset V^1$ and the principal ends are attached along these cut points. Note, however, that some other, smaller components of $\cl (\tB_f \sm \B_f)$ can be attached to the points of $\VV^1$.

The following lemma, immediate from the fact that $\B_f \supset P_f$, says that the ends can be attached to the bush only at strictly pre-periodic points.

\begin{lemma}[Ends are attached at pre-periodic points]
\label{Lem:Preper}
The set $\VV^1$ of cut points consists of strictly pre-periodic points; each is a landing point of at least two rays in $f^{-1}(\Rr)$. \qed
\end{lemma}

%%%%%%%%%%%%%%%%%%%%%%%%%%%%%%%%%%%%%%%%%%%%%%%%%%%%%%%%%%%%%
\subsection{Loci $\L_\bUpsilon$}
\label{ss:intro:M}
%%%%%%%%%%%%%%%%%%%%%%%%%%%%%%%%%%%%%%%%%%%%%%%%%%%%%%%%%%%%%

\begin{figure}[t]
\centering
\includegraphics[scale=1.3]{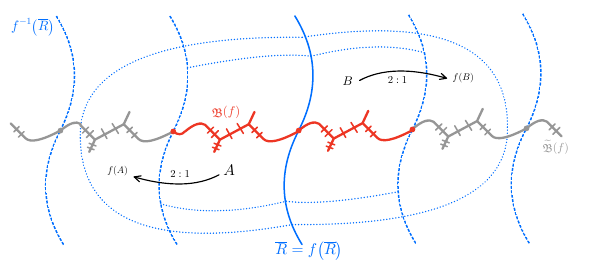}
\caption{Given an entire function $f\in \L_{\bUpsilon}$, its bush $\B_f$ (shown in red) is the non-escaping set of $f$ restricted to appropriately truncated puzzles in $\bY^1_{B,f}$ (denoted by $\Y^1_{B,f}$ and shown in the figure as $A$ and $B$). The full preimage $\tB_f$ of $\B_f$, called the ivy and depicted in gray, can be unbounded. See Figure~\ref{Fig:RealBush} for a computer-generated bush.}
\label{Fig:DfnBush}
\end{figure}

We are now ready to give the formal definition of the main loci of maps. We assume that each $f$ in question comes with a finite collection $\Rr$ of forward invariant external (polynomial or transcendental) rays landing in pairs, as in \S\ref{SSec:InitialMarkov}. This choice of rays gives rise to a puzzle Markov map (in the sense of see $\S$\ref{ss:intro:M2}) together with the bush $\B_f$ (as in \S \ref{SSec:Bush}) containing the postcritical set:
\begin{equation}
\label{eq:puzzle map}
(f,\hookrightarrow) \colon \Y^1_{B,f} \rightrightarrows \Y^0_f, \quad P_f \subset \B_f \subset \Y^0_f.
\end{equation}
We refer to Figure~\ref{Fig:DfnBush} for a cartoon example, and to Figure~\ref{Fig:RealBush} for a computer-generated example of the bush. 

\begin{figure}[p]
\centering
\includegraphics[width=0.8\textwidth,  trim={0 100 0 0}, clip]{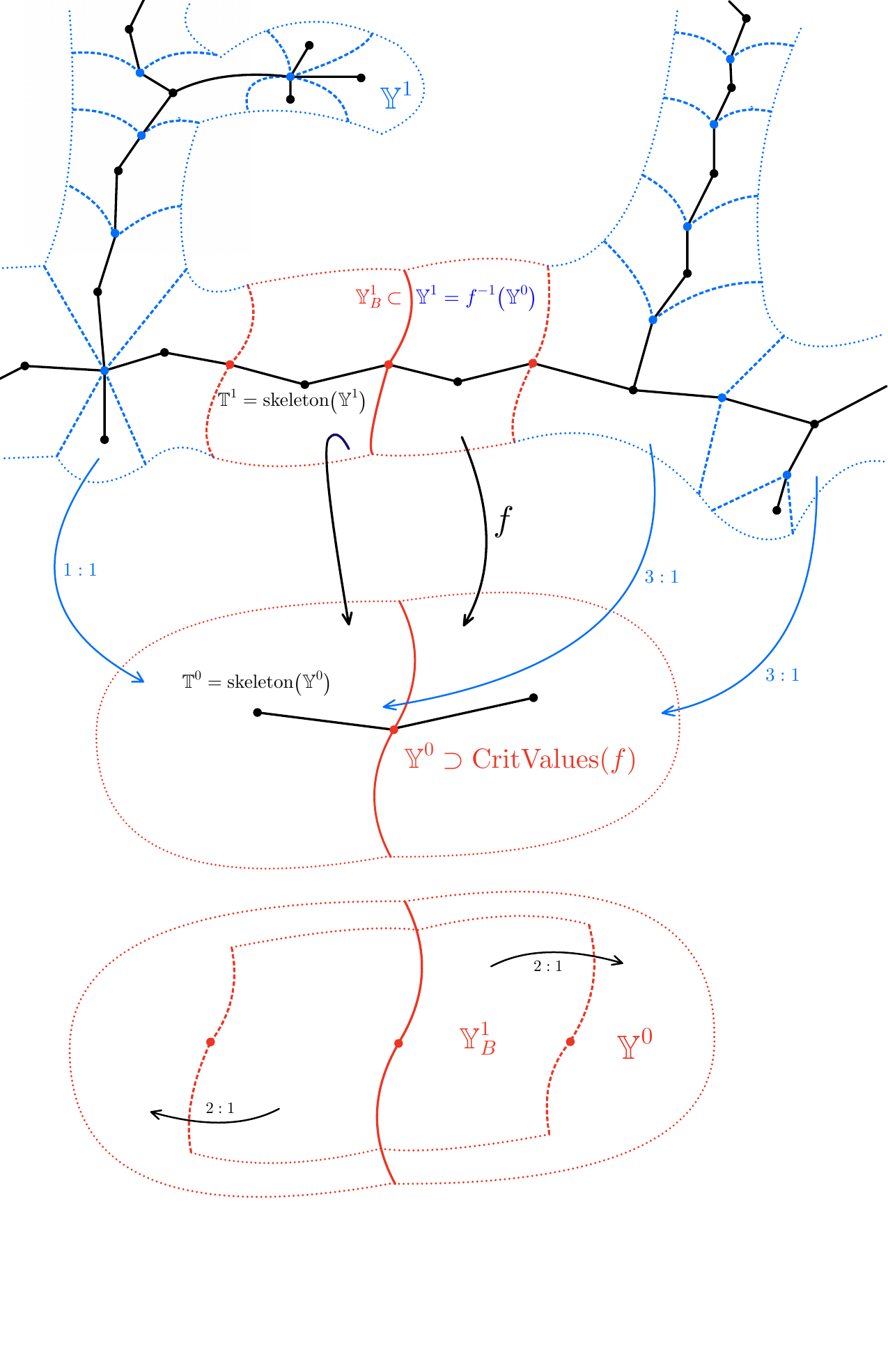}
\caption{We say that a map $f\in \L_{\bUpsilon}$ if $f$ admits an initial finite puzzle Markov map $(f,\hookrightarrow)\colon \Y^1_{B,f}\to \Y^0_f$ (illustrated at the bottom of the picture) such that the skeleton $\Tr^1$ of the full lift $\Y_f^1=f^{-1}(\Y_f^0)$ (illustrated at the top of the picture) is a tree with finitely many ends of ``uniform width'' and vertices of uniformly bounded degrees, see details in {$\S$\ref{ss:intro:M}}.}
\label{Fig:EL_Upsilon'}
\end{figure}

As discussed in \S \ref{ss:intro:M2}, the puzzle map~\eqref{eq:puzzle map} is symbolically parameterized by the induced map $\phi$ on the {skeletons} $\Tr^1_{B,f},\  \Tr^0_f$ of $\bY^1_{B,f},\  \bY^0_f$ (see Figure~\ref{Fig:EL_Upsilon'} for an illustration). We write 
\begin{equation}
\label{Eq:Marking}
(\Y^1_{B,f},\  \Y^0_f,\ f , \ \hookrightarrow) \ \simeq \  (\Tr^1_{B,f},\  \Tr_f^0,\ \phi ,\ \iota) =: \bUpsilon',
\end{equation}
where
\begin{itemize}
\item the piece-wise branched covering $f\colon \Y^1_{B,f}\to \Y^0_f$ is parameterized by $\phi\colon \Tr^1_{B,f}\to \Tr_F^0$;
\item the inclusion $\hookrightarrow \colon \Y^1_{B,f}\to \Y^0_f$ is parameterized by the inclusion $\iota\colon \Tr^1_{B,f}\to \Tr_f^0$.
\end{itemize}
We will say that $f$ is \emph{marked by $\bUpsilon'$}. We note that this is a finite-condition marking: for a pair of $f$ and $\bUpsilon'$ there are at most finitely many ways to mark $f$ by $\bUpsilon'$; every such way is uniquely defined by the choice (marking) of $\Rr$.

We say that a collection $Y_0, \ldots, Y_m \in \bY^1_f$ of puzzle pieces forms a \emph{chain} if $Y_i \cap Y_{i+1} \neq \emptyset$ for every $i = 0, \ldots, m-1$, and $Y_i \cap Y_j = \emptyset$ for all indices $i$ and $j$ satisfying $|i - j| \ge 2$. 

\begin{definition}[The locus $\L_{\bUpsilon}$]
\label{Def:MUpsilon} 
An entire function $f \colon \C \to \C$ belongs to $\L_{\bUpsilon}$ if $f$ has no asymptotic values and there is a collection
\[
\bUpsilon= \Big(\bUpsilon', (M,s, N), (\bp, \#\bS) \Big),
\]
where $\bUpsilon'$ is a symbolic dynamics on finite trees, $(M,s,N)$ are the \emph{tameness parameters}, and $(\bp, \#\bS)$ are the \emph{combinatorial torrent resistance parameters} such that:
\begin{enumerate}
\item
(\textit{Puzzle structure marked by $\bUpsilon'$}) $f$ has an initial Markov map around the postcritical set $P_f$ marked by $\bUpsilon'$ as in \eqref{Eq:Marking}.
\item
\label{It:Tame}
(\textit{Tameness of ends controlled by $(M,s,N)$}, compare Figure~\ref{Fig:EL_Upsilon'}) If $\Tr_f^0, \, \Tr^1_{B,f}$ are the skeletons of the initial puzzle partitions $\bY^0_f, \,\bY^1_{B,f}$, then the full pre-image $\Tr^1_f := f^{-1}(\Tr^0_f)$ is \emph{tame} in the following sense:
\begin{itemize}
\item
each vertex in $\Tr_f^1$ has degree at most $M$;
\item
there are at most $s$ chains in $\Tr_f^1 \sm \Tr^1_{B,f}$ (called \emph{the principal ends}) so that every vertex in $\Tr^1_f \sm \Tr^1_{B,f}$ lies at combinatorial distance at most $N$ from one of the principal ends (recall that two vertices in a graph are at combinatorial distance $t$ if they can be joined within the graph by a chain of $t$ edges); we call $N$ the \emph{width of the principal ends}. 
\end{itemize}

\item
(\textit{Combinatorial torrent resistance}) 
\label{It:CTR}
For every chain $Y_0, \ldots, Y_{\bp+1} \in \bY^1_f$ of $\bp+2$ puzzle pieces there exists a puzzle piece $Y_i$ with $1 \le i \le \bp$ such that one of the following conditions is satisfied:
\begin{enumerate}
\item
(\textit{Mixing}) There exists a pair of points $a_i, b_i \in \tilde V^1 \cap \partial Y_i$ \emph{along the chain}, i.e., $a_i \in \partial Y_{i-1} \cap \partial Y_i \cap \tilde V^1$ and $b_i \in \partial Y_{i} \cap \partial Y_{i+1} \cap \tilde V^1$, such that $f(a_i) \neq f(b_i)$;
\item
(\textit{Landing of critical points}) Each critical value corresponding to a critical point in $Y_i$ is either in $V^1$, or belongs to a finite marked set $\bS_f = \bS \subset \B_f \sm V^1$ of critical values of cardinality $\#\bS$, i.e., 
\[
\{f(c) : c \in \Crit(f) \cap Y_i\} \subseteq V^1 \cup \bS_f, \qquad \# \bS_f=\# \bS.
\]
\end{enumerate}
\end{enumerate}

\noindent  Maps in the loci $\L_\bUpsilon$ are considered up to conformal conjugacy respecting the marking induced by~$\bUpsilon'$.
\end{definition}

The Mixing condition prevents the mapping to the same point in the bush of the points from $\tilde V^1$ along long chains in the ivy, i.e., the images of points from $\tilde V^1$ should ``mix'' from time to time (controlled by $\bp$).

\begin{figure}[p]
    \centering
    \includegraphics[width=0.8\textwidth]{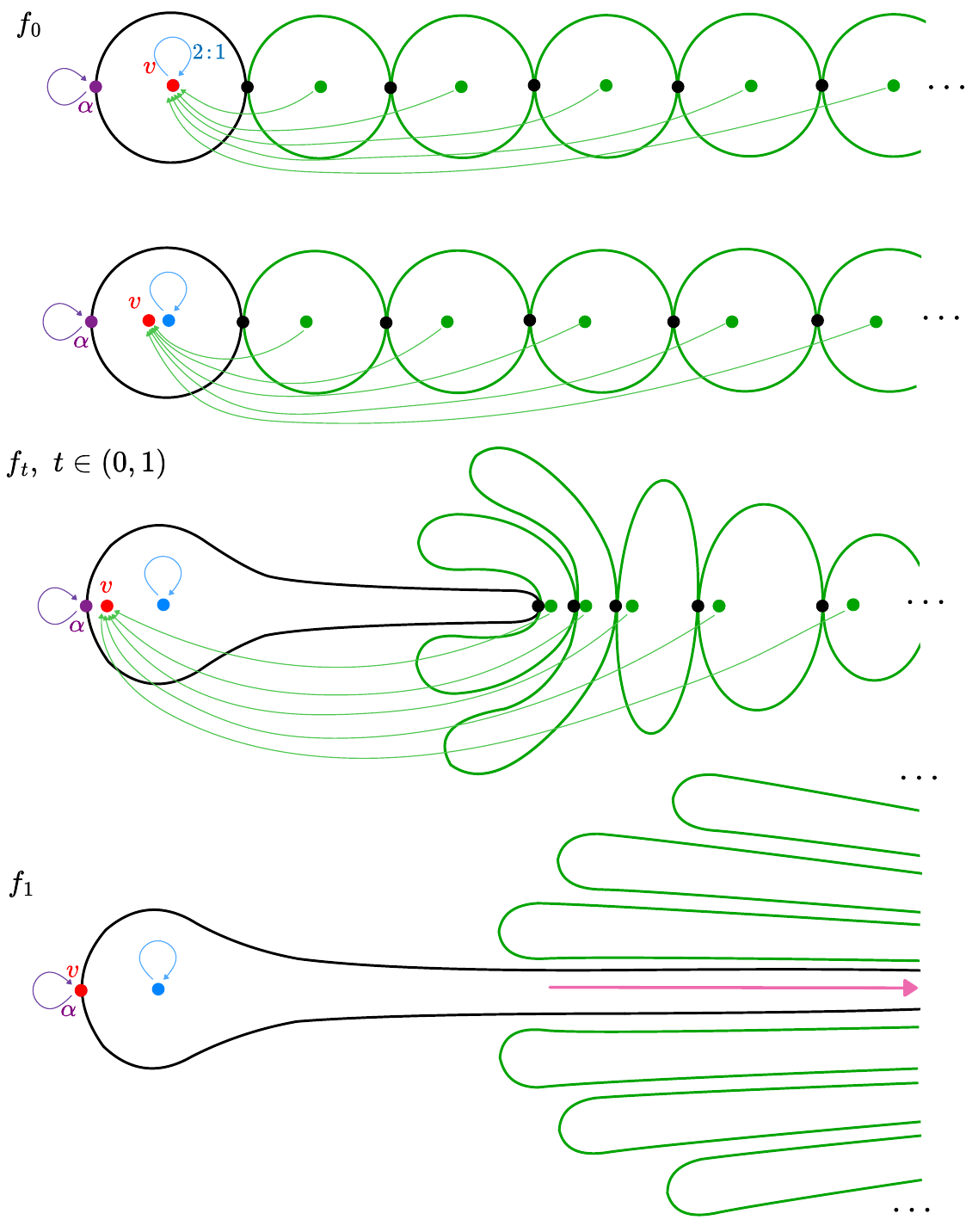}
    \caption{This example illustrates how critical points can evolve into asymptotic paths in a somewhat controlled pattern.  We start with the map $f_0$ on the top of the figure. It has one fixed critical point marked with a blue ``$2:1$ arrow'', infinitely many critical points (marked in green) mapping to $v$ (marked in red), and infinitely many critical points (marked in black) mapping to the $\alpha$-fixed point (marked in purple). The postcritical set of $f_0$ is $\{\alpha,v\}$. The maps $f_t, t\in(0,1)$ are obtained from $f_0$ by moving the critical value $v$ towards the $\alpha$-fixed point within the attracting basin of the blue fixed point. All black points lie in $\tV^1$ and $\alpha \in V^1$. For the map $f_1$, the point $v=\alpha$ becomes an asymptotic value; the unique asymptotic path is marked with the pink arrow. Most critical points (green and black) escape to infinity to form the asymptotic path. The maps $f_t$, $t<1$, satisfy all the conditions of Definition~\ref{Def:MUpsilon}. However,  the torrent resistance Condition~\eqref{It:CTR} is non-uniform and fails at $t=1$. (Namely, the ``landing of critical points'' Alternative fails at $t=1$;  the ``mixing'' Alternative fails for all $t$.) The map $f_1$ is postsingularly finite with two postsingular points at $\alpha$ and the fixed (blue) critical point.}
    \label{Fig:Counter} 
\end{figure}

The main purpose of the Mixing and the Landing of Critical Points condition is to prevent the counterexample shown in Figure~\ref{Fig:Counter}, where a mechanism for the development of an asymptotic path in the absence of the combinatorial torrent resistance condition is illustrated. We want the locus $\L_\bUpsilon$ to be closed under taking suitable limits, and we do not allow asymptotic values in $\L_\bUpsilon$; this is the reason for imposing Item~\eqref{It:CTR} in Definition~\ref{Def:MUpsilon}.

Note that the Landing of Critical Points condition does not preclude the possibility that the critical values are dense in the bush $\B_f$: it only assumes that from time to time (once in every chain of length $\bp+2$) there exists a `good' puzzle piece for which the critical points land in a special finite set of critical values. 

Furthermore, in the definition above, we do not distinguish between polynomials and entire transcendental maps. In this way, the full preimage $\Tr^1_f$ of $\Tr^0_f$ can be unbounded (as illustrated in Figure~\ref{Fig:EL_Upsilon'}).

%%%%%%%%%%%%%%%%%%%%%%%%%%%%%%%%%%%%%%%%%%%%%%%%%%%%%%%%
%%%%%%%%%%%%%%%%%%%%%%%%%%%%%%%%%%%%%%%%%%%%%%%%%%%%%%%%

%\section{Combinatorics of bushes and ivies}
\section{Bushes, ivies, and their \Ca boundaries}

A brief outline of this section is as follows:
\begin{itemize}
\item Given a continuum $X\subset \Cc$,  its \Ca boundary is, by definition, the ideal boundary of the complement $\partial^c X\simeq \partial^c (\Cc\setminus X)$.  In~\S\ref{SSec:Car}, we apply this concept to the bush $\B_f$ and the ivy $\tB_f$.

\item In~\S\ref{ss:CombinIntervals}, we introduce the notion of combinatorial and rational intervals for $\Cpartial\B_f$ and $\Cpartial \tB_f$. We also introduce the metrics $|\cdot |_{\B}$ on  $\Cpartial\B_f$ and $|\cdot |_{\tB}$ on $\Cpartial \tB_f$: we assume that $|\Cpartial \B_f|_{\B}=1$, the induced covering map $f^c\colon (\Cpartial \tB_f, |\cdot|_{\tB}) \to (\Cpartial \B_f, |\cdot|_{\B})$ is an isometry, while the inclusion
\[\iota^c\colon (\Cpartial \B_f, |\cdot|_{\B})\ \to \ (\Cpartial \tB_f, |\cdot|_{\tB})\]
is a piece-wise linear expansion relative level $0$ combinatorial intervals, see Lemma~\ref{Lem:PF}. 

\item By definition, the bush $\B_f$ of an entire map $f\colon\C\selfmap$ comes with a global finite (untruncated) puzzle $\bY_f^0$ partition of $\C$.  The associated lift $\bY_f^1$ is a puzzle partition around $\tB_f$.

\item In~\S\ref{ss:blocks}, we decompose $\bY_f^1$ into blocks, where a block is a connected set composed of several elements from $\bY_f^1$. Such decomposition induces a block decomposition of $\tB_f$. Key properties of the block partition: its skeleton is a tree with at most $s$ paths emerging from the central block (i.e., all small ``dead-ends are consumed") and each component of the \Ca boundary within every block has length $\ge 2$. 
\end{itemize}

%%%%%%%%%%%%%%%%%%%%%%%%%%%%%%%%%%%%%%%%%%%%%%%%%%%%%%%%
%%%%%%%%%%%%%%%%%%%%%%%%%%%%%%%%%%%%%%%%%%%%%%%%%%%%%%%%

%%%%%%%%%%%%%%%%%%%%%%%%%%%%%%%%%%%%%%%%%%%%%%%%%%%%%%%%%%
\subsection{\Ca boundary of the bush and \Ca length}
%%%%%%%%%%%%%%%%%%%%%%%%%%%%%%%%%%%%%%%%%%%%%%%%%%%%%%%%%%
\label{SSec:Car}

Consider a compact connected set $X\subset \Cc$ with a single component $U=\Cc\setminus X$ in the complement. The \emph{Carath\'eodory} boundary $\partial ^c X$ is the ideal boundary $\partial^{i} U$ of $U$ defined as the set of its prime ends. A Riemann map \[Q_{X,a}\colon \Cc\setminus X\to \Cc\setminus \overline \disk, \sp\sp\sp Q_X(a)=\infty, \sp\sp\sp a\in U\] identifies $\partial^c  X$ with the unit circle $\Circle=\partial \disk\simeq \partial^{\text{ideal}} (\Cc\setminus \overline \disk)$. Note that Carath\'eodory boundary $\partial ^c X = \partial^{\text{ideal}} U$ is independent of $a$.

 If a compact connected set $X\subset \Cc$ has finitely many connected components $U_1,\dots, U_m$ in the complement, then $\partial^c_{\Cc} X := \bigcup_{s=1}^m \partial^{\text{ideal}} U_s$.
 
For an interval $I \subset \Cpartial X$, we say that a simple curve $\gamma \colon (0,1) \to \C \sm X$ is \emph{above} $I$ if $\gamma(0), \gamma(1) \in X$ and $I \subset \Cpartial U$, where $U$ is the bounded connected component of $\C \sm \big(X \cup \gamma(0,1)\big)$.     
 
Since the bush $\B_f$ is a compact connected set with the complement $\Cc \sm \B_f$ connected, we can define its \Ca boundary $\Cpartial \B_f$ as above. If the degree of $f$ is finite (i.e., $f$ is a polynomial), we can define the \Ca boundary $\Cpartial \tB_f$ for $\tB_f$ in the same way. If the degree of $f$ is infinite (i.e., $f$ is a transcendental entire function), we define the \Ca boundary of $\tB_f$ in $\C$ (denoted $\Cpartial_\C \tB_f$) to be 
\[
\Cpartial_{\C} \tB_f\ \equiv \ \partial^c_{\Cc} \tB_f\cap \C\ := \bigcup_{s=1}^m \partial^{\text{ideal}} U_s \setminus \{\infty\},
\]
where $U_s$ are the connected components of $\Cc \sm \tB_f$. The boundary $\Cpartial_{\C} \tB_f$ is well defined because $\infty$ is uniquely represented in each $\Cpartial U_s$. For later use, we will simplify the notation $\Cpartial_\C \tB_f$ to $\Cpartial \tB_f$. The \Ca boundary can also be introduced by uniformizing components of $\C\setminus \tB_f$. Note that in the-infinite degree case, we implicitly use the properness of the ivy (roughly, since it is a lift of a compact set, the ivy cannot return infinitely many times to a bounded subset of $\C$).

The covering map 
\[
f \colon \C \sm \tilde \B_f \to \C \sm \B_f
\]
(understood component-wise if $f$ is transcendental and hence $\C\sm \tB_f$ is not connected) induces a covering map $f^c$ between the respective \Ca boundaries: 
\[
f^c \colon \Cpartial \tilde \B_f \to \Cpartial \B_f. 
\]
This covering can be of finite or infinite degree. We assign the \emph{\Ca length} of $\Cpartial \B_f$ by defining a metric $|\cdot|_{\B}$ on $\Cpartial \B_f$; we normalize it by 
\[
|\Cpartial \B_f|_{\B} := 1.
\]
This metric can be pulled back under the covering $f^c$ to obtain a metric, denoted by $|\cdot|_{\tB}$, on $\Cpartial \tB_f$. We will also call $|\cdot|_{\tB}$ the \Ca length. This metric is invariant under the action of the deck transformation group of the covering $f \colon \C \sm \tilde \B_f \to \C \sm \B_f$, and the fundamental interval of this action has \Ca length $1$ by construction. If the degree of $f$ is finite and equal to $d \ge 2$, then under our normalization we obtain that $|\Cpartial \tB_f|_{\tB} = d$. Finally, the map $f^c$ locally preserves the \Ca length by construction.

%%%%%%%%%%%%%%%%%%%%%%%%%%%%%%%%%%%%%%%%%%%%%%%%%%%%%%%%%
\subsection{Combinatorial intervals and adapted \Ca length}\label{ss:CombinIntervals}
%%%%%%%%%%%%%%%%%%%%%%%%%%%%%%%%%%%%%%%%%%%%%%%%%%%%%%%%%

For a given $n \ge 1$, let $V^{n,c}$, $\tV^{n,c}$ be the vertices that correspond to the level $n$ vertices $V^n, \tV^n$ on the \Ca boundaries $\Cpartial \B_f$ and $\Cpartial \tB_f$, respectively. A connected component of the \Ca boundaries will be called an \emph{interval}. An interval is \emph{rational} if it connects a pair of points that correspond to periodic or pre-periodic points. A connected component of the \Ca boundary between any two consecutive points in $V^{n,c}, \tV^{n,c}$ is called a \emph{combinatorial interval of level $n$}. In a similar way, we define the combinatorial intervals of level $0$ between the consecutive points in the set $V^{0,c} \subset \Cpartial \B_f$ that correspond to the level $0$ vertices. Note that the combinatorial intervals of level $0$ are defined only on the \Ca boundary of the bush. Furthermore, every combinatorial interval is, by definition, also a rational interval. 

The set of level $n \ge 0$ combinatorial intervals forms \emph{combinatorial tilings} $\tI_n$ and $\I_n$ of $\Cpartial \tB_f$ and $\Cpartial \B_f$, respectively.  The elements of these tilings obey the Markov property: the tiles of level $n+1$ tile each element of the tiling of level $n$. Furthermore, $\tI_n \subset \I_n$.

By further specifying the \Ca metric, we can assign the lengths to the intervals in $\I_0$ in an arbitrary way but respecting the normalization so that these lengths sum up to $1$. By lifting under $f^c$, this choice prescribes the \Ca lengths for each interval in $\tI^1$:
\[
|J|_{\tB} = |f^c(J)|_{\B}, \quad \forall J \in \tI_1.
\]

Using the standard Perron--Frobenius theory, we can make the initial choice of lengths in $\I_0$ so that the inclusion map $\iota^c \colon \Cpartial \B_f \to \Cpartial \tB_f$ becomes an expanding map. The proof of the following lemma is left to the reader.

\begin{lemma}[Inclusion of \Ca boundaries is an expansion]
\label{Lem:PF}
There exists a unique assignment of the \Ca lengths of the intervals in $\I_0$ such that for every $I \in \I_0$ there exists $\lambda_I \in (0,1)$ with the following property: If $J \subset I$, then the inclusion map
\[
\iota^c \colon J \to \iota^c(J)
\]
is a linear expansion with factor $1/\lambda_I$. In particular, 
\[
\big|J\big|_{\B} = \lambda_I \cdot \big|\iota^c(J)\big|_{\tB}.
\]
\qed 
\end{lemma}

Let $1/\lambda  = \min_{I \in \I_0} 1/\lambda_I$ be the smallest expansion factor among the ones given by Lemma~\ref{Lem:PF} (where the minimum is taken over all $I \in \I_0$). Since $f^c$ is an isometry between $(\Cpartial \tB_f, |\cdot|_{\tB})$ and $(\Cpartial \B_f, |\cdot|_{\B})$, Lemma~\ref{Lem:PF} implies that
\begin{equation}
\label{Eq:Expansion}
f^c  \circ \iota^c \colon \big(\Cpartial \B_f, |\cdot|_{\B}\big) \to \big(\Cpartial \B_f, |\cdot|_{\B}\big) \text{ is an expansion with factor }1/\lambda > 1.
\end{equation}
Hence, the inverse branches $(f^c \circ \iota^c)^{-1}$ contract with factor $\lambda \in (0,1)$. Now, if $I_n \in \I^n$, $n \ge 1$, is an interval, then applying $n$ times the contracting branches and using our normalization $|\Cpartial \B_f|_{\B} = 1$, we obtain
\[
\big|I_n\big|_{\B} \le \lambda^{n-1}. 
\]  
In particular, 
\[
\forall I_n \in \I_n, \quad \big|I_n\big|_{\B} \to 0 \quad \text{ as }\quad n \to \infty.
\]

From now on, we assume that the \Ca length is chosen to satisfy Lemma~\ref{Lem:PF}, with all the discussed implications. 

%%%%%%%%%%%%%%%%%%%%%%%%%%%%%%%%%%%%%%%%%%%%%%%%%%%%%%%%%
\subsection{Combinatorial blocks along ends and intervals of level $-1$}\label{ss:blocks}
%%%%%%%%%%%%%%%%%%%%%%%%%%%%%%%%%%%%%%%%%%%%%%%%%%%%%%%%%

Our standing assumption is that $f \in \L_{\bUpsilon}$, and hence $f$ has $(M,s,N)$-tame ends (see Definition~\ref{Def:MUpsilon}). Observe that the constants $M,s,$ and $N$ depend on the choice of the set $\Rr$ of co-landing rays. However, it is easy to see that if $f$ has $(M,s,N)$-tame ends and $\Rr' \subseteq \Rr$ is a forward invariant extension of the set of co-landing rays, then $f$ has $(M,s,N')$-tame ends, with $N' \ge N$.  

For the later analysis, it will be convenient to combine several puzzle pieces along principal ends. This leads us to the notion of a \emph{block} defined as follows.

Let $E$ be a principal end. Since $E$ is a chain in the tree, we can choose a (finite or infinite) linearly ordered sequence $(a_i)$ with $a_0 \in \VV^1$ and $a_1, a_2, \ldots \in \tV^1 \sm V^1$, of vertices of level $1$ along $E$. The upcoming construction of blocks will depend on this choice. For each of the $a_i$'s, choose two co-landing rays $\gamma_i, \gamma_i' \in \Rr$ that separate $E$. If now $\mathcal G_{E,N} \subset \overline{\Tr^1 \sm \Tr^1_{P_f}}$ is combinatorial neighborhood around $E$ of size $N$, then we define the $i$th \emph{block} $B_{i,E}$, $i \ge 1$, as the union of puzzle pieces in $\bY_f^1(\mathcal G_{E,N})$ that lie between $\ovl{\gamma_{i-1} \cup \gamma'_{i-1}}$ and $\ovl{\gamma_{i} \cup \gamma'_{i}}$. The sequence of $a_i$'s is further chosen so as to include possible common branching points between $E$ and any other end $E'$. This means that we arrange the construction of blocks so that if a pair of principal ends $E$ and $E'$ intersect, then the starting blocks for $E$ and $E'$ coincide. 

In this way, the blocks $B_{i,E}$ are linearly ordered along the principal end $E$, and every two neighboring blocks intersect over a pair of co-landing rays. 

For a principal end $E$ and the $i$-th block $B_{i,E}$ within this end, define 
\begin{equation}
\label{eq:dfn:blocks}
\tilde \B_{i,E} := B_{i,E} \cap \tilde \B_f.
\end{equation}
(We will suppress $E$ in the notation if it is clear from the context which end we are talking about.)

Finally, we define the \emph{central block}, $B_0$, as the union of puzzle pieces of depth $1$ whose interiors do not intersect any of the depth-$1$ puzzle pieces contained in any other block. Likewise, we define 
\[\tB_{0} := B_0 \cap \tB_f.\]
%Note that the latter set is equal to $B_0 \cap \B_f =: \B_{0}$.
We will use the formalism that $\tB_{0,E} = \tB_0$ for all ends $E$.

For any choice of blocks (including the central block), a \emph{tiling of level {-1}}, denoted $\tI_{-1}$, consists of the connected components of the \Ca boundary of $\tB_f$ within blocks. In this way, each element of $\tI_{-1}$ (called an \emph{interval of level $-1$}) is a union of finitely many intervals of level $1$, and together they tile $\Cpartial \tB_f$. Therefore, for every $I_{-1} \in \tI_{-1}$, the image $f^{c}(I_{-1})$ is a union of one of several consecutive intervals in $\I_0$. Note, however, that the intervals of level $0$ do not tile intervals of level $-1$ (the Markov property is not satisfied).

The number of intervals of level $1$ within each interval of level $-1$ (and hence the \Ca length) depends on the choice of the blocks. Because $f$ has tame ends (controlled by $\bUpsilon$), we can make the initial choice of blocks so that each interval of level $-1$ has \Ca length at most $C' = C'(\bUpsilon)$ and there are at most $s'=s'(\bUpsilon)$ intervals of $\tI_{-1}$ within each block. The next lemma shows that we can make this number strictly bigger than $1$, but smaller than a constant that depends only on the parameters in $\bUpsilon$.  

\begin{definition}[Blocks of uniformly bounded size]
\label{Def:Blocks}
We say that the choice of the blocks is of \emph{uniformly bounded size} if there exists a constant $C = C(\bUpsilon) > 2$ such that
\[
2 < \big|I\big|_{\tB} < C \quad \text{ for every } \quad I \in \tI_{-1}.
\]
\end{definition}

\begin{lemma}[Choosing blocks of uniformly bounded size]
\label{Lem:UniformlyBdd}
For every $f \in \L_{\bUpsilon}$, there is an adjustment of the starting choice of blocks by taking unions so that all new blocks are of uniformly bounded size.

Furthermore, we can further choose blocks so that for each block any chain of puzzle pieces from $bY^1_f$ intersecting that block is of size at least $\bp$ (see Condition~\eqref{It:CTR} in Definition~\ref{Def:MUpsilon} for the notion of chains and $\bp$).
\end{lemma}

\begin{proof}

Observe that the union of $k = k(\bUpsilon) < \infty$ adjacent blocks of bounded size is a block of bounded size. To get the block that is not small, we need to make sure that each interval of level $-1$ in it is the union of at least $3$ and at most $C$ intervals of level $1$, for some $C$ that depends only on $\bUpsilon$. 

Let us consider an end $E$ and the initial blocks $(B_{i, E})_{i=1}^m$, $m \in \N \cup \{\infty\}$, along it. This end contains only $2$ combinatorial intervals of level $1$, then we adjoin its blocks to the central block. Otherwise, we proceed by induction as follows:

If some of the intervals of level $-1$ in $B_{i,E}$ have \Ca length 2 or less, we adjoin to this block the next $2$ blocks $B_{i+1,E}$ and $B_{i+2,E}$. If there are fewer than $2$ blocks after $i$ are left along $E$, then we adjoin what is left, and the resulting block is adjoined to the previous block $B_{i-1,E}$ (which can also be central).

This process can be organized so as to preserve the branching property of blocks: if two ends $E$ and $E'$ overlap, then the blocks along those two ends should be equal up to the branching point.

Note that since the ends of $f$ are tamed, the initial choice of blocks was done so that each interval of length $-1$ has \Ca length at most $C' = C'(\bUpsilon)$ and there were at most $s'=s'(\bUpsilon)$ intervals of level $-1$ within each block. Hence, adjoining at most $s'$ blocks in the inductive procedure above keeps the blocks of uniformly bounded size.

The last assertion of the lemma can be easily achieved by concatenating, if necessary, uniformly many adjacent blocks.
\end{proof}

By Lemma~\ref{Lem:UniformlyBdd}, from now on we will assume that the blocks are of uniformly bounded size.

By construction, the skeleton of the blocks is a finite or infinite tree with at most $s$ principal ends (in the finite case, these will be the leaves of the tree). With this definition, we now have two ways to measure the combinatorial distance along principal ends: along the skeleton of the partition (denoted $d_1$) and along the skeleton of blocks (denoted $d_{-1}$). We will call $d_{-1}$ the \emph{(combinatorial) block distance}. Observe that  those lengths are comparable, i.e., there exists a constant $C = C(\bUpsilon) > 0$ such that 
\[
d_{-1}(x) \le d_1(x) \le d_{-1}(x) + C, \quad \forall x \in \Cpartial \tB_f.
\]
Clearly, the distances $d_{1}$ and $d_{-1}$ give rise to the corresponding notions of lengths. In the sequel, we will fix the selection of blocks (non-canonical) and will consider only the distance along the skeleton of blocks. This distance is more adapted to the partition of $\Cpartial \tB_f$ with respect to the vertices in $\partial \tB_f$. 

Finally, for $T \in \N_{\ge 0}$, we will write 
\[
\tB_{\le T, f} := \tB_0 \cup \bigcup_{E} \bigcup_{i=1}^T \tB_{i, E} \subset \tB_f
\]
for the union of all blocks at combinatorial blocks distance at most $T$ from the central block; we call it \emph{the truncation of the pre-image of the bush at distance $T$}.

%%%%%%%%%%%%%%%%%%%%%%%%%%%%%%%%%%%%%%%%%%%%%%%%%%%%%%%%%
%%%%%%%%%%%%%%%%%%%%%%%%%%%%%%%%%%%%%%%%%%%%%%%%%%%%%%%%%
\section{Escaping snakes}\label{s:EscSnakes}
%%%%%%%%%%%%%%%%%%%%%%%%%%%%%%%%%%%%%%%%%%%%%%%%%%%%%%%%%
%%%%%%%%%%%%%%%%%%%%%%%%%%%%%%%%%%%%%%%%%%%%%%%%%%%%%%%%%

In this section, we will study the first degeneration parameter, namely, the escaping snake. We fix a map $f \in \L_{\bUpsilon}$. 

Here, and everywhere below, it will be useful to use the notation $O_{A,B,C...}(1)$ for a parameter (an ``additive error'') that depends (implicitly) on the quantities $A, B, C,\dots$. By contrast, we write $X \gg_{A, B, C...}1$ if $X$ is bigger than any prescribed parameter depending  (implicitly) on $A,B,C,\dots$. In practice, in various arguments,  $X \gg_{A, B, C...}1$ means that we can assume finitely many times that $X$ is bigger than $O_{A,B,C...}(1)$.

For $L \in \mathbb N_{\ge 0}$, to \emph{complement} the truncated ivy $\tilde \B_{\le L,f}$ (defined in \S\ref{ss:blocks}), we define
\[
\tB_{>L,f} := \tB_f \sm \tB_{\le L,f}.
\]
We will use the notation $\tilde \B_{>L, E, f}$, $\tilde \B_{\le L,E,f}$ if we want to emphasize the part of the truncated ivy or its complement along a principal end $E$. 

Since the map $f$ is fixed, to lighten the notation, in this section we will drop $f$ from the notation if several sub-indices are present (e.g., $\tB_{\le L, f} =: \tB_{\le L}$, etc.). 

\begin{figure}
    \centering
    \includegraphics[width=1.1\textwidth]{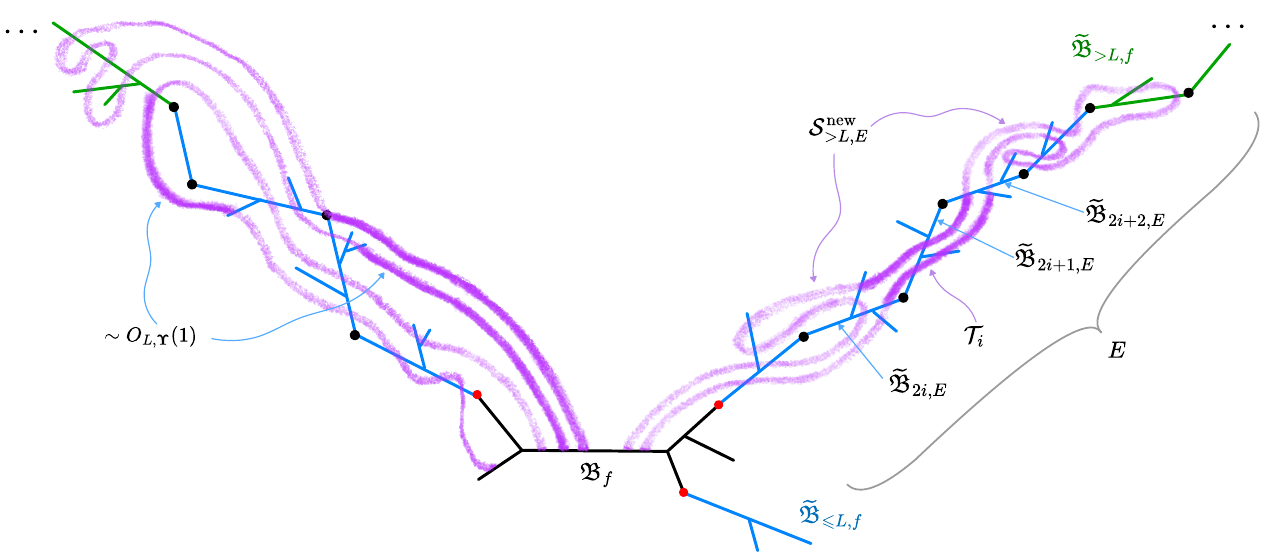}
    \caption{The $L$-escaping snake $\mathcal S$ is shown in purple. The subfamily of $\mathcal S$ that submerges into the blocks of the end $E$, without skipping the blocks (``snake-like fashion"), is shown on the right; see the proof of Proposition~\ref{Prop:SnakeAmplification} for further notation.}
    \label{fig:snake}
\end{figure}

\begin{definition}[Escaping snake]
For $L \ge 1$, an \emph{$L$-escaping snake} is a lamination $\Ss \subset \C \sm \B_f$ starting and ending in $\Cpartial \B_f$ such that every leaf of $\Ss$ intersects $\tilde \B_{>L,f}$ (see Figure~\ref{fig:snake}).
\end{definition}

\begin{definition}[Torrent through a block]
\label{Def:TorrentBlock}
For $i \ge 1$, let $\tB_{i,E}$ be the $i$th block of the ivy along the principal end $E$. A \emph{torrent through $\tB_{i,E}$} is a lamination $\Tt \subset (\C \sm \tB_f) \cup \tB_{i,E}$ such that every leaf $\gamma$ of $\Tt$ starts on $\Cpartial \tB_{i-1,E}$, ends on $\Cpartial \tB_{i+1, E}$, and its interior intersects $\tB_{i,E}$. (We will also say that ``$\Tt$ submerges into $\tB_{i,E}$''.)
\end{definition}

We show the following:

\begin{proposition}[Escaping snakes produce amplified torrents through blocks]
\label{Prop:SnakeAmplification}
Let $\Ss$ be an $L$-escaping snake of width $\W(\Ss) \gg_{L, \bUpsilon} 1$. Then there exists a principal end $E$, a block $\tilde \B_{i,E}$, and a submerging torrent $\Tt$ through $\tB_{i,E}$ so that
\[
\W(\Tt) \ge \frac{L}{2s} \cdot \W(\Ss) - O_{L, \bUpsilon}(1) \ge \frac{L}{4s} \cdot \W(\Ss).
\] 
\end{proposition}

\begin{proof}
Since $\Ss$ intersects $\tB_{>L, f}$, we can consider the restriction $\Ss_{>L}$ of  $\Ss$ between $\tB_0$ and $\tB_{>L,f}$ (see Appendix~\ref{s:Appendix:A} for the definition of the operation of restriction); recall that $\tB_0 \supset \B_f$. By monotonicity of extremal width, because $\Ss$ overflows $\Ss_{>L}$, we obtain that 
\[
\W(\Ss_{>L}) \ge \W(\Ss).
\]

Next, since there are at most $s > 0$ principal ends, there exists an end $E$ so that at least $1/s \cdot \W(\Ss_{>L})$ of curves in $\Ss_{>L}$ intersect this end. Let us choose this end and consider the restriction of $\Ss_{> L}$ between $\tB_0$ and $\tB_{>L,E,f}$. Denote this restriction $\Ss_{>L,E}$; by construction,
\[
\W(\Ss_{>L,E}) \ge \frac{1}{s} \W(\Ss_{>L}) \ge \frac{1}{s} \W(\Ss).
\]
The lamination $\Ss_{>L,E}$ consists of curves $\gamma$ that start at $\tB_0$, end at $\tB_{>L,E,f}$, and do not intersect other ends along blocks at distance greater than $L$. Note, however, that some of these curves can intersect other blocks at distance less than $L+1$ from the bush.  

Consider a pair $\tB_{i,E}$, $\tB_{i', E'}$ of distinct blocks such that either $E \neq E'$, or $E=E'$ but $|i-i'| \ge 2$. For such a pair, let $\Ss_{i,E,i',E'}$ be the sub-lamination of $\Ss_{>L,E}$ (possibly empty) consisting of all curves $\gamma'$ in the complement of the ivy that connect $\tB_{i,E}$ and $\tB_{i',E'}$.  Observe that $\Ss_{i,E,i',E'}$ is empty if both $i > L$ and $i' > L$. Since every leaf in $\Ss_{i,E,i',E'}$ is above at least one fundamental interval of $\Cpartial \tB_f$ (Lemma~\ref{Lem:UniformlyBdd}), the Log Rule (Lemmas~\ref{Lem:Abelian:Log}, \ref{Lem:Abelian:Log:infty}) applied to the covering $f \colon \C \sm \tB_f \to \C \sm \B_f$ with the metric introduced in \S\ref{ss:CombinIntervals}, implies that 
\[
\W(\Ss_{i,E,i',E'}) = O_{L,\bUpsilon}(1).
\]
Since one of the indices ($i$ or $i'$) is at most $L$, there can only be finitely many such laminations; their number depends on $L$ and $s$. Let us remove from $\Ss_{>L,E}$ all curves $\gamma$ that contain at least one leaf of some $\Ss_{i,E,i',E'}$; we call the resulting lamination $\Ss_{>L,E}^{\new}$. We get 
\[
\W(\Ss_{>L,E}^{\new}) \ge \W(\Ss_{>L,E}) - O_{L,\bUpsilon}(1) \ge \frac{1}{s} \W(\Ss) - O_{L,\bUpsilon}(1).
\] 
By construction, the lamination $\Ss_{>L,E}^{\new}$ submerges in a ``snake-like'' fashion  into $\tB_{>L,E,f}$ without skipping the blocks (see Figure~\ref{fig:snake}). Formally, for each $i = 0,1, ..., \lfloor L/2\rfloor$, we define $\Tt_i$ to be the restriction of $\Ss_{>L,E}^{\new}$ between $\tB_{\le 2i, E,f}$ and $\tB_{\ge 2i+2, E,f}$ (with $\tB_{\le 0, E,f} := \tB_0$). In this way, we obtain a disjoint collection of $(\lfloor L/2 \rfloor + 1)$ sub-laminations such that each $\Tt_i$ is exactly a torrent through the block $\tB_{2i+1, E}$ in the sense of Definition~\ref{Def:TorrentBlock}. The lamination $\Ss_{>L,E}^{\new}$ overflows all these torrents in order (``in a snake-like fashion''), and hence by \eqref{Eq:Factor}, if $\Tt_j$ has the largest width among all $\Tt_i$'s, then
\[
\W(\Tt_j) \ge \frac{L}{2} \cdot \W(\Ss_{>L,E}^{\new}) \ge \frac{L}{2s} \cdot \W(\Ss) - O_{L, \bUpsilon}(1),
\]
and the proposition follows with $\Tt := \Tt_j$. The final inequality 
\[
\frac{L}{2s} \cdot \W(\Ss) - O_{L, \bUpsilon}(1) \ge \frac{L}{4s} \cdot \W(\Ss)
\]
is obtained by assuming that the width of $\Ss$ is sufficiently large (depending on $\bUpsilon$ and $L$) to overcome the additive error.
\end{proof}

%%%%%%%%%%%%%%%%%%%%%%%%%%%%%%%%%%%%%%%%%%%%%%%%%%%%%%%%%%
%%%%%%%%%%%%%%%%%%%%%%%%%%%%%%%%%%%%%%%%%%%%%%%%%%%%%%%%%%
\section{Waves and systems of waves}\label{s:Waves}
%%%%%%%%%%%%%%%%%%%%%%%%%%%%%%%%%%%%%%%%%%%%%%%%%%%%%%%%%%
%%%%%%%%%%%%%%%%%%%%%%%%%%%%%%%%%%%%%%%%%%%%%%%%%%%%%%%%%%

Let $\B' \in \{\B, \tB\}$. If a puzzle piece $Y_i^n$ intersects $\B'_f$, then we will write $\B'(Y_i^n) := \B'_f \cap Y^i_n$, and also $\Cpartial \B'(Y_i^n)$ for the Carath\'eodory boundary of $\B'(Y^n_i)$. 

%A connected component of $\Cpartial \B'(Y_i^n)$ is called a \emph{combinatorial interval of level $n$} on $\Cpartial \B'_f$.

\begin{definition}[Wave]
\label{Def:Wave}
Let $\B' \in \{\B, \tB\}$, and let $I \subset \Cpartial \B'_f$ be an interval. A \emph{wave relative $\B'_f$ above $I$} is a lamination in $\C \sm \B'_f$ that connects $\Cpartial \B'_f \sm I$ in such a way that every leaf of this lamination intersects every curve within $\C \sm \B'_f$ connecting $I$ to $\infty$ (we call such curves \emph{transversals to $I$}; the last condition justifies the term `above $I$').
\end{definition}

Next, our goal is to show how waves produce escaping snakes or can be further amplified. For that, we need a new concept. Recall the notion of route lamination from Appendix~\ref{s:Appendix:A}: such laminations are composed of routes, where each route is a finite collection of disjoint curves.  

\begin{figure}[ht]
\includegraphics[width=0.5\textwidth]{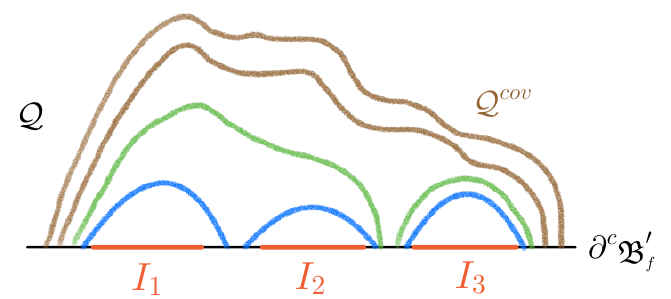}
\caption{The system of waves $\mathcal Q$ over $I_1 \sqcup I_2 \sqcup I_3 \subset \Cpartial \B'$; four routes are shown.}
\label{Fig:SWDefinition}
\end{figure}

\begin{figure}[ht]
\includegraphics[width=0.7\textwidth]{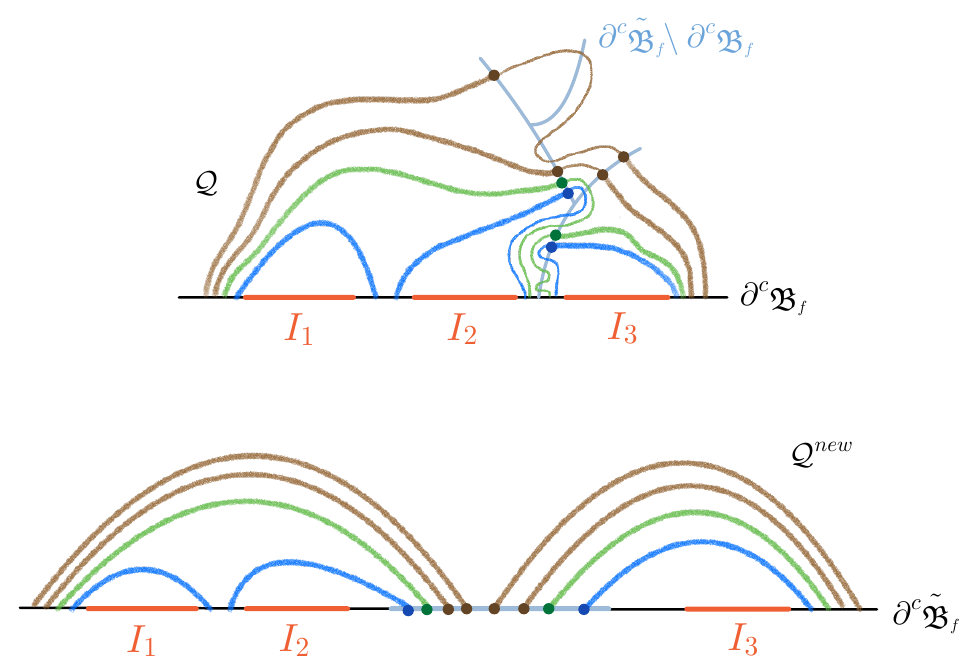}
\caption{The restriction of the system of waves $\mathcal Q$ to a new system of waves $\mathcal Q^{\new}$.}
\label{Fig:SWRestriction}
\end{figure}

\begin{definition}[System of waves]
\label{Def:SystemOfWaves}
Let $\B_f' \in \{\B_f, \tB_f\}$, and let $I_1, \ldots, I_k \subset \Cpartial \B'_f$ be a finite collection of disjoint intervals, numbered clockwise along the boundary and let $\tilde I \subset \Cpartial \B'_f$ be the shortest interval starting at $I_1$, ending at $I_k$, and containing $\mathcal I:= \bigsqcup_{i=1}^k I_i$; we call $\tilde I$ \emph{the supporting interval} of this disjoint union. A \emph{system of waves above $\mathcal I$ relative to $\B_f'$} is a route lamination $\mathcal Q$ in $\C \sm \B'_f$ that connects $\Cpartial \B'_f \sm \mathcal I$ in such a way that for every route $\gamma = (\gamma_i \colon (0,1) \to \C \sm \B'_f)$ and for every interval $I_j$ there exists a unique path component $\gamma_i$ in $\gamma$ above $I_j$ (see Figure~\ref{Fig:SWDefinition}).

The maximal route sub-lamination over the supporting interval $\tilde I$ is a wave over $\tilde I$ in the sense of Definition~\ref{Def:Wave}; we will call this wave \emph{the covering wave} of $\mathcal Q$ and will denote it by $\mathcal Q^{\cov}$. The covering wave can be empty (compare the bottom lamination in Figure~\ref{Fig:SWRestriction}).
\end{definition}

Under this definition, a wave is a particular case of a system of waves. 

\begin{definition}[Untangled and entangled systems]
Given $L>0$ and a system of waves $\mathcal Q$ relative the ivy $\tB_f$ that starts and ends on $\tB_{\le L, f}$ (called \textit{$L$-controlled system of waves}), we say that $\mathcal Q$ is \emph{untangled} if its covering wave $\mathcal Q^{\cov}$ is either empty, or $\W(\mathcal Q^{\cov}) = O_{L, \bUpsilon}(1)$. Otherwise, i.e., if $\mathcal Q^{\cov}$ is not empty and $\W(\mathcal Q^{\cov}) \gg_{L, \bUpsilon} 1$, we call this system \emph{entangled}.
\end{definition}

The following lemma is immediate from the definition of the system of waves:

\begin{lemma}
Let $\mathcal Q$ be a collection of waves. Then every route in $\mathcal Q$, given by a collection of curves $\gamma_i \colon (0,1) \to \C \sm \B'_f$, $\gamma_i(0), \gamma_i(1) \in \Cpartial \B'_f$, $i \in \{1, \ldots, m\}$, visits the connected components of $\Cpartial \B'_f \sm \mathcal I$ in order in the following sense:
\begin{enumerate}
\item
if these connected components are numbered as $1, 2, \ldots, k$ along $\Cpartial \B'_f$, with $\Cpartial \B'_f \sm \tilde I$ being the $1$st component, then $\gamma_1$ starts at the $1$st component, and $\gamma_{m}$ ends at the $1$st component, and furthermore,
\item
for every $i \in  \{1, \ldots, m-1\}$, if $\gamma_i$ ends at the $p$th component, $p \neq 1$, then $\gamma_{i+1}$ starts at the $p$-th component (in particular, $m \le k$).
\end{enumerate}
\qed
\end{lemma}

Recall the construction of combinatorial intervals and cut points $\VV^1$ from \S\ref{ss:CombinIntervals}. In particular, the principal ends are attached to the bush along the cut points.

\begin{lemma}[Restricting system of waves]
\label{Lem:RestrictionSystem}
Let $\bigsqcup_{i=1}^k I_i$ be a disjoint union of intervals such that its supporting interval is contained in one combinatorial interval of $\Cpartial \B_f$, and let $\mathcal Q$ be a system of waves relative $\B_f$ above this union. Then there exists a system of waves $\mathcal Q^{\new}$ relative $\tB_f$ above the same collection of intervals such that $\mathcal Q$ overflows $\mathcal Q^{\new}$. In particular,
\[
\W(\Q^{\new}) \ge \W(\Q).
\]
\end{lemma}

\begin{proof}
Let $r = \left(\gamma_i \colon (0,1) \to \C \sm \B_f\right)$ be a route in $\mathcal Q$. Consider the connected components of $r \sm \tB_f$ defined as the collection of connected components of $\gamma_i(0,1) \sm \tB_f$. For each interval $I_j$, viewed as an interval in $\Cpartial \tB_f$, let $\gamma'_i$ the first connected component in each $\gamma_i \sm \tB_f$ over $I_j$. Some of these curves might be empty. Out of all such first connected components, let $\gamma_j'$ be the outermost. Since $\Q$ is the system of waves over $I_j$, $\gamma_j'$ is not empty. Note that it is possible that $\gamma'_{j} = \gamma'_\ell$ for $j \neq \ell$. We define the route $r'$ as the collection of $\gamma_j'$ over all $j \in \{1, \ldots, k\}$. Finally, define a route lamination $\Q^{\new}$ in $\C \sm \tB_f$ as the union of all routes $r'$ (see Figure~\ref{Fig:SWRestriction}). In this way, $\Q^{\new}$ is a system of waves over $\bigsqcup_{i=1}^k I_i$ in the sense of Definition~\ref{Def:SystemOfWaves}: all the properties can be easily verified; in particular, since the union $\bigsqcup_{i=1}^k I_i$ is contained in one fundamental interval, the covering wave $\Q^{\cov}$ restricts to the covering wave $\Q^{\new,\cov}$ of $\Q^{\new}$. Since $r$ overflows $r'$ for each route $r \in \Q$, we have that $\Q^{\new}$ overflows $\Q$, and hence $\W(\Q^{\new}) \ge \W(\Q)$.
\end{proof}

The following lemma gives a mechanism for how the waves and systems of waves can be amplified. It will be useful the introduce the following notion: for an interval $I \subset \Cpartial \B_f$, let us call its \textit{ivy extension} the smallest by inclusion set $\mathbb I$ in the \Ca boundary $\Cpartial \tB_f$ of the ivy so that $\mathbb I \supset I$. This set is not necessarily bounded (for example, if $f$ is a transcendental map and $I$ contains a point where one of the principal ends is attached to the bush). 

\begin{lemma}[Wave amplification]
\label{Lem:Amplification}
For given $k \ge 1$ and $L \ge 1$, let $\Vv$ be a system of waves relative $\B_f$ above $\bigsqcup_{i=1}^k I_i \subset \Cpartial \B_f$ that lies in $\C \sm \tB_{\ge L, f}$ and with width $\W(\Vv) \gg_{L,\bUpsilon} 1$. Assume that the corresponding ivy extension $\tilde{\mathbb I} \subset \tB_f$ of the supporting interval $\tilde I \subset \B_f$ satisfies 
\[
\big|\,\hat{\mathbb I}\,\big|_{\tB} \in (1, \infty].
\]
Then there exists a wave $\Vv_\circ$ relative $\B_f$ above some interval $I_\circ \subset \Cpartial \B_f$ such that
\[
\W(\Vv_\circ) \ge 2 \W(\Vv) - O_{L, \bUpsilon}(1).
\] 
\end{lemma}

\begin{proof}
Since the ivy extension $\tilde {\mathbb I}$ of $\tilde I$ has \Ca length at least $1$, the map $f^c \colon \Cpartial \tB_f \to \Cpartial \B_f$ restricted to this interval cannot be injective. By the Abelian Covering Lemmas~\ref{Lem:Abelian}, \ref{Lem:Abelian:infty}, the system of waves $\Vv$ must intersect the ivy (because otherwise, $\W(\Vv) = O_{\bUpsilon, L}(1)$, contradicting to the assumption). Hence, there exists an end $E$ such that the covering wave $\Vv^{\cov}$ intersects $\tB_{\le L, f, E}$ and $E$ intersects $\tilde I$ at some point $x \in \VV^1$. Let $\tilde I_-$, respectively, $\tilde I_+$ be the maximal sub-interval of $\tilde I$ to the left, respectively to the right of $x$ along $\Cpartial \B_f$. Let $I_-$ be the leftmost interval among $I_i \cap \tilde I_-$, $i \in \{1,\ldots,k\}$; similarly, let $I_+$ be the rightmost interval among $I_i \cap \tilde I_+$, $i \in \{1,\ldots,k\}$.

For each route $r \in \Vv$ and for each choice of the signs, let $r_\pm$ be the first connected component of $r \sm \tB_f$ over $I_\pm$. The collection of such $r_\pm$ forms a wave over $I_\pm$, which we denote by $\Vv_\pm$. 

The system of waves $\Vv$ overflows each $\Vv_-$ and $\Vv_+$, hence, by \eqref{Eq:Factor},
\[
2 \W(\Vv) \le \max\{\W(\Vv_+), \W(\Vv_-)\}.
\]
Without loss of generality, we can assume that $\max\{\W(\Vv_+), \W(\Vv_-)\} = \W(\Vv_-)$. By Lemmas~\ref{Lem:Abelian} and \ref{Lem:Abelian:infty}, we can push the wave $\Vv_-$ relative $\tB_f$ above $I_- \subset \Cpartial \tB_f$ to a wave relative $\B_f$ above some interval $I_\circ \subset \Cpartial \B_f$ almost injectively. Namely, there exists a sub-wave $\Vv_-^{\new} \subset \Vv_-$ over some interval $I_-^{\new}$ such that $f|\Vv_-^{\new}$ is injective, and hence the image $\Vv_\circ := f(\Vv_-^{\new})$ is a wave over some interval interval $I_\circ := f(I_-^{\new}) \subset \Cpartial \B_f$ and its width satisfies
\[
\W(\Vv_\circ) = \W(\Vv_-^{\new}) \ge \W(\Vv_-) - O_{L, \bUpsilon}(1)
\]  
Here, we used the assumption that $\Vv$, and hence $\Vv_-$, is disjoint from $\tB_{\ge L,f}$ to get the additive error depending only on $L$ and the complexity $\bUpsilon$. The conclusion follows.
\end{proof}

The following proposition shows how new, wider waves are extracted from the starting waves, unless there are escaping snakes.

\begin{WaveLmm}[Wave Amplification or $\exists$ $L$-Escaping Snake]
\label{Lmm:WaveAmplification} 
For every $n \in \mathbb N,$ there exists $\eps = \eps(n, \bUpsilon)> 0$ so that for all $L \in \mathbb N$ we have the following property. If $\mathcal V$ is a wave over a combinatorial interval $I \subset \Cpartial \B_f$ of level $n$ with $\W(\mathcal V) \gg_{L,\eps,\bUpsilon, n} 1$, then one of the following alternatives holds true:
\begin{enumerate}
\item
There exists a combinatorial interval $I_{\circ} \subset \Cpartial \B_f$ of level $1$ and a wave $\mathcal V_{\circ}$ over $I_{\circ}$ such that 
\[
\W(\mathcal V_\circ) \ge 1.5 \cdot \W(\mathcal V); % - O_{L,\bUpsilon, n}(1),
\]
%where $\delta = \delta(\eps, n, \bUpsilon)$ and $\delta \to 0$ as $\eps \to 0$.
\item
There exists an $L$-escaping snake $\Ss_{\circ}$ such that 
\[
\W(\Ss_{\circ}) \ge \eps \cdot \W(\mathcal V).
\]
\end{enumerate}
\end{WaveLmm}

\begin{proof}

Starting with the wave $\Vv_0 := \Vv$, we inductively construct two sequences $(\Vv_{2j})_{j=0}^{m}$ and $(\Vv_j')_{j=0}^{2m+1}$ of systems of waves such that the size $m$ of the sequences depends only on $\bUpsilon$ and $n$, and for each $k \in \{0, \ldots, m\}$,
\begin{itemize}
\item
$\Vv_{2k}$ and $\Vv_{2k}'$ are systems of waves relative $\B_f$,
\item
$\Vv_{2k+1}'$ is a system of waves relative $\tB_f$.
\end{itemize}
For $k = 0, 1, \ldots$, the procedure is as follows.

For the given $L \in \mathbb N$, let $\Ss_{\circ, 2k}$ be a sub-lamination of $\Vv_{2k}^{\cov}$ consisting of leafs that intersect $\partial \tB_{>L,f}$. If $\W(\Ss_{\circ, 2k}) \ge \eps \cdot \W(\Vv)$ for the given $\eps > 0$, then $\Ss_{\circ} := \Ss_{\circ, 2k}$ is the required $L$-escaping snake. Otherwise, $\W(\Ss_{\circ, 2k}) < \eps \cdot \W(\Vv)$, and hence by deleting $\Ss_{\circ, 2k}$ from $\Vv_{2k}$ we obtain a system of waves $\Vv'_{2k}$, still relative $\B_f$ such that 
\[
\W(\Vv'_{2k}) \ge \W(\Vv_{2k}) - \eps \cdot \W(\Vv)
\]
and such that 
\begin{equation}
\label{Eq:DepOnL}
\text{every leaf of the covering wave of $\Vv'_{2k}$ is disjoint from $\partial \tB_{>L,f}$.}
\end{equation}

If the covering wave of $\Vv_{2k}'$ is a wave over an interval whose ivy extension has length (in the ivy) at least $1$, then the induction stops with $m = k$ and the claim follows by Lemma~\ref{Lem:Amplification}, as will be explained below. If not, then we can apply Lemma~\ref{Lem:RestrictionSystem} to obtain a new system of waves $\Vv'_{2k+1}$ relative $\tB_f$ (by restricting $\Vv_{2k}$) such that 
\[
\W(\Vv'_{2k+1}) \ge \W(\Vv_{2k}').
\]
By Lemmas~\ref{Lem:Abelian} and~\ref{Lem:Abelian:infty}, we can push the system of waves $\Vv'_{2k+1}$ by $f$ almost injectively to obtain a new system of waves $\Vv_{2k+2}$ relative $\B_f$ such that
\[
\W(\Vv_{2k+2}) \ge \W(\Vv_{2k+1}') - O_{L, \bUpsilon}(1)
\]
(here, we use \eqref{Eq:DepOnL} to get the additive error that depends only on $L$ and the combinatorial bound $\bUpsilon$).

Since the mapping $f^c \circ \iota^c \colon \Cpartial \B_f \to \Cpartial \B_f$ is a uniform expansion in the metric of $\Cpartial \B_f$ (see Lemma~\ref{Lem:PF} and equation~\eqref{Eq:Expansion}), the induction will stop after $m$ steps, where $m$ depends only on the complexity $\bUpsilon$ and level $n$. In particular, after  $m$ steps, unless there exists an $L$-escaping snake with required width, or we obtain a system of waves $\Vv_{2m}$ relative to $\B_f$ over a collection of intervals in the bush so the ivy extension of their supporting interval has length (in the ivy) bigger than $1$, and such that the width satisfies
\[
\W(\Vv_m) \ge (1 - \eps \cdot m) \W(\Vv) - m \cdot O_{L, \bUpsilon}(1),
\] 
and after one more step due to Lemma~\ref{Lem:Amplification}, we obtain a wave $\Vv''_m$ relative bush such that 
\[
\W(\Vv_m'') \ge 2(1 - \eps \cdot m) \W(\Vv) - (m+1) \cdot O_{L, \bUpsilon}(1) = 2(1 - \eps \cdot m) \big(\W(\Vv) - O_{L, \eps, \bUpsilon, n}(1)\big).
\] 
Choosing $\eps$ (depending on $m$, and hence on $n$ and $\bUpsilon$) and the starting bound $\W(\Vv) \gg_{L, \eps, \bUpsilon, n}\,1$ so that, say, $2(1 - \eps \cdot m) \ge 7/4$ and $\W(\Vv) - O_{L, \eps, \bUpsilon, n}(1) \ge 6/7 \cdot \W(\Vv)$, we obtain the claim with $\Vv_\circ := \Vv_m''$.
\end{proof}

\begin{corollary}
\label{Cor:NoWaves}
For every $n \in \mathbb N,$ there exists $\eps = \eps(n, \bUpsilon)> 0$ so that for all $L \in \mathbb N$ we have the following property. If $\mathcal V$ is a wave over a combinatorial interval $I \subset \Cpartial \B_f$ of level $n$ with $\W(\mathcal V) = K \gg_{L,\eps,\bUpsilon, n} 1$, then there exists an $L$-escaping snake $\Ss_\circ$ with $\W(\Ss_\circ) \ge \eps \cdot K$.
\end{corollary}

\begin{proof}
The claim follows immediately from the Wave Lemma~\ref{Lmm:WaveAmplification}: the alternative (1) in the conclusion of that lemma cannot appear infinitely many times due to the existence of some initial non-uniform \ap bounds on the bush.
\end{proof}

%%%%%%%%%%%%%%%%%%%%%%%%%%%%%%%%%%%%%%%%%%%%%%%%%%%%%%%%%%%%%%%%%%%%%%%%%%%%%%%%%%%%%%%%%%%%%%%%%%%%%%%%%%%%%%%%%%%%%%%%%%
%%%%%%%%%%%%%%%%%%%%%%%%%%%%%%%%%%%%%%%%%%%%%%%%%%%%%%%%%%%%%%%%%%%%%%%%%%%%%%%%%%%%%%%%%%%%%%%%%%%%%%%%%%%%%%%%%%%%%%%%%%
\section{Loci $\L^{\comb}_\bUpsilon$ and Yoccoz-type maps}
\label{Sec:CombClass}
%%%%%%%%%%%%%%%%%%%%%%%%%%%%%%%%%%%%%%%%%%%%%%%%%%%%%%%%%%%%%%%%%%%%%%%%%%%%%%%%%%%%%%%%%%%%%%%%%%%%%%%%%%%%%%%%%%%%%%%%%%
%%%%%%%%%%%%%%%%%%%%%%%%%%%%%%%%%%%%%%%%%%%%%%%%%%%%%%%%%%%%%%%%%%%%%%%%%%%%%%%%%%%%%%%%%%%%%%%%%%%%%%%%%%%%%%%%%%%%%%%%%%

In this section, we introduce Yoccoz-type maps in $\L_\bUpsilon$, following the classical definition for quadratic polynomials and their multicritical generalizations. Because of their rigidity properties, Yoccoz maps can be specified by combinatorial patterns of landing periodic and pre-periodic rays and by normalization in the attracting Fatou basins. To make this precise, and thus define the Yoccoz part of $\L_\bUpsilon^\comb$ (see Remark \ref{main.rem:8}), we use the combinatorics of the initial puzzle partition available in $\L_\bUpsilon$ by definition, together with its possible refinements using rational external and \emph{internal} rays. Here, internal means rays within attracting basins, while external means rays within the basin of infinity (for polynomials) or within the escaping set (for transcendental entire maps). This refines the classical setting of polynomials, where often the combinatorics is specified only in terms of (rational) external laminations. Recall that a ray is called \emph{rational} if it is periodic or pre-periodic. 

The use of internal rational rays makes the combinatorial data complete because patterns of external rational rays landing together (rational laminations) alone do not distinguish Yoccoz polynomials. For example, a cubic polynomial with one critical point $c_1$ being a superattracting fixed point and the second critical point $c_2$ on the boundary of the immediate basin of $c_1$ and with an infinite orbit has a trivial rational lamination, just like $z\mapsto z^3$. We emphasize that an appropriate version of the Douady--Hubbard \emph{landing theorem} is also applicable for rational internal rays in the \emph{attracting} Fatou components; i.e., such internal rays (just as external rays) move continuously unless a critical orbit is being hit.

As a substitute for rational laminations, we will use the framework of combinatorial puzzle partitions to combinatorially encode landing ray patterns of rational external and internal rays. For the theory of rational laminations for polynomials, we refer to \cite{Kiwi}.

Our definition of Yoccoz combinatorics is given as the equivalence class of sequences of increasing \emph{finite data} (Items~\eqref{it:CD.1},\eqref{it:CD.2}, and \eqref{it:CD.3} in \S\ref{SSSec:Admissible}) induced by finite puzzle partitions refining the initial partition encoded in $\bUpsilon$ (more specifically, in $\bUpsilon'$). We say that each finite data is \emph{admissible} if it is realized by some subhyperbolic polynomial; see \S\ref{SSSec:Admissible}. The admissibility of subhyperbolic polynomials reduces (via a quasiconformal surgery within attracting Fatou components) to the case of postcritically finite polynomials; the latter can be understood in terms of Hubbard trees or spiders (see \cite{Spider, Po}). This somewhat indirect approach allows us to avoid an abstract axiomatization of admissibility for Yoccoz combinatorics, including dealing with various planarity issues. 

In other words, we define Yoccoz maps in $\L_\bUpsilon^\comb$ to be the ones \emph{contained} in the combinatorial closure of \emph{finite} data representing subhyperbolic polynomials in $\L_\bUpsilon$. As we will show in \S\ref{Sec:Approximation}, if a sequence of finite combinatorics converges to some Yoccoz combinatorics, then their realizations via subhyperbolic polynomials converge (locally uniformly on compact subsets of $\C$) to an entire function realizing the given Yoccoz combinatorics. This justifies the concept of admissibility introduced in this section.

The section is structured as follows: 
\begin{itemize}
\item
In \S\ref{SSec:Fatou}, \S\ref{SSec:IR}, and \S\ref{SSec:Refinement}, we define the two components of the Combinatorial Data: the Fatou data (\S\ref{SSec:Fatou}), internal rays and truncated Fatou data (\S\ref{SSec:IR}), and the puzzle data (\S\ref{SSec:Refinement}); the latter is defined via subordinate puzzle refinements using external and internal rational rays (the latter are discussed in \S\ref{SSec:IR}).

\item 
In \S\ref{SSec:Subhyp}, we specify the combinatorial data arising specifically for subhyperbolic polynomials in $\L_\bUpsilon$. We call this \emph{finite admissible combinatorics}.  

\item 
In \S\ref{SSec:Comb}, we use this finite admissible data to define \emph{Yoccoz combinatorics} as equivalence classes of certain sequences of finite admissible combinatorics. This will specify the Yoccoz part of the combinatorial counterpart $\L_\bUpsilon^\comb$ of $\L_\bUpsilon$. This definition is motivated by the expected properties of Yoccoz-type maps in $\L_\bUpsilon$ (which will be discussed in \S\ref{ssec:TorrentRigidDef}). 
\item 
In \S\ref{SSec:Convergence}, given a truncation level $T \ge 0$, we define convergence up to truncation level $\le T$ for Yoccoz combinatorics in $\L_\bUpsilon^\comb$.   

\item
In \S\ref{ssec:YoccozDef}, we define Yoccoz-type maps in $\L_\bUpsilon$. These maps carry Yoccoz-type combinatorics. For such mappings, using the theory of puzzle renormalizations via box mappings, we conclude the combinatorial rigidity of bushes and some further corollaries. The bounds that we obtain in this section are non-uniform; i.e., they depend on the map and on its degree. (The promotion to uniform bounds follows from Theorems \ref{thm:Yocc:bUpsilon} and \ref{thm:Yocc:propagation} combined with Theorem~\ref{thm:key}.)

\item 
Finally, in \S\ref{SSec:CombGeomPoly}, we give a proof of Main Theorem~\ref{mainthm:2:short} for the case of Yoccoz polynomials in $\L_\bUpsilon$. This establishes a folklore fact that the geometric and combinatorial convergences for Yoccoz polynomials are equivalent; the proof is given for completeness. 
 \end{itemize}

%%%%%%%%%%%%%%%%%%%%%%%%%%%%%%%%%%%%%%%%%%%%%%%%%%%%%%%%%%
\subsection{Fatou data}
\label{SSec:Fatou}
%%%%%%%%%%%%%%%%%%%%%%%%%%%%%%%%%%%%%%%%%%%%%%%%%%%%%%%%%%
Assume that the Fatou set $F_f$ of a map $f \in \L_\bUpsilon$ is not empty. Let $a \in F_f$ be a marked point, and $U_a$ be the Fatou component containing $a$. The construction of the Fatou data depends on the choice of marked points; each of them can be either \emph{periodic} or \emph{preperiodic}.

We always require that a \emph{marked set} be a forward-invariant finite set within the Fatou set of a bush or an ivy. Beyond \S\ref{SSec:Fatou}, a marked set will usually be implicit.

For a \emph{marked} Fatou component $(U_a,a)$, we consider the Riemann map $\phi_a \colon (U_a, a) \to (\disk_a, 0)$ normalized so that $\phi_a(a) = 0, \phi_a'(0) = 1$. Such Riemann maps provide a \emph{disk coordinate} of $U_a$ centered at $a$. The same Fatou component can have different disk coordinates centered at different points. As mentioned above, the set of all marked points should still be finite and forward invariant.

%%%%%%%%%%%%%%%%%%%%%%%%%%%%%%%%%%%%%%%%%%%%%%%%%%%%%%%%%%
\subsubsection{Finite Fatou data $\mathcal U$ of $f$ rel markings}
\label{SSSec:FatouCoordinates}
We can now rewrite the dynamics in the basin of attraction using disk coordinates as follows. If $f \colon U_a \to U_{f(a)}$ is the mapping between the Fatou components for a pair of marked points $a, f(a)$, then we define $\hat f \colon \disk_a \to \disk_{f(a)}$ by $\hat f := \phi_{f(a)}\circ f \circ \phi_a^{-1}$. By construction, this is a finite-degree covering of the unit disk. We call these \emph{Fatou coordinates} of the attracting Fatou components $U_a$. The set of Fatou coordinates for a finite collection $\mathcal U$ of Fatou components in $F_f$ (for some choice of marked points) is called \emph{Fatou data $\mathcal U$ (rel the markings)}.  

%%%%%%%%%%%%%%%%%%%%%%%%%%%%%%%%%%%%%%%%%%%%%%%%%%%%%%%%%%
\subsubsection{Convergence of finite Fatou data rel markings}
\label{SSSec:FatouConverg}
Let $f_n, f \in \L_\bUpsilon$ be a sequence of maps with only hyperbolic periodic points, and $\mathcal U$ is a \emph{finite, forward-invariant} collection of Fatou components of $f$. We say that \emph{the Fatou data of the sequence $(f_n)$ converges to the Fatou data $\mathcal U$ rel markings} if there exists a non-vacuous choice of forward-invariant sets of marked points $S \subset F_f$, $S_n \subset F_{f_n}$, with at least one marked point in each component in $\mathcal U$ and $\#S = \#S_n < \infty$, and a bijection $\eta_n \colon S \to S_n$  for every $n \ge 1$ so that for every $a \in S$ the sequence of Fatou coordinates $(\widehat{f}_n, \disk_{\eta_n(a)})$ centered at $\eta_n(a)$ converges locally uniformly in $\disk$ to the corresponding Fatou coordinate $(\widehat f, \disk_a)$.

\begin{remark}
This definition is a dynamical version of the pointed \Ca convergence (see, e.g., \cite[Section 5.1]{McM3}) adapted to our setting. This definition will be used to prescribe and control the Fatou normalization as part of Combinatorial Data.  
\end{remark}

%%%%%%%%%%%%%%%%%%%%%%%%%%%%%%%%%%%%%%%%%%%%%%%%%%%%%%%%%%
\subsubsection{Convergence of the Fatou sets rel marking} 
\label{SSSec:FatouConvergGeneral}

In the notation of \S\ref{SSSec:FatouConverg}, we say that \emph{the Fatou set of the sequence $(f_n)$ converges to the Fatou set of $f$ rel markings} if there is a monotone exhaustion $\mathcal U_m$ of the Fatou set $F_f$ into finite forward-invariant sets (i.e., $F_f = \bigcup_m \mathcal U_m$) and a choice of the markings $S_m \subset F_f$, $S_{m,n} \subset F_{f_n}$ so that:
\begin{itemize}
    \item 
    both sequences $(S_m)_m$ and $(S_{m,n})_m$ are monotone in $m$;
    \item 
    for every $m$, the Fatou data of the sequence $(f_n)$ converges to the Fatou data $\mathcal U_m$ of $f$ rel markings $S_m$ in the sense of \S\ref{SSSec:FatouConverg}.
\end{itemize}

%%%%%%%%%%%%%%%%%%%%%%%%%%%%%%%%%%%%%%%%%%%%%%%%%%%%%%%%%%
\subsection{Internal rays and truncated Fatou data}
\label{SSec:IR}

As above, we assume that $f \in \L_\bUpsilon$ has only hyperbolic periodic points. We want to specify internal rays within the Fatou components of $f$. For our purposes, internal rays will play the same role as external, and will allow us to cut through the boundaries of the Fatou components to specify the symbolic dynamics there. We will choose internal rays in a stable way using a system of fundamental annuli (rel marked points) as follows.

\subsubsection{Fundamental annulus and its holomorphic motion} 
\label{SSSec:FA}

Consider a marked Fatou component $U_a$ of $f$. Assume first that $U_a$ and $a$ are fixed under $f$. 

Consider the Fatou coordinate $\hat f \colon \disk_a \selfmap$ (as in~\ref{SSSec:FatouCoordinates}) of $(f, U_a)$. A fundamental annulus $\hat A \subset \disk_a$ is an annulus such that $a$ is contained in the disk bounded by the inner part $\partial^i \hat A$ of the annulus, the outer boundary $\partial^o \hat A$ is mapped to the inner one $\hat f (\partial^o \hat A) = \partial^i \hat A$, and we further assume that critical values and points of $\hat f |_{\disk_a}$ are disjoint from $\hat A$.

Let $\mathcal F_{\hat A}$ be a foliation of $\hat A$ connecting $\partial^i \hat A$ to $\partial^o \hat A$. There are many choices of such a foliation, and we pick one. This foliation specified internal rays for $\hat f \colon \disk_a \selfmap$ and $f\colon U_a\selfmap$.

Given $\delta > 0$ small, consider the disk $\disk_{a}(1-\delta) \subset \disk_a$ of radius $1-\delta$ so that $\hat A \subset \disk_a(1-\delta)$. For a sufficiently small $\eps> 0$, consider the Banach ball 
\[
\mathcal B = \{g \colon \disk_a \to \C : \big\|g - \hat f\big\|_{\ovl{\disk_a(1-\delta)}} \le \eps\}
\]
of holomorphic functions $g$ that are $\eps$-close to $\hat f$ in the uniform norm on the disk of radius $1-\delta$.

The boundary $\partial \hat A = \partial \hat A(\hat f)$ moves holomorphically and $g$-equivariant over $\mathcal B\ni g$ by freezing the inner boundary $\partial^i \hat A_g:= \partial^i \hat A_f$ and defining $\partial^o \hat A_g$ to be the $g$-lift of $\partial^i \hat A_g$. By the $\lambda$-lemma (see, e.g., \cite[\S17]{LyuBook}), this holomorphic motion extends to the holomorphic motion of $\C$ (over a smaller Banach ball $\mathcal B' \subset \mathcal B$). In particular, it gives the holomorphic motion of the annulus $\hat A$ and thus of the foliation $\mathcal F_{\hat A}$. In this way, we can dynamically define an annulus and its foliation for all maps close to $f$ (in the marked Fatou coordinates), once the fundamental annulus and a foliation is chosen for $f$. We will use the notation $A = \phi_a^{-1}(\hat A)$ and $\mathcal F_A = \phi_a^{-1}(\mathcal F_{\hat A})$ for the corresponding objects in the original coordinates.  

Finally, for periodic $a$ or $U_a$ of period $\ge 2$, to execute the construction above, we can first pass to an iterate and then spread the foliated fundamental annulus by the dynamics. For strictly pre-periodic $a$ or $U_a$, unless such $a$ is already contained in an annulus constructed for the periodic points, we define the foliated fundamental annulus by pullbacks. 

In this way, we construct a system of foliated fundamental annuli that moves holomorphically around all marked points. Note that several marked points can share the same fundamental annulus. By the $\lambda$-lemma, the annuli and their foliations move holomorphically in some small neighborhood of $f$ (in the Fatou coordinates).

%%%%%%%%%%%%%%%%%%%%%%%%%%%%%%%%%%%%%%%%%%%%%%%%%%%%%%%%%%
\subsubsection{Fatou holes around markings}
\label{SSSec:Mixed}

Given a fundamental annulus $A$ around a marked point $a$, a \emph{Fatou hole} is a bounded connected component bounded by an iterated preimage of the inner boundary $\partial^i A$. We will distinguish only those holes that contain marked points. We will denote such a hole by $H_b$ in the situation when it contains a marked point $b$ (which can be different from $a$). Note that it is possible that $H_b = H_c$ for two marked points $b \neq c$. We further write $\widehat H_b := \phi_b(H_b) \subset \disk_b$ the Fatou coordinate of $H_b$. 

In this way, each Fatou hole comes with its Fatou coordinate. We say that the sequence of Fatou holes $H_a^{(n)}$ has \emph{exhausting Fatou coordinates} if $\bigcup_n \widehat H_a^{(n)} = \disk_a$, i.e., in the Fatou coordinates these holes exhaust the unit disk. 

A collection of Fatou holes as above for the map $f$ (that might correspond to different fundamental annuli) will be denoted $(H^i_f)$. Note that this is a finite collection since the marked set is finite. Furthermore, by construction, this is a forward-invariant collection.

%%%%%%%%%%%%%%%%%%%%%%%%%%%%%%%%%%%%%%%%%%%%%%%%%%%%%%%%%%
\subsubsection{Finite truncated Fatou data and their $\varepsilon$-closeness} 
\label{SSSec:TruncatedData}

By \emph{finite truncated Fatou data} we mean a finite forward-invariant collection $\mathcal U$ of Fatou components of $f$, a finite collection of disjoint Fatou holes $\mathcal H=(H^i_f) \subset \mathcal U$ (as in \S\ref{SSSec:Mixed}) with at least one marked point in each of the holes marked by a forward-invariant marking set $S \subset \mathcal U$. Each finite truncated Fatou data comes with the Fatou coordinates (as in \S\ref{SSSec:FatouCoordinates}) of the Fatou holes relative to their marking.

Similar to \S\ref{SSSec:FatouConverg}, we say that for a sequence $(f_n), f$ in $\L_\bUpsilon$, \emph{the finite truncated Fatou data of $f_n$ converges to the finite truncated Fatou data $\mathcal H \subset \mathcal U$ of $f$ rel markings} if there exist forward invariant marking sets $S \subset F_f, S_n \subset F_{f_n}$, a collection of Fatou holes $\mathcal H_n$, and a bijection $\eta_n \colon S \to S_n$ so that for every Fatou hole $H_{a} \in \mathcal H$ containing a marked point $a \in S$ there exists a Fatou hole $H_{\eta_n(a)} \in \mathcal H_n$ containing the marked point $\eta_n(a) \in S_n$ so that the Fatou coordinates $(\widehat f_n, \widehat H_{\eta_n(a)})$ converge locally uniformly to the corresponding Fatou coordinate $(\widehat f, \widehat H_a)$. In particular, the equipotentials $\partial \widehat H_{\eta_n(a)}$ converge to the equipotential $\partial \widehat H_{a}$ (and the same in the original coordinates).      

Similarly to \S\ref{SSSec:FatouConvergGeneral}, we can define the convergence of truncated Fatou data relative to markings for the whole Fatou set by exhaustion.

Finally, given $\eps > 0$, $T\ge 0$, and $f, g \in \L_\bUpsilon$, we say that the truncated Fatou data of $f$ and $g$ are \emph{$\eps$-close} if for all Fatou components in $\tB_{f,\le T},\tB_{g,\le T}$ of period and pre-period up to $1/\eps$ there are markings so that the associated (truncated) Fatou data of $f,g$ are $\eps$-close on disks of radius $1-\varepsilon$ in their respective Fatou coordinates relative to the choice of markings.

%%%%%%%%%%%%%%%%%%%%%%%%%%%%%%%%%%%%%%%%%%%%%%%%%%%%%%%%%%
\subsubsection{Rational internal rays} 
\label{SSSec:Rays}

In the notation of \S\ref{SSSec:FA}, given a foliation $\mathcal F_{A}$ of a fundamental annulus $A \subset U_a$, one can extend this foliation by pullbacks under $f$ in a standard way as follows. For a curve $\sigma_1 \in \mathcal F_A$ connecting $x \in \partial^i A$ to $y \in \partial^o A$, and a curve $\sigma_2$ connecting $f(y) \in \partial^i A$ and $z \in \partial^o A$, there exists a unique branch $f_1$ of $\hat f^{-1}$ sending $f(y)$ to $y$. We extend $\sigma_1$ by concatenating it with $f_1(\sigma_2)$. For the endpoint of the resulting arc different from $x$, we repeat the procedure, and so on. We continue this process inductively for all curves in $\mathcal F_A$. This gives rise to the \emph{internal rays} in $U_a$. The construction of an internal ray is well-defined unless the ray meets a critical point. Nonetheless, periodic and pre-periodic rays are well-defined, and by a classical hyperbolic contraction argument, they land at (pre-)periodic points in $\partial U_a$ (that are repelling periodic points or their preimages). This gives \emph{rational internal rays}. They connect the marked Fatou hole $H_a$ to $\partial U_a$ and are forward invariant in $U_a \sm H_a$. This is the compatibility between the internal rays in the Fatou components and Fatou holes.

A similar construction works for all holes with non-periodic marked points inside, by lifting the rational internal rays associated to the periodic holes (and truncating by equipotentials if necessary).

Furthermore, given an external rational ray landing at the boundary of a Fatou component $U_a$, we can adjoin to it a piece of an internal rational ray through $U_a$. Together with the external ray, they form a \emph{mixed ray pair}. Mixed ray pairs cut through the boundary of Fatou components. We say that a collection of mixed ray pairs is \emph{forward invariant} if it is forward invariant in the complement of the chosen (marked) Fatou holes $H^i_f$.

Observe crucially that, because of the holomorphic motion of the foliated annuli (\S\ref{SSSec:FA}), the convergence of truncated Fatou data (as in \S\ref{SSSec:TruncatedData}) rel markings gives rise to the convergence of internal rational rays constructed rel the marked Fatou holes.

%%%%%%%%%%%%%%%%%%%%%%%%%%%%%%%%%%%%%%%%%%%%%%%%%%%%%%%%%%
\subsection{Puzzle refinements and puzzle data}
\label{SSec:Refinement}
%%%%%%%%%%%%%%%%%%%%%%%%%%%%%%%%%%%%%%%%%%%%%%%%%%%%%%%%%%
Assume that $f \in \L_\bUpsilon$ has only hyperbolic periodic points. We want to refine the initial puzzle partition $(\Y^1_f, \Y_f^0)$ (and its untruncated version $(\bY^1_f, \bY^0_f)$) using the concept of a subordinate puzzle partition to detect finer combinatorial data of~$f$. Such a subordinate puzzle partition can include mixed ray pairs (see \S\ref{SSSec:Rays}).

%%%%%%%%%%%%%%%%%%%%%%%%%%%%%%%%%%%%%%%%%%%%%%%%%%%%%%%%%%
\subsubsection{Subordinate puzzle refinement $( \bX_{\le T,f}^1, \bX_f^0)$ of $(\bY^1_f, \bY^0_f)$ by adding rays}
\label{SSSec:Refinement}

Given a puzzle partition $\bY^0_f$, we can \emph{refine} it to a puzzle partition $\bX^0_f$ by adding to $\Rr$ a forward-invariant collection $\tilde R_0$ of rational rays, external or mixed ray pairs. We assume that the additional mixed ray pairs are non-crossing. This is equivalent to the assumption that between any two internal rays forming these mixed ray pairs there is at least one external ray. Adding mixed ray pairs comes with a choice of a forward-invariant collection of marked Fatou holes $H^i_f$ (as in \S\ref{SSSec:TruncatedData}). These holes are connected components of $\bY^0_f \sm \bigcup_{X \in \bX^0_f} X$. We call such $\bX^0_f$ a \emph{subordinate puzzle refinement of $\bY^0_f$}. 

In the same way, we define the subordinate puzzle refinement $\bX^{1}_f$ of $\bY^1_f$ as the lift of a subordinate puzzle refinement of $\bX_f^0$. This is equivalent to adding to $\bY^1_f$ the full preimage $\tilde R_1 = f^{-1}(\tilde R_0)$ of the additional rays $\tilde R_0$. Since the mixed ray pairs in $\tilde R_0$ are non-crossing, the mixed ray pairs in $\tilde R_1$ are also non-crossing. 

In this way, $\bX^1_{\le T,f}$, i.e., a truncation of $\bX^1_f$ at distance $T$, is a subordinate puzzle refinement of $\bY^1_{\le T,f}$. The subordinate refinement $(\bX^1_{\le T,f}, \bX^0_f)$ is thus obtained from $(\bY^1_f, \bY^0_f)$ by adding ray sets $(\tilde R_1,\tilde R_0)$, $\tilde R_1 = f^{-1}(\tilde R_0)$, and truncating at distance $T \ge 0$.

The puzzle refinement $\bX_f^0$ comes with its corresponding truncated Fatou data (as in \S\ref{SSSec:TruncatedData}); it contains the Fatou coordinates of the equipotential lines used to define the holes with at least one marked point in each Fatou hole, and the choice of foliated fundamental annuli (as in \S\ref{SSSec:FA}). The corresponding Fatou data is also associated to $\bX_f^1$, $\bX_{\le T,f}^1$.

%%%%%%%%%%%%%%%%%%%%%%%%%%%%%%%%%%%%%%%%%%%%%%%%%%%%%%%%%%
\subsubsection{Subordinate puzzle refinement $(\tilde \bX^1_f, \tilde \bX^0_f)$ of $(\bX^1_f, \bX^0_f)$}
\label{SSSec:Refinement2}

Similarly to \S\ref{SSSec:Refinement}, given a puzzle refinement $\bX^0_f$ (with the corresponding Fatou data), we can define its \emph{subordinate puzzle refinement} $\tilde \bX^0_f$ by adding to $\bX^0_f$ more external and mixed ray pairs, forward invariant outside of some forward-invariant collection of Fatou holes $\tilde H^j_f$. This collection of holes must contain the collection of Fatou holes $H^i_f$ (part of the Fatou data of $\bX^0_f$). By lifting and truncating, we define the corresponding subordinate refinements $\tilde \bX_{f}^1, \tilde \bX_{\le T, f}^1$ of $\bX_{f}^1, \bX_{\le T, f}^1$. 

Note that $(\tilde \bX^1_f, \tilde \bX^0_f)$ is a subordinate puzzle refinement of $(\bY^1_f, \bY^0_f)$.

\subsubsection{Symbolic dynamics of rays in $(\bX_{\le T,f}^1, \bX_f^0)$}
\label{SSSec:Itinerary} External rays in $\bX_{\le T,f}^1$ naturally have symbolic dynamics through the initial puzzle pieces encoded in $\bY'$. Internal rays are within mixed ray pairs and inherit symbolic dynamics from the external rays. Consequently, the \emph{symbolic itinerary of rays} is well defined. The \emph{itinerary of a puzzle piece} $X \in \bX_{\le T,f}^1$ is given by the itinerary of rays forming its boundary.

Observe that a puzzle piece $X = X_0 \in \bX^1_f$ can also be iterated under $(\bX^1_f, \bX^0_f, f, \hookrightarrow)$ as follows. The image $X_1 = f(X_0)$ is a puzzle piece in $\bX^0_f$. Using the inclusion $\bX^1_f \hookrightarrow\bX_f^0$, the refinement $\bX^1_f$ subdivides $X^1$ into a \emph{cluster} of puzzle pieces in $\bX^1_f$. The union of their images under $f$ is called $X_2$; this is a finite union of puzzle pieces in $\bX^0_f$. If $f \colon X_1 \to X_2$ is not a branched cover, we terminate the (branched covering) orbit at $X_1$. Otherwise, we proceed by induction as long as the branched covering property is satisfied. Namely, $\bX^1_f \hookrightarrow\bX_f^0$ subdivides $X_2$ into puzzle pieces of $\bX_f^1$, and the union of their images is called $X_3$. We recall that in this iteration there is a natural truncation by the holes in the Fatou set introduced in \S\ref{SSSec:Mixed}. This process will terminate after finitely many steps. This iteration can also be used to specify an itinerary of a puzzle piece.

%%%%%%%%%%%%%%%%%%%%%%%%%%%%%%%%%%%%%%%%%%%%%%%%%%%%%%%%%%
\subsubsection{Puzzle data}
\label{SSSec:PuzzleData}
A \emph{puzzle data} is a subordinate puzzle refinement $(\bX^1_{\le T,f}, \bX^0_f)$ (as in \S\ref{SSSec:Refinement}), refining (as in \S\ref{SSSec:Refinement}) the starting partition $(\bY^1_{\le T,f}, \bY^0_f)$. Note that a puzzle data comes with the collection of the corresponding Fatou data \[\text{FatouData}_{\le T,f}\ \equiv\  \text{FatouData}_{\le T,f}(\bX^1_{\le T,f})\]
consisting of Fatou holes of $\bX^1_{\le T,f}$, see~\S\ref{SSSec:Refinement}. Later, in~\S\ref{SSSec:Towers}, we will require that all critical points in $(\bY^1_{\le T,f}, \bY^0_f)$ are within the Julia set.

%%%%%%%%%%%%%%%%%%%%%%%%%%%%%%%%%%%%%%%%%%%%%%%%%%%%%%%%%%
\subsection{Combinatorial data arising from subhyperbolic polynomials in $\L_\bUpsilon$}
\label{SSec:Subhyp}
%%%%%%%%%%%%%%%%%%%%%%%%%%%%%%%%%%%%%%%%%%%%%%%%%%%%%%%%%%

Recall that a polynomial $f \in \L_\bUpsilon$ is called \emph{subhyperbolic} if for each critical point, the orbit is either finite or lies in the basin of an attracting periodic point. Such polynomials can be understood combinatorially (assuming that the Fatou data is given).

%%%%%%%%%%%%%%%%%%%%%%%%%%%%%%%%%%%%%%%%%%%%%%%%%%%%%%%%%%
%\subsubsection{Saturated puzzle refinement}

\subsubsection{Admissible finite combinatorial data $\bG = (\bG^1_{\le T,f}, \bG^0_f)$}\label{SSSec:Admissible}

Let us now consider a subhyperbolic polynomial ${f\in \L_\bUpsilon}$. Consider a possible subordinate puzzle refinement $(\bX_f^1, \bX_f^0)$ of $(\bY_f^1, \bY^0_f)$ (as in \S\ref{SSSec:Refinement}). We now want to abstract this concept by suppressing ``$\simeq$'' in \eqref{Eq:Marking} and writing it as
\begin{equation}
\label{Eq:Marking.v2} 
    (\Y^1_{B,f},\  \Y^0_f,\ f , \ \hookrightarrow)^\comb \ = \  (\Tr^1_{B,f},\  \Tr_f^0,\ \phi ,\ \iota) \equiv \bUpsilon'.
\end{equation}
For the puzzle refinement $(\bX^1_{\le T, f}, \bX^0_{f})$ of $(\bY^1_{\le T, f}, \bY^0_{f})$, we write 
\begin{equation}
\label{Eq:G.data}
\left[(\bX^1_{\le T, f}, \bX^0_{f},f, \hookrightarrow )^\comb,  \text{FatouData}_{\le T,f}\right]=:\mathbf G_{\le T,f} = (\bG^1_{\le T,f}, \bG^0_f).
\end{equation}
By a \emph{finite combinatorial data} $\bG_{\le T, f}$ we mean the following data extracted from $f$:

\begin{enumerate}
    \item\label{it:CD.1} a choice of the truncation level $T \ge 0$;
    \item\label{it:CD.2} finite truncated Fatou data, i.e., the corresponding Fatou data of finitely many truncated Fatou components (abbreviated above as $\text{FatouData}_{\le T,f}$), see in~\S\ref{SSSec:TruncatedData};
    \item\label{it:CD.3} finite puzzle data (see~\S\ref{SSSec:PuzzleData}) given by the puzzle refinement $(\bX^1_{\le T,f}, \bX_f^0)$ rel truncated Fatou data in~\eqref{it:CD.2}. We recall that this implies that the inner boundary of the puzzle partition $\bX^1_{\le T,f}$ coincides with the outer boundary of $\text{FatouData}_{\le T,f}$.
\end{enumerate}
Given $T\ge 0$, we say that $\bG$ is \emph{admissible data (up to truncation level $T$)} if there exists a subhyperbolic polynomial $f$ such that $\bG = \bG_{\le T, f}$. In this way, $\bG = (\bG^1_{\le T}, \bG^0)$, where $\bG^0 = \bG^0_f$, $\bG^1_{\le T} = \bG^1_{\le T, f}$. Note that there can be several subhyperbolic polynomials realizing (or \emph{witnessing}) the same admissible data.

Slightly abusing the notation, we will write $\bUpsilon' \subset \bG$ to indicate $\bUpsilon' \subset \bG^0$. Furthermore, given $T \ge T' \ge 0$, we will also write $(\bG_{\le T'})_{\le T}$ for the truncation of $f^{-1}(\bG^0_f)$ at distance $T$; this is equivalent of further truncating $\bG_{\le T'}$ to remove all data at distance $>T$ from $\bG_f^0$.

%%%%%%%%%%%%%%%%%%%%%%%%%%%%%%%%%%%%%%%%%%%%%%%%%%%%%%%%%%
\subsubsection{Saturated finite combinatorial data recovering a subhyperbolic polynomial} 
As we mentioned in \S\ref{SSSec:Admissible}, finite admissible combinatorial data does not uniquely determine a subhyperbolic polynomial. However, for each subhyperbolic polynomial $f$ there exists a subordinate puzzle refinement $(\widetilde\bX_f^1, \widetilde\bX_f^0)$ of $(\bX_f^1, \bX_f^0)$ (as in \S\ref{SSSec:Refinement2}) so that every critical point of $f$ is either at the vertex of one of the puzzle pieces, or is in one of the Fatou holes. We will call such a puzzle refinement $(\widetilde\bX_f^1, \widetilde\bX_f^0)$ \emph{saturated}. A saturated puzzle refinement uniquely defines a subhyperbolic polynomial.  

Consequently, subhyperbolic polynomials are thus those that can be described by some \emph{finite} (saturated) combinatorial data $\bG$.

%%%%%%%%%%%%%%%%%%%%%%%%%%%%%%%%%%%%%%%%%%%%%%%%%%%%%%%%%%
\subsubsection{Combinatorial refinement (nesting) of finite data $\bG_1 \subset \bG_2$}
\label{SSSec:CombRef}

Given two admissible data $\bG_1, \bG_2$ as in \S\ref{SSSec:Admissible}, we say that $\bG_2$ \emph{(combinatorially) refines} $\bG_1$, and write $\bG_1 \subset \bG_2$, if for the subhyperbolic polynomials $f_1, f_2$ witnessing $\bG_1, \bG_2$ the following holds: Let $(\bX^1_{\le T_i, f_i}, \bX^0_{f_i})$, $i \in \{1,2\}$, be saturated puzzle refinements of the corresponding subhyperbolic polynomials $f_1, f_2$. Then $T_2 > T_1$ and there exists a puzzle refinement $(\widetilde\bX^1_{\le T_2, f_2}, \widetilde\bX^0_{f_2})$ of $f_2$ and  a bijection $\widetilde\psi \colon (\bX^1_{\le T_1, f_1}, \bX^0_{f_1}) \to  (\widetilde\bX^1_{\le T_1, f_2}, \widetilde\bX^0_{f_2})$ so that:
    \begin{itemize}
        \item The refinement $(\bX^1_{\le T_1, f_2}, \bX^0_{f_2})$  is subordinate to $(\widetilde\bX^1_{\le T_1, f_2}, \widetilde\bX^0_{f_2})$ (as in \S\ref{SSSec:Refinement2}).
        \item The itinerary (as in \S\ref{SSSec:Itinerary}) of every puzzle piece $X \in (\bX^1_{\le T_1, f_1}, \bX^0_{f_1})$ is equal to the corresponding itinerary of $\widetilde \psi (X) \in (\widetilde\bX^1_{\le T_1, f_2}, \widetilde\bX^0_{f_2})$.
        \item $X$ and $\tilde \psi(X)$ have equal corresponding Fatou data for some choice of markings in the holes (as in \S\ref{SSSec:Refinement}).
    \end{itemize}

%%%%%%%%%%%%%%%%%%%%%%%%%%%%%%%%%%%%%%%%%%%%%%%%%%%%%%%%%%
\subsubsection{Combinatorial identification of finite data}
\label{SSSec:Pushforward}

Using the combinatorial identification $\tilde \psi$ from \S\ref{SSSec:CombRef}, we can push forward the finite combinatorial data $\bG_1$ to obtain data that is refined by $\bG_2$; we will denote this pushforward $\tilde \psi_* \bG_1$. Both data $\bG_2$ and $\tilde \psi_* \bG_1$ are now in the dynamical plane of $f_2$.

%%%%%%%%%%%%%%%%%%%%%%%%%%%%%%%%%%%%%%%%%%%%%%%%%%%%%%%%%%
\subsubsection{Finite combinatorial data $\bH^1_{\le T, f}\supset \bY^1_{\le 0, f}$ induced by adding rays} \label{sss:dfn:bH:s.h.}

Given $T \ge 0$ and a forward-invariant collection $\tilde R$ of rational rays, external or mixed, intersecting the truncated ivy $\tB_{\le T,f}$ and satisfying the assumption in \S\ref{SSSec:Refinement}, we can add them to $\bY^1_{\le 0,f}$ to refine it to a partition of $\tB_{\le T,f}$. We will denote this new partition $\bH^{1}_{\le T,f}$. Note that we do not require in this construction that $\tilde R$ comes as a preimage of some forward-invariant collection of rays (as in \S\ref{SSSec:Refinement}).

%%%%%%%%%%%%%%%%%%%%%%%%%%%%%%%%%%%%%%%%%%%%%%%%%%%%%%%%%%
\subsection{Yoccoz-type combinatorics in $\L_\bUpsilon^\comb$}
\label{SSec:Comb}
%%%%%%%%%%%%%%%%%%%%%%%%%%%%%%%%%%%%%%%%%%%%%%%%%%%%%%%%%%

In this subsection we formalize the notion of Yoccoz combinatorics in the combinatorial counterpart $\L_\bUpsilon^\comb$ of $\L_\bUpsilon$. As we have already mentioned, these combinatorics will arise as the closure of combinatorics encoding subhyperbolic polynomials. Throughout this section, we will keep the explicit combinatorial identification $\tilde \psi_*$ as in~\S\ref{SSSec:Pushforward} between different dynamical planes of subhyperbolic polynomials.

%%%%%%%%%%%%%%%%%%%%%%%%%%%%%%%%%%%%%%%%%%%%%%%%%%%%%%%%%%
\subsubsection{Infinite towers of finite combinatorial data}
\label{SSSec:Towers}

An \emph{infinite tower} (of finite combinatorics) is an infinite sequence of admissible finite data, see Items~\eqref{it:CD.1},\eqref{it:CD.2} and \eqref{it:CD.3} in \S\ref{SSSec:Admissible}, nested in the sense of \S\ref{SSSec:CombRef} as 
\begin{equation}
\label{eq:dfn.tower}    
\mathbf T = \left(\bUpsilon' \subset \bG_1 \subset \bG_2 \subset \ldots \subset \bG_n \subset \ldots\right)
\end{equation}
and so that
\begin{itemize}
    \item the following pullback relations hold for an increasing sequence $T_1 \le T_2 \le \ldots < T_n \le \ldots$ of truncations with $T_n\to \infty$:
\begin{equation} 
\label{eq:dfn:bG_n}
\quad \bG^0_{n+1} = \bigl((\tilde \psi_n)_*\bG^1_{\le T_n, f_n}\bigr)_{\le 0}, \quad \bG^1_{n+1} = \bigl(f_{n+1}^{-1}(\bG_{n+1}^0)\bigr)_{\le T_{n+1}},
\end{equation}
where $f_n$ is a hyperbolic polynomial witnessing $\bG_n$,
\item 
the Fatou coordinates of each sequence of the nested holes in the Fatou data of $\bG_n$ are exhausting as $n \to \infty$ in the sense of \S\ref{SSSec:Mixed}, and
\item 
$\bG^0_1$ is chosen so that all critical points that are in the puzzle pieces of $f_1$ are in the Julia set of $f_1$. Similarly, we require that $(T_n)$ grow sufficiently slowly so that this property holds for $\bG^1_n$.
\end{itemize}
Here, $\tilde \psi_n$ is the combinatorial identification from $\bG_n$ to the dynamical plane of $\bG_{n+1}$ (\S\ref{SSSec:CombRef}-\ref{SSSec:Pushforward}).

%%%%%%%%%%%%%%%%%%%%%%%%%%%%%%%%%%%%%%%%%%%%%%%%%%%%%%%%%%
\subsubsection{Combinatorial inclusion}
\label{SSSec:CombInclusion}

Given a combinatorial tower $\bT$, we will write 
\[
Y_n \supset_c Y_m
\]
for some puzzle pieces $Y_n \in \bG_n$, $Y_m \in \bG_m$, $\bG_n \subset \bG_m$ if $Y_m \subset \tilde \psi_m \circ \ldots \circ \tilde \psi_{n+1} \circ \tilde \psi_n(Y_n)$ for the combinatorial identifications $\tilde \psi_n$ from \S\ref{SSSec:CombRef}-\ref{SSSec:Pushforward}.

%%%%%%%%%%%%%%%%%%%%%%%%%%%%%%%%%%%%%%%%%%%%%%%%%%%%%%%%%%
\subsubsection{$f_\bT^\comb$ induced by a tower $\bT$}
\label{SSSec:fcomb}

Given a tower $\bT$ as in \S\ref{SSSec:Towers}, we can define several combinatorial objects \emph{rel $\bT$}. A \emph{combinatorial nest} is a collection of puzzle pieces $X_n \subset \bG_n$ nested as $X_1 \supset_c X_2 \supset_c \ldots \supset_c X_n \supset_c \ldots$. We want to treat such a combinatorial nest as a point of the combinatorial tower $\bT$, and define a \emph{combinatorial map} $f_\bT^\comb$ rel $\bT$ acting on such sequences: 
\[
{\bf x} = [X_1 \supset_c X_2 \supset_c \ldots \supset_c X_n \supset_c \ldots], \quad f_\bT^\comb({\bf x}) := [f_2(X_2) \supset_c \ldots \supset_c f_n(X_n) \supset_c \ldots].
\] Note that the definition of $f_\bT^\comb({\bf x})$ involves the shift operation: the term $f_1(X_1)$ is removed. We again use the combinatorial identification stated in \S\ref{SSSec:CombRef}.

A combinatorial point $\bf x$ as above is periodic with period $k \ge 1$ if $(f_\bT^\comb)^k(\bf x) = \bf x$.

Any finite sub-nest $X_1 \supset_c \ldots \supset_c X_n$ can be realized as an actual nest $Y_1 \supset \ldots \supset Y_n$ of puzzle pieces in the dynamical plane of $f_n$ via identifications $Y_n = X_n$, $Y_{n-1} = \tilde \psi_{n-1}(X_{n-1})$, $Y_{n-2} = \tilde \psi_{n-1} \circ \tilde \psi_{n-2}(X_{n-2})$, and so on. We will say that this sub-nest is \emph{witnessed by $f_n$}.

%%%%%%%%%%%%%%%%%%%%%%%%%%%%%%%%%%%%%%%%%%%%%%%%%%%%%%%%%%
\subsubsection{Fatou set of $f_\bT^\comb$}
\label{sss:Fat.set:f.comb}

We define the \emph{Fatou set} of $f_\bT^\comb$ as the union of Fatou sets of $\bG_n$ (viewed in the Fatou coordinates).

%%%%%%%%%%%%%%%%%%%%%%%%%%%%%%%%%%%%%%%%%%%%%%%%%%%%%%%%%%%
\subsubsection{Critical puzzles and combinatorial degree}
\label{sss:crit.puzzles} 

Recall that a puzzle piece $X \in \bG_n$ is \emph{critical} if its interior contains a critical point of the polynomial $f_n$. A non-critical puzzle piece can contain a critical point on its boundary. The \emph{combinatorial degree} of a critical puzzle piece $Y \in \bG_m$ is one plus the number of critical points of $f_\bT^\comb$ that are contained in the interior of $Y$, counting multiplicity. The \emph{combinatorial degree} of a non-critical puzzle piece is $1$.
%%%%%%%%%%%%%%%%%%%%%%%%%%%%%%%%%%%%%%%%%%%%%%%%%%%%%%%%%%%

\subsubsection{Critical points of $f_\bT^\comb$}
\label{sss:crit.pts.comb} We define three types of \emph{combinatorial critical points} of $f_\bT^\comb$:
\begin{itemize}
 \item \emph{Fatou critical points}; they are encoded by the Fatou set of $f_\bT^\comb$ specified in~\S\ref{sss:Fat.set:f.comb}; 
 \item \emph{rational Julia critical points}; they encoded by vertices of puzzle partitions in $\bG_n$ for all sufficiently big $n$; and 
 \item \emph{irrational Julia critical points}; they are given as infinite sequences $X_{1}\supset_c X_2\supset_c \dots \supset_c X_n\supset_c \dots$ (as in \S\ref{SSSec:fcomb}) of critical puzzle pieces $X_n\in \bG_n$.
\end{itemize}
The multiplicity is well defined and encoded in all three cases,

The combinatorial orbit of a combinatorial critical point $c_0$ (or just a \emph{critical orbit}) is well defined. For every puzzle piece $Y\in \bG_m$ and every $k\ge 0$, we can naturally decide whether $(f_\bT^\comb)^k(c_0)$ is in the interior of $Y$, outside of $Y$, or on the boundary of $Y$ by iterating as in \S\ref{SSSec:fcomb}.

%%%%%%%%%%%%%%%%%%%%%%%%%%%%%%%%%%%%%%%%%%%%%%%%%%%%%%%%%%%
\subsubsection{External and internal rays of $f^\comb_\bT$}
\label{SSSec:Rays2}

Given a puzzle piece $X\in \bG_n$, we can decide if an external or an internal ray of $f_n$ is in $X$. Given a combinatorial point ${\bf x} = [X_{1}\supset_c X_2\supset_c \dots \supset_c X_n\supset_c \dots]$, we say that an external or an internal ray $R$ \emph{combinatorially lands} at $\bf x$ if $R$ belongs to all puzzle pieces $X_n$.  

%%%%%%%%%%%%%%%%%%%%%%%%%%%%%%%%%%%%%%%%%%%%%%%%%%%%%%%%%%%
\subsubsection{Finitely renormalizable towers}
\label{SSSec:FinitelyRenorm} In the definition below, we assume that the puzzle partition in $\bG_1$ is selected sufficiently refined so that it does not admit any polynomial-like restrictions. 

A tower $\bT$ is called (polynomial-like) \emph{renormalizable at most finitely many times} if there is no sequence of critical puzzles $(X_{n+km} \in \bG_{n+km})_{k \ge 0}$ for $n>0$ such that $X_{n+(k+1)m}\subset_c X_{n+km}$ and such that $(f_\bT^\comb)^m$ maps $X_{n+(k+1)m}$ to $X_{n+km}$ with the same combinatorial degree $\ge 2$ for all $k$ (recall the notion of combinatorial degree from \S\ref{sss:crit.puzzles}). 

%%%%%%%%%%%%%%%%%%%%%%%%%%%%%%%%%%%%%%%%%%%%%%%%%%%%%%%%%%%
\subsubsection{Puzzles shrink} 

The following lemma expresses combinatorially that puzzle pieces shrink under the assumption of finite renormalizability.

\begin{lemma}\label{lem:rays.in.bT}
Assume that a tower $\bT$ is at most finitely renormalizable as in \S\ref{SSSec:FinitelyRenorm}. Consider an infinite combinatorial nest of puzzle pieces
    \[ {\bf x} = [X_1\supset_c X_2 \supset_c \dots \supset_c X_n\supset_c \dots ],\qquad X_n \in \bG_n. \]
Then there are at most finitely many external and internal rays that land at ${\bf x}$ in the sense of \S\ref{SSSec:Rays2}.    
\end{lemma}
\begin{proof} The case of the ivy (i.e., $X_n\in \bG^1_n$) follows from the case of the bush, i.e., $X_n\in \bG^0_n$. For bushes, it is sufficient to check this for polynomials, which is well known, and it follows from the no-wandering $n$-gons theorem for sufficiently large $n$ from~\cite{KiwiWandering}. More precisely, using the lamination viewpoint, every combinatorial point ${\bf x} $ corresponds to either a polygon or an (infinite) gap in the associated lamination. The condition in~\S\ref{SSSec:FinitelyRenorm} prevents (infinite) periodic gaps. By the no-wandering $n$-gons theorem (for large $n$), which is also applicable to infinite gaps, there are no infinite gaps.
\end{proof}

%%%%%%%%%%%%%%%%%%%%%%%%%%%%%%%%%%%%%%%%%%%%%%%%%%%%%%%%%%%
\subsubsection{Clusters of rays} 
\label{SSSec:Clusters}

By Lemma~\ref{lem:rays.in.bT}, for every combinatorial point ${\bf x}$ of the tower $\bT$, there are at most finitely many rays landing at $\bf x$.  These rays form the \emph{ray precluster} at $\bf x$. Preclusters can intersect; e.g., for the rational $\bf x$. The ray cluster $\RC_{\bf x}$ at $\bf x$ is the minimal union of preclusters so that $\RC_{\bf x}$  is disjoint from any precluster not in  $\RC_{\bf x}$.

Recall that there is an initial symbolic dynamics on rays in each $\bG_n$; see~S\ref{SSSec:Itinerary}. This leads to the symbolic dynamics of each ray cluster $\RC_{\bf x}$ using how $\bf x$ is defined; see~\S\ref{SSSec:fcomb}.
Observe that rays at periodic or pre-periodic points can be witnessed by some subhyperbolic polynomial from the tower, and thus have finite symbolic dynamics.

Let us introduce the following notation: 
\begin{itemize}
    \item $\RC(f^\comb_\bT)$ to be the marked collection of all ray clusters $\RC_{\bf x}$, marked by their symbolic dynamics;
    \item $\RC^{\mathbb Q}(f^\comb_\bT) \subset \RC(f^\comb_\bT)$ to be the collection of all \emph{rational} ray clusters $\RC_{\bf x}$, i.e., landing at periodic or pre-periodic points, again marked by their symbolic dynamics.
\end{itemize}

%%%%%%%%%%%%%%%%%%%%%%%%%%%%%%%%%%%%%%%%%%%%%%%%%%%%%%%%%%
\subsubsection{Equivalence of complete towers}\label{sss:compl.tower}

As a concept, we say that a tower $\bT$ is \emph{complete} if all combinatorial nests of puzzle pieces shrink to ray clusters with finitely many rays. By Lemma~\ref{lem:rays.in.bT}, it is true, in particular, for towers that are at most finitely many times renormalizable (in the sense of \S\ref{SSSec:FinitelyRenorm}).

We further say that two complete towers $\bT_1$ and $\bT_2$ are \emph{equivalent} if $\RC^{\mathbb Q}(f_{\bT_1}^\comb) = \RC^{\mathbb Q}(f_{\bT_2}^\comb)$.

\begin{remark}
   In the non-finitely renormalizable case, the notion of a complete tower requires an extension; cf,~\S\ref{sss:beyond.Yoccoz}.
\end{remark}

%%%%%%%%%%%%%%%%%%%%%%%%%%%%%%%%%%%%%%%%%%%%%%%%%%%%%%%%%%
\subsubsection{Convergence of combinatorial points as $\bG_n$ approximates $f^\comb_{\bT}$}\label{sss:conv.pts}

We can view \eqref{eq:dfn.tower} as a special type of combinatorial approximation of $f^\comb_{\bT}$ by $\bG_n$, or, essentially equivalently, by the combinatorics $f_n^\comb$ of a subhyperbolic polynomial $f_n$ witnessing $\bG_n$. 

Given a combinatorial point ${\bf x}$ either in the Fatou set of $f_{\bT}^\comb$ (\S\ref{sss:Fat.set:f.comb}) or of Julia type (rational and irrational, as in \S\ref{sss:crit.pts.comb}), we say that a sequence of combinatorial points ${\bf x}_n$ of the same nature for $f_n^\comb$ \emph{approximates ${\bf x}$} if:
\begin{enumerate}
    \item\label{it1:sss:conv.pts} for the Fatou type, ${\bf x}_n \to {\bf x}$ in the usual sense of convergence in Fatou coordinates~\S\ref{SSSec:FatouCoordinates};
    \item\label{it2:sss:conv.pts}  for the irrational Julia type, if 
    \begin{equation*}
        \begin{aligned}
            {\bf x}_n &= [X^{(n)}_1\supset_c X^{(n)}_2 \supset_c \dots \supset_c X^{(n)}_k\supset_c \dots ], \quad X^{(n)}_k \in \bG_n \,\,\forall k,\\
            {\bf x} &= [X_1\supset_c X_2 \supset_c \dots \supset_c X_n\supset_c \dots], \quad X_n \in \bG_n,
        \end{aligned}
    \end{equation*}
    are the nests of puzzle pieces, then for every $n \ge 1$ there exists $k$ so that $X^{(n)}_k$ is realized as $X_n$ in ${\bf x}$;
    \item \label{it3:sss:conv.pts} for the rational Julia type, the condition is the same as above but for the finite union of puzzle pieces (``puzzle flowers") containing ${\bf x}_n$.
\end{enumerate}

This notion of convergence will be extended to the notion of proximity in~\S\ref{sss:dfn:comb_proxy}.

%%%%%%%%%%%%%%%%%%%%%%%%%%%%%%%%%%%%%%%%%%%%%%%%%%%%%%%%%%

\subsubsection{Definition of Yoccoz combinatorics in $\L_{\bUpsilon}^\comb$}
\label{SSSec:YoccozComb}
Finally, we define a \emph{Yoccoz-type combinatorics} in $\L_\bUpsilon^\comb$ as the equivalence class of complete non-infinitely renormalizable towers (see~\eqref{eq:dfn.tower} and \S\ref{SSSec:FinitelyRenorm}, \S\ref{sss:compl.tower}) together with a choice of an extra finite marked set $\bS_{f_\bT^\comb}$ for Combinatorial Torrent Resistance. For Yoccoz combinatorics, we will use a suppressed notation $f^\comb \equiv f^\comb_{\bT}$:
\[
f^\comb = \left[\mathbf T = \left(\bUpsilon' \subset \bG_1 \subset \bG_2 \subset \ldots \subset \bG_n \subset \ldots\right)\right]/_\sim.
\]

The set $\bS_{f_\bT^\comb}\equiv \bS_{f^\comb}$ is required to satisfy Item~\eqref{It:CTR} of Definition~\ref{Def:MUpsilon}; note that the conditions in Item~\eqref{It:CTR} are combinatorial and can be checked on a subhyperbolic polynomial $f_1$ witnessing $\bG_1$. Points in $\bS_{f^\comb}$ are encoded similarly to how critical points are encoded in \S\ref{sss:crit.pts.comb} (i.e., as  Fatou, rational Julia, and irrational Julia types). We require that subhyperbolic polynomials $f_n$ witnessing $\bG_n$ also have a set of marked points $\bS_{f_n^\comb}$ satisfying Item~\eqref{It:CTR} such that  $\bS_{f_n^\comb}$ converges to $\bS_{f^\comb}$ as in~\S\ref{sss:conv.pts} as $f_n^\comb$ approximates $f^\comb_\bT$.

We will further use the notation $f^\comb_{\le T}$ to indicate the combinatorics up to truncation level $T$:
\[
f_{\le T}^\comb = \left[\mathbf T_{\le T} = \left(\bUpsilon' \subset \bG_{1,\le T} \subset \bG_{2,\le T} \subset \ldots \subset \bG_{n,\le T} \subset \ldots\right)\right]/_\sim.
\]

\begin{remark}
    \label{Rem:Realization}
    By our Main Theorem~\ref{mainthm:1:short}, if a sequence of finite combinatorics approximates a given Yoccoz combinatorics, then their geometric realizations converge to the realization of the Yoccoz combinatorics (which is unique). This justifies our definition of Yoccoz combinatorics via infinite towers of finite combinatorial data.
\end{remark}

This gives the combinatorial counterpart of $\L_{\bUpsilon}^\comb$, see Definition~\ref{Def:MUpsilon}. In particular, we have naturally defined marked points $\bS_{f_\bT^\comb}$ (of Fatou, rational Julia and irrational Julia types similar to \S\ref{sss:crit.pts.comb}). These are part of the marking data coming with sub-hyperbolic polynomials witnessing the tower $\bT$.

%%%%%%%%%%%%%%%%%%%%%%%%%%%%%%%%%%%%%%%%%%%%%%%%%%%%%%%%%%
\subsubsection{Finite combinatorial data $\bH^1_{\le T, f^\comb}\supset \bY^1_{\le 0, f^\comb}$ induced by adding ray clusters} \label{sss:dfn:bH} We can now extend the notion of  $\bH^1_{\le T, f}\supset \bY^1_{\le 0, f}$ from~\S\ref{sss:dfn:bH:s.h.} to the combinatorial notion of $\bH^1_{\le T, f^\comb}\supset \bY^1_{\le 0, f^\comb}$ so that $\bH^1_{\le T, f^\comb}$ is obtained from $\bY^1_{\le 0, f^\comb}$ by adding finitely many ray subclusters  $\overline R$ from $\RC^{\mathbb Q}(f^\comb_{\le T})$ so that $\overline R$ satisfies the assumptions from~\S\ref{SSSec:Refinement} (i.e., forward-invariance and non-crossing).

%%%%%%%%%%%%%%%%%%%%%%%%%%%%%%%%%%%%%%%%%%%%%%%%%%%%%%%%%%
\subsection{Combinatorial convergence of Yoccoz-type combinatorics in $\L_\bUpsilon^\comb$}
\label{SSec:Convergence} The combinatorial setting below is guided by Lemma~\ref{Lem:Stability} on geometric stability of rational rays and attracting Fatou components.
%%%%%%%%%%%%%%%%%%%%%%%%%%%%%%%%%%%%%%%%%%%%%%%%%%%%%%%%%%

%%%%%%%%%%%%%%%%%%%%%%%%%%%%%%%%%%%%%%%%%%%%%%%%%%%%%%%%%%
\subsubsection{Stable ray clusters}
\label{SSSec:Stable}

Using the concept of rational ray clusters from \S\ref{SSSec:Clusters}, we want to identify clusters that survive small perturbations. For this, we say that a ray cluster $\RC_{\bf x}$ is \emph{stable} if the orbit of $\bf x$ (\S\ref{SSSec:fcomb}) does not land at a pre-critical point of $f^\comb$ (\S\ref{sss:crit.pts.comb}). In particular, periodic ray clusters are stable. Hence, we define
\begin{itemize}
    \item 
    $\RC^{\mathbb Q, \stab}(f^\comb) \subset \RC^{\mathbb Q}(f^\comb)$ to be the marked collection of stable rational ray clusters. 
\end{itemize}

Since all ray clusters of $\RC(f^\comb)$, $\RC^{\mathbb Q}(f^\comb)$, $\RC^{\mathbb Q, \stab}(f^\comb)$ are marked by the symbolic dynamics of $\bUpsilon'$, it makes sense to compare ray clusters for a sequence of combinatorics.  

%%%%%%%%%%%%%%%%%%%%%%%%%%%%%%%%%%%%%%%%%%%%%%%%%%%%%%%%%%
\subsubsection{Combinatorial convergence}
\label{sss:dfn:comb_conver}

We say that a sequence $(f_n^\comb) \subset \L^\comb_\bUpsilon$ of Yoccoz combinatorics \emph{combinatorially converges} to a Yoccoz combinatorics $f_\infty^\comb \in \L_\bUpsilon^\comb$ if:
\begin{enumerate}
\item
(\textit{Covergence of Fatou data})
\label{It:C1}
The Fatou data of $f_n^\comb$ converges locally uniformly, as $n\to \infty$, to the Fatou data of $f^\infty$ (relative to the choice of markings); 
\item
\label{It:C2}
(\emph{Convergence of stable clusters}) $\liminf_n \left(\RC^{\mathbb Q}(f_n^\comb)\right) \supseteq \RC^{\mathbb Q, \stab}(f_\infty^\comb)$, i.e., every stable rational ray cluster of $f_\infty^\comb$ is eventually realized as a rational ray sub-cluster of $f_n^\comb$ for all $n$ large enough (relative to the choice of markings in \eqref{It:C1}). 

\item\label{It:C3}
$\bS_{f_n^\comb} \to \bS_{f^\comb_\infty}$ (relative to the choices in \eqref{It:C1} and \eqref{It:C2} above) as in~\S\ref{sss:conv.pts}.
\end{enumerate}
\noindent Implicitly, we use in  Item~\eqref{It:C3} that ray clusters $\RC^{\mathbb Q, \stab}(f_\infty^\comb)$ are dense in the Julia part in the ``combinatorial ivy''. See Item~\eqref{It:P3} in~\S\ref{sss:dfn:comb_proxy} for an alternative viewpoint.

Note that the convergence of rational ray clusters in \eqref{It:C2} is relative to the convergence of the internal rays, as explained in \S\ref{SSSec:Rays}. 

Let us remark that a posteriori, if $f_\infty^\comb$ is Yoccoz, then every stable ray cluster of  $f_\infty^\comb$ as in~\eqref{It:C2} will also be a ray cluster in $f_n^\comb$.

%%%%%%%%%%%%%%%%%%%%%%%%%%%%%%%%%%%%%%%%%%%%%%%%%%%%%%%%%%
\subsubsection{Combinatorial proximity}
\label{sss:dfn:comb_proxy}

Similarly to combinatorial convergence in \S\ref{sss:dfn:comb_conver}, we can define combinatorial proximity as follows. 

Given $T \ge 0$, we say that two Yoccoz combinatorics $g^\comb_{\le T} \in \L^\comb_\bUpsilon$ is \emph{$\eps$-close} to $f_{\le T}^\comb\in \L^\comb_\bUpsilon$ if:
\begin{enumerate}
\item
\label{It:P1}
The truncated Fatou data of $g_{\le T}^\comb$ and $f_{\le T}^\comb$ are $\eps$-close (relative to the choice of markings in the sense of \S\ref{SSSec:TruncatedData}); 
\item
\label{It:P2}
The stable clusters of $\RC^{\mathbb Q, \stab}(f_{\le T}^\comb)$ of all periods and pre-periods $\le 1/\eps$ exist as sub-clusters in $\RC^{\mathbb Q}(g_{\le T}^\comb)$ relative to the proximity of Item~\eqref{It:P1}; 
\end{enumerate}
consequently, Items~\eqref{It:P1} and~\eqref{It:P2} imply that $f^\comb_{\le T}$ and $g^\comb_{\le T}$ have $\varepsilon$-close data $\bH^1_{\le T, f^\comb}$
and $\bH^1_{\le T, g^\comb}$ induced by adding stable clusters from $\RC^{\mathbb Q, \stab}(f_{\le T}^\comb)$ of period and pre-period $1/\eps$ to $\bY^1_{\le 0, f^\comb}$ and to $\bY^1_{\le 0, g^\comb}$ respectively, as in \S\ref{sss:dfn:bH}; we further require that:
\begin{enumerate}[start=3]
\item\label{It:P3}
$\bS_{g^\comb_{\le T}}$ is $\eps$-close to $\bS_{f^\comb_{\le T}}$ relative to $\bH^1_{\le T, f^\comb}$
and $\bH^1_{\le T, g^\comb}$ as in Items~\eqref{it1:sss:conv.pts}, \eqref{it2:sss:conv.pts}, ~\eqref{it3:sss:conv.pts} of \S\ref{sss:conv.pts}, with appropriate adjustments in Item~\eqref{it2:sss:conv.pts}.
\end{enumerate}

Finally, we say that two Yoccoz combinatorics $g^\comb \in \L^\comb_\bUpsilon$ is \emph{$\eps$-close} to $f^\comb\in \L^\comb_\bUpsilon$ if $g^\comb_{\le T} \in \L^\comb_\bUpsilon$ is {$\eps$-close} to $f_{\le T}^\comb\in \L^\comb_\bUpsilon$ for every truncation $T \ge 0$.

%%%%%%%%%%%%%%%%%%%%%%%%%%%%%%%%%%%%%%%%%%%%%%%%%%%%%%

%%%%%%%%%%%%%%%%%%%%%%%%%%%%%%%%%%%%%%%%%%%%%%%%%%%%%%%%%%
\subsection{Yoccoz-type maps in $\L_\bUpsilon$}
\label{ssec:YoccozDef}

In this subsection, we define a dynamical counterpart of Yoccoz-type combinatorics.

%%%%%%%%%%%%%%%%%%%%%%%%%%%%%%%%%%%%%%%%%%%%%%%%%%%%%%%%%%
\subsubsection{Finitely many times renormalizable maps in $\L_\bUpsilon$}
We say that $f \in \L_\bUpsilon$ is \emph{renormalizable} around a critical point $c \in C_f$ if there exist a pair of topological disks $U_1 \Subset V_1 \subset \C$ and an integer $n_1 \in \N$ such that $f_1:=(f^{n_1} \colon U_1  \to V_1)$ is a polynomial-like map with connected Julia set $J_{f_1} \subsetneq J_f$ and $c \in K_{f_1}$. We call such $f_1$ a \emph{polynomial-like restriction} of $f$.

If $f_1$ admits a polynomial-like restriction $f_2 := (f_1^{n_2} \colon U_2 \to V_2)$, $U_2 \Subset V_2\Subset U_1$ with connected Julia set $J_{f_2} \subsetneq J_{f_1}$ and $c \in K_{f_2}$, then $f$ is \emph{twice} renormalizable around $c$. We say that $f$ is \emph{at most finitely many times renormalizable} around $c$ if there exist only finitely many non-trivial polynomial-like restrictions as above. Equivalently, (absolute) renormalization periods are bounded. This also includes the \emph{non-renormalizable case}, i.e., when for some $k \ge 0$, the map $f_k$ admits no non-trivial polynomial-like restrictions (here, we set $f_0 := f$). 

%%%%%%%%%%%%%%%%%%%%%%%%%%%%%%%%%%%%%%%%%%%%%%%%%%%%%%%%%%
\subsubsection{Yoccoz-type maps in $\L_\bUpsilon$}

A map $f \in \L_\bUpsilon$ is called of \emph{Yoccoz-type} (or simply \emph{Yoccoz}) if $f$ has no neutral periodic orbits and $f$ is at most finitely many times renormalizable around each of its critical points. 

By the classical construction, every complex polynomial $f$ without neutral periodic points possesses a Markov system around its postcritical set, and thus in our notation, $f \in \L_\bUpsilon$. In the quadratic case, this has been shown and used by Yoccoz~\cite{HY, MiLocConn}, based on the Douady-Hubbard landing theorem. By performing a count of fixed rays, the construction generalizes to all degrees. Therefore, in our notation, $f \in \L_\bUpsilon$ (note that the Combinatorial torrent resistance condition in Definition~\ref{Def:MUpsilon} can be trivially satisfied for some value of $\bp$). 

Every Yoccoz polynomial in $\L_\bUpsilon$ has a Yoccoz-type combinatorics in the sense of \S\ref{SSSec:YoccozComb}. 

%%%%%%%%%%%%%%%%%%%%%%%%%%%%%%%%%%%%%%%%%%%%%%%%%%%%%%%%%%
\subsubsection{Rigidity of bushes for Yoccoz-type maps}
\label{SSSec:RigBushes}

Observe that for a map $f \in \L_\bUpsilon$ (not necessarily polynomial), the interior of $\B_f$ is not empty if and only if $f$ has attracting cycles. For every attracting cycle, we can associate (pieces of) internal rays that land at periodic or pre-periodic points on the boundary (for example, as discussed in \cite{KvS09}). We say that a point $x \in \partial \B_f$ on the boundary of the bush $\B_f$ has \emph{trivial fiber} \cite{Kiwi, Sch1, Sch2} if for every $y \in \partial \B_f \sm \{x\}$ either there exists a pair of landing (external) rays or a pair of landing external and internal rays that separate $x$ and $y$. If $x \in \partial \B_f$ has trivial fiber, then we say that $x$ is \emph{dynamically rigid}. In many cases, dynamical rigidity implies local connectivity of the boundary of the bush.

There has been a lot of progress on rigidity of Yoccoz polynomials. J.-C.~Yoccoz \cite{HY} showed that for quadratic Yoccoz polynomials all points in $\partial \B_f$ are dynamically rigid. In their seminal paper, Kahn and Lyubich \cite{KLUnicr} established the same result in the unicritical case of arbitrary degree. Finally, for Yoccoz polynomials with an arbitrary many critical points, the dynamical rigidity of $\partial \B_f$ was proven by Kozlovski and van Strien \cite{KvS09}. It relies on the geometric arguments of \cite{KL09} and the multicritical combinatorial setting of \cite{KSS}. 

Using the generalized renormalization techniques (via generalized polynomial-like maps or box mappings \cite{LyuActa, CDKvS}), all these results immediately extend to the bushes of the maps in $\L_\bUpsilon$, i.e., for maps that come with the Markov structure around their postcritical set. In particular, we have the following extension of \cite{RY08}:

\begin{proposition}[Attracting Fatou components are Jordan domains]
\label{cor:FC:jordan}
If $U\subset \B_f$ is an attracting Fatou component, then $\overline U$ is a closed Jordan disk. Moreover, every point $x\in \partial U$ has a trivial fiber. \qed
\end{proposition}

\begin{lemma}
\label{Lem:Map2Comb}
Every Yoccoz-type map $f \in \L_\bUpsilon$ has a Yoccoz-type combinatorics $f^\comb \in \L_\bUpsilon^\comb$ in the sense of \S\ref{SSSec:YoccozComb}. 
\end{lemma}

\begin{proof}
    For a given depth $N \ge 0$ and truncation level $T \ge 0$, we can consider collection of puzzle pieces $\bX^n_{B,f}$ of depths $n < N$ intersecting the bush $\B_f$ and their preimages $\bX^{n+1}_{\le T,f} = f^{-1}(\bX^n_{B,f})$ intersecting the truncated ivy $\tB_{\le T,f}$. They are chosen from the starting partition $(\bY^1_{\le T,f}, \bY^0_f)$ by adding external and mixed rays to cut all possible small Julia sets (that may exist as $f$ is finitely many times renormalizable). The partition $(\bX^{n+1}_{\le T,f}, \bX^{n}_{B,f})$ is obtained by pullbacks and then restrictions to $\tB_{\le T, f}$ and $\B_f$. Symbolically, we modify orbits of critical points that are in the interior of the puzzle pieces of $\bX_{\le T,f}^{n+1}$ to make them land at vertices of the partition. This specifies a topological subhyperbolic polynomial. Piecewise expanding dynamics of the puzzle data (it comes from a complex map, see \S\ref{SSec:InitialMarkov}) implies that this topological polynomial is unobstructed. And hence, it is realized as a complex subhyperbolic polynomial by Thurston's Realization Theorem \cite{DH:Thurst}; in this way we obtain admissible data $\bG_n = (\bG^1_{\le T}, \bG^0)$. Sending $n$ and $T$ to infinity gives the required sequence of admissible data that specifies a Yoccoz combinatorics $f^\comb$.
\end{proof}

\subsubsection{Combinatorial equivalence of Yoccoz-type maps}
Using Lemma~\ref{Lem:Map2Comb}, we can define the concept of combinatorial equivalence:

\begin{definition}[Combinatorial equivalence]
\label{Def:CombEquiv}
Given $T \ge 0$, two Yoccoz-type maps $f, g \in \L_\bUpsilon$ are called \emph{combinatorially equivalent up to truncation level $\le T$} if $f^{\comb}_{\le T} = g^\comb_{\le T}$. 

Two Yoccoz-type maps $f, g \in \L_\bUpsilon$ are \emph{combinatorially equivalent} if they are combinatorially equivalent up to truncation level $T$ for every $T \ge 0$, i.e., $f^\comb = g^\comb$.
\end{definition}

\subsubsection{Non-uniform \ap bounds}
Finally, using the existing Markov structure around the postcritical set for maps in $\L_\bUpsilon$, we can establish the following \emph{non-uniform} analogue of our main uniform \ap bounds (Theorem~\ref{thm:key}) and follow the strategy of the proofs in \cite{KvS09, CDKvS} (see the exposition in \cite{DY}).

\begin{theorem}[Rigidity of bushes and truncated ivies for Yoccoz maps]
\label{Thm:RigidityBushesYoccoz}
\phantom{symbol}
\begin{enumerate}
    \item[(A)]
    Let $f \in \L_\bUpsilon$ be a Yoccoz map. Then, for every $T \ge 0$, every point in $\partial \tB_{\le T, f}$ has trivial fiber.

    \item[(B)]
    Let $f, g \in \L_\bUpsilon$ be two Yoccoz maps that are combinatorially equivalent up to truncation level $T \ge 0$ (in the sense of Definition~\ref{Def:CombEquiv}). Then there exists $K = K(\bUpsilon, f, g, T)$ and a $K$-quasiconformal homeomorphism $h \colon (\C, \tB_{\le T, f}) \to (\C, \tB_{\le T,g})$  that conjugates $f|_{\tB_{\le T,f}}$ and $g|_{\tB_{\le T,g}}$ and has the dilatation vanishing in the interior of $\tB_{\le T, f}$.  
\end{enumerate}
\end{theorem}

\begin{proof}
The proof follows from the theory of puzzle renormalizations via the box-mapping framework \cite{LyuActa, CDKvS}.
\end{proof}

%%%%%%%%%%%%%%%%%%%%%%%%%%%%%%%%%%%%%%%%%%%%%%%%%%%%%%%%%%
\subsection{Equivalence of geometric and combinatorial convergence for Yoccoz polynomials}
\label{SSec:CombGeomPoly}
%%%%%%%%%%%%%%%%%%%%%%%%%%%%%%%%%%%%%%%%%%%%%%%%%%%%%%%%%%%%%%%%%

In this subsection, we revise the known result (essentially due to Kiwi) that for Yoccoz polynomials, the notions of combinatorial and geometric convergences are equivalent. One of the key results of this paper is the corresponding result for transcendental entire maps in $\L_\bUpsilon$.

We start with the following stability lemma. Note that we extend the discussion about marked truncated Fatou data of \S\ref{SSSec:TruncatedData} from $\L_\bUpsilon$ to $\M^\comb_{z^d+\dots}$.

\begin{lemma}[Stability of (rational) combinatorics]
\label{Lem:Stability}
Consider $L_\bUpsilon$ or $\M_{z^d+\dots}$ with two dynamically meaningful points in $\C$ being normalized.

Let $f$ be a map without neutral periodic points in $L_\bUpsilon$ or $\M_{z^d+\dots}$. Then for every $\varepsilon\ge 0,T\ge 0$ there are $\delta>0$ and $R>0$ such that for all $g$ in $L_\bUpsilon$ or in $\M_{z^d+\dots}$ that is $\delta$-close to $f$ on the disk with radius $R$ in the uniform norm, the rational combinatorics representing $g^\comb_{\le T}$ (essentially, the truncated Fatou data and landing patterns of $f$-stable rational rays) is $\varepsilon$-close to the rational combinatorics representing $f^\comb_{\le T}$ in the sense of ~\S\ref{sss:dfn:comb_proxy}. 
\end{lemma}
\noindent We refer to~\S\ref{sss:beyond.Yoccoz} for the discussion of rational combinatorics.

\begin{proof}
The claim follows from the stability of fundamental annuli in \S\ref{SSSec:FA} and the stability of repelling periodic points (that are the landing points of rays used in the construction of $f$-stable rational rays $\RC^{\mathbb Q, \stab}(f^\comb_{\le T})$).
\end{proof}

Finally, let us give a proof of a folklore statement that for Yoccoz polynomials, the combinatorial convergence is equivalent to the geometric convergence\footnote{Even though all ingredients towards this result were known, we are not aware if this particular formulation was ever stated in the literature before.}. 

\begin{theorem}[Equivalence of combinatorial and geometric convergence for Yoccoz polynomials]\label{thm:PlynomEquiv:Yoccoz}
All polynomial Yoccoz combinatorics in $\M^\comb_{z^d+\dots}$ and in $\L^\comb_\bUpsilon$ are uniquely realized in $\M_{z^d+\dots}$ and, respectively, in $\L_\bUpsilon$.

Moreover, consider sequences of Yoccoz polynomials and their combinatorics so that 
\begin{itemize}
    \item either $f_n,f\in \M_{z^d+\dots}$ and $f^\comb_n,f\in \M^\comb_{z^d+\dots}$; 
    \item or $f_n, f \in \L_\bUpsilon$ and $f^\comb_n, f^\comb \in \L^\comb_\bUpsilon$.  
\end{itemize}
Then, as $n \to \infty$,
\begin{equation}\label{eq:thm.PlynomEquiv:Yoccoz}
f_n^{\comb} \to f^{\comb} \quad \Longleftrightarrow \quad f_n \to f    
\end{equation}
(where the convergence is uniform on compacts).
\end{theorem}

\begin{proof}
($\Leftarrow$) Follows from the stability Lemma~\ref{Lem:Stability}.

($\Rightarrow$) Let us assume that the degree of $f$ is equal to $d \ge 2$. Let us choose $d+1$ starting puzzle partitions $\X_f^0(1), \ldots, \X_f^0(d+1)$ (we work with truncated partitions) such that for every $i \neq j$:
\begin{itemize}
\item
the grand orbits of the puzzle pieces in $\X_f^0(i)$ and $\X_f^0(j)$ are different.
\item
the set of all periods of external rays used for constructing $\X_f^0(i)$ and $\X_f^0(j)$ are different.   
\end{itemize}

By the result of Kiwi \cite{Kiwi}, all Yoccoz combinatorics are realized by actual polynomial maps. By the rigidity of Yoccoz maps, each combinatorics is realized by a unique map. Since $f_n^\comb \to f^\comb$, for every $k$ there exists $N$ so that for all $i \in \{1, \ldots, d+1\}$ all polynomials $f_n$ for $n \ge N$ have combinatorially equivalent puzzle partitions $\X_{f_n}^k(i)$ to $\X_f^k(i)$.  By the diagonal argument, we can extract a sub-sequence $f_{n_k}$ so that $\X_{f_{n_k}}^k(i)$ is combinatorially equivalent to $\X_{f}^k(i)$. At least one of the $d+1$ partitions $\X_{f_{n_k}}^k(i)$, say for $i=s,$ converges to $\X_{f_\infty}^\infty(s)$ where there are no parabolic landing points (because there are at most $d$ parabolic cycles). It follows that $\X_{f_\infty}^\infty(s)$ is combinatorially equivalent to the puzzle partition $\big(\X_f^k(s)\big)_k$. Hence, since the puzzle pieces shrink to points, $f_{n_k} \to f_\infty = f$ uniformly on compacts.  
\end{proof}

\subsubsection{Comments about beyond Yoccoz' setting}\label{sss:beyond.Yoccoz} In fact,~\eqref{eq:thm.PlynomEquiv:Yoccoz} can be extended to non-Yoccoz combinatorics as follows. For a polynomial $f$, set $f^{\comb,\mathbb Q}$ to be the rational part of its ``combinatorics'' encoding its attracting dynamics and the landing patterns of external and internal rational rays, where internal rays are considered only in the attracting basins. Let us say that $f$ is \emph{rationally rigid} if 
\begin{itemize}
\item $f$ has no neutral periodic cycles;
\item $f$ is uniquely determined by its rational combinatorics $f^{\comb,\mathbb Q}$.
\end{itemize}
If $f$ is rationally rigid, then we have
\begin{equation}\label{eq:rem.thm.PlynomEquiv:Yoccoz}
f_n^{\comb,\mathbb Q} \to f^{\comb,\mathbb Q} \quad \Longleftrightarrow \quad f_n \to f.    
\end{equation} 
In~\eqref{eq:rem.thm.PlynomEquiv:Yoccoz}, we do not require that $f_n$ are rationally rigid. 

Yoccoz polynomials are rationally rigid, which explains why $f^\comb=f^{\comb,\mathbb Q}$ is natural. It is natural to expect that $f$ is rationally rigid if $f$ does not belong to \emph{parameter molecules} consisting of maps that are either neutral or infinitely renormalizable of satellite polynomial-like type. Note that infinitely renormalizable polynomials of satellite polynomial-like type might also be rationally rigid. For example, the classical periodic-doubling Feigenbaum parameter for quadratic polynomials has this property.

The proof of~\eqref{eq:rem.thm.PlynomEquiv:Yoccoz} is the same as that of Theorem~\ref{thm:PlynomEquiv:Yoccoz} and relies on the stability of rational combinatorics; see Lemma~\ref{Lem:Stability}.

%%%%%%%%%%%%%%%%%%%%%%%%%%%%%%%%%%%%%%%%%%%%%%%%%%%%%%%%%%%
%%%%%%%%%%%%%%%%%%%%%%%%%%%%%%%%%%%%%%%%%%%%%%%%%%%%%%%%%%%
\section{Main Theorem~\ref{mainthm:2:short}: {a priori} bounds for torrent rigid maps}
\label{s:proof:bounds}
\label{s:Break ofTorrent}
%%%%%%%%%%%%%%%%%%%%%%%%%%%%%%%%%%%%%%%%%%%%%%%%%%%%%%%%%%%
%%%%%%%%%%%%%%%%%%%%%%%%%%%%%%%%%%%%%%%%%%%%%%%%%%%%%%%%%%%

In this section, we axiomatize a subclass $\L_\bUpsilonPlus\subset\L_\bUpsilon$ of \emph{torrent rigid maps} (Definition~\ref{Def:MUPlus}) consisting of maps in $\L_\bUpsilon$ with an explicit bound $\mathbb K$ so that the Torrent Subloop in the Feedback Loop illustrated in Figure~\ref{Fig:Degeneration}  is available relative to $\mathbb K$. This class is modelled after Yoccoz maps in $\L_\bUpsilon$. The justification of the Torrent Subloop is the main subject of \S\ref{Sec:Yoccoz}. In this section, we justify and assemble other parts of the Feedback Loop for the axiomatized class $\L_\bUpsilonPlus$ and establish the main \ap bounds:

 \begin{theorem}[First Part of Main Theorem~\ref{mainthm:2:short}]
 \label{thm:key}
 For every $T\in \N_{\ge 0}$, every $\bUpsilonPlus = (\bUpsilon, \K)$, and for all pairs of torrent rigid maps $f, g \in \L_{\bUpsilonPlus}$ that are combinatorially equivalent up to the truncation level $T$, there exists a quasi-conformal homeomorphism
\[h_T\colon \Big(\C , \ \tB_{\le T,f}\Big)\to \Big(\C,\,\tB_{\le T,g}\Big)\]
that is equivariant on $\tB_{\le T,f}$ with dilatation depending only on $\bUpsilonPlus$.

Moreover, $\tB_{\le T,f}$ uniformly stabilizes on compact subsets of $\C$ in the following sense: for every compact set $U \subset \C$ there exists $T_0 = T_0(\bUpsilonPlus, U)$ such that for all $T_1,T_2  \ge T_0$ and for all $f\in \L_{\bUpsilonPlus}$ it follows that 
\[
\tB_{\le T_1,f}\ \cap\  U \ \  =\  \ \tB_{\le T_2,f} \ \cap\  U.
\] 
\end{theorem}

A key assumption in Definition~\ref{Def:MUPlus} is Item~\ref{cond:2Def:MUPlus}: maps in $\L_\bUpsilonPlus$ admit the torrent-breaking property, allowing us to trade a torrent rel the ivy for a wave rel the bush. Item~\ref{It:CTR} of Definition~\ref{Def:MUpsilon} of class $\L_\bUpsilon$  is designed so that a torrent rel the ivy can be traded into a torrent rel the bush, see Remark~\ref{rem:Def:MUPlus}. Therefore, Item~\ref{cond:2Def:MUPlus} of Definition~\ref{Def:MUPlus} follows from Item \ref{cond:2':RemDef:MUPlus} stated in Remark~\ref{rem:Def:MUPlus}. This Item \ref{cond:2':RemDef:MUPlus} will be justified in Theorem~\ref{thm:key:2} (Second Part of Main Theorem~\ref{mainthm:2:short})  for Yoccoz maps in $\L_\bUpsilon$ using the positivity of their entropy. The positivity of entropy is responsible for the torrent subloop of the Feedback Loop illustrated in Figure~\ref{Fig:Degeneration} and will be the main focus in~\S\ref{Sec:Yoccoz}. The rest of the Feedback Loop is implemented in the proof of Theorem~\ref{thm:key}.

This section is structured as follows:
\begin{itemize}
\item
In \S\ref{ssec:TorrentRigidDef}, we use the concept of combinatorial equivalence up to truncation level $\le T$ in Definition~\ref{Def:MUPlus} to identify a subclass $\L_{\bUpsilonPlus} \subset \L_{\bUpsilon}$ of maps, which we call \emph{torrent rigid maps}. Torrent rigid maps are characterized by the property that \emph{combinatorial equivalence on bushes implies rigidity}, as well as by the existence of two mechanisms relative to the bush: the \emph{torrent breaking property} and the \emph{a posteriori bound propagation}, both of which are quantified by $\mathbb K$. The first mechanism allows us to pass the degeneration of torrents through blocks (\S\ref{s:EscSnakes}) to the waves above fundamental intervals on shallow levels. The second mechanism allows us to extend uniform \ap bounds from shallow levels to uniform outer \emph{a posteriori} bounds on all positive combinatorial levels.

\item
In \S\ref{SSec:ShallowLevels}, we run the main induction using the Feedback Loop of Figure~\ref{Fig:Degeneration}: assuming a sufficient degeneration of the outer geometry of the bush $\B_f$, the Feedback Loop guarantees a uniform multiplicative increase of this degeneration after one loop. Since such a positive reinforcement loop cannot run for infinitely many steps, we obtain an eventual contradiction with any starting (non-uniform) bounds on the bush. This yields \emph{uniform} bounds on the outer geometry of the bush at shallow levels of the combinatorial tiling of $\Cpartial \B_f$, as stated in Theorem~\ref{Thm:BoundsLevelN}. 
\item
After Theorem~\ref{Thm:BoundsLevelN}, all subsequent results are done in the \emph{a posteriori} setting: resulting \emph{geometric bounds} are obtained without explicit dependence on the a priori bounds in Theorem~\ref{Thm:BoundsLevelN} (in contrast to the explicit linear estimates used to establish Theorem~\ref{Thm:BoundsLevelN}). 
\item
Namely, at the end of \S\ref{SSec:ShallowLevels}, we use the \emph{a posteriori bound propagation mechanism} embedded into the definition of the class $\bUpsilonPlus$ to update the bounds of Theorem~\ref{Thm:BoundsLevelN} from shallow combinatorial levels to all positive levels on the bush (Corollary~\ref{Cor:WaveBound}), and by lifting, to all levels $\ge -1$ on the truncated ivies (Corollary~\ref{Cor:WaveBoundIvy}).
\item
In \S\ref{SSec:ShrubAllLevels}, we extend the uniform bounds on the outer geometry of the ivy at levels $\ge -1$ obtained in Corollary~\ref{Cor:WaveBoundIvy} to the uniform (over $\L_{\bUpsilonPlus}$) bounds on the conformal outer geometry of the truncated ivies $\tB_{\le T,f}$ at levels $\ge -m$, for some $m \in \mathbb N_{\ge 2}$, using a \emph{descent with amplification} argument (Theorem~\ref{Thm:ShrubAllLevels}). We define the concept of negative levels in that subsection. We end the subsection by constructing combinatorially defined nests of tilings with uniformly bounded geometry on the boundary of the bush and truncated ivy.

\item
Finally, in \S\ref{SSec:MainProof} we prove Main Theorem~\ref{thm:key}: we use the uniform control of the outer geometry of $\tB_{\le T, f}$ for all $T \ge 0$ and a welding argument to promote the non-uniform quasiconformal equivariant identification $\hat h \colon (\C ,\tB_{\le T, f}) \to (\C, \tB_{\le T, g})$ for a pair of maps $f, g\in \L_{\bUpsilonPlus}$ to an equivariant quasiconformal map $h \colon (\C ,\tB_{\le T, f}) \to (\C, \tB_{\le T, g})$ with dilatation independent of the truncation level $T$.
\end{itemize}

%%%%%%%%%%%%%%%%%%%%%%%%%%%%%%%%%%%%%%%%%%%%%%%%%%%%%%%%%
%%%%%%%%%%%%%%%%%%%%%%%%%%%%%%%%%%%%%%%%%%%%%%%%%%%%%%%%%
%%%%%%%%%%%%%%%%%%%%%%%%%%%%%%%%%%%%%%%%%%%%%%%%%%%%%%%%%%
\subsection{Torrent rigid maps}
\label{ssec:TorrentRigidDef}
%%%%%%%%%%%%%%%%%%%%%%%%%%%%%%%%%%%%%%%%%%%%%%%%%%%%%%%%%%

In this subsection, we define a subclass of maps in $\L_{\bUpsilon}$ for which our main results will hold. In order to state it, let us introduce quantities that are useful to control the outer geometry of the bush, the ivy, and truncated ivies.

Suppose $\mathfrak D \in \{\B_f, \tB_f, \tB_{\le T,f}, \tB_{i,E}\}$ be one of the listed sets, where $\tB_{i,E}$ is a block of the ivy $\tB_f$. For a combinatorial interval $I$ in $\Cpartial \mathfrak D$ of level $m \in \mathbb Z_{\ge -1}$, let $I_-$ and $I_+$ be the adjacent to $I$ combinatorial intervals of the same level $m$ along the \Ca boundary $\Cpartial \mathfrak D$.

\begin{definition}[$W_3^+$ notation]
\label{Def:W3}
We set $\WtCp(I, \mathfrak D)$ to be the width of the family of curves $\gamma \colon (0,1) \to \C \sm \mathfrak D$ such that each curve is either above $I_-$, or above $I_+$; see \S\ref{SSec:Car} for the concept of `above'. 
\end{definition}

In particular, the width of curves connecting $I$ and $\Cpartial \mathfrak D \sm (I_- \cup I \cup I_+)$ is encoded by $\WtCp(I, \mathfrak D)$. Note also that we allow the curves to start and end in the interval $I$ in a homotopically non-trivial way in $\C \sm \mathfrak D$. In this way, $\WtCp(I, \mathfrak D)$ measures the width of waves over $I_-$ and $I_+$ in $\C \sm \mathfrak D$, and hence also gives control over the conformal position of $\infty$ with respect to $\mathfrak D$.

\begin{definition}[$W_3^+$ bounds]
\label{Def:W3Bounds}
A map $f \in \L_\bUpsilon$ has  \emph{$(W_3^+, K)$-bounds on level $n \in \mathbb Z$ relative $\B_f$} if for every combinatorial interval $I \in \mathcal I_n$ one has $\WtCp(I, \B_f) \le K$. Similarly, we define $W_3^+$ bounds relative $\tB_f$, $\tB_{\le T,f}$, and each block $\tB_{i,E}$. 
\end{definition}

\begin{definition}[Torrent Breaking Property]
\label{Dfn:NoTorrents}
We say that a map  $f \in \L_{\bUpsilon}$ has the \emph{torrent breaking property with parameters $(\nn, \nK, \beps)$} if for every torrent $\Tt$ through a block of the ivy $\tB_f$ (in the sense of Definition~\ref{Def:TorrentBlock}) satisfying $\W(\Tt)\ge \nK$, there exists a combinatorial interval $I$ of level $\le \nn$ in $\Cpartial \B_f$ and a wave $\Vv$ relative the bush $\B_f$ over $I$ such that $\W(\Vv) \ge \beps \W(\Tt)$.
\end{definition}

We will call the waves over intervals of level $\le \nn$ \emph{shallow}, and the intervals over which these waves are constructed \emph{shallow intervals}. In short, the torrent-breaking property of Definition~\ref{Dfn:NoTorrents} postulates that wide torrents through blocks can be `traded' into shallow waves with some fraction of the width.

We say that $f \in \L_{\bUpsilon}$ has an \emph{$\nK$-bound for torrents through the blocks} if for every torrent $\Tt$ through a block of the ivy in the sense of Definition~\ref{Def:TorrentBlock} we have $\W(\Tt) \le \nK$. 

\begin{definition}[A posteriori Bound Propagation Mechanism]
\label{Def:Propagation}
We say that a map $f \in \L_{\bUpsilon}$ has an \emph{a posteriori bound propagation mechanism with parameters $(\nn, \nK,\nK')$} if $(W_3^+, \nK)$-bounds relative the bush $\B_f$ on levels $\le \nn$ and $\nK$-bounds for torrents through the blocks imply $(W_3^+, \nK')$-bounds on all levels $\ge 1$ relative the bush $\B_f$ and each of the blocks $\tB_{i,E}$, for some choice of blocks. 
\end{definition}

\begin{remark}
\label{rem:block vs bush}
In Definition~\ref{Def:Propagation}, we treat blocks (that are not canonically defined, but that come from finite configuration families) as ramified versions of bushes (obtained by specifying finite-degree lifts). Hence, the propagation mechanism is postulated to work not only for the bush, but also uniformly over all blocks.
\end{remark}

We are ready to define a dynamically natural sub-class of $\L_\bUpsilon$, that we call \emph{torrent rigid maps}. This sub-class includes all Yoccoz-type maps in $\L_\bUpsilon$, as will be justified in \S\ref{Sec:Yoccoz}.

\begin{definition}[Torrent rigid maps $\L_{\bUpsilonPlus}$]
\label{Def:MUPlus}
We say that an entire map $f$ is a \emph{torrent rigid map} and write $f \in \L_{\bUpsilonPlus}$, where $\K = (\nn, \nK, \beps, \nK')$ and $\bUpsilonPlus = (\bUpsilon, \K)$, if:
\begin{enumerate}[label=\text{(\arabic*)},font=\normalfont,leftmargin=*]
\item $f\in \L_{\bUpsilon}$; 
\item \label{cond:2Def:MUPlus}
(\textit{Breaking of torrents rel $\tB_f$}) $f$ has the torrent breaking property with parameters $(\nn, \nK, \beps)$ in the sense of Definition~\ref{Dfn:NoTorrents};
\item 
\label{It:CutProtect} (\textit{A posteriori bound propagation}) 
$f$ possesses an a posteriori bound propagation mechanism with parameters $(\nn, \nK, \nK')$ in the sense of Definition~\ref{Def:Propagation};
\item 
\label{It:Rigidity}
(\textit{Rigidity on bushes}) The bush $\B_f$ is conformally rigid, i.e., if $g \in \L_{\bUpsilon}$ is another map that is combinatorially equivalent to $f$ up to truncation level $0$, then there exists a quasiconformal map $h \colon (\C, \B_f) \to (\C, \B_g)$ that conjugates $f|{\B_f}$ to $g|{\B_g}$ and has dilatation vanishing on $\B_f$.
\end{enumerate}
\end{definition}

\begin{remark}
\label{rem:Def:MUPlus} Let $\Tt$ be a sufficiently wide torrent through a block of an ivy as in Definition~\ref{Dfn:NoTorrents}. We recall that a block is a ramified version of a bush (see Remark~\ref{rem:block vs bush}). Combinatorial torrent resistance postulated in Item~\ref{It:CTR} of Definition~\ref{Def:MUpsilon} of Class $\L_\bUpsilon$ allows us to push forward $\Tt$ into a torrent rel $\B_f$ so that the result is still sufficiently wide and on a sufficiently shallow combinatorial level. Such a pushforward will be applied in \S\ref{SSec:TBP} to relax Item~\ref{cond:2Def:MUPlus} in the following way: 
\begin{enumerate}[label=\text{(\arabic*')},font=\normalfont,leftmargin=*,start=2] 
\item \label{cond:2':RemDef:MUPlus}
(\textit{Breaking of torrents rel $\B_f$}) for every shallow torrent $\Tt$ rel $\B_f$ satisfying $\W(\Tt)\ge \nK$, there exists a shallow wave $\Vv$ rel $\B_f$ with $\W(\Vv) \ge \beps \W(\Tt).$ The notion of a `shallow' torrent will be defined in \S\ref{SSec:TBP} (roughly, this corresponds to torrents that flow through a union of puzzle pieces of depth $\le \nn$).
\end{enumerate}

\end{remark}

%%%%%%%%%%%%%%%%%%%%%%%%%%%%%%%%%%%%%%%%%%%%%%%%%%%%%%%%
%%%%%%%%%%%%%%%%%%%%%%%%%%%%%%%%%%%%%%%%%%%%%%%%%%%%%%%%
\subsection{Outer geometric bounds, levels $\ge -1$}
\label{SSec:ShallowLevels}
%%%%%%%%%%%%%%%%%%%%%%%%%%%%%%%%%%%%%%%%%%%%%%%%%%%%%%%%
%%%%%%%%%%%%%%%%%%%%%%%%%%%%%%%%%%%%%%%%%%%%%%%%%%%%%%%%

\begin{theorem}[Bounds on waves for $\B_f$, Shallow Levels]
\label{Thm:BoundsLevelN}
Fix the class $\bUpsilonPlus$. Then there exists $K = K(\bUpsilonPlus) > 0$ such that if $f \in \L_\bUpsilon$ satisfies the breaking of the torrents rel $\tB_f$ property (property \ref{cond:2Def:MUPlus} of Definition~\ref{Def:MUPlus}), then for every combinatorial interval $I$ of level $\le \nn$ in $\Cpartial \B_f$ and for every wave $\Vv$ relative $\B_f$ over $I$, one has
\[
\W(\Vv) \le K.
\]
In particular, $f$ has $(\W_3^+, K)$-bounds on all combinatorial levels $0 \le n \le \nn$ relative to the bush (in the sense of Definition~\ref{Def:W3Bounds}). 
 \end{theorem}

\begin{proof}
The proof follows the idea of the feedback loop in Figure~\ref{Fig:Degeneration}. 

We argue by contradiction. Indeed, assume that the conclusion does not hold. Then there exists $n \le \nn$ such that for every $K$ there exists a combinatorial interval $I \subset \Cpartial \B_f$ of level $n$ and a wave $\Vv$ in $\C \sm \B_f$ over $I$ with width $\W(\Vv) \ge K$. For a given $L \in \mathbb N_{\ge 1}$ (will be specified below), we choose $\eps_1$ depending on $\bUpsilonPlus$ and $n$, and $K$ sufficiently big so that Corollary~\ref{Cor:NoWaves} holds with $\eps_1$. Let $\eps = \min\{\eps_1, \beps\}$, where $\beps$ is given by Definition~\ref{Def:MUPlus} \ref{cond:2Def:MUPlus}. Hence, there exists an $L$-escaping snake $\Ss$ with $\W(\Ss) \ge \eps \cdot K$. By Proposition~\ref{Prop:SnakeAmplification}, we can find a torrent $\Tt$  through a block of the ivy of width $\W(\Tt) \ge \eps^2 \cdot L \cdot K$. Hence, if to choose $L$ sufficiently big so that $\eps^2 \cdot L \cdot K \ge \nK$, Definition~\ref{Dfn:NoTorrents} will imply that there exits a combinatorial interval $I' \in \mathcal I_{m}$, $m \le \nn$, $I' \subset \Cpartial \B_f$, and a wave $\Vv'$ over $I'$ relative $\B_f$ such that $\W(\Vv') \ge \eps^3 \cdot L \cdot K$.

Finally, we further choose $L$ large enough so that $\eps^3 \cdot L \cdot K \ge 1.5 K$. In this way, starting with the wave $\Vv$ of width $\ge K$ we have obtained a new wave $\Vv'$ relative $\B_f$ of width $\ge 1.5 K$ over a combinatorial interval of level $\le m \le \nn$. We can repeat this procedure. However, since at each ``full loop'' of this procedure the width is multiplied by a fixed factor $>1$, we cannot make infinitely many such loops (this is due to some starting, non-uniform bounds on the bush $\B_f$ at levels $\le \nn$). This gives the desired contradiction. 
\end{proof}

The first consequence of the previous theorem and the torrent breaking property (Definition~\ref{Dfn:NoTorrents}) is the following corollary.

\begin{corollary}[Bounds on torrents through blocks]
\label{Cor:BlockBound}
For every $\bUpsilonPlus$, there exists $K' = K'(\bUpsilon)$ such that every $f \in \L_\bUpsilonPlus$ has a $K'$-bound for torrents through blocks (for the choice of blocks as in Definition~\ref{Def:MUPlus}). 
 \end{corollary}
 
 \begin{proof}
 Assume the contrary, that is, for every $K' > 0$ there exists a torrent $\Tt$ and a block $\tB_{i,E}$ of the ivy such that $\W(\Tt) \ge K'$. Choose $K' \ge \nK$ so that we can apply the torrent breaking property guaranteed by item \ref{cond:2Def:MUPlus} of Definition~\ref{Def:MUPlus}. In this way, there exists a wave $\Vv$ relative to the bush over a shallow combinatorial interval with $\W(\Vv) \ge \beps \cdot K'$. If $K'$ is further chosen so that $\eps \cdot K' > K$, where $K$ is the bound from Theorem~\ref{Thm:BoundsLevelN}, then we arrive at a contradiction with the uniform bounds on the width of shallow waves.  
 \end{proof}

The next corollary is the second consequence of the previous theorem and corollary.

\begin{corollary}[$W_3^+$ bounds relative bush, Levels $\ge 0$]
\label{Cor:WaveBound}
For every $\bUpsilonPlus$ there exists $K = K(\bUpsilonPlus)$ such that every $f \in \L_\bUpsilonPlus$ has $(W_3^+,K)$-bounds on all levels $n \in \mathbb Z_{\ge 1}$ relative $\B_f$ and each of the blocks $\tB_{i,E}$.
\end{corollary}

\begin{proof}
This is an immediate consequence of Theorem~\ref{Thm:BoundsLevelN}, Corollary~\ref{Cor:BlockBound} and the a posteriori bound propagation property of maps in the class $\bUpsilonPlus$ (see item \ref{It:CutProtect} of Definition~\ref{Def:MUPlus}).
\end{proof}

We can promote the bounds from Corollary~\ref{Cor:WaveBound} on all non-negative levels of combinatorial intervals on the bush to the combinatorial intervals of levels $-1, 1, \ldots$ on truncated ivies (recall the definition of combinatorial level $-1$ from \S\ref{ss:blocks}). Here we use the convention that $\tB_f = \tB_{\le \infty, f}$.

\begin{corollary}[$W_3^+$ bounds relative ivy, Levels $\ge -1$]
\label{Cor:WaveBoundIvy}
For every $\bUpsilonPlus$ there exists $K = K(\bUpsilonPlus)$ such that for every $T \in \mathbb N_{>0} \cup \{\infty\}$ each map $f \in \L_{\bUpsilonPlus}$ has $(W_3^+, K)$-bounds on all levels $n \in \mathbb Z_{\ge -1}$ relative $\tB_{\le T, f}$.
\end{corollary}

\begin{proof}
Recall that the levels of combinatorial intervals on the ivy are measured as $-1, 1, 2,\ldots$, where every level $-1$ interval is a union of at most $C = C(\bUpsilon)$ and at least $3$ intervals of level $1$ (see Lemma~\ref{Lem:UniformlyBdd}). By construction in \S\ref{ss:blocks}, the cutting from $\tB_f$ to $\tB_{\le T, f}$ is done along some points in $\tV^1 = f^{-1}(\ovl V^0)$. 

Let $I \subset \Cpartial \tB_{\le T, f}$ be a combinatorial of level $n \in \mathbb Z_{\ge -1} \sm \{0\}$. We distinguish three cases: (A) $n \ge 1$ and the interval $I$ is not adjacent to one of the points in $\tV^1$; (B) $n \ge 1$ and the interval $I$ is adjacent to one of the points in $\tV^1$; and (C) $n=-1$.

(A) In this case, the bound follows by monotonicity and lifting the corresponding bound from $\B_f$, where it is guaranteed by Corollary~\ref{Cor:WaveBound} applied rel $\B_f$.

(B) In this case, this is a consequence of Corollary~\ref{Cor:WaveBound} applied rel blocks $\tB_{i,E}$. 

(C) Now assume $n=-1$. The idea is to apply a splitting argument. Let $I_{\pm}$ be the adjacent to $I$ along $\Cpartial \tB_{\le T, f}$ combinatorial intervals of level $-1$. If $I$ is not adjacent to any of the cutting points of the truncated ivy $\tB_{\le T, f}$, then the claim follows from the Log Rule (Lemmas~\ref{Lem:Abelian:Log}, \ref{Lem:Abelian:Log:infty}). If $I$ is adjacent to one of the cutting points, say $q_j \in \tV^1$ (i.e., either $I_-$ or $I_+$ is not adjacent to $I$ along $\Cpartial \tB_f$), then the bound follows from the bound on waves on level $1$ as follows.

Let $I_1, \ldots, I_s \subset \Cpartial \tB_{\le T,f}$, $3 \le s \le C(\bUpsilon)$, be the ordered intervals of level $1$ that together give $I$ (i.e., $I = \cup_{j=1}^s I_j$), and assume that $I_s$ has $q_j$ on its boundary. By the Log Rule, the width of the family of curves in $\C \sm \tB_{\le T, f}$ that start in $I$ and go over $I_s$ is $O_{\bUpsilonPlus}(1)$, i.e., bounded only in terms of $\bUpsilonPlus$. On the other hand, the width of the family of curves in $\C \sm \tB_{\le T, f}$ that start in $I_s$ is bounded above in terms of $\bUpsilonPlus$ by the result for waves on level $1$, as shown above. The claim follows.
\end{proof}

%%%%%%%%%%%%%%%%%%%%%%%%%%%%%%%%%%%%%%%%%%%%%%%%%%%%
\subsection{Outer geometric bounds, all levels}
\label{SSec:ShrubAllLevels}
%%%%%%%%%%%%%%%%%%%%%%%%%%%%%%%%%%%%%%%%%%%%%%%%%%%%%

Let $\tB_{\le T, f}$ be the level $T\ge 0$ truncation of the ivy $\tB_{f}$, and let $J \subset \Cpartial \tB_{\le T,f}$ be a concatenation of $\ell \ge 2$ \emph{adjacent} combinatorial intervals of level $-1$. For such intervals $J$, we will adopt the notation $\|J\|_{-1} := \ell$.

For such $J$, let $J_\pm \subset \Cpartial\tB_{\le T,f} \sm J$ be the concatenations of exactly $\ell$ combinatorial intervals of level $-1$ (i.e., $\|J_\pm\|_{-1} = \ell$) such that the resulting intervals $J_-$ and $J_+$ are adjacent to $J$ along the \Ca boundary of $\tB_{\le T, f}$. We define the width $W_{3,\C}^+(J, \tB_{\le T,f})$ in the same way as in Definition~\ref{Def:W3}, but using the triple $(J_-,J, J_+)$ instead of adjacent combinatorial intervals.

\begin{theorem}[Bounds on waves for $\tB_{\le T, f}$, concatenations of level $-1$ intervals]
\label{Thm:ShrubAllLevels}
For every $\bUpsilonPlus$ there exists $K = K(\bUpsilonPlus)$ such that for all $f \in \L_\bUpsilonPlus$, $T \ge 0$, and every interval $J \subset \Cpartial \tB_{\le T, f}$ that is given as the concatenation of finitely many adjacent intervals of level $-1$, one has
\[
W_{3,\C}^+(J, \tB_{\le T,f}) \le K.
\]
\end{theorem}

\begin{remark}
Note that the ``untruncated version'' of the theorem above, i.e., the uniform estimate for $W_{3,\C}^+(J, \tB_{f})$, follows immediately from Corollary~\ref{Cor:WaveBoundIvy} and the Log Rule. Hence, the main technical difficulty in establishing Theorem~\ref{Thm:ShrubAllLevels} is to account for the truncation of the ivy (from $\tB_f$ to $\tB_{\le T,f}$). This difficulty is similar to the truncation from $\tB_f$ to $\B_f$ that was taken care of in the \emph{a posteriori} bound propagation mechanism on shallow levels.
\end{remark}

In the proof below, we will call the points where the components of $\tB_f \sm \tB_{\le T, f}$ are attached to the truncated ivy $\tB_{\le T, f}$ \emph{truncation points}. Each such point is in $\tV^1$.

\begin{proof}[Proof of Theorem~\ref{Thm:ShrubAllLevels}]
Assume that $J$ is composed of $\|J\|_{-1} \ge 2$ adjacent intervals of level $-1$. If the union $J_- \cup J \cup J_+$ does not contain any of the truncation points, then the claim of the theorem follows from Corollary~\ref{Cor:WaveBoundIvy} and the Log Rule (Lemmas~\ref{Lem:Abelian:Log}, \ref{Lem:Abelian:Log:infty}). 

Hence, let us assume that $J_- \cup J \cup J_+$ contains $t = t(\bUpsilon)$ truncation points $a_1, \ldots, a_t \in \tV^1$, $t \ge 1$. Let us denote the closure of the component of $\tB_f \sm \tB_{\le T, f}$ attached at $a_i$ as $B_i$. Each $B_i$ is a tree of blocks. Note that the uniformity of the bound $t = t(\bUpsilon)$ follows from the construction of the blocks, see Lemma~\ref{Lem:UniformlyBdd}. 

We assume that the points $a_i$ are labeled in their order of appearance in the union $J_- \cup J \cup J_+$ along $\Cpartial \tB_{\le T, f}$. Note that the distance between $a_i$ and $a_{i+1}$ along the \Ca boundary of $\tB_f$ is at least one interval of level $-1$.

Choose a constant $\widehat T \in \N$ that is comparable to $\|J\|_{-1}$, e.g., $C^{-1} \le \widehat T/\|J\|_{-1} \le C$ for some universal constant $C$, 
and define 
\[
\widehat B_i := \cl \left(B_i \cap \tB_{\le{T + \widehat T, f}}\right)
\]
(see Figure~\ref{Fig:Descent}).

In this way $a_i \in \widehat B_i$, and we allow for the possibility that $\widehat B_i = B_i$. By construction, if $B_i\sm \widehat B_i$ is not empty, then every linearly ordered chain of blocks in $\widehat B_i$ connecting $J_- \cup J \cup J_+$ and $B_i \sm \widehat B_i$ has the block length comparable to $\|J\|_{-1} = \|J_\pm\|_{-1}$.

\begin{figure}[th]
\includegraphics[width=0.85\textwidth, trim= 0 0 0 0, clip]{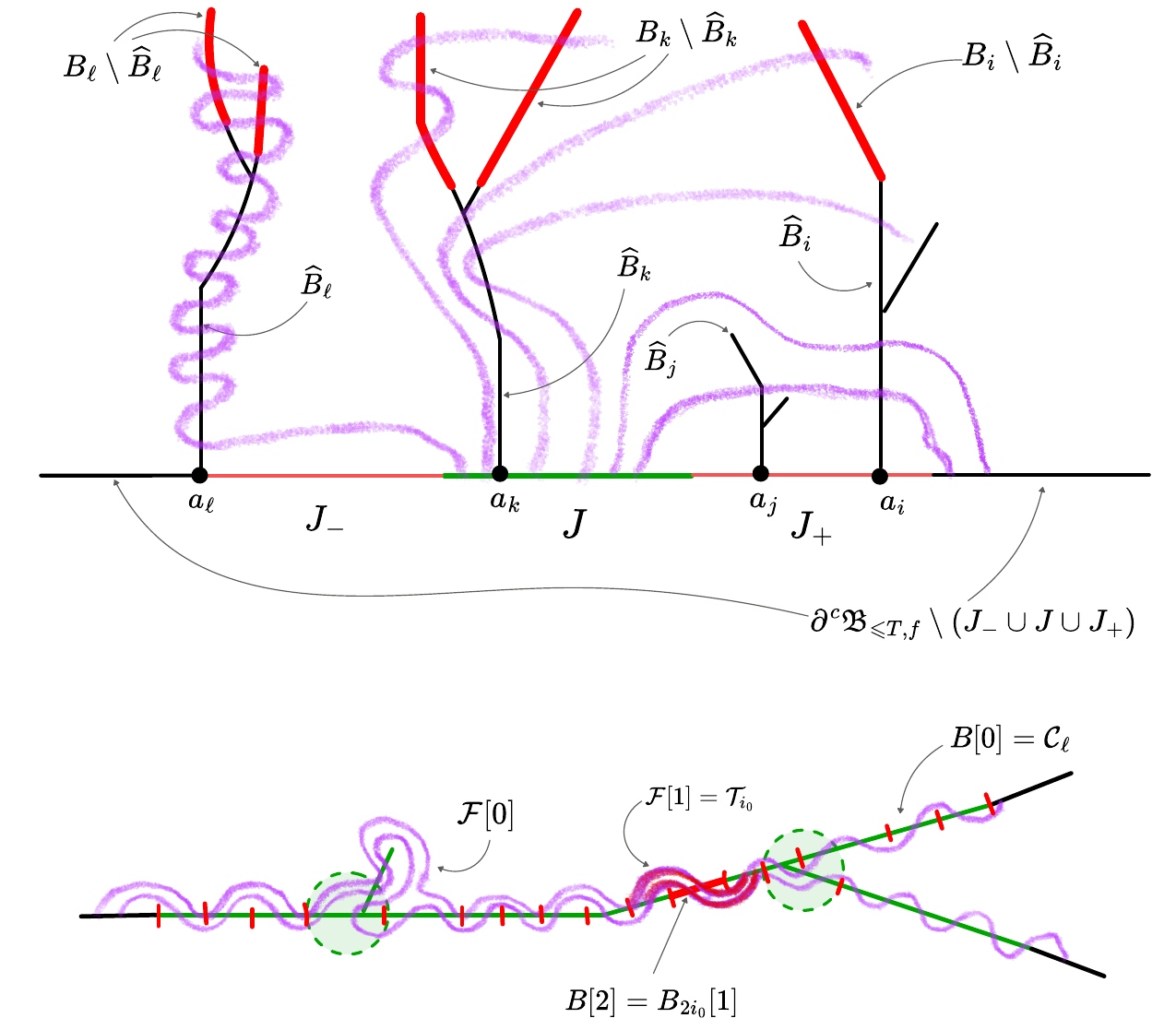}
\caption{The illustration of the descent with amplification mechanism of Theorem~\ref{Thm:ShrubAllLevels} and Lemma~\ref{Lem:DWA}. }
\label{Fig:Descent}
\end{figure}

Let $\Ff$ be a family of curves in $\C \sm \tB_{\le T, f}$ connecting $J$ to $\Cpartial \tB_{\le T, f} \sm (J_- \cup J \cup J_+)$. Our goal is to estimate $\W(\Ff)$. The family $\Ff$ partitions into the following subfamilies of curves (below, all indices are in $\{1, \ldots, t\}$; see Figure~\ref{Fig:Descent}):
\begin{enumerate}
\item
The curves in $\Ff$ that do not intersect any $B_i$;
\item
For a choice of $i$, the curves in $\Ff$ that intersect only $\widehat B_i$; 
\item
For $k \neq i$, the curves in $\Ff$ that overflow a wave in $\C \sm \tB_f$ connecting $\widehat B_i$ and $\widehat B_k$;
\item
For $k \neq i$, curves in $\Ff$, not of type (3), whose first intersection with $\tB_f$ is in $\widehat B_i$ and that intersect $B_k \sm \widehat B_k$ before intersecting any other $B_j \sm \widehat B_j$, $j \neq k$;
\item
For a choice of $i$, the curves in $\Ff$, not of type (3), whose first intersection with $\tB_f$ is in $B_i \sm \widehat B_i$;
\item
For a choice of $i$, the curves in $\Ff$, not of type (3), whose first intersection with $\tB_f$ is in $\widehat B_i$ and which intersect $B_i \sm \widehat B_i$ before intersecting any other $B_j \sm \widehat B_j$, $j \neq i$. 
\end{enumerate}

By the Log Rule (Lemmas~\ref{Lem:Abelian:Log}, \ref{Lem:Abelian:Log:infty}) and the choice of the sets $\widehat B_i$, the width of each subfamily of type (1), (2), (4), and (5) is equal to $O_{\bUpsilon}(1)$. The number of such subfamilies depends only on $\bUpsilon$ and $t = t(\bUpsilon)$. Hence, by deleting these finitely many subfamilies of curves from $\Ff$ we obtain a new family $\Ff'$ such that 
\[
\W(\Ff') \ge \W(\Ff) - O_{\bUpsilon}(1),
\]   
and that each curve in $\Ff'$ is either of type (3) or of type (6). 

Pick a large integer $Q \ge 2$, set $\widehat T_Q := \lfloor\widehat T/Q\rfloor$, and for each $i \in \{1, \ldots, t\}$, define the sets
\[
\widehat B_i[j] := \big(\widehat B_i \sm \tB_{\le(T + j \cdot \widehat T_Q), f}\big) \cap \tB_{\le(T + (j+1) \cdot \widehat T_Q), f}\qquad \text{ where } \qquad j\in \{0, \ldots, Q-1\}. 
\]

By the Log Rule (Lemmas~\ref{Lem:Abelian:Log}, \ref{Lem:Abelian:Log:infty}), the subfamily of $\Ff$ that overflows a wave connecting $\widehat B_i[j]$ and $\widehat B_{i'}[j']$ for $i \neq i'$ has width $O_Q(1)$. There are $O_{\bUpsilon, Q}(1)$ of such subfamilies. Hence by deleting these subfamilies from $\Ff'$ we obtain a new family $\Ff''$ such that
\[
\W(\Ff'') \ge \W(\Ff') - O_{\bUpsilon, Q}(1) 
\] 
and each curve in $\Ff''$ is of type (6). Furthermore, we can partition $\Ff''$ into at most $t$ disjoint subfamilies $\Ff_i''$ such that for each curve $\gamma \colon (0,1) \to \C \sm \tB_{\le T, f} $ in $\Ff''_i$ there exists the smallest $s \in (0,1)$ so that $\gamma(s) \in B_i \sm \widehat B_i$ and $\gamma\big((0,s)\big)$ intersects only $\widehat B_i$ in a non-empty set. We have
\[
\sum_{i = 1}^t \W(\Ff''_i) = \W(\Ff'') \ge \W(\Ff) - O_{\bUpsilon, Q}(1) \ge \W(\Ff) - O_{\bUpsilon, Q}(1).
\]
In particular, there exists $\ell \in \{1, \ldots, t\}$ such that
\[
\W(\Ff''_\ell) \ge \frac{1}{t} \W(\Ff) - O_{\bUpsilon,Q}(1)
\] 
(here we used the fact that $t$ depends only on $\bUpsilon$ and hence $\frac{1}{t} \cdot O_{\bUpsilon,Q}(1) = O_{\bUpsilon,Q}(1)$).

Note that $\widehat B_\ell$ is a tree of blocks. In this tree, there are at most $\kappa = O_\bUpsilon(1)$ linearly ordered maximal chains of blocks connecting $J_- \cup J \cup J_+$ to $B_\ell \sm \widehat B_\ell$. There exists at least one maximal chain $\mathcal C_\ell$ so that the subfamily of curves $\Ff'''_\ell \subset \Ff''_\ell$ intersecting $\mathcal C_\ell$ has the width
\[
\W(\Ff_\ell''') \ge \frac{1}{\kappa} \W(\Ff''_\ell) \ge  \frac{1}{\kappa t} \W(\Ff) - O_{\bUpsilon}(1). 
\]
By construction, $\mathcal C_\ell$ contains $\widehat T$ linearly ordered blocks. Define 
\[
\tau := 2Q \cdot \kappa \cdot t.
\]

Set $B[0] := \mathcal C_\ell$, $T[0] := \widehat T$, and $\Ff[0] := \Ff_\ell'''$. Let us further denote $T[1] := \lfloor T[0] / (2\tau) \rfloor$ and for $0 \le i < 2\tau$ define 
\[
B_i[1] := \big(B[0] \sm \tB_{\le (T + i \cdot T[1]), f}\big) \cap \tB_{\le (T + (i+1)\cdot T[1]), f}.
\]
In this way, each $B_i[1]$ is a chain consisting of $T[1]$ linearly ordered blocks, and there are $2\tau$ of such subchains in $B[0]$. Out of these $2\tau$ subchains, there exist at most $C_\bUpsilon = O_\bUpsilon(1)$ subchains with the branching points of $\widehat B_\ell$; call these subchains \emph{exceptional}. The remaining $2\tau - C_\bUpsilon$ non-exceptional subchains contain no branching points. By choosing $Q$ large enough, we can assume $2\tau - C_\bUpsilon \ge \tau$, and thus $T_{i}[1] \ge T[0] / \tau$.

With the same argument as in the proof of Proposition~\ref{Prop:SnakeAmplification} (with $\tau$ playing the role of $L$ in that proposition), after removing $O_{\bUpsilon, \tau}(1) = O_{\bUpsilon, Q}(1)$ curves from $\Ff[0]$ we obtain a subfamily $\Ff'[0]$ so that each of its curves submerges into each non-exceptional subchain $B_i[1]$ in order (in a snake-like fashion) in the complement of the exceptional subchains, see Figure~\ref{Fig:Descent}. We have
\[
\W(\Ff'[0]) \ge \frac{1}{\kappa t} \W(\Ff) - O_{Q, \bUpsilon}(1).
\]

Define the restriction $\Tt_i$ of $\Ff'[0]$ between $B_{2i-1}[1]$ and $B_{2i+1}[1]$ for each admissible value of $i$. In this way we obtain $\tau/2 = Q \cdot \kappa \cdot t$ disjoint families of curves such that $\Ff'[0]$ overflows them in order. Therefore, there exists $i_0$ such that 
\[
\W(\Tt_{i_0}) \ge \frac{\tau}{2}\cdot \W(\Ff'[0]) \ge Q \cdot \W(\Ff) - O_{\bUpsilon, Q}(1).
\]  
Set $\Ff[1] := \Tt_{i_0}$ and $B[2] := B_{2i_0}[1]$. For this family we have
\[
\W(\Ff[1]) \ge Q \cdot \W(\Ff) - O_{\bUpsilon, Q}(1)
\]
and each curve in $\Ff[1]$ submerges into $B[2]$ and connects two intervals, each of which is a concatenation of $T[1]$ intervals of level $-1$. 

Choose $Q$ large enough so that $\W(\Ff[1]) \ge 2 \W(\Ff)$.  Now we want to proceed by induction using the following \emph{descent with amplification} argument. 

\begin{lemma}[Descent with amplification]
\label{Lem:DWA}
In the notation above, for $s=1,2, \ldots$, let $B[s]$ be a concatenation of $T[s]$ linearly ordered blocks without branching points, and let  $\Ff[s]$ be a family of curves that submerges into $B[s]$ and connects a pair of adjacent (along $\partial\tB_f$) intervals $J_\pm[s]$ with $\|J_\pm[s]\|_{-1} = T[s]$. Assume that 
\[
\W(\Ff[s]) \ge 2 \W(\Ff).
\] 
Then there exists a concatenation $B[s+1]$  of 
\[
T[s+1] := \left\lfloor \frac{T[s]}{2Q} \right\rfloor 
\]
 linearly ordered blocks  and a family $\Ff[s+1]$ of curves that submerges into $B[s+1]$ and connects a pair of adjacent (along $\partial\tB_f$) intervals $J_\pm[s+1]$ so that $\|J_\pm[s+1]\|_{-1} = T[s+1]$ and   
\[
\W(\Ff[s+1]) \ge  2 \W(\Ff).
\]  
\end{lemma}

\begin{proof}
The proof follows the strategy of the proof of Proposition~\ref{Prop:SnakeAmplification}. For this, let $d_s$ be the block distance between $B[s]$ and $\tB_{\le T,f}$ and set
\[
B_i[s+1] := \big(B[s] \sm \tB_{\le (T + d_s + i \cdot T[s+1]), f}\big) \cap \tB_{\le (T + d_s + (i+1)\cdot T[s+1]), f}  \qquad \text{for} \qquad 0 \le i < 2Q.
\]
In the same way as in Proposition~\ref{Prop:SnakeAmplification}, we obtain a collection of $Q$ disjoint subfamilies $\Tt_i$ overflown by $\Ff[s]$ in order, each $\Tt_i$ submerging into $B_{2i}[s+1]$ and connecting adjacent intervals given as a concatenation of $T[s+1]$ intervals of level $-1$. One of such subfamilies, which we call $\Ff[s+1]$, then satisfies
\[
\W(\Ff[s+1]) \ge Q \cdot \W(\Ff[s]) - O_{\bUpsilon, Q}(1) \ge 2Q \cdot \W(\Ff) - O_{\bUpsilon, Q}(1).
\]   
By increasing $Q$ once (if necessary) to surpass the additive error, we can guarantee that $\W(\Ff[s+1]) \ge 2 \W(\Ff)$.
\end{proof}

After $p := O(\log T_\ell / \log Q)$ of the descent with amplification steps (Lemma~\ref{Lem:DWA}), we obtain a family $\Tt$ that connects intervals that are concatenation of $O(1)$ level $-1$ intervals and whose width satisfies 
\[
\W(\Tt) \ge 2 \W(\Ff).
\]  
By Corollary~\ref{Cor:WaveBound} applied to blocks, we know that $\W(\Tt) \le K$ for some $K = K(\bUpsilonPlus)$. This gives the required bound for $\W(\Ff)$.
\end{proof}

Finally, we are ready to summarize several bounds that were obtained in the previous subsections to build nests of tilings on $\Cpartial \B_f$ and $\Cpartial \tB_{\le T, f}$. We refer to Appendix~\ref{App:Tiling} for the relevant definitions. Below, for convenience, we treat $\tB_{\le 0, f}$ as $\B_{f}$.

\begin{theorem}[Nest of tilings with bounded combinatorics and geometry on $\tB_{\le T,f}$, $T \ge 0$]
\label{Thm:Tiling}
For every $\bUpsilonPlus$ there exist $K = K(\bUpsilonPlus), L = L(\bUpsilonPlus)$ such that the following holds. 

For every $f \in \L_{\bUpsilonPlus}$ and $T \ge 0$ there exists a nest of tilings $\Tt = (\Tt_n)_{n \ge m}$, $m \in \mathbb Z_{\le 0}$, of $\Cpartial \tB_{\le T,f}$ with $(K,L)$-bounded geometry in the sense of Definition~\ref{Def:BG}. Moreover, each $\Tt_n$, $n \ge 0$, coincides with the tiling of combinatorial intervals of level $n$, while each interval in $\Tt_n$, $n < 0$, is a concatenation of intervals of level $-1$. 
\end{theorem}

\begin{proof}
If $T = 0$, and hence $\tB_{\le 0, f}=\B_f$, then the claim follows immediately from Corollary~\ref{Cor:WaveBound}.

Now let $T \ge 1$, and let $\ell$ be the number of intervals of level $-1$ in $\Cpartial \tB_{\le T, f}$. Note that $\ell$ grows with $T$; to fight this, we will introduce more negative ``shallow'' levels by combining intervals of level $-1$ inductively. Indeed, we start with level $-1$, and suppose the tiling of level $k < -1$ is introduced. If the number of intervals of level $k$ is less than $2$, then we stop and set $m:=k$. Otherwise, in some cyclic order, we define intervals of level $k-1$ as a concatenation of $3$ intervals of level $k$ until $0,1,$ or $2$ intervals of level $k$ are left. These remaining intervals we concatenate to any adjacent interval of level $k-1$ that was defined already. And we proceed by induction. (Note, that $m = O(\log_3 \ell) = O(\log_3 T)$). The bounded geometry of the resulting nest of tilings follows from Corollary~\ref{Cor:WaveBoundIvy} and Theorem~\ref{Thm:ShrubAllLevels}.
\end{proof}

%%%%%%%%%%%%%%%%%%%%%%%%%%%%%%%%%%%%%%%%%%%%%%%%%%%%%%%
\subsection{Proof of Main Theorem~\ref{thm:key}}
\label{SSec:MainProof}
%%%%%%%%%%%%%%%%%%%%%%%%%%%%%%%%%%%%%%%%%%%%%%%%%%%%%%%

Let $f, g \in \L_{\bUpsilonPlus}$ be a pair of maps that are combinatorially equivalent up to truncation level $T \in \mathbb N_{\ge 0}$. We distinguish two cases, $T = 0$ and $T \in \mathbb N_{>0}$.

%%%%%%%%%%%%%%%%%%%%%%%%%%%%%%%%%%%%%%%%%%
\subsubsection{Case $T = 0$}
\label{PartA}
%%%%%%%%%%%%%%%%%%%%%%%%%%%%%%%%%%%%%%%%%%

Since the bushes are conformally rigid in the class $\L_{\bUpsilonPlus}$ (condition \ref{It:Rigidity} of Definition~\ref{Def:MUPlus}), there exists a quasiconformal homeomorphism $h \colon (\C, \B_f) \to (\C, \B_g)$ that provides a conformal conjugacy between $f|\B_f$ and $g|\B_g$ (in the sense that the dilatation of $h$ vanishes almost everywhere on $\B_f$, and hence it is conformal in $\inter(\B_f)$).  

Consider uniformazing maps $\phi_f \colon (\Cc \sm \B_f, \infty) \to (\disk, 0)$ and $\phi_g \colon (\Cc \sm \B_g, \infty) \to (\disk, 0)$. Each of these maps extends continuously to the corresponding \Ca boundary $\Cpartial \B_f$ and $\Cpartial \B_g$. 

Let $\Tt^f$ and $\Tt^g$ be the nest of tiles with $(K, L)$-bounded geometry for $f$ and for $g$ given by Theorem~\ref{Thm:Tiling}. We can send these nests of tiles via the corresponding uniformizing maps to obtain the nests $\hat \Tt^f = \big(\hat \Tt^f_n\big)_n$ and $\hat \Tt^g = \big(\hat \Tt^g_n\big)_n$ on $\partial \disk$ for $f$ and for $g$. These nests will have $(K, L)$-bounded geometry as well. Moreover, since the tiles on $\Cpartial \B_f$ and $\Cpartial \B_g$ are defined dynamically, they are preserved by $h$. Hence, the corresponding tiles $J_{n,i}^f \in \hat \Tt^f_n$ and $J_{n,i}^g = \in \hat \Tt^f_n$  are preserved by the map $\tth := \phi_g \circ h \circ \phi_f^{-1} \colon \partial \disk \to \partial \disk$:
\[
\tth\big(J^f_{n,i}\big) = J^g_{n,i}, \quad \forall n, \,\forall i. 
\]

Since $\hat \Tt^f$ and $\hat \Tt^g$ have $(K,L)$-bounded geometry, Lemma~\ref{Lem:AppendixTiling} gives a $K' = K'(K,L)$-quasiconformal map $\tth_0 \colon \disk \to \disk$ that extends $\tth \colon \partial \disk \to \partial \disk$. We can modify $\tth_0$ quasiconformally away from a neighborhood of $\partial \disk$ so that the modified map fixes $0$. We keep the same notation $\tth_0$ for this modification. Its dilatation $K'' = K''(K')$ again depends only on $\bUpsilonPlus$.   

Now, define the homeomorphism $h_0 \colon \C \to \C$, $h_0(\infty) = \infty$ by
\[
h_0(x) := \left\{
\begin{aligned}
&h(x), &\quad &\text{if } x \in \B_f,\\
&\phi_g^{-1} \circ \tth_0 \circ \phi_f(x), &\quad &\text{if }x \in \C \sm \B_f.
\end{aligned}
\right.
\]
The homeomorphism $h_0$ is $K''$-quasiconformal in $\Cc \sm \B_f$, and it coincides with the quasiconformal map $h \colon \C \to \C$ on $\B_f$. By the Sewing Lemma (see, e.g., \cite{Ri} or \cite[Lemma 2]{PolyLike}), $h_0$ is quasiconformal, with its dilatation equal to the maximum between the dilatation of $h_0 |_{\C \sm \B_f}$ and the dilatation of $h |_{\B_f}$; the latter is zero by rigidity of the bushes. Hence, the dilatation of $h_0$ is bounded by $K'' = K''(\bUpsilonPlus)$. The quasiconformal map $h_0$ is the required homeomorphism in Main Theorem~\ref{thm:key} for $T = 0$.

%%%%%%%%%%%%%%%%%%%%%%%%%%%%%%%%%%%%%%%%%%
\subsubsection{Case $T > 0$}
%%%%%%%%%%%%%%%%%%%%%%%%%%%%%%%%%%%%%%%%%%

Let now $T \in \mathbb N_{>0}$. We use the same argument as in \S \ref{PartA}. Indeed, for this we need to construct a quasiconformal homeomorphism $h_{\le T} \colon (\C, \tB_{\le T, f}) \to (\C, \tB_{\le T, g})$ that provides a conjugacy between $f|\tB_{\le T, f}$ and $g|\tB_{\le T, g}$ with dilatation vanishing almost everywhere on $\tB_{\le T, f}$. Since $f, g \in \bUpsilonPlus$, there exists a quasiconformal homeomorphism $h \colon (\C, \B_f) \to (\C, \B_g)$ that provides a conformal conjugacy between $f|\B_f$ and $g|\B_g$. Choose a truncation by equipotential-like curves to obtain a compatible hybrid conjugacy $h \colon \Y^0_f \to \Y^0_g$. Since, by assumption, the maps $f$ and $g$ are combinatorially equivalent up to truncation level $T$ (see Definition~\ref{Def:CombEquiv}), the positions of the critical points in $\Y^1_{\le T, f}$ and $\Y^1_{\le T, g}$ is respected by $h$, we can lift $h$ to a quasiconformal homeomorphism $\tilde h_{\le T} \colon (\Y^1_{\le T, f}, \tB_{\le T, f}) \to (\Y^1_{\le T, g}, \tB_{\le T, g})$ equivariant on $\tB_{\le T, f}$ with dilatation vanishing on that set almost everywhere. Since the intersection of $\Y^0_f$ with $\B_f$ consists of repelling periodic points or preimages of repelling periodic points (and the same for $g$), we can choose the boundaries $\partial \Y^0_f$, $\partial \Y^0_g$ to consist of piecewise quasisymmetric arcs with generating quasisymmetries that admit local quasiconformal extensions compatible with $h$ in the neighborhood of the intersection points with $\B_f$, $\B_g$. This structure can be lifted to $\tilde h_{\le T} \colon (\Y^1_{\le T, f}, \tB_{\le T, f}) \to (\Y^1_{\le T, g}, \tB_{\le T, g})$. Thus, if $\Ss^1_f$, respectively $\Ss^1_g$, is the boundary of the union of the components in $\Y^1_{\le T,f}$, respectively $\Y^1_{\le T,g}$, then $\Ss^1_f$, $\Ss^1_g$ are topological circles and $\tilde h_{\le T} \colon \Ss^1_f \to \Ss^1_g$ is an  $L_1$-quasisymmetric map for some $L_1 = L_1(\bUpsilonPlus)$. We extend this map (non-dynamically) as an $L_2 = L_2(L_1) = L_2(\bUpsilonPlus)$ quasiconformal homeomorphism $\hat h_{\le T} \colon \C \sm \Y^1_{\le T, f} \to \C \sm \Y^1_{\le T, g}$. Finally, the desired quasiconformal homeomorphism $h_{\le T} \colon (\C, \tB_{\le T, f}) \to (\C, \tB_{\le T, g})$ is defined as
\[
h_{\le T}(x) := \left\{
\begin{aligned}
&\tth_{\le T}(x), &\quad &\text{if } x \in \Y^1_f,\\
&\hat h_{\le T}(x), &\quad &\text{if }x \in \C \sm \Y^1_f.
\end{aligned}
\right.
\]
After that, the proof proceeds as in \S \ref{PartA}, where for Theorem~\ref{Thm:Tiling} we make the same choices for $f$ and for $g$ in the construction of tilings on the negative levels.

\subsubsection{Stabilization}
Finally, the stabilization $\tB_{\le T_1,f}\ \cap\  U \ \  =\  \ \tB_{\le T_2,f} \ \cap\  U$ for $T_1, T_2$ sufficiently large (depending on the domain $U$ and $\bUpsilonPlus$) immediately follows from the Log Rule and the \ap bounds in the form of Theorem~\ref{Thm:Tiling} (compare to the discussion about the QC Model of the ivy in~\S\ref{s:main:9}).
\qed

%%%%%%%%%%%%%%%%%%%%%%%%%%%%%%%%%%%%%%%%%%%%%%%%%%%%
%%%%%%%%%%%%%%%%%%%%%%%%%%%%%%%%%%%%%%%%%%%%%%%%%%%%
\section{Breaking of torrents and torrent rigidity for Yoccoz maps}
\label{Sec:Yoccoz}
%%%%%%%%%%%%%%%%%%%%%%%%%%%%%%%%%%%%%%%%%%%%%%%%%%%%
%%%%%%%%%%%%%%%%%%%%%%%%%%%%%%%%%%%%%%%%%%%%%%%%%%%%

This section is dedicated to showing that each Yoccoz-type map in the class $\L_{\bUpsilon}$ lies in some $\L_{\bUpsilonPlus}$. The main theorem in this section is the following:

\begin{theorem}[Second Part of Main Theorem~\ref{mainthm:2:short}]
 \label{thm:key:2}
 For every Yoccoz-type map $f\in \L_\bUpsilon$, there is $\K=\K(f)$ such that: 
\begin{enumerate}[label=\text{(\arabic*)},font=\normalfont,leftmargin=*]
\item\label{item:L_Yoccoz:1} $f\in \L_{\bUpsilon_\mathbb K}$, and, moreover, 
\item\label{item:L_Yoccoz:2} if $g\in \L_\bUpsilon$ is a Yoccoz map sufficiently combinatorially close to $f$ (in the sense of $\S\ref{sss:dfn:comb_proxy}$), then $g\in \L_{\bUpsilon_\mathbb K}$.
\end{enumerate}
 \end{theorem}

 \begin{proof}
 The claim of the theorem follows immediately by combining Theorems~\ref{Thm:RigidityBushesYoccoz} (presented in \S\ref{ssec:YoccozDef}), Theorem \ref{thm:Yocc:bUpsilon} (presented in \S\ref{SSec:TBP}), and Theorem \ref{thm:Yocc:propagation} (presented in \S\ref{SSec:BoundPropagation}).
 \end{proof}

The section is structured as follows:

\begin{itemize}

\item
We will show that Yoccoz maps possess torrent sub-loops as shown in Figure~\ref{Fig:Degeneration} of~\S\ref{ss:intro:outline}. Consequently, given a torrent through a block of the ivy (as given in Proposition~\ref{Prop:SnakeAmplification}), the sub-loop produces a wave or an amplified torrent. Since a torrent cannot be amplified indefinitely, the sub-loop eventually produces a wave. In~\S\ref{SSec:TBP}, we name such a (sub-loop) mechanism a \emph{Torrent Breaking Property}. The main result of \S\ref{SSec:TBP} is Theorem~\ref{thm:Yocc:bUpsilon} that asserts the existence of the Torrent Breaking Property for each Yoccoz-type map $f \in \L_\bUpsilon$, with parameters depending on the combinatorics of $f|\B_f$. The proof of this theorem occupies the rest of the subsection. Namely, we define two dynamical objects, \emph{torrent-breaking strips} and \emph{Fatou-grounded half-strips}, responsible for the breaking of torrents, and show that Yoccoz-type maps possess \emph{systems} of such objects effectively separating special and marked points along the bush.

\item
In \S\ref{SSec:BoundPropagation}, we show that Yoccoz-type maps possess an {a posteriori bound propagation mechanism} (Theorem~\ref{thm:Yocc:propagation}); this mechanism is based on the self-similarity around the repelling points that are the landing points of $\Rr$ and the local connectivity of the bush.  
\end{itemize}

%%%%%%%%%%%%%%%%%%%%%%%%%%%%%%%%%%%%%%%%%%%%%%%%%%%
\subsection{Torrent breaking property of Yoccoz maps}
\label{SSec:TBP}
%%%%%%%%%%%%%%%%%%%%%%%%%%%%%%%%%%%%%%%%%%%%%%%%%%%

In this subsection, we show that Yoccoz maps $f \in \L_{\bUpsilon}$ have the torrent breaking property in the sense of Definition~\ref{Dfn:NoTorrents} for some choice of parameters depending on $f$. The central result is the following theorem, the proof of which will occupy the rest of this subsection.

\begin{theorem}[Yoccoz maps in $\L_\bUpsilon$ break torrents]
\label{thm:Yocc:bUpsilon}
For every Yoccoz map $f \in \L_\bUpsilon$, there exists a set of parameters $\K' =\K'(f) =(\nn, \nK, \beps)$ such that $f$ has the torrent breaking property with parameters $(\nn, \nK, \beps)$ in the sense of Definition~\ref{Dfn:NoTorrents}. In particular, every such $f$ satisfies condition \ref{cond:2Def:MUPlus} of Definition~\ref{Def:MUPlus} of torrent rigid maps.

Furthermore, if $g \in \L_\bUpsilon$ is another Yoccoz map sufficiently combinatorially close to $f$, then $g$ has the breaking of torrents rel $\tB_g$ controlled by the same set of parameters $\K'$.
\end{theorem}

%%%%%%%%%%%%%%%%%%%%%%%%%%%%%%%%%%%%%%%%%%%%%%%%%%%%%%%%%%
\subsubsection{Torrent Pre-Breaking System for Yoccoz maps}
\label{SSec:TBS}
%%%%%%%%%%%%%%%%%%%%%%%%%%%%%%%%%%%%%%%%%%%%%%%%%%%%%%%%%%

In this subsection, we introduce the two main mechanisms responsible for breaking the torrents for Yoccoz maps: breaking \emph{by puzzle strips} and by \emph{by Fatou-grounded half-strips}. The second mechanism will be employed if a significant part of a torrent passes through a Fatou component together with half-strips grounded on it; otherwise, we will use the first mechanism. 

\begin{definition}[Torrent breaking triple of puzzle strips]
\label{Def:TBTriple}
We say that a triple of puzzle strips $(S, S_-, S_+)$ is \emph{torrent breaking} if $S_- \subset S, S_+ \subset S$, $S_- \cap S_+ = \emptyset$, and there exist $n_\pm \in \mathbb N_{\ge 1}$ such that $f^{n_\pm}(S_\pm) = S$ and each map $f^{n_\pm} \colon S_\pm \to S$ is a conformal isomorphism. The \emph{depth} of a torrent breaking triple is the largest depth of the puzzle strips in the triple. 
\end{definition}

By definition of the class $\L_{\bUpsilon}$, each $f \in \L_{\bUpsilon}$ posses an initial Markov map around $\B_f$. Consider a connected component of some attracting basin $U \subset \B_f$; by Corollary~\ref{cor:FC:jordan}, $U$ has a locally connected boundary and is a topological disk. We denote by $\Cpartial U \simeq \partial U$ the \Ca boundary of $\ovl U$. This boundary embeds into $\Cpartial \B_f$, and hence into $\Cpartial \tB_f$.

Let $U_0$ be a periodic attracting Fatou component of $f$ with period $p$, and $P(f, U_0)$ be the postcritical set of $f$ restricted to the grand orbit of $U_0$. Choose some forward-invariant collection $(D_{i,a})_{i \ge 0}$ of open topological disks (Fatou holes) so that  $D_{i,a}\subset f^i(U_0)$, $i \ge 0$ (see \S\ref{SSSec:Mixed}). We choose then so that $D_{0,a}$ contains the postcritical set $P(f, U_0) \cap U_0$. 

Observe that the construction is stable under small perturbations of $f$ (see \S\ref{SSSec:FA}), and hence there exist a combinatorial neighborhood $\mathcal U(f) \subset \L_\bUpsilon$ of $f$ and $\bdelta = \bdelta(f) > 0$ so that all finitely many attracting periodic cycles of $f$ survive for all $\hat f \in \mathcal U(f)$, and if we denote by $\hat U_0$ the corresponding to $U_0$ perturbed Fatou component of $F(\hat f)$ and put $\hat U_i := \hat f^i(\hat U_0)$, we have that:
\begin{equation}
\label{Eq:EpsilonSepar}
\begin{aligned}
    &\text{for every $\hat f \in \mathcal U(f)$, the critical and postcritical set of $\hat f$ in each $\hat D_i$}\\
    &\text{is separated from $\partial \hat U_i$ by an annulus $\hat A_i$ with $\modulus(\hat A_i) \ge \bdelta$.}
\end{aligned}
\end{equation}
We remark that for maps in $\mathcal U(f)$, new critical points can enter Fatou components containing $\hat D_i$. 

In particular, the marked set of critical values $\bS_{\hat f} \cap F(\hat f)$ is separated from the boundary of the corresponding Fatou components by an annulus of modulus at least $\bdelta$. For the construction below, we fix the choice of $\bdelta$ and the separating annuli. 

Let $U := f^i(U_0)$ be a component in the cycle (for some $i$), and $D := D_{i,a} \subset U$ be the disk as above. Recall that a \emph{mixed rational ray} is a curve formed by the external ray landing at a (pre-)periodic point in $\partial U$, together with its landing point and the piece of the internal ray in $U \sm \ovl D$.

\begin{definition}[$\bdelta$-Fatou-grounded half-strip]
\label{Def:Grounded}
    Given a periodic component $U$, a  \emph{$\bdelta$-Fatou-grounded half-strip (grounded in $U$)} is a domain $H$ bounded by a pair of mixed rational rays through (pre-)periodic points $x, y \in \partial U$ together with the shortest arc of $\partial D$ where these rays meet the boundary of the disk $D$. We assume that $H$ does not contain any further external rays landing at $x$ or $y$. By \eqref{Eq:EpsilonSepar}, the boundary $\partial D$ is separated from $\partial U$ by an annulus of modulus at least $\bdelta$.

    A Fatou-grounded half-strip grounded in pre-periodic Fatou components $U'$ is constructed by pullbacks of half-strips from the periodic component.
\end{definition}

As in \S\ref{ss:CombinIntervals}, an interval $I \subset \partial U$ is rational if it connects a pair of periodic or pre-periodic points, and is also a rational interval in $\Cpartial \tB_f$. Let $\hat I$ be the union of $I$ and all decorations of $\tB_f$ attached to it, i.e., the union of the connected components of $\tB_f \sm \ovl U$ whose closure intersects the interior of $I$. We call such $\hat I$ the \emph{induced decorated interval} (thus, hats over rational intervals will denote such induced objects). In particular, $\Cpartial \hat I$ is an interval in the \Ca boundary $\Cpartial \tB_f$. 

By construction, the Fatou-grounded half-strip $H_I$ given by the mixed rational rays passing through the endpoints of $I$ satisfies
\[
(H_I \cap \tB_f) \sm U = \hat I.
\]

The following definition is similar to Definition~\ref{Def:TBTriple}, but describes how a torrent can be broken using Fatou-grounded half-strips. This is the mechanism of breaking using Fatou components.

\begin{definition}[Torrent breaking triple of $\bdelta$-grounded half-strips]
\label{Def:TBIntervals}
For a Fatou component $U$, we say that a triple of half-strips $(H, H_-, H_+)$ $\bdelta$-grounded in $U$ is \emph{torrent breaking} if $H_\pm \subset H$, $H_- \cap H_+ = \emptyset$, and there exist iterates $n_\pm$ such that $f^{n_\pm}(H_\pm) = H$ and the maps $f^{n_\pm} \colon H_\pm \to H$ are conformal isomorphisms. The \emph{depth} of $(H, H_-, H_+)$ is the maximal pre-period of the intervals $H \cap\partial U$, $H_\pm \cap \partial U$. 
\end{definition}

\begin{definition}[Torrent Pre-Breaking System by strips and $\bdelta$-grounded half-strips]
\label{Def:TBS}
Given $\nn \in \N_{\ge 1}$, we say that a map $f \in \L_{\bUpsilon}$ possesses a \emph{torrent pre-breaking ($\bdelta$-grounded half-)strip at depth $\nn$ between a pair $x, y \in V^1 \cup \bS_f \subset \B_f$} if one of the following structures exists:

\begin{enumerate}
\item
\label{Def:TBS1}
{\it(breaking by puzzle strips)} there exist a \emph{pre-breaking} puzzle strip $\tilde S$ of depth at most $\nn$, an iterate $k \in \mathbb N_{\ge 0}$, and a torrent breaking triple $(S, S_-, S_+)$ of depth at most $\nn$ (Definition~\ref{Def:TBTriple}) so that:
\begin{itemize}
\item
$\tilde S$ separates $x$ and $y$ along $\B_f$;
\item
$f^k(\tilde S) = S$ and $f^k \colon \tilde S \to S$ is a conformal isomorphism.
\end{itemize}

\item
\label{Def:TBS2}
{\it(breaking by Fatou-grounded half-strips)} there exist a Fatou component $\tilde U$ separating $x$ and $y$ along $\B_f$, an iterate $k \in \mathbb N_{\ge 0}$, and a periodic Fatou component $U = f^k(\tilde U)$ with the following property. 

For every non-trivial compact connected set ${\bf X}$ in $\partial \B_f$ that contains (`connects') $x$ and $y$ there exists a \emph{pre-breaking} half-strip $\tilde H$ of depth at most $\nn$ $\bdelta$-grounded in $\tilde U$ and a torrent breaking triple of half-strips $(H, H_-, H_+)$ of depth at most $\nn$ grounded in $U$ with parameter $\bdelta$ (Definition~\ref{Def:TBIntervals}) so that:

\begin{itemize}
    \item 
    $\tilde H$ intersects ${\bf X}$ (grounded in it), and $H$ intersects $f^k({\bf X} \cap \partial \tilde U) \subset \partial U$ (grounded in it);
    \item 
    $f^k(\tilde H) = H$ and the map $f^k \colon \tilde H \to H$ is a conformal isomorphism. 
\end{itemize}
\end{enumerate}

Collections of pre-breaking (half-)strips will be called \emph{Torrent Pre-Breaking Systems}.
\end{definition}

We remark that the construction of half-strips implicitly uses the bound $\bdelta$ chosen in \eqref{Eq:EpsilonSepar}.

The following theorem shows that Yoccoz maps in $\L_\bUpsilon$ admit a torrent-breaking system. 

\begin{theorem}[Yoccoz-type maps admit torrent breaking system]
\label{Thm:TBSExists}
For every Yoccoz map $f \in \L_{\bUpsilon}$ and for every combinatorially defined finite set $X \subset \partial \B_f$, there exists $\nn \in \mathbb N$ such that for every pair of points $x, y \in X$ the map $f$ admits a torrent pre-breaking (half-)strip of depth $\le \nn$ in the sense of Definition~\ref{Def:TBS} between $x$ and $y$. 

Furthermore, if the set $X = X_f$ is combinatorially stable under perturbations of $f$, then the torrent pre-breaking (half-)strip can also be chosen to be combinatorially stable, namely, if $g \in \L_{\bUpsilon}$ is a Yoccoz map sufficiently close to $f$, then $g$ admits a torrent pre-breaking (half-)strip at depth $\nn$ as above between any pair of points in $X_g$. 
\end{theorem}

\begin{proof}

Let us say that a small Julia set is \emph{rationally atomic} if it does not possess any dividing repelling periodic cycles. 

If $f$ is renormalizable, we can enlarge (following the conventions of~\S\ref{SSec:Bush}) the set $\Rr$ of external rays by adding dividing rays landing at repelling periodic points so that the enlarged set of rays cuts all small non-atomic Julia sets of this renormalization. By Lemma~\ref{Lem:Addition}, this enlargement does not change the bush $\B_f$. Since $f$ is finitely many times renormalizable, after finitely many such enlargements, we can assume that all small Julia sets of $f$ are rationally atomic.   

Consider the set $\ovl V^0 \subset V^0$ of periodic landing points of $\Rr$. By construction, these are repelling periodic points and $\VV^1 \subset V^1 = f^{-1}(\ovl V^0) \cap \B_f$.

For every periodic point $x_i \in \ovl V^0$, define $\mathcal A(x_i)$ to be the set of accesses to $x_i$ in $\C \sm \Rr$. In this way, $\mathcal A := \{(x_i, v_j) : x_i \in \ovl V^0, v_j \in \mathcal A(x_i)\}$ is a finite set of all possible accesses to points in $\ovl V^0$. 

Since $f$ is of Yoccoz-type, it follows \cite{CDKvS} that every pair $(x_i, v_j) \in \mathcal A$ exactly one of the following alternatives holds:
\begin{enumerate}
\item
the intersection of all untruncated puzzle pieces that have $x_i$ on their boundary and share the same access $v_j$ to $x_i$ is just a pair of landing rays that realize the access $v_j$; we denote the set of all such pairs $\mathcal A_{(1)}$;
\item
there exists a component $U$ of some attracting basin with $x_i \in \partial U$ and so that $U$ is attached to $x_i$ within $v_j$; we denote the set of all such pairs $\mathcal A_{(2)}$.
\end{enumerate}

In this way, we have the splitting $\mathcal A= \mathcal A_{(1)}\sqcup \mathcal A_{(2)}$ into two disjoint subsets depending whether a pair $(x_i, v_j)$ satisfies item $(1)$ or item $(2)$ above.

For $(x_i, v_j) \in \mathcal A_{(1)}$, let $\ell_j, \ell_j' \subset \Rr$ be the pair of rays that give the access $v_j$. We can construct a puzzle strip ${\bf S}_{ij}$ of arbitrarily large depth so that if $f^{-p_i}$ is the branch of the iterated inverse that fixes $x_i$, then ${\bf S}_{ij}' := f^{-p_i}({\bf S}_{ij}) \Subset {\bf S}_{ij}$ and $f^{p_i} \colon {\bf S}_{ij}' \to {\bf S}_{ij}$ is a conformal isomorphism. Fix the system of such puzzle strips $({\bf S}_{ij})$; the construction below depends on this choice. 

Let $x_{ij}' \in \partial {\bf S}_{ij}$ be the second vertex in the puzzle strip ${\bf S}_{ij}$, and $v_j'$ be the access to $x_i'$ within the strip (recall that a puzzle strip has exactly two vertices). We call $(x_i', v_j')$ the \emph{twin pair}. 

For each twin pair $(x_i', v_j')$ there exists an iterate $f^{q_{ij}}$ that sends $(x_i', v_j')$ over some $(x_{i'}, v_{j'}) \in \mathcal A$. In this way, we obtain a map
\[
G \colon \mathcal A_{(1)} \to \mathcal A, \hspace{1cm} G \colon  (x_i, v_j) \mapsto (x_{i'}, v_{j'}).
\] 

Since the set $\mathcal A$ is finite, every orbit under $G$ either lands in a periodic cycle in $\mathcal A_{(1)}$, or lands on an element in $\mathcal A_{(2)}$. 

Let us discuss the first possibility. Let $(x_{i_0}, v_{j_0}) \in \mathcal A_{(1)}$ be one of such periodic points, ${\bf S}_{i_0 j_0}$ be the associated puzzle strip, and $(x_{i_0}', v_{i_0}')$ be the twin pair. By periodicity, there exists an iterate $f^q$ that sends the twin pair $(x_{i_0}', v_{i_0}')$ over $(x_{i_0}, v_{i_0})$. Let us choose an iterated preimage puzzle strip ${\bf S}_{i_0 j_0}' \Subset {\bf S}_{i_0 j_0}$ that realizes the same access $v_{j_0}$ and such that $f^{q'} \colon {\bf S}_{i_0 j_0}' \to {\bf S}_{i_0 j_0}$ is a conformal isomorphism. We can pull back ${\bf S}_{i_0 j_0}'$ to a puzzle strip ${\bf S}_{i_0 j_0}'' \Subset {\bf S}_{i_0 j_0}$ under the suitable inverse branch $f^{q+q'}$ that sends $x_{i_0}$ to $x_{i_0}'$. By shrinking the initial puzzle strips if necessary, we can assume that $f^{q+q'} \colon {\bf S}_{i_0 j_0}'' \to {\bf S}_{i_0 j_0}$ is a conformal isomorphism. In this way, to every periodic point under $G$ we can associate the triple $({\bf S}, {\bf S}_-, {\bf S}_+) := ({\bf S}_{i_0 j_0}, {\bf S}_{i_0 j_0}', {\bf S}_{i_0 j_0}'')$ and a pair of interates $(n_-, n_+) := (q, q+q'')$ such that
\[
{\bf S}_\pm \Subset {\bf S}, \quad f^{n_\pm} \colon {\bf S}_\pm \to {\bf S} \text{ is a conformal isomorphism}.
\]

Since $f$ is Yoccoz, any two points $x, y \in X$ either lie in an $n$-fold iterated preimage of some rationally atomic small Julia set, or can be separated by an $n$-fold iterated pre-image of a pair $(x_i, v_j) \in \mathcal A$ (i.e., there is a pair of rays $\ell_j, \ell_j'$ landing at $x_i$ and generating the access $v_j$ so that an $n$-fold preimage of $\ell_j \cup \{x_i\} \cup \ell_j'$ separate $x$ and $y$). In both case, the depth $n$ depends on the combinatorics of the set $X$ and $(f|_{\B_f})^\comb$. 

\medskip 
\noindent\textsc{Case 1.} If the first case appears, i.e., $x$ and $y$ are separated by some preimage $K'$ of a periodic small filled Julia set $K$, i.e., $f^\ell(K') = K$ and $f^m(K) = K$ for some minimal $\ell \ge 0$ and $m \ge 1$. By construction, every such atomic small filled Julia set $K$ is a bouquet of attracting Fatou components. In particular, the images $x_0 := f^\ell(x),  y_0:=f^\ell(y)$ can be separated by half-strips grounded in the periodic Fatou components of $K$ as follows.

Let $U \subset K$ be a component of an immediate basin of attraction of an attracting fixed point. By passing to an iterate of $f$, assume that $U$ is fixed; we keep the notation for $x_0, y_0$. Suppose $\bX \subset \partial \B_f$ is a compact connected set containing $x_0$ and $y_0$ and intersecting $\partial U$. Set $I_{\bX} := \bX \cap \partial U$. By Proposition~\ref{cor:FC:jordan}, the dynamics of $f|\partial U$ is topologically conjugate to the expanding linear map $\phi \colon x \mapsto d \cdot x \pmod 1$ on $\Circle$, where $d = \deg(f \colon U \to U)$. Under this conjugacy, $I_{\bX}$ corresponds to a closed interval $J_0$. Because periodic points of $\phi$  are dense in $\Circle$, for every subinterval $J_1 \subsetneq J_0$ we can find a triple of closed intervals $J_\pm, J$ such that $J_\pm \subsetneq J$, $J_- \cap J_+ = \emptyset$, the boundaries $\partial J, \partial J_\pm$ are pairwise disjoint, and so that there exist iterates $n_\pm \ge 0$ so that $\phi^{n_\pm}(J_\pm) = J$. Under the conjugacy, the triple $(J,J_-,J_+)$ correspond to a triple of intervals $(I, I_-, I_+) \subset \partial U$. Using the freedom of choosing $J_1$, we can guarantee that the corresponding decorated intervals $(\hat I, \hat I_-, \hat I_+)$ are so that both maps $f^{n_\pm} \colon \hat I_\pm \to \hat I$ are conformal isomorphisms. The corresponding Fatou grounded half-strips $H_{I}, H_{I_\pm}$ based on such $I, I_\pm$ provide the required separation between $x_0, y_0$ through $I_{\bX}$.

Lifting this separation by the corresponding inverse branch of $f^\ell$ gives the separation between $x,y$ by a pre-breaking half-strip. Note that $\ell, m$ depend only on the combinatorics of $X$ and $(f|_{\B_f})^\comb$.

\medskip
\noindent\textsc{Case 2.} Let us now treat the second case. Here, we distinguish whether $(x_i, v_j)$ is in $\mathcal A_{(1)}$ or $\mathcal A_{(2)}$. 

If $(x_i, v_j) \in \mathcal A_{(1)}$, and this pair that lands under $G$ to a periodic cycle of $(x_{i_0}, v_{j_0}) \in \mathcal A_{(1)}$, the required pre-breaking puzzle strip in Definition~\ref{Def:TBS} \eqref{Def:TBS1} is constructed by pulling back the triple the puzzle strip ${\bf S}$ from the triple $({\bf S}, {\bf S}_-, {\bf S}_+)$ associated to $(x_{i_0}, v_{j_0})$ as above.

If $(x_i, v_j) \in \mathcal A_{(2)}$, or $(x_i, v_j) \in \mathcal A_{(1)}$ but its orbit under $G$ lands in an element of $\mathcal A_{(2)}$, then $x$ and $y$ are separated by a pair that is attached to a component of an attracting basin. We obtain a separation between $x, y$ by half-strips that satisfy Definition~\ref{Def:TBS} \eqref{Def:TBS2} similarly to \textsc{Case 1}.

\medskip

Finally, let us show that we can choose the pre-breaking (half-)strips to be stable under small perturbations of $f$. We illustrate the procedure for strips; the argument for half-strips is similar.

If the pre-breaking strip $\tilde S$ is not stable under small perturbations, then there is a critical point $c \in \B_f$ whose orbit lands in $\partial S \cap \partial \B_f$ or $\partial S_\pm \cap \partial \B_f$ for the torrent-breaking triple $(S, S_-, S_+)$ associated to $\tilde S$. Let us interpret the corresponding conformal isomorphisms $f^{n_\pm} \colon S_\pm \to S$, which can be viewed as an iterated function system. We can assume that the non-escaping set $\mathcal K$ of this iterated function system contains no Fatou components (because otherwise we can do a separation by puzzle strips instead). These conformal isomorphisms give rise to a symbolic dynamical system on $\mathcal K$ with the alphabet $\{0,1\}$ corresponding to the strips $\{S_-, S_+\}$ respectively.  Since on $\partial \B_f$ this iterative function system is hyperbolic, every infinite code corresponds to a unique point in $\mathcal K$. We focus on periodic symbolic sequences; they correspond to repelling periodic points of $f$. Choose a pair of periodic points in $S \cap \partial \B_f$ that are not in the orbit of any critical point in $\partial \B_f$ (of which there are only finitely many). The rays landing at those points will give a puzzle strip $S' \subset S$ stable under small perturbations of $f$. Lifting $S'$ under the corresponding inverse branches $f^{-n_\pm} \colon S \to S_\pm$, will give a stable pair $S_-', S_+'$ of puzzle strips. Together, $(S', S'_-, S_+')$ is the required stable torrent breaking triple. 
\end{proof}

%%%%%%%%%%%%%%%%%%%%%%%%%%%%%%%%%
\subsubsection{Proof of Theorem~\ref{thm:Yocc:bUpsilon}}
%%%%%%%%%%%%%%%%%%%%%%%%%%%%%%%%%

In this subsection, we prove the main result of this section. In preparation, we start by specializing the concept of a torrent through a block to the concept of a torrent through a puzzle piece.

\begin{definition}[Torrent through a puzzle piece]
\label{Def:TorrentPuzzle}
Let $\mathfrak{\B'} \in \{\B_f, \tB_f\}$, and let $Y \subset \bY^n_f$ be an untruncated puzzle piece intersecting $\B'$. A \emph{torrent through $Y$ relative $\B'$} is a lamination $\Tt$ in $(\C \sm \B') \cup Y$ such that:
\begin{itemize}
\item
each leaf of $\Tt$ connects two different connected components of $(\C \sm \B') \sm Y$;
\item
if $\B'=\tB_f$, then every leaf of the torrent should start and end either at the block containing $Y$ or at one of the adjacent blocks.
\end{itemize}
Finally, if additionally each leaf of $\Tt$ intersects $Y(\B')$, we call $\Tt$ \emph{submerging}.
\end{definition}
(See Figure~\ref{Fig:PS} for a schematic example of a torrent (shown in orange and red-orange) through a puzzle piece (shown in green).)

\begin{remark}
In the constructions below, torrents through puzzle pieces will be constructed as restrictions of torrents through blocks (Definition~\ref{Def:TorrentBlock}). This will force the leaves of torrents through a puzzle piece to start and end combinatorially close to the puzzle piece. This excludes the possible appearance of wide waves (that are usually treated using wave sub-loops as in \S\ref{s:Waves}).
\end{remark}

The following statement shows that we can effectively restrict torrents through blocks (constructed earlier for all maps in $\L_\bUpsilon$) to submerging torrents through puzzle pieces, unless there are wide waves. To state it, let us denote by $(f|_{\B_f}, \bS_f)^\comb$ the combinatorial position of the critical values in the marked set $\bS_f$ within the extended puzzle partition of the bush $\B_f$. In particular, if $f$ is a Yoccoz map, then by Theorem~\ref{Thm:RigidityBushesYoccoz}, there exists a finite depth ${\bf m}$ of the subordinate puzzle refinement $\bX^{\bf m}_f$ of $\bY^{\bf m}_f$ so that the closure of each puzzle piece contains at most one point from $\bS_f\cup V^1$.

\begin{proposition}[Torrents through blocks produce torrents or waves rel the bush]
\label{Cor:Snakes}
Let $f \in \L_{\bUpsilon}$ be Yoccoz and $\Tt_0$ be a torrent rel $\tB_f$ through a block $\mathcal B = \B_{i,E}$ of width $\W(\Tt_0) \gg_{\bUpsilon} 1$. Then there exist $m = m(\bUpsilon, (f|_{\B_f}, \bS_f)^\comb) \ge 1$ and $\delta = \delta(\bUpsilon) \in (0,1)$ so that:
\begin{itemize}
    \item 
    either there exist a combinatorial interval $I \subset \Cpartial \B_f$ of level $m$ and a wave $\Vv$ over $I$ with
\[
\W(\Vv) \ge \delta \W(\Tt_0),
\] 
\item 
or there exists a torrent pre-breaking strip or half-strip $H$ at depth $m$ (in the sense of Definition~\ref{Def:TBS}) intersecting the bush $\B_f$ in the complement of $\bS_f$ and a submerging torrent $\Tt$ through $H$ rel $\B_f$ with 
\[
\W(\Tt) \ge \delta \W(\Tt_0).
\]   
\end{itemize}
\end{proposition}

\begin{proof}
By construction of blocks (Lemma~\ref{Lem:UniformlyBdd}), each chain of puzzle pieces from $\bY^1_f$ intersecting $\mathcal B$ is of length at least $\bp$. There are at most $b = b(\bUpsilon)$ chains intersecting $\mathcal B$. Hence, by restriction, there exists a chain $\mathcal C$ of $\bp+2$ puzzle pieces $Y_0, \ldots, Y_{\bp+1}$ in $\bY^1_f$ and a torrent $\Tt_1$ rel $\tB_f$ so that
\begin{itemize}
    \item 
    $\Tt_0$ overflows $\Tt_1$;
    \item 
    each leaf in $\Tt_1$ connects $\Cpartial\left(Y_0 (\tB_f)\right)$ and $\Cpartial\left(Y_{\bp+2}(\tB_f)\right)$;
    \item 
    the interior of each leaf in $\Tt_1$ is disjoint from $(Y_0 \cup Y_{\bp+2})(\tB_f)$ and intersects every $Y_j(\tB_f)$, $j \in \{1, \ldots, \bp\}$, in order;
    \item 
    the width of $\Tt'$ satisfies
    \[
    \W(\Tt_1) \ge \frac{1}{b} (1-\delta)\W(\Tt_0) \ge \delta_1 \cdot \W(\Tt_0), \qquad \text{where} \qquad \delta_1 = \delta_1(\bUpsilon) \in (0,1).
    \]
\end{itemize}
Here, to guarantee the second-to-last item above, we argue as follows. If $\Tt_0$ overflows a wave of width at least $\delta \W(\Tt_0)$ over a connected component $\Cpartial Y_j(\tB_f)$ for some $j \in \{1, \ldots, \bp\}$, then we are in the first alternative, and we are done. Hence, at least $(1-\delta)\W(\Tt_0)$ submerges into the union of $Y_j(\tB_f)$. The constant $\delta_1$ is chosen to ensure the last inequality (depending on $\bUpsilon$).   

By the Combinatorial Torrent Resistance property (see Condition~\eqref{It:CTR} in Definition~\ref{Def:MUpsilon}), there exists a puzzle piece $Y_\ell$, $\ell \in \{0, \ldots \bp\}$, with either the Mixing or the Landing of critical points Alternative. Let $\Tt_{1|\ell}$ be the restriction of $\Tt_1$ to $Y_\ell$. Put $d +1 := \deg(f|Y_\ell) \ge 1$; this degree is bounded above depending only on $\bUpsilon$. Hence, the image puzzle piece $Y_\ell':=f(Y_\ell) \in \bY^0_f$ contains in its interior at most $d$ critical values of $f|Y_\ell$. Note that $Y_\ell'$ can contain infinitely many critical values of $f$ coming from some other branches of $f$. 

Let us analyze the two alternatives:

\medskip
(a) Suppose $Y_\ell$ satisfies the Mixing Alternative. This means that there is a pair of points $a_\ell, c_\ell \in \tV^1 \cap \partial Y_\ell$ along $\mathcal C$ so that $f(a_\ell) =: a_\ell' \neq f(c_\ell) := c'_\ell$. 

This means that there exists a depth $m = m(\bUpsilon)$ and a puzzle strip $H' \subset Y'_\ell$ of depth $m$ that contains none of the critical values of $f|Y_\ell$ and that separates $a_\ell'$ and $c_\ell'$ along the bush $\B_f$. Let $H$ be the lift of $H'$ under the branch $f \colon Y_\ell \to Y_\ell'$ that separates $a_\ell$ and $b_\ell$ along the ivy $\tB_f$. Define $\Ff$ to be the restriction of $\Tt_{1|\ell}$ to the puzzle strip $H$, and let $\Ff'$ be the pushforward of $\Ff$ under $f$. By monotonicity, $\W(\Ff') \ge \W(\Tt_{1|\ell})\ge \W(\Tt_{1})$, and by construction, $\Ff'$ is either a torrent rel $\B_f$ submerging into a puzzle strip of depth $m$, or a union of $n = n(\bUpsilon)$ waves over the connected components of $\Cpartial \left(H(\B_f)\right)$. 
In the first case, $\Ff'$ is the required torrent $\Tt$. In the second case, at least one of the waves, call it $\Vv$, has width at least $1/n \cdot \W(\Ff')$. These two cases provide the required conclusion of the proposition in alternative (a) (with $\delta$ depending on $\delta_1$ and $n$). 

\medskip
(b) Suppose $Y_\ell$ satisfies the Landing of critical points Alternative. The argument is somewhat similar to the case (a) above. Indeed, in $Y'_\ell$ we can find a collection of at most $s' = s'(\bUpsilon)$ puzzle strips $H_1', \ldots, H_s' \subset Y'_\ell$ that separate all the points in $(V^1 \cup \bS_f) \cap \ovl{Y_\ell'}$, where $\bS_f$ is the marked set of critical values of cardinality $\#\bS$ from the Landing of critical points condition. These puzzle strips can be chosen to have depth $m = m(\bUpsilon, (f|\B_f, \bS_f)^\comb)$ (in particular, $m$ will depend on how combinatorially close the marked critical values from $\bS_f$ are to the special points $V^1 \cap \partial Y_\ell'$ on the boundary of the puzzle piece $Y_\ell$). Lifting this collection of puzzle strips under the branch $f \colon Y_\ell \to Y_\ell'$ we obtain a collection of puzzle strips $H_1, \ldots, H_s$, where $s = s(s', d) = s(\bUpsilon)$. The torrent $\Tt_1$ intersects each of these puzzle strips. Hence, there is a sub-torrent $\Tt_2 \subset \Tt_1$ and a puzzle strip $H_j$ so that $\Tt_2$ intersects $H_j$ and has width
\[
\W(\Tt_2) \ge \frac{1}{s} \W(\Tt_1).
\]
Defining $\Ff$ to be the restriction of $\Tt_2$ to $H_j$, and $\Ff'$ to be the pushforward of $\Ff$, we conclude exactly as in case (a) above.  

In the presence of attracting Fatou components in $Y_\ell$, we use puzzle half-strips instead of puzzle strips.  
\end{proof}

%%%%%%

We are now ready to prove the main result of this subsection.

\begin{proof}[Proof of Theorem~\ref{thm:Yocc:bUpsilon}]

Our goal is to show that we can find parameters $\K'= \K'(f) = (\nn, \nK, \beps)$ such that every torrent $\Tt_0$ through a block of the ivy that is sufficiently wide $\W(\Tt_0) \ge \nK$ can be broken into a wave, i.e., there exists a wave $\Vv$ rel $\B_f$ over a combinatorial interval of level $\le \nn$ with width $\W(\Vv) \ge \beps \W(\Tt_0)$.

First we choose $\nK$ large enough so that Proposition~\ref{Cor:Snakes} applies. If the proposition, in its stated alternatives, gives a wave $\Vv$ (with parameters $\delta$ and $m$), then the conclusion of Theorem~\ref{thm:Yocc:bUpsilon} holds with $\nn = m$ and $\beps = \delta$. We are left with analyzing the second alternative in Proposition~\ref{Cor:Snakes}: let $\Tt$ be the torrent rel $\B_f$ through a puzzle strip or a puzzle half-strip $S'$ of depth $\le \nn$ with $\W(\Tt) \ge \delta \W(\Tt_0)$.

Since $f$ is a Yoccoz map, Theorem~\ref{Thm:TBSExists} gives a torrent-breaking system by puzzle strips and Fatou components at some depth $\nn$. Let us go over the cases in Definition~\ref{Def:TBS}.

\begin{figure}[t]
\includegraphics[width=0.8\textwidth]{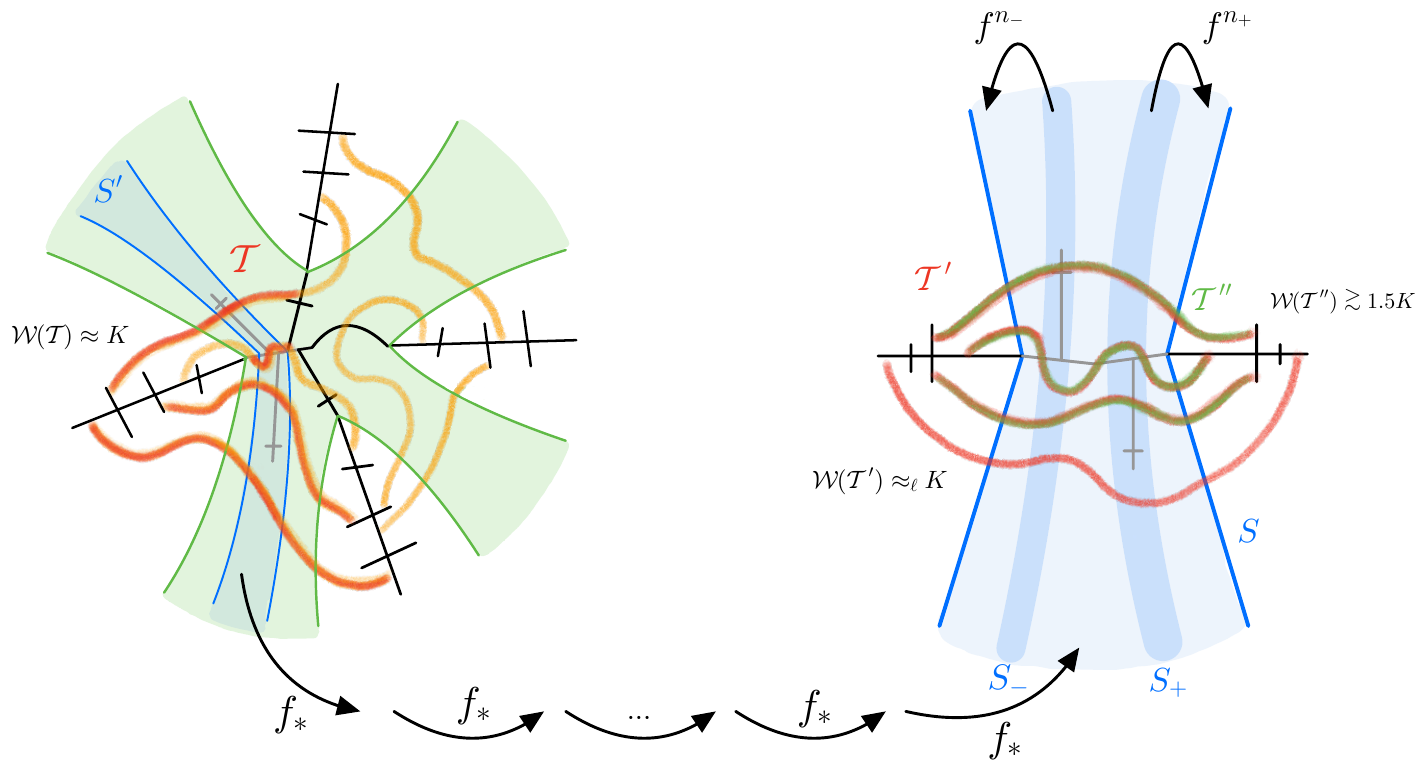}
\caption{The torrent amplification mechanism through puzzle strips.}
\label{Fig:PS}
\end{figure}

(1) Suppose $S'$ is a puzzle strip; by Proposition~\ref{Cor:Snakes}, it is torrent pre-breaking. This means that there exists a torrent breaking triple $(S, S_-, S_+)$ (in the sense of Definition~\ref{Def:TBTriple}) of depth at most $\nn$ and a univalent map $f^\ell \colon S' \to S$. Note that the depth of the strip $S$ is at most $\nn$. Let us denote $(A,A_-, A_+)$ the intersection of the components in the triple $(S, S_-, S_+)$ with $\B_f$. By the definition of a torrent breaking triple, there exist iterates $n_\pm$ so that $f^{n_\pm} \colon S_\pm \to S$ are conformal isomorphisms (see Figure~\ref{Fig:PS}). 

Let $\Tt'$ be the pushforward under $f^\ell$ of the torrent $\Tt$. In this way, $\Tt'$ is a torrent through the puzzle strip $S$. Fix $\delta' \in (0,1/8)$; the exact bound will be clear below. If at least $2\delta'$-proportion of the curves in $\Tt'$ do not intersect either $A_-$, or $A_+$, then they form waves over the combinatorial intervals $\Cpartial A_-$ and $\Cpartial A_+$. The latter two sets have two connected components, i.e., there are at most $4$ waves. Hence, at least one of them has width $\ge \delta' \cdot \W(\Tt)$ and is a wave over a connected component of $\Cpartial A_-$. Call this wave $\Vv'$ and the connected component $J'$. Then the pushforward $\Vv$ of $\Vv'$ under $f^{n_-}$ is the required wave over the combinatorial interval $f^{n_-}(J') \subset \Cpartial A$ of level at most $\nn$. We conclude with $\beps = \delta \cdot \delta'$.

Otherwise, at least $(1-2\delta')$-proportion of curves in $\Tt'$ submerges in both $A_-$ and $A_+$; let us denote this new family by $\Tt''$. If $\Tt''_*$, $* \in \{+, -\}$ are the restriction of the torrent $\Tt''$ to the corresponding puzzle strips $S_\pm$, then $\Tt''$ overflows both torrents $\Tt''_-$ and $\Tt''_+$, and thus by \eqref{Eq:Factor}, at least one of those torrents, say, $\Tt''_-$ is of width 
\[
\W(\Tt'') \ge 2 \cdot (1 - 2\delta')  \cdot W(\Tt') \ge 1.5\cdot \W(\Tt'). 
\]     

The pushforward of $\Tt''$ under $f^{n_-}$ yields a new torrent $\Tt''_-$ through the puzzle strip $S$ satisfying $\W(\Tt''_-) \ge 1.5 \W(\Tt')$. 

We can now repeat the amplification explained above with $\Tt''_-$ instead of $\Tt'$ to produce the next torrent through $S$ rel $\B_f$ of width $1.5\cdot \W(\Tt''_-) \ge 1.5^2 \cdot \W(\Tt')$. Proceeding this way, we construct a sequence $(\Tt[i])_{i \ge 0}$ of torrents through $S$ rel $\B_f$ such that 
\[
\W(\Tt[i]) \ge 1.5^i \cdot \W(\Tt').
\]
This sequence cannot be unbounded because of some non-uniform bounds on the level $\nn$ of the bush $\B_f$. Hence, after some number of steps, we will produce a wave, as required.

(2) The case when $S'$ is a puzzle half-strip is similar.
\end{proof}

%%%%%%%%%%%%%%%%%%%%%%%%%%%%%%%%%%%%%%%%%%%%%%%%%
%%%%%%%%%%%%%%%%%%%%%%%%%%%%%%%%%%%%%%%%%%%%%%%%%
\subsection{Bound propagation for Yoccoz maps}
\label{SSec:BoundPropagation}
%%%%%%%%%%%%%%%%%%%%%%%%%%%%%%%%%%%%%%%%%%%%%%%%%
%%%%%%%%%%%%%%%%%%%%%%%%%%%%%%%%%%%%%%%%%%%%%%%%%

In this subsection, we establish the following bound propagation result for Yoccoz maps in $\L_\bUpsilon$.

\begin{theorem}[Yoccoz maps in $\L_\bUpsilonPlus$ have a posteriori bound propagation]
\label{thm:Yocc:propagation}
For every Yoccoz map $f \in \L_\bUpsilon$ there exists a set of parameters $\K = \K(f^\comb)$ such that $f$ has the a posteriori bound propagation mechanism controlled by parameters $\K$ in the sense of Definition~\ref{Def:Propagation}. In particular, every such $f$ satisfies condition \ref{It:CutProtect} of Definition~\ref{Def:MUPlus} of torrent rigid maps.

Furthermore, if another Yoccoz map $g \in \L_\bUpsilon$ is sufficiently combinatorially close to $f$, then $g$ has the a posteriori bound propagation mechanism controlled by the same set of parameters $\K$.
\end{theorem}

The proof of this theorem will occupy the rest of the subsection. We start by constructing special protecting annuli around the cut points.

\begin{definition}[Protections around cut points] 
\label{Dfn:CutProtect}
We say that cut points $\VV^1$ (see \S\ref{SSec:Special}) admit  \emph{$(\nn, \delta)$-protection} if there is a system of annuli $\{A_x\}$ around each periodic point $x\in V^0$ such that:
\begin{itemize}
\item every $A_x$ surrounds level $\nn$ ``puzzle-like'' star around $x$ and is ``within'' level $\nn-1$ star around $x$, i.e., the intersection of $A_x$ with the bush is within level $\nn-1$ and $A_x$ has the correct homotopy type outside of the bush;
\item for every cut point $y \in \VV^1$ and every iterate $m$ such that $f^m(y)=x \in V^0$, the pullback $A_y$ of $A_x$ along the orbit $y \mapsto f(y) \mapsto \ldots \mapsto f^m(y)=x$ is a covering map with the only possible critical point at $y$;
\item
the modulus of $A_y$ satisfies
\[\modulus(A_y)= \frac{\modulus(A_x)}{\deg(y\mapsto x)}\ge \delta.\] 
\end{itemize} 

For each such $A_x$, we define the disk $D_x$ to be the smallest topological disk that contains $A_x$.
\end{definition}

The following lemma says that such a structure exists.

\begin{lemma}[Protecting  annuli around $\ovl V^0 \cup \VV^1$]
\label{Lem:ProtAnnuli}
    Every Yoccoz map $f \in \L_{\bUpsilon}$ admits $(\nn, \delta)$-protection via annuli $A_i$ and the corresponding disks $D_i$ around the points in $\ovl V^0 \cup \VV^1$ in the sense of Definition~\ref{Dfn:CutProtect}. 

    Furthermore, these protecting annuli can be pulled back to arbitrary depth around points in $\VV^1$.
\end{lemma}

\begin{proof}
Let $\ovl V^0$ be the set of repelling periodic orbits in the set $V^0$ of landing points of $\Rr$, and let $\nn$ be the smallest level such that $f$ is a conformal homeomorphism up to level $t$ around every repelling periodic point in $\ovl V^0$. It follows that $\nn$ depends only on $f^\comb$. For each point $p_i \in \ovl V^0$ we construct a {protecting} annulus $A_i$ as follows. Let $\mathcal J_i$ be the union of all combinatorial intervals of level $\nn$ in $\Cpartial \B_f$ that have $p_i$ as an endpoint. For each interval $J$ in this union, let $J'$ be the interval adjacent to $ J$ of level $\nn$ that is not in $\mathcal J_i$, and let $\mathcal J_i'$ be the union of all such $J'$s. Define $A_i \subset \C$ to be the largest annulus that separate $\mathcal J_i$ from $\Cpartial \B_f \sm \big(\mathcal J_i \cup \mathcal J_i'\big)$. By Theorem~\ref{Thm:BoundsLevelN}, there exists $\eps = \eps(t, \bUpsilon)$ such that
\[
\modulus (A_i) \ge \eps \quad \forall p_i \in \ovl{V}^0.
\]  
(in this construction, $\eps$ is of the order $1/K$, where $K$ is the bound from Theorem~\ref{Thm:BoundsLevelN}). 

For any $k > \nn$ and for every cut point $q_i \in \VV^1$ (see \S \ref{SSec:Special}) we can construct a protecting annulus $\hat A_i$ with the following properties:
\begin{enumerate}
\item
\label{it:7.2:1}
if $\hat{\mathcal J}_i$ is the union of all combinatorial intervals level $k$ along $\Cpartial \tB_f$ that have $q_i$ as their common boundary point, and $\hat{\mathcal J'}_i$ is the union of intervals of level $k$ that are adjacent to the intervals $\hat{\mathcal J'}$ but not contained in it, then $A_i'$ separates $\hat{\mathcal J}_i$ from $\Cpartial \B_f \sm \big(\hat{\mathcal J}_i, \hat{\mathcal J}_i'\big)$; 
\item
\label{it:7.2:2}
\begin{equation}
\label{Eq:ModProtAnnulus}
\modulus (\hat A_i) \ge \hat \eps = \hat \eps(t,\bUpsilon) \quad \forall q_i \in \VV^1,
\end{equation}
where $\hat \eps$ depends only on $\bUpsilon$ and $t$ (in particular, it does not depend on $k$).
\end{enumerate}
Indeed, let $p_i := f^k(q_i) \in \ovl V^0$, and let $A_i$ be the protecting annulus around $p_i$. We can pull back the annulus $A_i$ along the inverse branch of $f^{-k}$ that sends $p_i$ to $q_i$. By construction, this pullback is univalent for $k-1$ iterations, and thus $\modulus\big(f^{-(k-1)}(A_i)\big) = \modulus (A_i) \ge \eps = \eps(t, \bUpsilon)$. For the last pullback, which might not be a univalent pullback, we `lose' a bit of modulus. However, since we do only one pullback and it is in the bush, the loss depends only on $\bUpsilon$ and the combinatorics of $f$. And hence property \eqref{it:7.2:2} follows. Property \eqref{it:7.2:1} follows by construction.

For the discussion below, it will be useful to denote the disk bounded by the outer boundary of $\modulus\big(f^{-(k-1)}(A_i)\big)$ as $D_i'$, and the disk bounded by the outer boundary of $A_i$ as $D_i$, and the disk bounded by the outer boundary of $\hat A_i$ as $\hat D_i$. 

\end{proof}

Note that, in the same way, we can also construct protecting annuli at all levels with uniform bounds on their moduli around every point in $\tV^1 = f^{-1}(V^0) = f^{-1}(\ovl V^0)$ (see \S\ref {SSec:Special} for the notation).

The construction of special protecting annuli can be upgraded to the construction of special protecting waves over intervals adjacent to $\VV^0$ of all levels $\ge 0$.

\begin{definition}[Special protecting waves]
\label{Def:SpecialWaves}
Let $q_i \in \VV^1$ be one of the cut points, and for every $k$, let $\hat{\mathcal J_i}$ be the union of combinatorial intervals of level $k$ in $\Cpartial \tB_f$ adjacent to $q_i$. For an interval $J$ in $\hat{\mathcal J_i}$, we say that a wave $\hat \Vv_i$ over $J$ in $\C \sm \tB_f$ is a \emph{special protecting wave (over $J$)} if 
\begin{itemize}
\item
$\Vv_i$ connects the two adjacent to $J$ intervals $J_-, J_+ \subset \Cpartial \tB_f$ of level $k$;
\item
$\hat \Vv_i \subset \hat D_i$, where $\hat D_i$ is the outer disk of the protecting annulus $\hat A_i$ given by Lemma~\ref{Lem:ProtAnnuli} for the level $k$.
\end{itemize}    
\end{definition}

\begin{lemma}[Special protecting waves with bounds]
\label{Lem:SpecWaves}
There exists $\hat \delta = \hat \delta(\bUpsilonPlus) > 0$ (that depends only on $\bUpsilonPlus$) such that the special protecting waves in Definition~\ref{Def:SpecialWaves} near the cut points satisfy
\begin{equation}
\label{Eq:ModProtWaveSpecial}
\modulus(\hat \Vv_i) \ge \hat \delta = \hat \delta(\bUpsilonPlus) \quad \forall q_i \in \VV^1, \quad \text{for all levels }k.
\end{equation}

Furthermore, one can construct special protecting waves with uniform bounds for the combinatorial intervals around $\tV^1 = f^{-1}(V^0) = f^{-1}(\ovl V^0) \subset \partial \tB_f$.  
\end{lemma}

\begin{proof}
Indeed, by the construction in Lemma~\ref{Lem:ProtAnnuli}, the iterate $f^{k-\nn}$ sends the disk $\hat D_i$ over the disk $D_i$, and the degree of the map $f^{k-\nn} \colon \hat D_i \to D_i$ is bounded only in terms of $\bUpsilonPlus$ (in fact, it depends only on the largest degree of the critical points in $\B_f$, which is controlled by $\bUpsilon$ (without ``+''). Moreover, the map $f^{k-\nn-1} \colon f(\hat D_i) = D_i' \to D_i$ is univalent.

Hence, we can send the special protecting wave $\hat\Vv_i$ to a wave $f^{k-\nn}(\hat\Vv_i)$ in $\C \sm \B_f$ over a combinatorial interval $f^{k-\nn}(J)$ of level $t$. Since $\nn$ is fixed (by Lemma~\ref{Lem:ProtAnnuli}), the width $\W(f^{k-\nn}(\hat \Vv_i))$ is bounded above by some $K = K(\bUpsilonPlus)$ (Theorem~\ref{Thm:BoundsLevelN}). And therefore, 
\[
\modulus\big(f^{k-\nn}(\hat \Vv_i)\big) \ge \delta = \delta(\bUpsilonPlus).
\]
Since the degree of $f^{\nn-s} \colon \hat D_i \to D_i$ is bounded only in terms of $\bUpsilonPlus$, we conclude~\eqref{Eq:ModProtWaveSpecial} for some $\hat \delta$ (maybe smaller than $\delta$).
\end{proof}
    
The special protecting waves give the required control for the a posteriori bound propagation, thus giving the proof of Theorem~\ref{thm:Yocc:propagation}.

\begin{proof}[Proof of Theorem~\ref{thm:Yocc:propagation}]
If $\Vv$ is a wave over some combinatorial interval $I \subset \Cpartial \B_f$ of level $n$ in $\C \sm \B_f$, and $\Vv$ is also a wave in $\C \sm \tB_f$, then $\Vv$ can be pulled back by a map $f^c \colon \Cpartial \tB_f \to \Cpartial \B_f$ to a wave $\Vv'$ over a preimage interval $I'$ in $(f^c)^{-1}(I)$ of level $n+1$. We have that $\modulus(\Vv') = \modulus(\Vv)$; we call it a \emph{monotonic pullback}. The wave $\Vv'$ may admit a further monotonic pullback, etc.

Now let $I \subset \Cpartial \B_f$ be a combinatorial interval of an arbitrary level $n \ge 0$, and let $I_-, I_+ \Cpartial \B_f$ be the pair of intervals adjacent to $ I$ of level $n$. We say that a wave $\Vv$ over $I$ in $\C \sm \B_f$ is a \emph{protecting wave (over $I$)} if $\Vv$ connects $I_-$ and $I_+$.

We clam that there exists $\delta = \delta(\bUpsilon)>0$ so that for every such $I$ there is a protecting wave $\Vv \subset \C \sm \B_f$ over $I$ with
\begin{equation}
\label{Eq:ModProtWave}
\modulus(\Vv) \ge \delta = \delta(\bUpsilonPlus) \quad \forall \text{ combinatorial interval $I$ of level }n.
\end{equation}

Indeed, if the orbit $I, f^c(I), (f^c)^2(I), \ldots$ of the interval $I$ up to level $t$ does not intersect $\VV^1$, then \eqref{Eq:ModProtWave} follows from the monotonic pullback operation and uniform bounds on the width of the waves (and hence, of the protecting waves) on level $t$ (see Theorem~\ref{Thm:BoundsLevelN}). Otherwise, there exists the smallest iterate $k' \ge 0$ such that $J := (f^c)^{k'}(I)$ is a combinatorial interval of level $k:=n-k'$ such that one of its endpoints is some $q_i \in \VV^1$. Note that the orbit of any $I$ passes through a cut point at most once. For $J$, pick the special protecting wave $\hat \Vv_i$ over $J$ constructed in Lemma~\ref{Lem:SpecWaves}. We can now pull back $\hat \Vv_i$ along the orbit of $I$ under the covering map $f^c \colon \Cpartial \tB_f \to \Cpartial \B_f$ exactly $k'$ times to obtain a protecting wave over $I$; call this wave $\Vv$. Since all these pullbacks are monotone, we get
\[
\modulus(\Vv) = \modulus(\hat \Vv_i),
\]   
and hence \eqref{Eq:ModProtWave} follows from the corresponding estimate \eqref{Eq:ModProtWaveSpecial}.
\end{proof}

%%%%%%%%%%%%%%%%%%%%%%%%%%%%%%%%%%%%%%%%%%%%%%%%%%%%%%%%%%%
%%%%%%%%%%%%%%%%%%%%%%%%%%%%%%%%%%%%%%%%%%%%%%%%%%%%%%%%%%%
\section{Polynomial Approximation, Realization, and Rigidity Theorems}
\label{Sec:Approximation}
%%%%%%%%%%%%%%%%%%%%%%%%%%%%%%%%%%%%%%%%%%%%%%%%%%%%%%%%%%%
%%%%%%%%%%%%%%%%%%%%%%%%%%%%%%%%%%%%%%%%%%%%%%%%%%%%%%%%%%%

%%%%%%%%%%%%%%%%%%%%%%%%%%%%%%%%%%%%%%%%%%%%%%%%%%%%%

We say that a sequence $(f_n) \subset \L_{\bUpsilon}$ of Yoccoz maps is \emph{combinatorially exhausting} if for every truncation level $T \ge 0$ there exists $R = R(T) > 0$ such that for all $n, m \ge R$, it follows that $f_n$ and $f_m$ are combinatorially equivalent up to truncation level $T$ in the sense of Definition~\ref{Def:CombEquiv}.

\begin{MainTheorem}[Polynomial Approximation Theorem]
\label{thm:Approx}
Let $(f_n) \subset \L_{\bUpsilon}$ be a sequence of Yoccoz polynomials that is combinatorially exhausting. Then there exists a Yoccoz-type map $f \in \L_{\bUpsilon}$ such that 
\begin{enumerate}
\item
\label{It:1:Approx}
$f_n \to f$ as $n \to \infty$ locally uniformly on compacts in $\C$;
\item
\label{It:2:Approx}
for every $T \ge 0$ there exists $R = R(T)$ such that the map $f$ is combinatorially equivalent to $f_n$ up to truncation level $T$ for all $n \ge R$. 
\end{enumerate}
Furthermore, such $f$ is unique.
\end{MainTheorem}

This approximation result immediately yields the following corollary:

\begin{MainTheorem}[Realization, Yoccoz case] 
\label{thm:main:A}
 For every $\bUpsilon$, every transcendental Yoccoz-type combinatorics in $\L_{\bUpsilon}^\comb$ is realized. \qed
\end{MainTheorem}

\begin{proof}[Proof of Theorem~\ref{thm:Approx}]

By Theorem~\ref{Thm:TBSExists}, every Yoccoz polynomial $f_n$ is in some class $\L_{\bUpsilonPlus}$ of torrent-rigid maps. Since the maps $(f_n)$ are combinatorially exhausting, we can assume that all $f_n$'s are in the same class $\L_{\bUpsilonPlus}$ (i.e., they share the same $\bUpsilonPlus$).

By definition of combinatorial exhaustion, we know that for every $T$ there exists $R = R(T)$ such that for all $n > m \ge R$, the maps $f_n$ and $f_m$ are combinatorially equivalent up to truncation level $T$. By Main Theorem~\ref{thm:key}, there exists a $K$-quasiconformal map $h_n \colon \C \to \C$, where $K = K(\bUpsilonPlus)$, such the following diagram commutes:

\begin{equation}
\label{Eq:diagram7}
\begin{tikzcd}
\tB_{\le T, f_m} \arrow[r, "f_m"] \arrow[d, "h_{n}"'] & \B_{f_m} \arrow[d, "h_n"] \\
\tB_{\le T, f_n} \arrow[r, "f_n"'] & \B_{f_n}
\end{tikzcd}
\end{equation}

Since the family $(h_n)$ has uniformly bounded dilatation, after a normalization, we can extract a sub-sequential limit $h_\infty \colon \C \to \C$. With this limiting homeomorphism, we can define
\[
\tB_{\le T, \infty} := h_{\infty}\big(\tB_{\le T, f_m}\big), \quad \B_{\infty} := h_{\infty}\big(\B_{f_m}\big).
\]
These compact sets do not depend on $m$, and are the Hausdorff limits of, respectively, $\tB_{\le T, f_n}$ and $\B_{f_n}$ (with respect to $n$). Furthermore, for every $T' \ge T$, since the bushes and ivies of $f_m$ stabilize on compact sets by Main Theorem~\ref{thm:key}, we get
\begin{equation}
\label{Eq:Inclusion7}
\B_{\infty} \subset \tB_{\le T, \infty} \subset \tB_{\le T', \infty}.
\end{equation}

We may assume that $\tB_{f_n}$ is unbounded. Choose a sequence $T_1 \le T_2 \le ...$ of natural numbers, and for each $i$, consider the compact domain $U_i$ bounded by hyperbolic geodesics in each of the connected component $V$ of $\C \sm \tB_{f_n}$ connecting two points $\partial \tB_{\le T_i, f_n}$ within $V$. The sets $(U_{i,n})_{i=1}^\infty$ form a compact exhaustion of $\C$ for every $n$.

\begin{lemma}[Bounded sup norm]
\label{Lem:Norm7}
For every $i \in \N_{\ge 1}$ there exists $M_i > 0$ such that for every $n \in \N_{\ge 1}$ it holds that $\max_{z \in U_{i,n}} |f_n(z)| \le M_i$.
\end{lemma}

\begin{remark}
    \label{Rem:Norm7}
    The argument of this lemma will be applied in Proposition~\ref{Prop:Cpt}, where the same estimate will be used uniformly over the class.
\end{remark}

\begin{proof}[Proof of Lemma~\ref{Lem:Norm7}]
Indeed, by the discussion above, since the sequence $\big(\tB_{\le T_i, f_n}\big)_n$ (subsequentially) converges in the Hausdorff metric to $\tB_{\le T_i, \infty}$, there is a Hausdorff limit of $(U_{i,n})_n$ for every $i$. Call this limit $U_i$. By the Maximum modulus principle, $\max_{z \in U_{i,n}} |f_{n}(z)| \le \max_{z \in \partial U_{i,n}} |f_{n}(z)|$. Furthermore, since $\partial U_{i,n} \to \partial U_i$ in the Hausdorff sense, we obtain that  
\[
\max_{z \in \partial U_{i,n}} |f_{n}(z)| \le 2 \max_{z \in \partial U_{i}} |f_{n}(z)| \quad \forall n \gg 1.
\]

Let $\phi \colon \mathbb H \to \C \sm \B_{f_n}$ be a universal covering, where we equip $\C \sm \B_{f_n}$ with the hyperbolic metric. Consider the component $\gamma_{k,n}$ of the boundary $\partial U_{i,n}$ within the connected component $V_{k,n}$ of $\C \sm \tB_{i,f_n}$; by construction, $\gamma_{k,n}$ is a hyperbolic geodesic that converges in the Hausdorff metric to the corresponding boundary component $\gamma_k$ of $\partial U_i$. The number $k'$ of the components in $\C \sm \tB_{f_n}$ is bounded in terms of $\bUpsilon$. We know that $f_n \colon V_{k,n} \to \C \sm \B_{f_n}$ is the universal covering map, in particular, it is a local isometry in the hyperbolic metric. Hence, $f_n$ sends $\gamma_k$ to a curve that can be lifted by $\phi$ to a geodesic $\hat \gamma_{k,n} \subset \H$. Normalize all such lifts so that they pass through the same point for all $n$. Since the sets $\B_{f_n}$ converge to $\B_{\infty}$ in the Hausdorff metric, we obtain that the sequence of geodesics $(\hat \gamma_{k,n})_n$ converges in the Hausdorff metric to a geodesic $\hat \gamma_{k}$. It follows that
\[
\max_{z \in \partial U_{i}} |f_{n}(z)| \le 2 \cdot \max \limits_{k \in \{1, \ldots, k'\},\, w \in \phi(\hat \gamma_k)} |w| \quad \forall n \gg 1. 
\]   
(Here, in the same way as above, ``$n \gg 1$'' means that is estimate holds for all $n \ge N_i = N(U_i)$.) And thus the claim of the lemma follows with 
\[
M_i = \max\big\{4 \cdot \max \limits_{k \in \{1, \ldots, k'\},\, w \in \phi(\hat \gamma_k)} |w|, \max_{n \in \{1, \ldots, N_i\}, \, z \in \partial U_{i, n}}|f_{n}(z)|\big\}.
\]
\end{proof}

By Lemma~\ref{Lem:Norm7}, the sequence $(f_n \colon \C \selfmap)$ converges uniformly on compact subsets of $\C$ to an entire function $f_\infty = f \colon \C \selfmap$; this establishes~\eqref{It:1:Approx}. This limiting map is univalent in each component of the complement $U_i \sm \tB_{\le T_i, \infty}$. By \eqref{Eq:diagram7}, $f$ maps each $\tB_{\le T_i, \infty}$ to $\B_{\infty}$. We conclude that 
\[
\B_{\infty} = \B_f, \quad \text{ and }\quad \tB_{\le T_i, \infty} = \tB_{\le T_i, f},  
\]
and furthermore, the following diagram commutes for every $i$:
\[
\begin{tikzcd}
\tB_{\le T_i, f_m} \arrow[r, "f_m"] \arrow[d, "h_{\infty}"'] & \B_{f_m} \arrow[d, "h_\infty"] \\
\tB_{\le T_i, f} \arrow[r, "f"'] & \B_{f}.
\end{tikzcd}
\]

Finally, passing the the limit with $i \to \infty$, by \eqref{Eq:Inclusion7} we get that $\tB_{f} = f^{-1}(\B_f)$ is the Hausdorff limit of $\tB_{\le T_i, f}$ and  $f(\tB_{f})= \B_f$. Hence $f \in \L_{\bUpsilonPlus}$ and it satisfies \eqref{It:2:Approx} by construction. The limiting map does not depend on the chosen subsequence by rigidity Theorem~\ref{thm:main:C} below, and hence it is unique.
\end{proof}

%%%%%%%%%%%%%%%%%%%%%%%%%%%%%%%%%%%%%%%%%%%%%%%%%%%%%%%%%%%%%%%
\subsection{Rigidity of Yoccoz maps in $\L_\bUpsilon$}
%%%%%%%%%%%%%%%%%%%%%%%%%%%%%%%%%%%%%%%%%%%%%%%%%%%%%%%%%%%%%%%

\begin{MainTheorem}[Rigidity, Yoccoz-case]
\label{thm:main:C}
For every $\bUpsilon$, any two combinatorially equivalent transcendental maps of the Yoccoz type in $\L_{\bUpsilon}$ are conformally conjugate.
\end{MainTheorem}
\begin{proof}
The proof is a well-known application of the theory of generalized renormalization via box-mappings \cite{CDKvS}, and the rigidity of escaping dynamics \cite{LasseActa} and follows the same strategy as in \cite{DS, DY}.
\end{proof}

%%%%%%%%%%%%%%%%%%%%%%%%%%%%%%%%%%%%%%%%%%%%%%%%%%%%%%%%%%%
%%%%%%%%%%%%%%%%%%%%%%%%%%%%%%%%%%%%%%%%%%%%%%%%%%%%%%%%%%%
\section{Thurston-type Realization and Rigidity Theorem}\
\label{Sec:Thurston}
%%%%%%%%%%%%%%%%%%%%%%%%%%%%%%%%%%%%%%%%%%%%%%%%%%%%%%%%%%%
%%%%%%%%%%%%%%%%%%%%%%%%%%%%%%%%%%%%%%%%%%%%%%%%%%%%%%%%%%%

Let $f\colon (\R^2,A)\selfmap$ be a topological branched covering. Such a branched covering is \emph{postcritically finite} if its postcritical set $P_f$ is finite, i.e., the orbits of all branched points are finite (we keep the same notation for the postcritical set as in the holomorphic setting). We assume that $A$ is a finite forward-invariant set containing $P_f$. As usual, we suppose that $f$ has no asymptotic values.

\begin{definition}[Levy obstruction]
An essential simple closed curve $\gamma \subset \R^2 \sm A$ is called a \emph{Levy obstruction} if there exists $n \ge 1$ and simple closed curve $\gamma' \subset f^{-n}(\gamma)$ such that
\begin{itemize}
\item
$\gamma$ and $\gamma'$ are homotopic in $\mathbb R^2 \sm A$, and
\item
$f^n|_{\gamma'}$ is a covering of $\gamma$ of degree $1$.
\end{itemize}
(A curve is \emph{essential} in $\R^2 \sm A$ if it is not null-homotopic in $\R^2 \sm A$.)
\end{definition}

A branched covering map $f\colon (\R^2,A)\selfmap$, defined up to homotopy relative to $A$, is \emph{Thurston equivalent} (sometimes also called \emph{combinatorially equivalent}) to a branched covering $g \colon (\R^2,B)\selfmap$ if there is a representative $\tilde f$ in the homotopy class of $f$ relative $A$ such that $\tilde f$ and $g$ are topologically conjugate. The Thurston equivalence is a slightly weaker notion than the combinatorial equivalence (Definition~\ref{Def:CombEquiv}); the latter has extra markings. Therefore, we will stick to the term `Thurston equivalence' to avoid confusion. 

\subsection{Line Complexes} 
\label{SSec:LC}

Let us recall the concept of a line complex following \cite[Chapter 7]{GO}. This is a purely function-theoretic (non-dynamical) concept encoding the natural (non-dynamical) parameter space. Below, we will apply this concept to maps with extra marked points. Namely, given a branched self-covering $f\colon (\R^2,A)\selfmap$, we view it non-dynamically as $f\colon \R^2\to (\R^2,A)$. We note that, up to isometry, extra markings would not change the line complex.

As before, we assume that $f$ has no asymptotic values. In particular, $f$ has a finite singular set $S(f)\subset A$. For such a map $f$, let $\gamma \subset S^2$ be an oriented simple closed curve passing through all points of $A \cup {\infty}$. Then $\R^2 \sm \gamma$ consists of two regions, $H_i$ (the interior) and $H_e$ (the exterior). We may regard $\gamma$ as a graph whose vertex set is $A \cup {\infty}$ and whose faces are $H_{i/e}$. Consider the graph $\Gamma$ dual to $\gamma$, which we view as embedded in $\R^2$. The vertex set of $\Gamma$ consists of two points $p_{i/e}$, where $p_i \in H_i$ is the internal vertex and $p_e \in H_e$ is the external vertex. The faces of $\Gamma$ correspond to the vertices of $\gamma$, and each edge of $\Gamma$ intersects exactly one edge of $\gamma$, and does so exactly once.

Let $\tilde \Gamma := f^{-1}(\Gamma) \subset \R^2$ be the full preimage of $\Gamma$. The graph $\tilde \Gamma$ is unbounded. Each connected component $\widetilde V$ of $\R^2 \sm \tilde \Gamma$ is mapped onto the corresponding component $V$ of $\R^2 \sm \Gamma$, and $f \colon \widetilde V \to V$ is a proper map of finite degree if $V$ contains a critical value, or of infinite degree if $V \subset \R^2$ is unbounded. In the latter case, $f \colon \widetilde V \to V$ is a universal covering. The graph $\tilde \Gamma$ is bipartite: each edge is mapped $1:1$ onto an edge connecting $p_i$ and $p_e$.

The \emph{(marked) line complex} of $f$ is the graph $\tilde \Gamma = f^{-1}(\Gamma)$ together with the labels of the singular values along the curve $\gamma$. Given a complex structure in the range of $f$ together with position and markings of singular values, there exists a unique transcendental entire map (up to pre-composition with an affine map) that realizes this line complex; see \cite{GO} and \cite{LasseAdam}. Equivalently, a marked line complex (up to natural equivalences on graphs) defines the natural parameter space of maps in the sense of Eremenko and Lyubich; see the discussion in \cite{LasseAdam}. If there exists at least one entire map with a line complex, this class is not empty. 

\begin{figure}[t]
\includegraphics[width=0.9\textwidth, ]{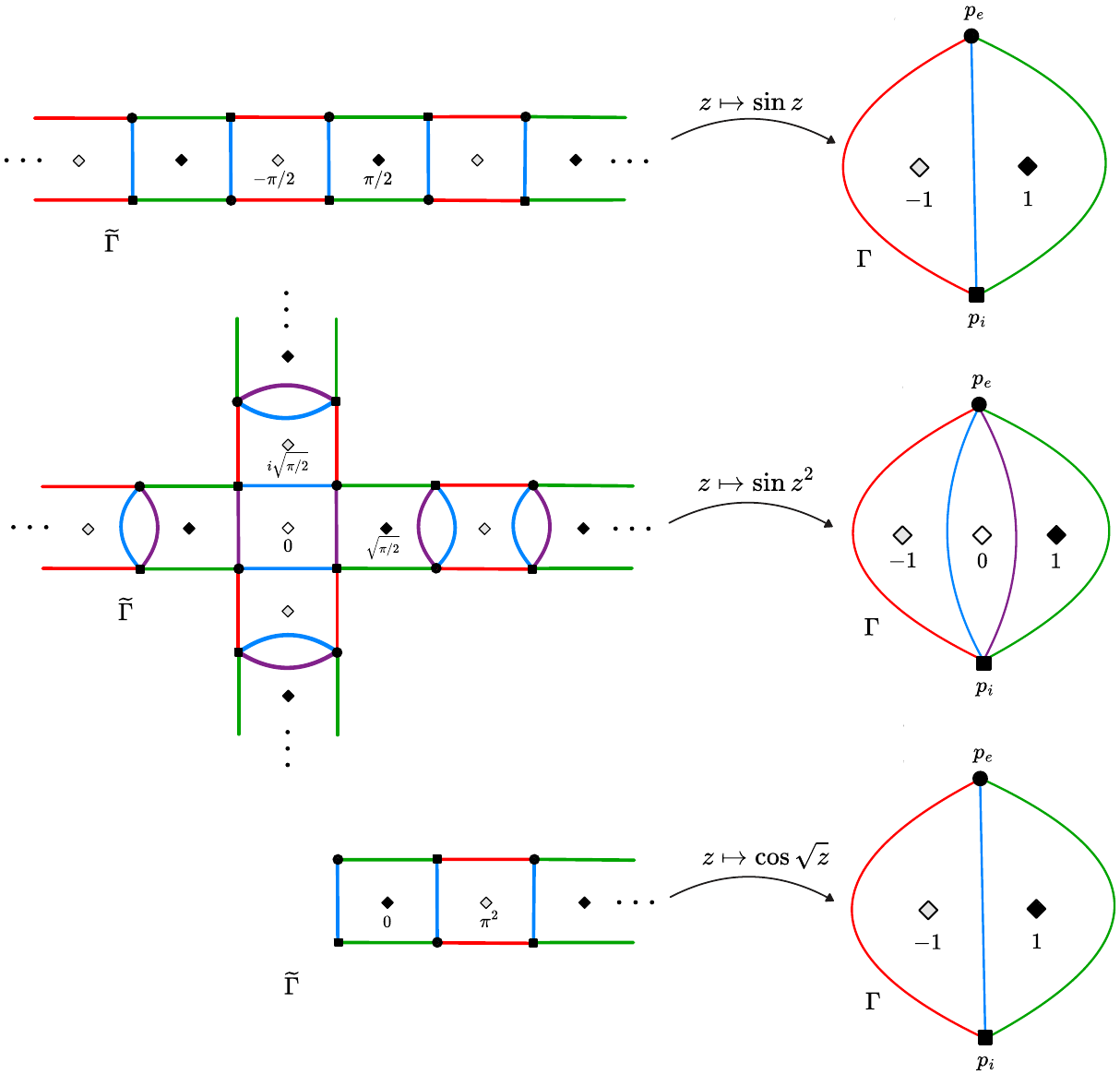}
\caption{Several examples of entire functions with $(M,s,N)$-controlled line complexes. From top to bottom: the $(2,2,0)$-controlled line complex for $z \mapsto \sin z$; the $(2,4,0)$-controlled complex for $z \mapsto \sin z^2$;  the $(2,1,0)$-controlled complex for $z \mapsto \cos \sqrt{z}$. On the left, the branched (critical) points are marked with diamond symbols.}
\label{Fig:LC}
\end{figure}

A \emph{skeleton} of the line complex $\tilde \Gamma$ is a tree $\tilde T \subset \C$ whose vertices correspond to the bounded faces of $\tilde \Gamma$, and two vertices of $\tilde T$ are connected by an edge if the corresponding faces of $\tilde \Gamma$ share an edge. We assume that $\tilde \Gamma$ passes through the branching points of $f$ by choosing its vertices in the faces to be the branching points.

\begin{definition}[$(M,s,N)$-controlled line complex]
\label{Def:MsNControl}
For a triple $(M,s,N)$ of  non-zero integers, a line complex $\tilde \Gamma$ is called \emph{$(M,s,N)$-controlled} if its skeleton $\tilde T$ satisfies the following properties:
\begin{enumerate}
\item
(\emph{Bounded criticality}) The degree of vertices in $\tilde T$ are uniformly bounded by $M$.
\item
(\emph{Ends of uniform width}) There exists at most $s$ infinite paths in $\tilde T$ such that every vertex in $\tilde T$ lies at combinatorial distance at most $N$ from one of those paths. 
\end{enumerate}
\end{definition}

This definition is a topological counterpart of the tameness condition \eqref{It:Tame} in Definition~\ref{Def:MUpsilon}. Thus, all maps in $\L_\bUpsilon$ have $(M,s,N)$-controlled line complexes. See Figure~\ref{Fig:LC} for examples of functions with a $(M,s,N)$-controlled line complexes.

%%%%%%%%%%%%%%%%%%%%%%%%%%%%%%
\subsection{Construction of periodic spider}
\label{SSec:PeriodicSpider}
%%%%%%%%%%%%%%%%%%%%%%%%%%%%%%

In order to control the mapping properties of branched covers, we will use the concept of \emph{spiders}. It was introduced in \cite{Spider} for finite-degree branched coverings with a fully ramified branched point (topological polynomials). 

For a branched covering $f \colon (\R^2, A) \selfmap$, a \emph{spider} is a homotopy class rel $A$ of $\#|A|$ disjoint unbounded rays (called \emph{spider legs}) landing at the points in $A$. Usually we will be working with a representative of this homotopy class, and thus will be referring to a spider $S$ as a collection of curves defined up to homotopy rel $A$.

Observe that the spiders can be lifted rel $A$. Indeed, if $\gamma \subset S$ is a spider leg that lands at a point $x \in A$. Choose $\tilde x \in f^{-1}(x) \cap A$, if it exists. The branch $f \colon \tilde x \mapsto x$ then defines the lift of the leg $\tilde \gamma$ landing at $\tilde x$; if $\tilde x$ is a critical point, there are several choices. The whole homotopy class of legs is then well defined by the lifting of homotopies theorem and the choices that we make at critical points.

We will say that two spiders are \emph{disjoint} if the interiors of their legs are disjoint.

\begin{definition}[Periodic spider]
A spider $S$ is \emph{genuinely periodic} if there exist $n \ge 1$ and a sequence of spiders $S_0 = S, S_1, \ldots, S_{n}$ so that:
\begin{itemize}
    \item $S_0=S_n$, up homotopy rel $A$;
    \item  $S_{k} \subset f^{-1}(S_{k-1})$, up to homotopy rel $A$ for every $k \in \{1, \ldots, n\}$
    \item for all $i \neq j$, the spiders $S_i$ and $S_j$ are disjoint up to homotopy rel $A$; i.e., they do not have essential intersections.
\end{itemize}
The minimal $n$ with the properties above is called the \emph{period} of $S$. Note that the last item implies that $S_k$ and $S_{k+1}$ are disjoint for each $k \in \{0, \ldots, n-1\}$.
\end{definition}

Given two spider legs $\gamma$ and $\mu$, we denote the intersection number of their interiors as $\IN(\gamma, \mu)$. For a pair of spiders $S, S_0$, we define their intersection number
\[
\IN(S, S_0) := \min_{\widehat{S}_0 \sim S_0} \,\max_{\gamma \in S, \widehat \gamma \in \widehat{S}_0} \IN(\gamma, \widehat \gamma),
\]
where the first maximum is taken over all spiders $\widehat S_0$ homotopic $S_0$ rel $A$.

\begin{theorem}[Periodic spider]
\label{Thm:Spider}
Every postsingularly finite branched covering $f \colon (\R^2, A) \selfmap$ either has a Levy cycle, or possesses a genuinely periodic spider.
\end{theorem}

\begin{proof}
This result is folklore, and we will go briefly through the proof.

Choose an arbitrary spider $S_0$ and let $\tilde S_1$ be a lift of $S_0$. Homotope $\tilde S_1$ rel $A$ in its \emph{minimal position} $S_1$, i.e., so that the intersection number $\IN(S_0, S_1)$ of $S_0$ and $S_1$ is minimal among all $\IN(S_0, \hat S_1)$, where $\hat S_1$ is homotopic to $\tilde S_1$ rel $A$. We will call $(S_0, S_1)$ a \emph{minimal lift}. Inductively, we define a sequence $(S_n, S_{n+1})$ of minimal lifts using the prescribed branches. Since before the homotopy every point of intersection $\tilde S_{n+1} \cap S_n$ was projected to a distinct point of intersection $S_{n} \cap S_{n-1}$, after the homotopy that brings $\tilde S_{n+1}$ to $S_{n+1}$ and brings the pair $S_n, \tilde S_{n+1}$ into a minimal position, the intersection number $\IN(S_{n}, S_{n+1})$ cannot increase. Therefore, the sequence $\left(\IN(S_n, S_{n+1})\right)_{n \ge 0}$ is non-increasing. 

The same argument holds if we consider minimal lifts $(S_n, S_{n+r})$ for any fixed $r \ge 1$. 

Hence, the intersection number eventually stabilizes, i.e., there exists $K \in \N$ such that 
\[
\IN(S_{n+m+1}, S_{n+m}) = K  \quad \forall m \in \N.
\]
Note that, for spider legs that land at critical points (i.e., when $f$ has attracting cycles), the intersection number \emph{strictly} decreases because a branch with a smaller intersection number can be selected. That is, at attracting cycles the legs ``unwind''. Thus, if there are attracting cycles, the intersection of other legs with the legs landing at these attracting cycles eventually disappears under successive lifts and bringing spiders into minimal position.

If $K = 0$, then we obtain the desired periodic spider. Let us show that when $K > 0$, we can construct a Levy cycle. For this, we will use the following ``envelope argument". 

\begin{lemma}
\label{Lem:LevyDisk}
    Suppose that there is an infinite sequence of Jordan disks $D_0, D_1, \ldots$ considered up to homotopy rel $A$ such that each $D_n$ contains at least two points from $A$ and $D_{n+1}$ is a preimage of $D_n$ with $\deg(f \colon D_{n+1} \to D_n)=1$. Then $f$ has a Levy cycle.
\end{lemma}
\begin{proof}
Because $f \colon D_{j+1} \to D_n$ is injective, the number of marked points $A \cap D_n$ eventually stabilizes. So we can assume it is constant to begin with (it must be less than $\#A$). Furthermore, as above, for every fixed $r \ge 1$, the intersection number $\IN(\partial D_n, \partial D_{n+r})$ is eventually constant. If this constant is zero, the boundaries of the disk give rise to the Levy cycle (which can be easily seen by passing to an iterate and using the freedom of choosing $r$). If the constant is not zero, then we can take the union $D_n \cup D_{n+j} =: D'_0$ and define a new sequence of disks $D'_0, D_1', \ldots$ by pulling back $D_0'$. It follows that $\deg(f: D_{n+1}' \to D_n') = 1$ and each disks $D_n'$ contain strictly more points from $A$ than $D_n$ (constant for every $n$). Such a process of ``globalization" can be carried out for only finitely many steps. After that, we obtain a Levy cycle as above. This finishes the proof of the lemma.
\end{proof}

If the eventual intersection number $K$ is $\ge 1$, then we can construct a periodic pair of legs $\gamma$ and $\eta$ with a persisting intersection. Let $x$ and $y$ be the endpoints of $\gamma$ and $\eta$, and $z$ be their intersection. Choose $z$ closest to $x$ along $\gamma$. Construct a curve $\alpha \subset \gamma \cup \eta$ connecting $x$ to $y$ through $z$. In this way, this curve is periodic rel $A$. If $x \ne y$, then $\alpha$ is an arc (called a \emph{Levy arc}), and its small thickening gives a topological disk $D_0$ whose pullback orbit satisfies Lemma~\ref{Lem:LevyDisk}, thus producing a Levy cycle. If $x = y$, then $\alpha$ is a loop that must surround at least one point from $A$. We then construct the required disk $D_0$, whose pullback orbit satisfies Lemma~\ref{Lem:LevyDisk}, as a small thickening of the filling of the region bounded by $\alpha$.
\end{proof}

\subsection{Recognizing Hubbard tree and ivy tree}\label{ss:HubbTree}

Suppose $f$ has no Levy cycles. Then by Theorem~\ref{Thm:Spider}, $f$ has a genuinely periodic spider $\hat S$. Let $\hat S_0 = \hat S$, $\hat S_1, \ldots, \hat S_{n-1}$ be the cycle of $\hat S_0$. Using the disjointness of the legs in this cycle, we can define the spider graph $S$ as the union $\hat S_0 \cup \hat S_1 \cup \ldots \cup \hat S_{n-1}$, with legs homotopic rel $A$ identified. In this way, $S$ is an invariant graph $S \subseteq f^{-1}(S)$ (which can be viewed as a ``spider web"). 

For each $k \ge 0$, consider the full preimage $f^{-k}(S)$. This preimage subdivides the plane into countably many pieces. Note that the dual graph of $f^{-k}(S)$ (passing through the landing of the legs of $f^{-k}(S)$) is locally finite. This graph contains $A$. Define
\[
T_k := \text{Tree}_{f^{-k}(S)}(A)
\]
to be the spanning tree (the connected hull) of $A$ in this dual graph. This is a finite tree for each $k \ge 0$. Each tree in the sequence $(T_k)$ contains the postcritical set $P_f\subset A$. By the invariance of the spider, we get two maps
\[
\text{the $f$-induced map } \quad f \colon T_{k+1} \to T_k, \quad \text{ and a monotone map }\quad \iota \colon T_{k+1} \to T_k.
\]
The first map $f\quad f \colon T_{k+1} \to T_k$ respects edges: it maps each edge to a finite simple path formed by concatenation of edges.

We claim that the sequence $T_k$ stabilizes to a finite tree $H$ (defined up to homotopy rel $A$) together with the induced selfmap $f \colon H \selfmap$. In other words, this stabilization recovers the correct branching structure in the Hubbard tree. The stabilization follows because the maximal number of critical points in $T_k$ is bounded in terms of the pair $ (S, f^{-1}(S))$.

Since $f \colon H \selfmap$ is a dynamics on a tree, we can homotope $H$ so that periodic critical cycles in $A$ attract and the map $f|_H$ is expanding elsewhere (on the set of points that do not escape to those attracting cycles). Indeed, if such a homotopy does not exist, then there is a periodic Levy arc between two points in $A$ of the Julia type, giving the Levy obstruction, which we have excluded above.

Now, we can recognize the internal rays (as they form immediate attracting basins of periodic attracting cycles). Internal rays naturally come with their angular data. We identify internal rays with the same angular data. This gives a Hubbard tree, still denoted $H$, in the sense of \cite{Po}. 

Note that we slightly adjusted the Hubbard tree notion by considering only the connected hull of $A$. The full invariant comes by considering $\tilde H := f^{-1}(H)$. This is an infinite tree containing $H \subset \tilde H$; we call $\tilde H$ the \emph{ivy tree}.

In parallel to the pair $(H, \tilde H)$ of dynamical objects, consider the skeleton $\tilde T$ for the marked line complex $\tilde \Gamma$ of $f$ (see \S\ref{SSec:LC}). We can assume the marking curve $\gamma$ does not pass through $A \sm S(f)$. The line complex is a function-theoretic (topological) object. The following lemma relates the properties of the ivy tree $\tilde H$ and the skeleton $\tilde T$ of the line complex $\tilde \Gamma$. 

\begin{lemma}
\label{Lem:QI}
    The Hubbard ivy $\tilde H$ is quasi-isometric to the skeleton $\tilde T$ of the line complex of $\tilde \Gamma$. 
\end{lemma}

\begin{proof}
To pass from the marked curve $\gamma$ to the Hubbard tree $H$ we need finitely many operations of the following types:
\begin{itemize}
    \item adding extra marked points to $E$ to account for the points in $A$ that are not critical values. 
    \item performing finitely many Dehn twists in $\R^2 \sm A$.
\end{itemize}
The latter action occurs every time we add preimages of the periodic spider $\hat S$ in order to obtain the invariant spider graph $S$.

Because the line complex $\tilde \Gamma$ is $(M,s,N)$-controlled, the critical (branching) points in $\tilde T$ (and hence in $\tilde H$) have uniformly bounded degrees. Thus, the finitely many actions of the mapping class elements combined with a lift of uniformly bounded degree lead to a quasi-isometry between the graphs $\tilde H$ and $\tilde T$
\end{proof}

\subsection{Realization Theorem} We are now ready to state and prove the following realization theorem:

\begin{MainTheorem}[Thurston Theorem in Class $\L_{\bUpsilon}$] 
\label{thm:main:B}
Let $f\colon (\R^2,A)\selfmap$, $P_f \subset A$ be a postcritically finite branched covering with an $(M,s,N)$-controlled line complex. Then $f$ is Thurston equivalent to a complex map  $\widehat f\colon (\C, \hat A)\selfmap$ if and only if $f$ has no Levy obstruction. Moreover, such a realization $\widehat f$ is unique up to an affine change of coordinates.
\end{MainTheorem}

\begin{proof} 

Assume $f$ has no Levy cycle. By Theorem~\ref{Thm:Spider} of \S\ref{SSec:PeriodicSpider}, $f$ has a genuine periodic spider $\hat S$. Using $\hat S$, we recognize a Hubbard tree $H$ of $f$, as explained in~\S\ref{ss:HubbTree}. Using $H$, we can construct $\bUpsilon$ and a complex realization $\hat f$ of $f$ so that $\hat f \in \L_\bUpsilon$. The details are as follows.

By Lemma~\ref{Lem:QI}, if $f$ has $(M,s,N)$-controlled line complex, then there exist $(M', s', N')$ so that the ivy tree $\tilde H$ is $(M',s',N')$-controlled. This implies, in particular, that we do not run into the type problem for $f$.

For the pair $(H, \tilde H)$, we can define a truncation $\tilde H_{\le T}$ of the ivy tree $\tilde H$ at distance $T$ from the Hubbard tree by considering the connected subtree of $\tilde H$ consisting of vertices at combinatorial distance at most $T$ from $H$. 

Consider a sequence of truncation distances $(T_n)$ with $T_n \to \infty$. The mapping $f \colon \tilde H_{\le T_n} \to H$ can be extended to a topological branched covering $f_n \colon (\R^2, A) \selfmap$ of finite degree (this degree depends on $T_n$). Each such map has the combinatorics $f_n^\comb$ of a postcritically finite polynomial. Because $f|_H$ is expanding, all topological polynomials $f_n$ are unobstructed. By Thurston's realization theorem for polynomials \cite{DH:Thurst, Po}, there exists a unique (up to affine changes of coordinates) complex polynomial $\hat f_n \colon \C \selfmap$ that is combinatorially (Thurston) equivalent to $f_n$.

Using the fact that $\tilde H$ is $(M',s',N')$-controlled, we obtain the following lemma.

\begin{lemma}
\label{Lem:Realization}
The exists $\bUpsilon = \bUpsilon(M',s',N')$ such that $f_n^\comb \in \L_\bUpsilon^\comb$ for all $n$. In particular, $\hat f_n \in \L_\bUpsilon$ for all $n$. \qed
\end{lemma}

By construction, the sequence $(\hat f_n)$ is combinatorially exhausting in the sense of the definition at the beginning of \S\ref{Sec:Approximation}. Therefore, by Theorem~\ref{thm:Approx}, there exists a unique entire function $\hat f \in \L_\bUpsilon$ such that $\hat f_n \to f$ locally uniformly on compacts in $\C$ and for every $T$, the maps $\hat f$ and $\hat f_n$ are combinatorially equivalent up to truncation level $T$ for all $n$ sufficiently large. It follows that $\hat f$ is combinatorially (Thurston) equivalent to $f$, and hence is the required realization.
\end{proof}

%%%%%%%%%%%%%%%%%%%%%%%%%%%%%%%%%%%%%%%%%%%%%%%%%%%%%%%%%%%
%%%%%%%%%%%%%%%%%%%%%%%%%%%%%%%%%%%%%%%%%%%%%%%%%%%%%%%%%%%
\section{Main Theorem~\ref{mainthm:1:short}: Equivalence between $\L_\bUpsilon$ and $\L_\bUpsilon^\comb$ for Yoccoz maps}\label{s:main:9}
%%%%%%%%%%%%%%%%%%%%%%%%%%%%%%%%%%%%%%%%%%%%%%%%%%%%%%%%%%%
%%%%%%%%%%%%%%%%%%%%%%%%%%%%%%%%%%%%%%%%%%%%%%%%%%%%%%%%%%%

In Theorem~\ref{thm:PlynomEquiv:Yoccoz}, we stated the equivalence between $\M_{z^d+\dots}$ and $\M^\comb_{z^d+\dots}$ at Yoccoz parameters. In this section, we prove the analogous result for Yoccoz maps in $\L_\bUpsilon$.

The mechanism of the proof is expressed in Items~\eqref{It:Claim:1},~\eqref{It:Claim:2}, and~\eqref{It:Claim:3} in \S\ref{ss:prf:MainThm.1}. Item~\eqref{It:Claim:1} states the existence of limits, up to passing to subsequences, and it relies on the non-dynamical compactness in~\S\ref{ss:Non.dynam.comp.L.Upsil}. Item~\eqref{It:Claim:2} states that all arising limits are combinatorially equivalent. This follows from the main \ap bounds that reduce to the corresponding statement for polynomials via uniformly qc maps equivariant on bushes and truncated ivies. Item~\eqref{It:Claim:3} concludes the proof using rigidity: all limits are the same.

\subsection{Non-dynamical compactness in $\L_\bUpsilonPlus$}\label{ss:Non.dynam.comp.L.Upsil}
Before proving the main result, let us show the following (non-dynamical) compactness in $\L_\bUpsilon$. It is known that the connectedness locus $\mathcal M_{z^d+\ldots}$ of higher-degree polynomials is compact in the following sense: For every sequence of maps $(f_n) \subset \mathcal M_{z^d + \ldots}$ there exists a subsequence $(f_{n_k})$ and $g \in \mathcal M_{z^d+\ldots}$ such that $f_{n_k} \to g$ locally uniformly on compacts in $\C$ as $k \to \infty$. We want to provide a somewhat similar statement for the locus $\L_{\bUpsilonPlus}$. 

\begin{proposition}
\label{Prop:Cpt}
   For every sequence $(f_{n}) \subset \L_{\bUpsilonPlus}$ normalized so that each map fixes two points in $\C$  there exists a sub-sequence $(f_{n_k})$ and an entire map $g \colon \C \to \C$ such that $f_{n_k} \to g$ locally uniformly on compacts in $\C$ as $k \to \infty$. 
\end{proposition}

For the proof, we will need the following topological lemma.

\begin{lemma}
\label{Lem:Loop}
Let $X \subset \C$ be a full continuum, $x \in \C \sm X$ be a point, and $\gamma \colon [0,1] \to \C$, $\gamma(0)=\gamma(1)$, to be a simple closed curve with winding number $1$ around $x$ that intersects $X$. Then there exists an interval $[s,s'] \subset [0,1]$ such that $\gamma|_{(s,s')}$ is disjoint from $X$, $\gamma(s), \gamma(s') \in X$ and the bounded connected component of $\C \sm \left(\gamma([s,s']) \cup X\right)$ containing $\gamma([s,s'])$ on its boundary also contains $x$. 
\end{lemma}

\begin{proof}
Let us consider a continuous map $\eta \colon \C \to \R^2$ that collapses $X$ to a point $\hat X$ and is bijective otherwise. The image $\hat x := \eta(x)$ is well-defined, and $\hat \gamma := \eta \circ \gamma$ is a curve such that $\hat \gamma\setminus \hat X$ is a collection of countably many arcs meeting at $\hat X$, each forming a loop with $\hat X$. Since $\eta$ is continuous, the algebraic winding number of $\hat \gamma$ around $\hat x$ is $\pm 1$. All loops that do not surround $\hat x$ can be homotoped to $\hat X$ without changing the winding number of $\hat \gamma$. In this way, we end up with at most finitely many loops attached to the point $\hat X$ that geometrically wind around $\hat x$ exactly once (with algebraic winding number $+1$ or $-1$). Since the sum of algebraic winding numbers should be $\pm 1$, we conclude that there exists at least one such loop. This gives the required range $[s,s']$ and the corresponding arc.
\end{proof}

\begin{proof}[Proof of Proposition~\ref{Prop:Cpt}]

We claim that for every $f_n \in \L_\bUpsilonPlus$ the following bounded geometry estimate holds uniformly over $n$:
\begin{equation}
\label{Eq:Comparison}
|x - y| \asymp |x - z| \asymp \text{diam}_{\text{Euc}} \left(\B_{f_n}\right) \qquad \forall x, y \in V^1_{f_n}, \quad \forall z \in \bS_{f_n},    
\end{equation}
where $A \asymp B$ means that there exists $C = C(\bUpsilonPlus)$ such that $C^{-1} \le A/B \le C$, and $V^1_{f_n}$ denotes the set of vertices of level $1$ in the bush of $f_n$ (see \S\ref{SSec:Special}).

Indeed, assume the contrary, for example, that $\text{diam}_{\text{Euc}}\left(\B_{f_n}\right) \gg |x-y|$. The other estimates would follow in the same way. Then, there exists an annulus $A \subset \C$ with $\modulus(A) \gg 1$ and such that:
\begin{itemize}
    \item 
    all horizontal curves in $A$ intersect $\B_{f_n}$;
    \item 
    both $x$ and $y$ lie in the bounded component of $\C \sm A$.
\end{itemize}
Here ``$\gg 1$'' means that the modulus can be made as large as necessary by choosing $n$ large enough.

Let $X_-, X, X_+$ be a triple of disjoint linearly ordered adjacent puzzle strips or puzzle half-strips separating $x$ and $y$ along the bush as in Definition~\ref{Def:TBS}. We choose half-strips if $x$ and $y$ are separated by a Fatou component; otherwise, we choose puzzle strips. Such a triple always exists and can be chosen of depth $\le \nn$ (where $\nn$ is one of the parameters encoded in $\K$). 

Assume first that $X_\pm, X$ are puzzle strips. Let $\mathfrak X_- := X_- \cap \B_{f_n}$, $\mathfrak X := X \cap \B_{f_n}$, $\mathfrak X_+ := X_+ \cap \B_{f_n}$ be the corresponding pieces of the bush within each of these puzzle strips. We assume that $x, \mathfrak X_-, \mathfrak X, \mathfrak X_+, y$ are ordered in this way along the bush. Furthermore, let $\mathfrak X_+^*\supset \mathfrak X_+$ be the connected component of $\B_{f_n} \sm X$ that contains $y$, and let $\mathfrak X_-^*\supset \mathfrak X_-$ be the connected component of $\B_{f_n} \sm X$ that contains $x$. If a substantial part of the horizontal curves of $A$ does not intersect $\mathfrak X_-^*$, then by Lemma~\ref{Lem:Loop} applied to this family of curves, $x$, and the full continuum $\mathfrak X \,\cup \mathfrak X_+^*$, we obtain a wave over the combinatorial intervals within the \Ca boundary of $\mathfrak X_-$. The width of this wave can be as large as we want, which contradicts the uniform wave bounds of Corollary~\ref{Cor:NoWaves} (recall that all Yoccoz maps in $\L_\bUpsilonPlus$ are torrent rigid by Theorem~\ref{thm:key:2}). We get a similar contradiction if we assume that a substantial part of horizontal curves in $A$ do not intersect $\mathfrak X_{+}^*$. Therefore, we can assume that a substantial part of the horizontal curves in $A$ intersect both $\mathfrak X_{-}^*$ and $\mathfrak X_{+}^*$. By restricting this family, we obtain a wide torrent through the puzzle strip $X$. Using the torrent-breaking systems from \S\ref{SSec:TBP}, we can then obtain a wide wave as in the proof of Theorem~\ref{thm:Yocc:bUpsilon}, which is a contradiction to Corollary~\ref{Cor:NoWaves}.

If $x,y$ are not separated by puzzle-strips, then they can be separated by pairs of half-strips $X, X_\pm$ grounded at the same truncated Fatou component (see Definition~\ref{Def:Grounded}), and the argument proceeds in the same way. This finishes the proof of \eqref{Eq:Comparison}.

Using \eqref{Eq:Comparison}, we can normalize two points in each $\B_{f_n}$, uniformly over $n$, to ensure that, as $n \to \infty$, none of the vertices in $V^1$ collapse, and none of the marked critical values collapse with vertices in $V^1$.

Finally, we claim that for every $R > 0$ there exists $M = M(\bUpsilonPlus, R)$ such that for every $n$ we have
\begin{equation}
    \label{Eq:ModBound}
    \max \limits_{|z| \le R} |f_n(z)| \le M \quad \forall n.
\end{equation}
Since all estimates are uniform rel $\bUpsilonPlus$, the argument of Lemma~\ref{Lem:Norm7} is applicable (see Remark~\ref{Rem:Norm7}), and we conclude the desired estimate~\eqref{Eq:ModBound}.

With ~\eqref{Eq:ModBound}, we obtain the desired converging subsequence $(f_{n_k})$ similarly to the proof of Theorem~\ref{thm:Approx} and Lemma~\ref{Lem:Norm7} in \S\ref{Sec:Approximation}. 
\end{proof}

\subsection{Proof of Main Theorem~\ref{mainthm:1:short}}\label{ss:prf:MainThm.1}

By the Approximation theorem~\ref{thm:Approx}, every Yoccoz combinatorics in $\L_\bUpsilon^\comb$ is realized by a Yoccoz map in $\L_\bUpsilon$. Moreover, by Theorem~\ref{thm:main:C}, such a realization is unique.

Furthermore, by stability (see \S\ref{SSSec:Stable}), if a sequence of Yoccoz maps converges to another Yoccoz map as $f_n \to f_\infty$, then $f_n^\comb \to f_\infty^\comb$ (in the sense of combinatorial convergence \S\ref{sss:dfn:comb_conver}).

Thus, our main goal is to show that $f_n^\comb \to f_\infty^{\comb}$ for Yoccoz combinatorics in some $\L_\bUpsilon$ implies that their unique complex realizations $f_n \to f_\infty$. We can focus on the transcendental case (because otherwise the result follows from the corresponding polynomial convergence). Since $f_\infty$ is Yoccoz, there exists $\K = \K(f_\infty)$ such that $f_\infty \in \L_\bUpsilonPlus$. By Theorem~\ref{thm:key:2}, we can further assume, by discarding the beginning of the sequence if necessary, that all $f_n$ are also in $\L_\bUpsilonPlus$.

By Theorem~\ref{thm:Approx} and Main Theorem~\ref{mainthm:2:short}, for every $T \ge 0$ there exists a complex polynomial $P_{n,T} \colon \C \selfmap$, $P_{n,T} \in \L_{\bUpsilonPlus}$, of degree $d = d(T, \bUpsilon)$ combinatorially equivalent to $f_n$ up to truncation level $\le T$, and there exists a quasiconformal map 
\[
h_{n,T} \colon (\C, \tB_{\le T, f_n}) \to (\C, \tB_{P_{n, T}}),
\]
with dilatation independent of $n$ and $T$, conjugating $f_n$ and $P_{n,T}$ on the corresponding restrictions of the ivies, i.e., the following diagram is commutative:
\begin{equation}
    \label{Eq:Diagram3}
\begin{tikzcd}
\tB_{\le T, f_n} \arrow[r, "f_n"] \arrow[d, "h_{n,T}"'] & \B_{f_n} \arrow[d, "h_{n, T}"] \\
\tB_{P_{n, T}} \arrow[r, "P_{n,T}"'] & \B_{P_{n,T}}.
\end{tikzcd}    
\end{equation}
By construction, $P_{n,T}^\comb = f_{n, \le T}^\comb$ and, moreover, $P_{n,T}^\comb = f_{n,\le T}^\comb \to f_{\infty, \le T}^\comb$ as $n \to \infty$. By Theorem~\ref{thm:PlynomEquiv:Yoccoz}, there exists a Yoccoz polynomial $P_{\infty, T} \colon \C \selfmap$ whose degree is bounded by $d=d(T, \bUpsilon)$ such that
\[
P_{n,T} \to P_{\infty, T}, \qquad \text{ and }\qquad P_{\infty, T}^\comb = f_{\infty, \le T}^\comb.
\]
Furthermore, 
\[
\B_{P_{n,T}} \to \B_{P_{\infty, T}}, \qquad \tB_{P_{n,T}} \to \tB_{P_{\infty, T}},
\]
where the convergence is understood in the Hausdorff sense.

The sequence $(h_{n,T})_{n \in \N,\, T \ge 0}$ is uniformly quasiconformal in $n$. Therefore, it has a converging subsequence, and let $h_{\infty, T} \colon \C \to \C$ be the limit of this subsequence. We define the following ``candidates" for bushes and ivies:
\[
\B_{\infty, T} := h_{\infty, T}^{-1}(\B_{P_{\infty, T}}), \qquad \tB_{\infty, T} := h_{\infty, T}^{-1}(\tB_{P_{\infty, T}}).
\]
Because $(h_{\infty, T})_{T\ge0}$ is uniformly quasiconformal in $T \ge 0$, we can extract a converging subsequence with the limiting quasiconformal map $h_{\infty, \infty} \colon \C \to \C$. Furthermore, along this subsequence we have the Hausdorff limits 
\[
\tB_{\infty, T} \to \tB_{\infty, \infty}, \qquad \B_{\infty, T} \to \B_{\infty, \infty}.
\]

We are now ready to conclude the proof of the main theorem. Recall that we need to justify the existence and uniqueness of the limit $f_n \to f_\infty$. We have:

\begin{enumerate}
    \item\label{It:Claim:1}
    For every subsequence $(f_{n_k})$ of $(f_n)$ there is a convergent sub-subsequence
    \begin{equation}\label{eq:It:Claim:1}
        [f_{n_{k(s)}} \colon \C\to \C] \ \to\  [g\colon \C\to \C],
    \end{equation}
    locally uniformly on $\C$.
    \item\label{It:Claim:2} All $g$ arising in~\eqref{eq:It:Claim:1} are in $\L_{\bUpsilonPlus}$ and are combinatorially equivalent to $f_\infty$.  
    \item \label{It:Claim:3} By Rigidity Theorem~\ref{thm:main:C}, all $g$ arising in~\eqref{eq:It:Claim:1} are the same maps.
\end{enumerate}
Statement~\eqref{It:Claim:1} follows from Proposition~\ref{Prop:Cpt}. Statement~\eqref{It:Claim:3} is self-evident. 

Statement~\eqref{It:Claim:2} follows by taking a subsequential limit in~\eqref{Eq:Diagram3}. Namely, for any subsequence $(f_{n_k})$ of $(f_n)$, we can find a convergent sub-subsequence $f_{n_{k(s)}}$ with the limiting map $g \colon \C \to \C$, $\lim_{s \to \infty} f_{n_{k(s)}} = g$. 

By passing to the limit in \eqref{Eq:Diagram3}, in both $n$ and $T$ (along the subsequence of $n_{k(s)}$ and corresponding subsequences for $T$ that justify the existence of $h_{\infty, \infty}$ and the sets $\tB_{\infty}, \B_{\infty, \infty}$ ), we obtain that 
\[
\B_g = \B_{\infty, \infty}, \qquad \tB_g = \tB_{\infty, \infty}
\]
(by the equivariance on sets that converge in the Hausdorff distance). This gives the bush and the ivy of $g$. In particular, shows that $g \in \L_{\bUpsilonPlus}$. We conclude that $g^\comb = f_\infty^\comb$ (where the latter is the limit of $f^\comb_{n, \le T} = P_{n,T}^\comb$ along subsequences in $n$ and $T$).\qed

%%%%%%%%%%%%%%%%%%%%%%%%%%%%%%%%%%%%%%%%%%%%%%%%%%%%%
%%%%%%%%%%%%%%%%%%%%%%%%%%%%%%%%%%%%%%%%%%%%%%%%%%%%
\section{Density of Hyperbolicity for Yoccoz maps in $\L_\bUpsilon$}
\label{Sec:Density}
%%%%%%%%%%%%%%%%%%%%%%%%%%%%%%%%%%%%%%%%%%%%%%%%%%%%%
%%%%%%%%%%%%%%%%%%%%%%%%%%%%%%%%%%%%%%%%%%%%%%%%%%%%

Recall that an entire map $f \colon \C \selfmap$ is \emph{hyperbolic} if every critical point of $f$ lies in the basin of attraction of some attracting periodic point. The map $f$ is \emph{sub-hyperbolic} if every critical point is either in the basin of a periodic attractor, or its orbit in the Julia set is finite. See \cite{RSi} for a discussion on the notion of hyperbolicity in transcendental dynamics.

For an entire map $f$, following Eremenko and Lyubich \cite{ELParamSpace}, its \emph{(natural) parameter space} (quasiconformal equivalence class) is defined as the set of all entire maps $g \colon \C \to \C$ such that there exist two quasiconformal homeomorphisms $\phi, \psi \colon \Cc \to \Cc$ fixing $\infty$ such that $g = \phi \circ f \circ \psi$. If $f$ is in the Speiser class $\Ss$, i.e., when the set of singular values of $f$ is finite, then the natural parameter space is a finite-dimensional complex manifold. Recall that $f$ lies in class $\mathcal B$ if the set of singular values of $f$ is bounded. Clearly $\mathcal S \subset \mathcal B$.

\begin{MainTheorem}[Density of (sub-) Hyperbolicity for Yoccoz maps in $\L_\bUpsilon$]
\label{thm:main:D} 
Every Yoccoz map $f \in \L_\bUpsilon$ can be approximated by the following families:
\begin{enumerate}
\item\label{item:1:main:D} Subhyperbolic polynomials $(f_n) \subset \L_\bUpsilon$ locally uniformly in $\C$.
\item\label{item:2:main:D} Hyperbolic polynomials $(f_n)$ locally uniformly in $\C$. 
\end{enumerate}
\noindent Moreover, if $f$ is in class $\Ss$, then it can also be approximated by: 
\begin{enumerate}[start=3]
\item\label{item:3:main:D} Subhyperbolic maps $(f_n)\subset \L_\bUpsilon$ in the same same parameter space as $f$.

\item\label{item:4:main:D} Hyperbolic maps $(f_n)$ in the same same parameter space as $f$.
\end{enumerate}
\noindent Finally, $f$ is in class $\mathcal B$, then it can be approximated by:
\begin{enumerate}[start=5]
\item\label{item:5:main:D} Subhyperbolic maps $(f_n)\subset \L_\bUpsilon$ so that each skeleton $\Tr^1_{f_n}$ is combinatorially equal to the skeleton $\Tr^1_f$.    
\end{enumerate}

\end{MainTheorem}

Since strictly pre-periodic critical points can be frozen as a vertex of $\Y_f^0$, the sub-hyperbolicity restriction is necessary in Statements~\eqref{item:1:main:D}, \eqref{item:3:main:D}, and \eqref{item:5:main:D} so that the family $(f_n)$ is in $\L_\bUpsilon$. This restriction is minor.

\begin{proof}
Statements \eqref{item:2:main:D} and \eqref{item:4:main:D} follow from Statements \eqref{item:1:main:D} and \eqref{item:3:main:D} by applying the classical argument that subhyperbolic polynomials and maps in class $\mathcal S$ can be perturbed to hyperbolic ones. (In class $\mathcal S$, \cite{AC} shows hyperbolic approximation for a substantially more general class of Misiurewicz maps.)

Let us verify Statement~\eqref{item:5:main:D}. We consider the combinatorial class $f^\comb$ of $f$, see \S\ref{SSec:Comb}. Since the pre-periodic points are combinatorially dense in the ivy, we can approximate the combinatorial position of every non-pre-periodic non-hyperbolic critical point of $f^\comb$ by combinatorial positions of pre-periodic points. This gives a combinatorial approximation $(f_n^\comb)$ of $f^\comb$ by subhyperbolic combinatorics. By Main Theorem~\ref{mainthm:1:short}, the corresponding realizations $f_n$ converge to $f$ locally uniformly in $\C$.

Statement~\eqref{item:1:main:D} follows by the same argument as above combined with combinatorial truncation of the ivy. For Statement~\eqref{item:3:main:D}, we slightly adjust the combinatorial positions of critical values instead of critical points. This concludes the proof.
\end{proof}

%%%%%%%%%%%%%%%%%%%%%%%%%%%%%%%%%%%%%%%%%%%%%%%%%%%%%%%%
\appendix
%%%%%%%%%%%%%%%%%%%%%%%%%%%%%%%%%%%%%%%%%%%%%%%%%%%%%%%%

%%%%%%%%%%%%%%%%%%%%%%%%%%%%%%%%%%%%%%%%%%%%%%%%%%%%%%%%
%%%%%%%%%%%%%%%%%%%%%%%%%%%%%%%%%%%%%%%%%%%%%%%%%%%%%%%%
\section{Curve families and Abelian Covering Lemmas}\label{s:Appendix:A}
%%%%%%%%%%%%%%%%%%%%%%%%%%%%%%%%%%%%%%%%%%%%%%%%%%%%%%%%
%%%%%%%%%%%%%%%%%%%%%%%%%%%%%%%%%%%%%%%%%%%%%%%%%%%%%%%%

In this section, we collect key facts about curve families following \cite[Appendix A]{DL_Uniform}, \cite[\S 4]{KL09}.

%%%%%%%%%%%%%%%%%%%%%%%%%%%%%%%%%%%%%%%%%%%%%%%%%%%%%%%
\subsection{Notation}
%%%%%%%%%%%%%%%%%%%%%%%%%%%%%%%%%%%%%%%%%%%%%%%%%%%%%%%

We write \[f(x)\preceq g(x) \sp\sp \text {if}\sp  f(x)\le C g(x),\sp\sp f(x),g(x)>0\] 
for an absolute constant $C>0$. Similarly:
\[f(x)\preceq_\kappa g(x) \sp\sp \text {if}\sp  f(x)\le C_\kappa g(x),\sp\sp f(x),g(x)>0\] 
for a constant $C_\kappa>0$ depending on $\kappa$. The big $O(\sp )$ notation describes at most linear dependence on the argument: $O(f(x))\preceq f(x)$. Similarly, $O_\kappa(f(x))\preceq_\kappa f(x)$ is at most linear dependence on $f(x)$ with a constant depending on $\kappa$.

We will write ``$A\gg B$'' to assume that $A$ is sufficiently bigger than $B$. Similarly, ``$A\gg_\kappa B$'' means that $A$ is sufficiently big than $B$ depending on a parameter $\kappa$.

%%%%%%%%%%%%%%%%%%%%%%%%%%%%%%%%%%%%%%%%%%%%%%%%%%%%%%%%
\subsection{Curve families and extremal width} 
%%%%%%%%%%%%%%%%%%%%%%%%%%%%%%%%%%%%%%%%%%%%%%%%%%%%%%%%

Most of the time, we will work with finite-type (connected) Riemann surfaces $S \subset \Cc$ with boundary $\partial S$. In this setting, we consider naturally oriented curves $\gamma \colon [0,1] \to S$, i.e., continuous images of $[0,1]$ with the inherited orientation. We say that this curve is \emph{proper} if $\gamma\{0,1\} \subset \partial S$ and $\gamma(0,1) \subset \inter S$. We will assume that all our curves are rectifiable \cite{Ah}.

This discussion will be adapted to the setting of open (connected) Riemann surfaces of finite type considered with their \Ca boundary $\Cpartial S$. We say that a curve $\gamma \colon (0,1) \to S$ is \emph{proper} if for every fixed choice $a \in \{0,1\}$, every pair of sequences $\{t_n^1\}, \{t_n^2\}$, with $t_n^{1,2} \to a$ as $n \to \infty$, generate equivalent fundamental sequences $\{\gamma(t_n)\}$, $\{\gamma(t_n')\}$ in the sense of \cite[Section 4]{Ah}. Hence, each $\gamma(0)$ and $\gamma(1)$ corresponds to a uniquely defined prime end of $S$, and thus to a uniquely defined point in the \Ca boundary $\Cpartial S$; we will write $\gamma\{0,1\} \subset \Cpartial S$.

A proper curve can have self-intersection; we call a curve without self-intersections a \emph{path}. 

Given a family $\Gg$ of curves on a Riemann surface $S$ and a measurable conformal metric $\mu = \mu(z) |dz|$ on $S$, we can define the area $\text{Area}_\mu(S)$ of $S$ and the length $\ell_\mu(\gamma)$ of a curve $\gamma$ in this metric. We further say that $\mu$ is \emph{$\Gg$-admissible} if every curve $\gamma \in \Gg$ is rectifiable with respect to $\mu$ and $\ell_\mu(\gamma) \ge 1$. The \emph{extremal width} $\W(\Gg)$ of $\Gg$ is then defined as 
\[
\W(\Gg) := \inf \limits_{\mu \text{ is $\Gg$-admissible}} \big(\text{Area}_\mu(S)\big)^2.
\]
This quantity depends only on the family $\Gg$. We refer the reader to the references above for further details on this definition. 

The \emph{support} of a curve family $\Gg$ is the union $\bigcup_{\gamma \in \Gg} \gamma(0,1)$. Often, we will identify $\Gg$ with its support. 

%%%%%%%%%%%%%%%%%%%%%%%%%%%%%%%%%%%%%%%%%%%%%%%%%%%%%%%%
\subsection{Rectangles} 
%%%%%%%%%%%%%%%%%%%%%%%%%%%%%%%%%%%%%%%%%%%%%%%%%%%%%%%%

A \emph{Euclidean rectangle} is a rectangle of the form $E_x := [0, x] \times [0,1] \subset \C$. We associate the following terminology with $E_x$:
\begin{itemize}
\item
$(0,0), (0,1), (x,0), (x,1)$ are the \emph{vertices} of $E_x$;
\item
$\hor E_x := [0,x] \times \{0,1\}$ is the \emph{horizontal boundary} of $E_x$;
\item
$\base E_x := [0,x] \times \{0\}$ is the \emph{base} of $E_x$;
\item
$\roof E_x := [0,x] \times \{1\}$ is the \emph{roof} of $E_x$;
\item
$\Ff(E_x) := \{\{t\}\times[0,1] : t \in [0,x]\}$ is the \emph{vertical foliation} of $E_x$;
\item
$\Ff^{\full}(E_x) := \{\gamma \colon [0,1] \to E_x : \gamma(0) \in \base E_x, \gamma(1) \in \roof E_x\}$ is the \emph{full vertical family} of curves in $E_x$.
\end{itemize}

The \emph{extremal width} of $E_x$ is
\[
\W(E_x) := \W(\Ff^{\full}(E_x)) = \W(\Ff(E_x)) = x.
\]

A \emph{topological rectangle} in $\Cc$ is a closed Jordan disk $\Rrr$ together with a conformal map $h \colon \Rrr \to E_x$ onto some standard rectangle. Using this map, by pulling back we define the vertices, the base, the roof, the vertical foliation, and the full vertical family for the topological rectangle $\Rrr$. Equivalently, a rectangle $\Rrr$ is a closed Jordan disk in $\Cc$ with four marked points (vertices), and the base between two consecutive vertices. 

A \emph{genuine sub-rectangle} of $E_x$ is a rectangle of the form $[x_1, x_2] \times [0,1]$, $0 \le x_1 < x_2 \le x$; it can be identified with the standard Euclidean rectangle $E_{x_2 - x_1}$ via the map $z \mapsto z - x_1$. A genuine sub-rectangle of a topological rectangle is defined in a similar way. 

Let $\W(E_x) = x > 2\eps$. The \emph{left and right $\eps$-buffers} of $E_x$ are defined as rectangles $[0,\eps] \times [0,1]$ and $[x-\eps, x] \times [0,1]$ respectively. We say that the rectangle 
\[
E_x^{\new} := [\eps, x-\eps] \times [0,1]
\] 
is obtained from $E_x$ \emph{by removing $\eps$-buffers}. We have $\W(E_x^{\new}) = x-2\eps$. If $x \le 2\eps$, we set $E_x^{\new} = \emptyset$. The $\eps$-buffers of topological rectangles are defined accordingly.

Let $D \subset \C$ be a closed Jordan disk, and $I, J \subset \partial D$ be a pair of disjoint intervals. We denote by $\Ff_D^-(I,J), \Ff_{D,\Cc}^+(I,J), \Ff_{D, \Cc}(I,J)$ the families of curves connecting $I, J$ in, respectively, $D$, $\Cc \sm D$, and $\Cc \sm (I \cup J)$. We also introduce similar objects $\Ff_{D,\C}^+(I,J), \Ff_{D,\C}(I,J)$ for all the families of curves connecting those intervals in $\C \sm D$ and $\C \sm (I \cup J)$, respectively. For each of these curve families, we introduce their width with the corresponding sub- and superscripts, e.g., $\W_D^-(I,J)$ for $\W(\Ff_D^-(I,J))$, $\W_{D,\C}^-(I,J)$ for $\W(\Ff_{D,\C}^-(I,J))$, etc. Note that we can view $D$ as a topological rectangle $\Rrr$ with $\hor \Rrr = \partial D \sm (I \cup J)$. 

We can adjust this discussion to an open disk $D$ by considering a pair of disjoint intervals on its \Ca boundary $\Cpartial D$. In a similar way, we can adjust the discussion when $D$ is replaced by a finite-type Riemann surface $S \subset \C$. 

 Often, one can replace a full family by a finite collection of topological rectangles of comparable widths.

\begin{lemma}[From full family to rectangles]
Let $S$ be a finite-type open Riemann surface. Consider two disjoint intervals $I, J\subset \Cpartial S$. Then there are finitely many disjoint topological rectangles $\Rrr_1,\Rrr_2,\dots, \Rrr_n \subset S$, where $n=O(\chi(S))$, such that $\Ff^{\full}(\Rrr_i) \subset \Ff^-_S(I,J)$ and 
\[\mathcal W_S(I,J)=\sum_{i=1}^n \mathcal W(R_i) +O(\chi(S)).\] \qed
\end{lemma}

A \emph{closed annulus} $A \subset \Cc$ of modulus $\modulus(A) = 1/x$ is a Riemann surface that is biholomorphic to the rectangle $E_x$ with its vertical sides $\{0\} \times [0,1]$ and $\{1\} \times [0,1]$ identified by the isometry. The interior of $A$ is the \emph{open annulus} $\inter(A)$. The width of $A$ is the width of the full family of curves connecting its boundaries $\base A, \roof A$ (induced by the base and the roof of the rectangle).

%%%%%%%%%%%%%%%%%%%%%%%%%%%%%%%%%%%%%%%%%%%%%%%%%%%%%%%%
\subsection{Laminations and restrictions}
%%%%%%%%%%%%%%%%%%%%%%%%%%%%%%%%%%%%%%%%%%%%%%%%%%%%%%%%

Let $\Ll \subset \C$ be a collection of \emph{disjoint rectifiable} paths; each path of this kind will be called a \emph{leaf} of $\Ll$. We say that $\Ll$ is a \emph{lamination induced by rectangles} (or shortly \emph{a lamination}) if there is a finite collection of disjoint topological rectangles $\Rrr_1, \ldots, \Rrr_m \subset \C$ such that
\begin{itemize}
\item
$\Ll$ has measurable support;
\item
the union $\bigcup_{i=1}^m \Rrr_i$ contains the support of $\Ll$;
\item
every leaf $\ell \in \Ll$ is within a vertical arc $\tilde \ell \in \Ff(\Rrr_i)$ for some $i \in \{1, \ldots, m\}$ (i.e., $\ell \subset \tilde \ell$); 
\item
and for every vertical arc of any $\Rrr_i$ there exists at most one leaf of $\Ll$ that can lie in it.
\end{itemize}

The width of the lamination does not change if countably many leaves are removed. By removing all isolated leaves and repeating this operation countably many times, we can also impose that $\Ll$ has no isolated leaves.

\begin{remark}[On the notion of ``lamination'']
We adopted the notion of ``lamination'' the most suitable for our purposes. Namely, we view laminations as ``slight'' generalizations of rectangles. Usually, a lamination can be replaced by a rectangle (or a finite union of them) by selecting left- and right-most leaves.

In general, a lamination is a space partitioned into subspaces, with additional requirements depending on the setting, e.g., geodesic lamination, ending lamination, the quadratic Thurston lamination, etc. Often a variant of local product structure is assumed. In our setting, although we will not use this fact, most of a small neighborhood of any Lebesgue density point is foliated by leaves.
\end{remark}

The key example of a lamination is an object that one obtains as a \emph{restriction} of a rectangle. In fact, all laminations that we will consider are obtained by finitely many {restrictions} of vertical foliations of rectangles. The operation of restriction is defined as follows. 

Let $\Gg$ be a family of curves connecting $X \subset \C$ to $Y \subset \C$. Suppose 
\[
\tilde X \supseteq X, \quad \tilde Y \supseteq Y, \quad \tilde X \cap \tilde Y = \emptyset
\]
are some enlargements. For a curve $[\gamma \colon [0,1] \to \Cc] \in \Gg$, define \emph{the unique first shortest subcurve} $\gamma' \subset \gamma$ connecting $\tilde X$ to $\td Y$ as follows: There is a minimal $t_1 \in [0,1]$ for which there exists $t_2 > t_1$ such that
\[
\gamma((t_1, t_2)) \subset \C \sm (\td X \cup \td Y), \quad \gamma(t_1) \in \td X, \quad \gamma(t_2) \in \td Y. 
\]
We set $\gamma' := \gamma | [t_1, t_2]$.

The \emph{restriction} of $\Gg$ to $\td X$ and $\td Y$ is a new family $\Gg^\n$ consisting of $\gamma'$ for all $\gamma \in \Gg$. If $\Gg$ is a lamination, then so is $\Gg^\n$. A restriction of the vertical foliation of a rectangle is a lamination.
	
For a Riemann surface $S$ and a pair of disjoint intervals $I, J \subset \partial S$ (or $I, J \subset \Cpartial S$ if $S$ is open), a lamination $\Ll \subset S$ \emph{connects} $I$ and $J$ if every leaf of $\Ll$ connects $I$ and $J$. For such laminations, there exists a natural notion of \emph{left-most} and \emph{right-most} curves of $\Ll$ in the same homotopy type in $S$. Indeed, for each covering $\Rrr_i$, this notion comes from the order of curves in $\Rrr_i \cap \Ll$; for the left-most curves in each $\Rrr_i \cap \Ll$ in the same homotopy type, we can choose the left-most with respect to the order coming from $I$ and $J$. Similarly, for the right-most.

In applications, it might be convenient to replace a lamination $\Ll$ connecting two intervals $I,J$ in the boundary of the disk $D$ by the rectangle bounded by the left- and right-most curves of $\Ll$.

%%%%%%%%%%%%%%%%%%%%%%%%%%%%%%%%%%%%%%%%%%%%%%%%%%%%%%%%
\subsection{Properties of extremal width}
%%%%%%%%%%%%%%%%%%%%%%%%%%%%%%%%%%%%%%%%%%%%%%%%%%%%%%%%

Let us state the most useful properties of extremal width.

A family of curves $\Gg$ \emph{overflows} a family of curves $\Ff$ if every curve $\gamma \in \Gg$ contains a subcurve $\gamma' \in \Ff$. In this case, $\Ff$ is wider than $\Gg$:
\[
\W(\Gg) \le \W(\Ff).
\]

We can also adapt this discussion to rectangles: we say that $\Gg$ overflows a rectangle $\Rrr$ if $\Gg$ overflows $\Ff^{\full}(\Rrr)$.

If $\Gg$ overflows two families $\Ff_1$ and $\Ff_2$, and these two families are disjointly supported, then the \emph{Gr\"otzsch inequality} states that
\[
\W(\Gg) \le \W(\Ff_1) \oplus \W(\Ff_2),
\]
where $x \oplus y := (x^{-1}+y^{-1})^{-1}$.

For any two families of curves $\Gg_1$ and $\Gg_2$, we have
\[
\W(\Gg_1 \cup \Gg_2) \le \W(\Gg_1) + \W(\Gg_2),
\]
with equality sign if $\Gg_1$ and $\Gg_2$ are disjointly supported.

Let $\Gg$ be a family of curves connecting $X \subset \C$ to $Y \subset \C$. Suppose 
\[
\tilde X \supseteq X, \quad \tilde Y \supseteq Y, \quad \tilde X \cap \tilde Y = \emptyset
\]
are some enlargements. Consider the restriction $\Gg^{\new}$ of $\Gg$ to $\tilde X$ and $\tilde Y$. Since $\Gg$ overflows $\Gg^\n$, we have that their widths are related as
\[
\W(\Gg) \le \W(\Gg^\n).
\]

Now, suppose $\Gg$ is a lamination and $X_1, \ldots, X_m$ are pairwise disjoint sets. Assume that every curve in $\Gg$ intersects all $X_i$'s and it intersects $X_i$ before intersecting any $X_{i+j}$ for $j > 0$. Then every such curve $\gamma$ contains disjoint subcurves $\gamma_1, \ld, \gamma_{m-1}$, where $\gamma_i$ is the \emph{first shortest subcurve} connecting $X_i$ to $X_{i+1}$. For each $i$, let $\Gg_i$ be the lamination consisting of curves $\gamma_i$ over all $\gamma \in \Gg$. In this way, $\Gg_1, \ld, \Gg_{m-1}$ are disjoint laminations, $\Gg$ \emph{overflows} $\Gg_i$'s \emph{consecutively}, and we have
\[
\W(\Gg) \le \W(\Gg_1) \oplus \ldots \oplus \W(\Gg_{m-1}).
\]
In particular,
\begin{equation}
\label{Eq:Factor}
m \cdot \W(\Gg) \le \max\limits_{1 \le i \le m-1} \W(\Gg_i).	
\end{equation}

A \emph{route} is a finite collection of curves $\gamma_i \colon [0,1] \to \C$ such that their images are disjoint. It will be useful to extend the theory of extremal length and width from curve families to route families. All the properties of width of route families are extended verbatim.  Similarly, we will talk about a \emph{route lamination}, i.e., a family of routes. In particular, if $\Gg$ is a route lamination consisting of routes $\gamma = (\gamma_i)$, then
\[
\W(\Gg) = \inf_\mu \{\text{Area}_\mu(\Gg) \colon \gamma \in \Gg \text{ with }\mu(\gamma) \ge 1\}, \text{ where } \mu(\gamma) = \sum_i \mu(\gamma_i).
\]

We end this subsection with an important property of wide families \emph{Non-Crossing Principle}.

\begin{lemma}[Non-crossing principle]
\label{Lem:NonCrossing}
Let $D \subset \Cc$ be a closed Jordan disk, and let $\Rrr_1, \Rrr_2 \subset D$ be two rectangles such that
\[
\hor \Rrr_1, \hor \Rrr_2 \subset \partial D, \quad \hor \Rrr_1 \cap \hor \Rrr_2 = \emptyset.
\] 
If $\W(\Rrr_1) > 1$ and $\W(\Rrr_2) > 1$, then these two rectangles \emph{do not cross-intersect}, i.e., there exists a pair of vertical curves $\gamma_1 \in \Ff(\Rrr_1)$, $\gamma_2 \in \Ff(\Rrr_2)$ such that $\gamma_1 \cap \gamma_2 = \emptyset$. 
\end{lemma}

\begin{proof}
Indeed, otherwise (i.e., if every curve in $\Ff(\Rrr_1)$ intersects every curve in $\Ff(\Rrr_2)$) we obtain that $\Ff(\Rrr_1)$ overflows some subfamily $\Ff_{\text{v}}'$ in the full family $\Ff^{\full}_{\text{v}}(\Rrr_2)$ of \emph{horizontal} curves of $\Rrr_2$. Therefore, by monotonicity,
\[
\W(\Rrr_1) \le \W(\Ff_{\text{v}}') \le \W(\Ff^{\full}_{\text{v}}(\Rrr_2)) = \frac{1}{\W(\Rrr_2)}. 
\]
Hence, $\W(\Rrr_1) \cdot \W(\Rrr_2) \le 1$, a contradiction to the assumption $\W(\Rrr_1) > 1$, $\W(\Rrr_2) > 1$.
\end{proof}

%%%%%%%%%%%%%%%%%%%%%%%%%%%%%%%%%%%%%%%%%%%%%%%%%%%%
\subsection{Abelian coverings and Log-Rules}
%%%%%%%%%%%%%%%%%%%%%%%%%%%%%%%%%%%%%%%%%%%%%%%%%%%%

Let $X \subset \Cc$ be a closed annulus, punctured disk, or a closed half-plane, and let $X_1$ be a connected component of $\partial X$ that is not a singleton, and $X_2 = \partial X \sm X_1$. Let $J \subset X_1$ be a non-trivial interval. A \emph{wave above $J$ (in $X$)} is a lamination $\Ss \subset X$ such that 
\begin{itemize}
\item
every leaf of $\Ss$ starts and ends on $X_1 \sm J$;
\item
the interior of every leaf of $\Ss$ lies in the interior $\inter(X)$ of $X$;
\item
every curve connecting $J$ to $X_2$ intersects every leaf of $\Ss$.
\end{itemize}
For the wave $\Ss$, consider the rectangle $\Rrr$ bounded by the left-most (outermost) and the right-most (innermost) curves. We put $\base \Ss := \base \Rrr$ and $\roof \Ss := \roof \Rrr$.

A \emph{genuine subwave} $\Ss' \subset \Ss$ is a sub-lamination of $\Ss$ such that its corresponding rectangle $\Rrr'$ is a genuine sub-rectangle of $\Rrr$. 

We will need the following two lemmas, for finite- and infinite-degree covers, which can be established with the same argument as in \cite[Lemma 5.2]{DLFeig}. For completeness, we will provide a proof for the second lemma (the case of infinite degree).

\begin{lemma}[Abelian covering: case $d<\infty$]
\label{Lem:Abelian}
Suppose $f \colon X \to Y$ is a degree $d \in [1, \infty)$ covering between two closed punctured disks, and $J \subset \partial X$ is a non-trivial interval. Let $\Ss$ be a wave in $X$ above $J$ such that
\[ \min\left\{|\base \Ss|,\ |\roof \Ss|\right\} \le m,\]
where $| \cdot |$ represents a metric on $\partial X$ invariant under the actions of the group of deck transformations of $f$ and normalized so that a fundamental interval of this action has length $1$.

 Then $\Ss$ contains a genuine subwave $\Ss^{\new}$ such that $f | \Ss^{{\new}}$ is injective and 
\[
\W(\Ss^{\new}) \ge \W(\Ss) - O(\log m).
\]

In particular, if $f | J$ is not injective, then $\W(\Ss) = O(\log m)$. \qed
\end{lemma}

\begin{lemma}[Abelian covering: case $d=\infty$]
\label{Lem:Abelian:infty}

Let $f \colon \H \to \disk \sm \{0\}$ be a universal covering of the upper half plane onto a punctured disk that has a continuous extension to $f \colon \ovl \H  \to \ovl \disk \sm \{0\}$; set $X = \ovl \H$. Let $J \subset \partial X$ be an non-trivial interval and $\Ss$ be a wave in $X$ above $J$ such that
\[ \min\left\{|\base \Ss|,\ |\roof \Ss|\right\} \le m,\]
where $| \cdot |$ represents a metric on $\partial X$ invariant under the actions of the group of deck transformations of $f$ and normalized so that a fundamental interval of this action has length $1$.

 Then $\Ss$ contains a genuine sub-wave $\Ss^{\new}$ such that $f | \Ss^{{\new}}$ is injective and 
\[
\W(\Ss^{\new}) \ge \W(\Ss) - O(\log m).
\]

In particular, if $f | J$ is not injective, then $\W(\Ss) = O(\log m)$. 
\end{lemma}

\begin{proof}
Let $X_1 := \partial X = \partial \H \subset \C$ be the boundary of $\H$; we have $J \subset X_1$. Let $H$ be the group of deck transformations of the normal covering $f \colon \H \to \disk \sm \{0\}$. This group acts $H \curvearrowright X$ by conformal shifts, and the extension of this action $H \curvearrowright X_1$ is free, isometric, and transitive. 

We can decompose $\Ss$ into $T+1$ pairwise disjoint sub-waves $\Ss = \Ss^0 \sqcup \Ss^1 \sqcup \ldots \sqcup \Ss^T$ such that:
\begin{itemize}
\item
the curves in the wave $\Ss^0$ start and end at an interval $J_0^0 \subset X_1$ that is a fundamental interval for the action $H \curvearrowright X_1$, i.e., $|J_0^0| = 1$; it follows that $J \subseteq J^0_0$
\item
$\Ss^t$, $t \ge 1$, is a sub-wave over an interval $J_0^t$ such that $\base \Ss^t \subset J^t_- \subset X_1$, $\roof \Ss^t \subset J^t_+ \subset X_1$ and these three intervals satisfy the property 
\[
|J_0^t| = 2^t-1, \quad J^t \cap J \neq \emptyset, \quad \min\left\{|J_-^t|, |J_+^t|\right\} \le 2^t-1.
\]
\end{itemize}
Note that the intervals $J_0^t$, $J^t_+$ and $J^t_-$ are not necessarily adjacent.
Since 
\[ \min\left\{|\base \Ss|,\ |\roof \Ss|\right\} \le m,\]
if follows that $T = O(\ln m)$. 

Because for each $t \ge 1$, one of the components of $\hor \Ss^t$, say $\base \Ss^t$, has length no greater than the length of the interval $J_0^t$ over which the wave $\Ss^t$ is constructed, there exists an element $h$ of $H$ such that the base of $\Ss^t_{\shift}:= h \cdot \Ss^t$ lies in $J^t$. If we remove $1.1$-buffers from $\Ss^t$ and $\Ss^t_{\shift}$, the resulting waves $\tilde \Ss^t$ and $\tilde\Ss^t_{\shift}$ will be disjoint. This follows from the fact that $1.1$-buffers cannot cross-intersect (see Lemma~\ref{Lem:NonCrossing}) and that $\base \Ss^t \cap \base \Ss^t_{\shift} = \emptyset$ by construction. Note that the operation of removing buffers commutes with the action of $H$. Hence, we end up with two non-intersecting waves with 
\[
\W(\tilde \Ss^t) = \W(\Ss^t) - O(1), \quad \W(\tilde \Ss^t_{\shift}) = \W(\Ss^t_{\shift}) - O(1).
\]
By construction, $\tilde \Ss^t$ is a wave over an interval containing $\base \tilde \Ss^t_{\shift}$. Thus, the only way these two waves can be disjointly supported is when $\tilde \Ss^t$ is a wave over an interval containing the full horizontal boundary $\hor \tilde \Ss^t_{\shift}$. Let $I_{\shift}$ be the smallest such interval. Then $h^{-1} \cdot I_{\shift}=: I$ is an interval containing $\hor \tilde \Ss^t$ and $I_{\shift} \subsetneq I$. But $h$ is an isometry, hence $|I| = |I_{\shift}|$, and this is a contradiction. We conclude that $\tilde \Ss^t  = \emptyset$, and thus $\W(\Ss^t)$ was $O(1)$ to begin with. This argument is the essence of the Shift Argument \cite{DL_Uniform}.

We have 
\[
\W(\Ss^t) = O(1), \quad \forall t \ge 1.
\]
Thus,
\[
\W(\Ss^0) = \W(\Ss) - \sum_{t=1}^T \W(\Ss^t) = \W(\Ss) - O(\ln m).
\]
Let $\Ss^{\new}$ be a wave obtained from $\Ss^0$ by removing $1.1$-buffers. By the Non-Crossing principle, the elements in the orbit of $\Ss^{\new}$ under the action of $H$ will be disjoint. Hence, $f | \Ss^{\new}$ is injective. This is the required wave, and the claim of the lemma follows.  
\end{proof}

\begin{lemma}[Log-Rule for Abelian cover, $d\gg 1$]
\label{Lem:Abelian:Log}
Suppose \[f \colon A \overset{d:1}{\longrightarrow} B, \hspace{1cm} A=\C\setminus X, \ \  B=\C\setminus Y\] is a degree $d$  covering between open punctured  disks $A,B$. Let \[I, J\subset\Cpartial X , \hspace{1cm} \Cpartial X \cup \{\infty\} \simeq \partial^\text{ideal} A  \]
be two intervals with \[|I|, |J|, \dist(I,J)\ge 1,\]
where $| \ |, \dist(\ ,\ )$ represents a metric on $\Cpartial X$ invariant under the actions of deck transformations of $f$ normalized so that a fundamental interval has length $1$. We have: 
\begin{itemize}
\item if $\dist(I,J)\preceq \min \{|I|, |J|\}$, then
\[\W^+_{A} (I,J)  \asymp \log^+\left(\frac{\min \{|I|, |J|\}}{\dist(I,J)}\right)+1,\] 
\item otherwise, if $\dist(I,J)\succeq \min \{|I|, |J|\}$, then
\[\W^+_{A} (I,J)  \asymp \left(\log^+\left(\frac{\min \{|I|, |J|\}}{\dist(I,J)}\right)+1\right)^{-1}.\] 
\end{itemize}
 \qed
\end{lemma}

Here, we use  $\log^+(\ ) =\max\{\log(\ ), 0\}$.

\begin{lemma}[Log-Rule for Abelian cover, $d= \infty$]
\label{Lem:Abelian:Log:infty}
Suppose \[f \colon A \overset{\infty:1\ }{\longrightarrow} B, \hspace{1cm} A=\widehat\C\setminus X, \ \  B=\C\setminus Y\] is a universal covering from an open disk $A$ onto an open punctured  disk $B$. Let \[I, J\subset\Cpartial X  \simeq \partial^\text{ideal} A  \]
be two intervals with \[|I|, |J|, \dist(I,J)\ge 1,\]
where $| \ |, \dist(\ ,\ )$ represents a metric on $\Cpartial X$ invariant under the action of deck transformations of $f$ normalized so that a fundamental interval has length $1$. We have: 
\begin{itemize}
\item if $\dist(I,J)\preceq \min \{|I|, |J|\}$, then
\[\W^+_{A} (I,J)  \asymp \log^+\left(\frac{\min \{|I|, |J|\}}{\dist(I,J)}\right)+1,\] 
\item otherwise, if $\dist(I,J)\succeq \min \{|I|, |J|\}$, then
\[\W^+_{A} (I,J)  \asymp \left(\log^+\left(\frac{\min \{|I|, |J|\}}{\dist(I,J)}\right)+1\right)^{-1}.\] 
\end{itemize}
 \qed
\end{lemma}

\begin{proof}
The proof follows the proof of \cite[Lemma~2.5]{DL_Uniform}, and is based on the Splitting Argument applied to the case when $\min\{|I|, |J|\} \asymp \dist(I,J)$, see~\cite[Remark~2.6]{DL_Uniform}. Let us establish this case.
Assume $\min\{|I|,|J|\} = |I|$ and $|I| \asymp \dist(I,J)$. Let $I' \subset \Cpartial X$ be the interval between the endpoints of $I, J$ such that $|I'| = \dist(I,J)$. By the Shift Argument as in the proof of Lemma~\ref{Lem:Abelian:infty}, using the action of the group of deck transformations and the invariance of the metric, the family $\Ff:=\Ff_A^{+}(I,J)$, $\base \Ff = I$, and its conformal shift $\Ff_{\shift}$ under the action of the group so that $\base \Ff_{\shift} \subset I'$ cannot cross-intersect (after throwing away $O(1)$ of curves from $\Ff$). Therefore, $\W(\Ff) = \W_A^+(I,J) \asymp 1$, as required.
\end{proof}

%%%%%%%%%%%%%%%%%%%%%%%%%%%%%%%%%%%%%%%%%%%%%%%%%%%%%%%%%%%%%%%%%%%
\section{Tilings and nests of tilings}
\label{App:Tiling}
%%%%%%%%%%%%%%%%%%%%%%%%%%%%%%%%%%%%%%%%%%%%%%%%%%%%%%%%%%%%%%%%%%%

We summarize the discussion of \cite[\S11.1]{DL_Uniform}. 

For a closed quasidisk $D \subset \Cc$ and $m \in \mathbb Z$, let $\Tt = (\Tt_n)_{n \ge m}$ be a system of finite partitions $\Tt_n$ of $\partial D$ into finitely many closed intervals such that $\Tt_{n+1}$ is a refinement of $\Tt_n$. We call $n$ the \emph{level} of the partition $\Tt_n$, and we start our numbering from level $m$, which, for some practical purposes, can be negative. 

\begin{definition}[Nest of tilings and bounded combinatorics]
\label{Def:BC}
$\Tt$ is called a \emph{nest of tilings} if the maximal diameter of the intervals in $\Tt_n$ goes to zero as $n \to \infty$ and every interval in $\Tt_n$, $n \ge m$, consists of at least two intervals from $\Tt_{n+1}$. The nest $\Tt$ has \emph{$L$-bounded combinatorics}, $L>1$, if
\begin{enumerate}
\item
If the tiling of the starting level $\Tt_m$ has at most $L$ elements,
\item
for each $n \ge m$ every interval of $\Tt_n$ consists of at most $L$ intervals of $\Tt_{n+1}$. 
\end{enumerate}
\end{definition}

Let $q \in \inter(D)$ be a marked point in the disk, and $I \in \Tt_n$ be an interval of level $n$. Denote by $I_-, I_+ \in \Tt_n$ the neighboring to $I$ intervals of level $n$. Define $\W^-_{3, D\sm q}(I, \partial D)$ to be the width of the family of curves in $D \sm \{q\}$ connecting $I$ and $\partial D \sm (I_- \cup I \cup I_+)$.

\begin{definition}[Bounded inner geometry]
\label{Def:BG}
A nest of tilings $\Tt$ has \emph{$(K,L)$-bounded (inner) geometry} if $\Tt$ has $L$-bounded combinatorics (in the sense of Definition~\ref{Def:BC}) and 
\[
\W^-_{3,D\sm q}(I, \partial D) \le K \quad \forall I \in \Tt.
\]
\end{definition}
(Note that one can define a dual notion of $(K,L)$-bounded outer geometry)

The following lemma is an adaptation of \cite[Lemma 11.3]{DL_Uniform}.

\begin{lemma}[Uniform quasidisks from the uniform tilings]
\label{Lem:AppendixTiling}
For every pair $K,L > 0$ there exists $K'=K'(K,L)>1$ such that the following holds. 

Let $(D,q), (D',q') \subset \Cc$ be a pair of closed disks with marked points in their interiors, $\Tt, \Tt'$ be a pair of nests of tilings on the boundaries $\partial D, \partial D'$, and $h \colon (D, q) \to (D', q')$ be a quasiconformal homeomorphism that sends $\Tt$ to $\Tt'$. If $\Tt$ and $\Tt'$ have $(K,L)$-bounded (inner) geometry, then there exists a quasiconformal homeomorphism $\tilde h \colon (D, q) \to (D',q')$ that agrees with $h$ on $\partial D$ and whose dilatation is bounded above by $K'$. \qed 
\end{lemma}

%%%%%%%%%%%%%%%%%%%%%%%%%%%%%%%%%%%%%%%%%%%%%%


\begin{thebibliography}{CDKS}



%%%%%%%%%%%%%%%%%%%%%%%%%%%%%%%%%%%%%%%%%%%%%%%%%%
%		A
%%%%%%%%%%%%%%%%%%%%%%%%%%%%%%%%%%%%%%%%%%%%%%%%%%

\bibitem[Ah]{Ah}
Lars Ahlfors, \emph{Conformal invariants: Topics in Geometric Function Theory.} McGraw Hill Book Co., New York, 1973.

\bibitem[AM]{AM}
Artur Avila, Carlos Gustavo Moreira, \emph{Statistical properties of unimodal maps: the quadratic family}, Ann. Math., \textbf{161} (2005), no. 2, 831--881.

\bibitem[AL]{AL-posmeas} A. Avila and M. Lyubich. 
Lebesgue measure of Feigenbaum Julia sets. arXiv:1504.02986. 


\bibitem[AKLS]{AKLS}
Artur Avila, Jeremy Kahn, Mikhail Lyubich, Weixiao Shen, \emph{Combinatorial rigidity for unicritical polynomials}. Ann. Math., \textbf{170} (2009), no. 2, 783--797.


\bibitem[ALdM]{ALdM}
Artur Avila, Mikhail Lyubich, Welington de Melo, \emph{Regular or stochastic dynamics in real analytic families of unimodal maps}. Invent. Math. \textbf{154} (2003), 451--550.

\bibitem[AC]{AC}
Magnus Aspenberg, Weiwei Cui, \emph{Speiser Meets Misiurewicz}, Comm. Math. Phys. \textbf{405} (2024), no.\ 2, article 55.

%%%%%%%%%%%%%%%%%%%%%%%%%%%%%%%%%%%%%%%%%%%%%%%%%%
%		B
%%%%%%%%%%%%%%%%%%%%%%%%%%%%%%%%%%%%%%%%%%%%%%%%%%


\bibitem[Ba1]{BakWD1}
Noel Baker, \emph{Multiply connected domains of normality in iteration theory}. Math. Z. \textbf{81} (1963), 206--214.

\bibitem[Ba2]{BakWD2}
Noel Baker, \emph{An entire function which has wandering domains}. J. Austral. Math. Soc. Ser. A \textbf{22} (1976), no. 2, 173--176.

\bibitem[BaRi]{BR}
Noel Baker, Philip Rippon, \emph{Iteration of exponential functions}. Ann. Acad. Sci. Fenn. Ser. A I Math. \textbf{9} (1984) 49–77.

\bibitem[Be1]{Be}
Anna Miriam Benini, \emph{Triviality of fibers for Misiurewicz parameters in the exponential family}. Conform. Geom. Dyn. \textbf{15} (2011) 133--151.

\bibitem[Be2]{BeRigidity}
Anna Miriam Benini, \emph{Expansivity properties and rigidity for non-recurrent exponential maps}. Nonlinearity \textbf{28} (2015), no. 7.

\bibitem[BenLy]{BenL}
Anna Benini, Mikhail Lyubich, \emph{Repelling periodic points and landing of rays for post-singularly bounded exponential maps.} 
Ann. Inst. Fourier (Grenoble) \textbf{64} (2014), no. 4, 1493--1520.

\bibitem[BenRe]{AnnaLasse}
Anna Miriam Benini, Lasse Rempe, \emph{A landing theorem for entire functions with bounded post-singular sets}. Geom. Funct. Anal. \textbf{30} (2020), no. 6, 1465--1530.



\bibitem[BerRe]{BRSurvey}
Walter Bergweiler, Lasse Rempe, \emph{The escaping set in transcendental dynamics}, Jahresber. Dtsch. Math. Ver. \textbf{127} (2025), 1--141.

\bibitem[Bi]{Bi}
Christopher Bishop, \emph{Constructing entire functions by quasiconformal folding}. Acta Math. \textbf{214} (2015), no. 1, 1--60.

\bibitem[BDH+]{BDH+}
Clara Bodelón, Robert Devaney, Michael Hayes, Gareth Roberts, Lisa Goldberg, John Hubbard, \emph{Dynamical convergence of polynomials to the exponential}. J. Differ. Equations Appl. \textbf{6} (2000), no.3, 275--307.

\bibitem[Bo]{Bo}
Konstantin Bogdanov, \emph{Infinite-dimensional Thurston theory and transcendental dynamics II: Classification of entire functions with escaping singular orbits}. Adv. Math. \emph{452} (2024) 109818.

\bibitem[BDPR]{BDPR}
Konstantin Bogdanov, Kostiantyn Drach, Nikolai Prochorov, Lasse Rempe, \emph{The Transcendental Thurston Theorem}. hexagon:2612.00110v1, 2026

\bibitem[BC]{BC} Xavier Buff, Arnaud Cheritat. \emph{Quadratic Julia sets of positive area}. Ann. Math. \textbf{176} (2012) 673--746.





%%%%%%%%%%%%%%%%%%%%%%%%%%%%%%%%%%%%%%%%%%%%%%%%%%
%		C
%%%%%%%%%%%%%%%%%%%%%%%%%%%%%%%%%%%%%%%%%%%%%%%%%%

\bibitem[Cl]{C} Trevor Clark, {\em Regular or stochastic dynamics in families of higher-degree unimodal maps}. Ergodic Theory Dyn. Sys. {\bf 34} (2014), no. 5, 1538--1566.

\bibitem[CDKS]{CDKvS} Trevor Clark, Kostiantyn Drach, Oleg Kozlovski, Sebastian van Strien, \emph{The dynamics of complex box mappings}. Arnold Math. J. \textbf{8} (2022), no.~2, 319--410. 

\bibitem[CvS]{CvS}
Trevor Clark, Sebastian van Strien, \emph{Conjugacy classes of real analytic one-dimensional maps are analytic connected manifolds}, arXiv:2304.00883, 2023.

\bibitem[CT]{CT} P. Coullet and C. Tresser, It\'erations d’endomorphismes et groupe de renormalisation.  J. Phys. Colloque. C 539, C5-25 (1978).


%%%%%%%%%%%%%%%%%%%%%%%%%%%%%%%%%%%%%%%%%%%%%%%%%%
%		D
%%%%%%%%%%%%%%%%%%%%%%%%%%%%%%%%%%%%%%%%%%%%%%%%%%




\bibitem[DH1]{PolyLike} Adrien Douady, John Hubbard, \emph{On the dynamics of polynomial-like mappings}. 
 Ann. Sci. \'Ecole. Norm. Sup\'er. 4e series \textbf{18} (1985) 287--343.

\bibitem[DH2]{DH:Thurst} Adrien Douady, John Hubbard, \emph{A proof of Thurston's topological characterization of rational functions.} Acta Math., 171 (2), 263-297, (1993).

\bibitem[DFJ]{DFJ}
Robert Devaney, N\'uria Fagella, Xavier Jarque, \emph{Hyperbolic components of the complex exponential family}. Fund. Math. \textbf{174} (2002), no. 3, 193--215.

\bibitem[DG]{DG} Robert Devaney, Lisa Goldberg, \emph{Uniformization of attracting basins for exponential maps}. Duke Math. J. 55 (1987), no. 2, 253–266.

\bibitem[DGH]{DGH}
Robert Devaney, Lisa Goldberg, John Hubbard, \emph{A dynamical approximation to the exponential map by polynomials}. Preprint, Berkeley, CA, 1986.

\bibitem[DK]{DK}
Robert Devaney, Michal Krych, \emph{Dynamics of $\exp(z)$}. Ergodic Theory Dynam. Systems \textbf{4} (1984) 35--52.

\bibitem[DRS]{ThOverview}
Kostiantyn Drach, Bernhard Reinke, Dierk Schleicher, \emph{Thurston theory in geometry, topology, and dynamics}. Manuscript in preparation, 2025

\bibitem[DPU]{DPU}
Kostiantyn Drach, Leticia Pardo-Simón, Beno Učakar, \emph{Bounded-orbit wandering domains do not exist}, arXiv:2609.30103, 2026. 

\bibitem[DS]{DS}
Kostiantyn Drach, Dierk Schleicher, \emph{Rigidity of Newton dynamics}. Adv. Math. \textbf{408} (2022) 108591.

\bibitem[DY]{DY}
Kostiantyn Drach, Jonguk Yang, \emph{Rigidity of bounded-type Siegel polynomials}. arXiv:2511.21246, 2025. 

\bibitem[DL1]{DL_GAFA}
Dzmitry Dudko, Mikhail Lyubich, \emph{Local connectivity of the Mandelbrot set at some satellite parameters of bounded type}. GAFA, \textbf{33} (2023), no.~4, 1--136.

\bibitem[DL2]{DL_Uniform}
Dzmitry Dudko, Mikhail Lyubich, \emph{Uniform a priori bounds for neutral renormalization}. arXiv:2210.09280.

\bibitem[DL3]{DLFeig}
Dzmitry Dudko, Mikhail Lyubich, \emph{MLC at Feigenbaum points}. arXiv:2309.02107.

\bibitem[DLS]{DLS}
Dzmitry Dudko, Mikhail Lyubich, Nikita Selinger, \emph{Pacman renormalization and self-similarity of the Mandelbrot set near Siegel parameters}. Journal of the AMS \textbf{33} (2020) 653--733.

%%%%%%%%%%%%%%%%%%%%%%%%%%%%%%%%%%%%%%%%%%%%%%%%%%
%		E
%%%%%%%%%%%%%%%%%%%%%%%%%%%%%%%%%%%%%%%%%%%%%%%%%%

\bibitem[ERG]{LasseAdam}
Adam Epstein, Lasse Rempe-Gillen, \emph{On invariance of order and the area property for finite-type entire functions}. {Ann. Acad. Sci. Fenn. Math.} \textbf{40} (2015) 573--599.

\bibitem[Er]{Erem}
Alexandre Eremenko, \emph{On the iteration of entire functions}, Dynamical Systems and Ergodic Theory (Warsaw, 1986), Banach Center Publ., vol. 23, PWN, Warsaw, 1989, pp. 339--345.

\bibitem[EL0]{ELKharkiv}
Alexandre Eremenko, Mikhail Lyubich, \emph{Iterations of entire functions}. Preprint Institute for Low Temperature Physics, USSR Academy of Sciences, Kharkiv, No. 6, 1984 \url{https://www.math.stonybrook.edu/~mlyubich/entire.pdf}

\bibitem[EL1]{ELApprox}
Alexandre Eremenko, Mikhail Lyubich, \emph{Examples of entire functions with pathological dynamics}, J. London Math. Soc. \textbf{36} (1987), no. 3, 458--468.

\bibitem[EL2]{ELSurvey}
Alexandre Eremenko, Mikhail Lyubich, \emph{The dynamics of analytic transformations}. Leningrad Math. J. \textbf{1} (1990), no. 3, 563--634 (English), Translation from Algebra i Analiz 1 (1989), no. 3, 1--70.

\bibitem[EL3]{ELParamSpace}
Alexandre Eremenko, Mikhail Lyubich, \emph{Dynamical properties of some classes of entire functions}. Ann. Inst. Fourier (Grenoble) \textbf{42} (1992), no. 4, 989--1020.

%%%%%%%%%%%%%%%%%%%%%%%%%%%%%%%%%%%%%%%%%%%%%%%%%%
%		F
%%%%%%%%%%%%%%%%%%%%%%%%%%%%%%%%%%%%%%%%%%%%%%%%%%

\bibitem[FvS]{FvS}
Edson de Faria, Sebastian van Strien, \emph{Dennis Sullivan’s Work on Dynamics}. In: Holden, H., Piene, R. (eds) The Abel Prize 2018-2022. The Abel Prize. Springer, Cham, 2024.

\bibitem[F1]{F1} Mitchell  Feigenbaum, \emph{Quantitative universality for a class of nonlinear transformations}, J. Statist. Phys. 19 (1978), 25–52.

\bibitem[F2]{F2}  Mitchell Feigenbaum, \emph{The universal metric properties of nonlinear transformations}, J. Statist. Phys. 21 (1979), 669–706.

%%%%%%%%%%%%%%%%%%%%%%%%%%%%%%%%%%%%%%%%%%%%%%%%%%
%		G
%%%%%%%%%%%%%%%%%%%%%%%%%%%%%%%%%%%%%%%%%%%%%%%%%%

\bibitem[GK]{GK}
Lisa Goldberg, Linda Keen, \emph{A finiteness theorem for a dynamical class of entire functions}. Ergodic Theory Dynam. Systems \textbf{6} (1986), no. 2, 183--192.


\bibitem[GO]{GO}
Anatoliy Goldberg, Iosif Ostrovskii, \emph{Value distribution of meromorphic functions}. {Translations of Mathematical Monographs},  Volume 236 (2008) 488 pp.

\bibitem[GS]{GS} 
Jacek Graczyk, Grzegorz \'Swiatek, \emph{Generic hyperbolicity in the logistic family}. Ann. Math. \textbf{146} (1997), 1--52.

%%%%%%%%%%%%%%%%%%%%%%%%%%%%%%%%%%%%%%%%%%%%%%%%%%
%		H
%%%%%%%%%%%%%%%%%%%%%%%%%%%%%%%%%%%%%%%%%%%%%%%%%%

\bibitem[He]{He}
Michael Herman, \emph{Are there critical points on the boundaries of singular domains?}. Commun. Math. Phys. \textbf{99} (1985) 593--612.

\bibitem[Hu]{HY} John Hubbard, \emph{Local connectivity of Julia sets and bifurcation loci: three theorems of J.-C.~Yoccoz}. In: \emph{Topological Methods in Modern Mathematics}. Publish or Perish, Houston (1992), 467--511.

\bibitem[HS]{Spider}
John Hubbard, Dierk Schleicher, \emph{The spider algorithm}. Complex dynamical systems (Cincinnati, OH, 1994), 155--180, Proc. Sympos. Appl. Math., 49, AMS Short Course Lecture Notes, Amer. Math. Soc., Providence, RI, 1994.

\bibitem[HSS]{HSS}
John Hubbard, Dierk Schleicher, Mitsuhiro Shishikura, \emph{Exponential Thurston maps and limits of quadratic differentials}. J. Amer. Math. Soc. \textbf{22}(2009), no.1, 77--117.

%%%%%%%%%%%%%%%%%%%%%%%%%%%%%%%%%%%%%%%%%%%%%%%%%%
%		I
%%%%%%%%%%%%%%%%%%%%%%%%%%%%%%%%%%%%%%%%%%%%%%%%%%

\bibitem[In]{I:exm} Hiroyuki Inou. Talk ``Tuning and quasiconformal surgery'' in the conference ``Complex Dynamics in the Tropics'' (2022), \href{https://youtu.be/yrJRmyJZ3e4}{https://youtu.be/yrJRmyJZ3e4}

\bibitem[IS]{IS} Hiroyuki Inou, Mitsuhiro Shishikura. The renormalization for parabolic fixed points and their perturbations. Manuscript 2008. 


%%%%%%%%%%%%%%%%%%%%%%%%%%%%%%%%%%%%%%%%%%%%%%%%%%
%		K
%%%%%%%%%%%%%%%%%%%%%%%%%%%%%%%%%%%%%%%%%%%%%%%%%%


\bibitem[KL1]{KLUnicr} Jeremy Kahn, Mikhail Lyubich, \emph{Local connectivity of Julia sets for unicritical polynomials}. Ann. Math., \textbf{170} (2009), no. 1, 413--426.

\bibitem[KL2]{KL09} Jeremy Kahn, Mikhail Lyubich, \emph{The quasi-additivity law in conformal geometry}. Ann. Math., \textbf{169} (2009), no. 2, 561--593. 

\bibitem[Ka]{Kap}
Michael Kapovich. {Hyperbolic manifolds and discrete groups}. Birkh\"auser Boston, 2010.

\bibitem[Ki1]{KiwiWandering}
Jan Kiwi, \emph{Wandering orbit portraits}. Trans. Amer. Math. Soc. \textbf{354} (2002), no. 4, 1473--1485.

\bibitem[Ki2]{Kiwi} Jan Kiwi, \emph{$\R$eal laminations and the topological dynamics of complex polynomials}. Adv. Math., \textbf{184} (2004) 207--267.

\bibitem[KvS]{KvS09} Oleg Kozlovski, Sebastian van Strien, \emph{Local connectivity and quasi-conformal rigidity of non-renormalizable polynomials}. {Proc. London Math. Soc.} (3) \textbf{99} (2009) 275--296. 

\bibitem[KSS1]{KSS} Oleg Kozlovski, Weixiao Shen, Sebastian van Strien, \emph{Rigidity for real polynomials}. Ann. Math., \textbf{165} (2007) 749--841.

\bibitem[KSS2]{KSS-density} Oleg Kozlovski, Weixiao Shen, Sebastian van Strien, {\em Density of hyperbolicity in dimension one}. Ann. Math. \textbf{166} (2007), 145--182.
 

%%%%%%%%%%%%%%%%%%%%%%%%%%%%%%%%%%%%%%%%%%%%%%%%%%
%		L
%%%%%%%%%%%%%%%%%%%%%%%%%%%%%%%%%%%%%%%%%%%%%%%%%%

\bibitem[Lan]{Lan} Oscar Lanford,  \emph{A computer-assisted proof of the Feigenbaum conjectures}. Universality in Chaos, 2nd edition. Routledge, 2017. 245-252.

\bibitem[Lyu1]{LyuActa} Mikhail Lyubich, \emph{Dynamics of quadratic polynomials. I, II}. Acta Math. \textbf{178} (1997), no. 2, 185--297.

\bibitem[Lyu2]{LyuMilnor}
Mikhail Lyubich, \emph{Feigenbaum-Coullet-Tresser universality and Milnor’s Hairiness Conjecture}.
Ann. Math. \textbf{149} (1999), 319--420.

\bibitem[Lyu3]{LyuRegSt}
Mikhail Lyubich, \emph{Almost every real quadratic map is either regular or stochastic}.
Ann. Math. \textbf{156} (2002), 1--78.

\bibitem[Lyu4]{LyuBook} Mikhail Lyubich, \emph{Conformal Geometry and Dynamics of Quadratic Polynomials, vol I--II}, book in preparation. \href{http://www.math.stonybrook.edu/~mlyubich/book.pdf}{http://www.math.stonybrook.edu/~mlyubich/book.pdf}


\bibitem[LM]{LM}
Mikhail Lyubich, John Milnor,
\emph{The Fibonacci unimodal map}.
J. Amer. Math. Soc. \textbf{6} (1993), no. 2, 425--457.


%%%%%%%%%%%%%%%%%%%%%%%%%%%%%%%%%%%%%%%%%%%%%%%%%%
%		M
%%%%%%%%%%%%%%%%%%%%%%%%%%%%%%%%%%%%%%%%%%%%%%%%%%



\bibitem[MS]{MS}
David Martí-Pete, Mitsuhiro Shishikura, \emph{Wandering domains for entire functions of finite order in the Eremenko–Lyubich class}. Proc. Lond. Math. Soc. \textbf{120} (2020), no. 2, 155--191.

\bibitem[McM1]{McMSiegel}
Curtis McMullen, \emph{Self-similarity of Siegel disks and Hausdorff dimension of Julia sets}, Acta Math. \textbf{180} (1998), no. 2, 247--292.


\bibitem[McM2]{McM2} Curtis McMullen.  Complex Dynamics and Renormalization, Annals of Math. Studies 135, Princeton University Press, Princeton, NJ, 1994.
  
\bibitem[McM3]{McM3} Curtis McMullen. Renormalization and three manifolds which fiber over the circle. Princeton University Press, 1996.


\bibitem[Mil]{MiLocConn}
John Milnor, 
\emph{Local connectivity of Julia sets: expository lectures}. In: The Mandelbrot set, theme and variations (Tan Lei, ed.), 
London Math. Soc. Lecture Note Ser., 274, Cambridge Univ. Press, Cambridge, 2000; 67--116.

\bibitem[dMvS]{RealBook}
Welington de Melo, Sebastian van Strien, \emph{One-dimensional dynamics}. Springer-Verlag, New York, 1993.


\bibitem[MPR]{KolyaBernhardMala}
Malavika Mukundan, Nikolai Prochorov, Bernhard Reinke, \emph{Dynamical approximations of postsingularly finite entire maps}, to appear in Trans. AMS, arXiv:2305.17793v2.






%%%%%%%%%%%%%%%%%%%%%%%%%%%%%%%%%%%%%%%%%%%%%%%%%%
%		P
%%%%%%%%%%%%%%%%%%%%%%%%%%%%%%%%%%%%%%%%%%%%%%%%%%

\bibitem[Po]{Po}
Alfredo Poirier, \emph{Hubbard trees}. Fundamenta Mathematicae, \textbf{208} (2010), no. 3, 193--248.


\bibitem[Pr]{Kolya}
Nikolai Prochorov, \emph{Finite and infinite degree Thurston maps with a small postsingular set}. To appear in the Journal of LMS, arXiv:2410.01146.


\bibitem[PRW]{PRW}
Nikolai Prochorov, Lasse Rempe, James Waterman, \emph{Absence of bounded-orbit wandering domains}, arXiv:2609.28279, 2026. 

%%%%%%%%%%%%%%%%%%%%%%%%%%%%%%%%%%%%%%%%%%%%%%%%%%
%		R
%%%%%%%%%%%%%%%%%%%%%%%%%%%%%%%%%%%%%%%%%%%%%%%%%%

\bibitem[Re1]{LasseActa}
Lasse Rempe, \emph{Rigidity of escaping dynamics for transcendental entire functions}. Acta Math. \textbf{203} (2009), no.2, 235--267.

\bibitem[Re2]{LasseLean}
Lasse Rempe, \emph{The Transcendental Thurston Theorem}, Formal Lean Verification, \url{https://github.com/LR-UK/TranscendentalThurston/}, 2026

\bibitem[RSc1]{RS}
Lasse Rempe, Dierk Schleicher, \emph{Bifurcations in the space of exponential maps}. Invent. Math. \textbf{175} (2009), no. 1, 103--135.

\bibitem[RSc2]{RS2}
Lasse Rempe, Dierk Schleicher, \emph{Bifurcation loci of exponential maps and quadratic polynomials: local connectivity, triviality of fibers, and density of hyperbolicity}. In: Holomorphic dynamics and renormalization, 177--196, Fields Inst. Commun., 53, Amer. Math. Soc., Providence, RI, (2008).

\bibitem[RSc3]{RS3}
Lasse Rempe, Dierk Schleicher, \emph{Combinatorics of Bifurcations in Exponential Parameter Space}. Transcendental dynamics and complex analysis. In honour of Noel Baker (Rippon and Stallard, eds); London Mathematical Society Lecture Note Series 348, 317--370 (2008).

\bibitem[RSi]{RSi}
Lasse Rempe-Gillen, Dave Sixsmith, \emph{Hyperbolic entire functions and the  class: Class $\mathcal B$ or not class 
$\mathcal B$?}. Math. Z. \textbf{286} (2017), 783--800. 

\bibitem[Ri]{Ri}
Seppo Rickman, \emph{Removability theorems for quasiconformal mappings}. Ann. Ac. Scient. Fenn. \textbf{449} (1969), 1--8.

\bibitem[RY]{RY08}
Pascale Roesch, Yongcheng Yin, \emph{The boundary of bounded polynomial Fatou components}. C. R. Math. Acad. Sci. Paris 346 (2008), no. 15--16, 877--880.

\bibitem[RRRS]{RRRS}
G\"unter Rottenfu{\ss}er, Johannes R\"uckert, Lasse Rempe, Dierk Schleicher, \emph{Dynamic rays of bounded-type entire functions}.  Ann. of Math. \textbf{173} (2011), no. 1, 77--125. 


%%%%%%%%%%%%%%%%%%%%%%%%%%%%%%%%%%%%%%%%%%%%%%%%%%
%		S
%%%%%%%%%%%%%%%%%%%%%%%%%%%%%%%%%%%%%%%%%%%%%%%%%%

\bibitem[Sch1]{Sch1}
Dierk Schleicher, \emph{On fibers and local connectivity of compact sets in $\C$}. Stony Brook IMS preprint \#1998/12.

\bibitem[Sch2]{Sch2}
Dierk Schleicher, \emph{On fibers and local connectivity of Mandelbrot and Multibrot sets}. In: M.~Lapidus, M.~van Frankenhuysen (eds): Fractal Geometry and Applications: A Jubilee of Benoit Mandelbrot. Proceedings of Symposia in Pure Mathematics 72, American Mathematical Society, pp. 477--507 (2004).

\bibitem[Sch3]{SchTD}
Dierk Schleicher, \emph{Dynamics of entire functions}. Holomorphic dynamical systems, Lecture Notes in Math., vol. 1998, Springer, Berlin, 2010, pp. 295--339.

\bibitem[Sch4]{SchExp}
Dierk Schleicher, \emph{Attracting dynamics of exponential maps}. Ann. Acad. Sci. Fenn. Math. \textbf{28} (2003) 3--34.

\bibitem[Sch5]{SchCos}
Dierk Schleicher, \emph{The dynamical fine structure of iterated cosine maps and a dimension paradox}. Duke Math. J. \textbf{136} (2007), no. 2, 343--356.

\bibitem[Sch6]{SchTTT}
Dierk Schleicher, \emph{Transcendental Thurston Theory}. Conference presentations: Checiny, 2023 \url{https://holdyn23.mimuw.edu.pl/connections/pages/presentations/presentation-Schleicher.pdf}; Toulouse 2025, \url{https://indico.math.cnrs.fr/event/12318/contributions/13214/}.

\bibitem[She]{Sh}
Sergey Shemyakov, \emph{A topological characterization of certain postsingularly finite entire functions: transcendental dynamics and Thurston theory}. PhD thesis, Universit\'e d'Aix-Marseille, 2022. \url{https://www.theses.fr/2022AIXM0017}


\bibitem[Shi]{Shi:ann}
Mitsuhiro Shishikura, \emph{The Hausdorff dimension of the boundary of the Mandelbrot set and Julia sets}, Ann. Math., \textbf{147} (1998), no. 2, 225--267.

\bibitem[Six]{Six}
David Sixsmith, \emph{Dynamics in the Eremenko--Lyubich class}. Conform. Geom. Dyn. \textbf{22} (2018) 185--224.


\bibitem[Su1]{Sull:no:wand}  Dennis Sullivan, \emph{Quasiconformal homeomorphisms and dynamics. I. Solution of
the Fatou-Julia problem on wandering domains}, Ann. of Math. (2) 122 (1985),
no. 3, 401–418.

\bibitem[Su2]{Sullivan} 
Dennis Sullivan, {\em Bounds, quadratic differentials and renormalization conjectures}, AMS Centennial Publications, 2: Mathematics into Twenty-first Century, 1992.




\bibitem[Sm1]{Sm1}
Daniel Smania, \emph{Complex bounds for multimodal maps: bounded combinatorics}. 
Nonlinearity \textbf{14} (2001), no. 5, 1311--1330.

\bibitem[Sm2]{Sm2}
Daniel Smania, \emph{Puzzle geometry and rigidity: the Fibonacci cycle is hyperbolic}. J. Amer. Math. Soc. \textbf{20} (2007), no. 3, 629--673

\bibitem[Sm3]{Sm3}
Daniel Smania, \emph{Solenoidal attractors with bounded combinatorics are shy}, Ann. Math. \textbf{191} (2020), no. 1, 1--79.

\bibitem[vS1]{vS}
Sebastian van Strien, \emph{Thurston algorithm for real entire maps: existence and uniqueness}. arXiv:2611.07818, 2026.

\bibitem[vS2]{vSComplex}
Sebastian van Strien, \emph{The Thurston algorithm for general entire maps on the complex plane: Existence and uniqueness}. arXiv:2611.27925, 2026.


%%%%%%%%%%%%%%%%%%%%%%%%%%%%%%%%%%%%%%%%%%%%%%%%%%
%		T
%%%%%%%%%%%%%%%%%%%%%%%%%%%%%%%%%%%%%%%%%%%%%%%%%%

\bibitem[WTh]{Bill}
William Thurston. \emph{Hyperbolic structures on 3-manifolds I: Deformation of acylindrical manifolds.} Ann. Math. \textbf{124} (1986) 203--246.

\bibitem[DTh]{Dylan}
Dylan Thurston, \emph{A positive characterization of rational maps}. Ann. Math. \textbf{192} (2020), no. 1, 1--46. 

\bibitem[TC]{TC} 
Charles Tresser, Pierre Coullet, \emph{It\'erations d’endomorphismes et groupe de renormalisation}. C. R. Acad. Sci. Paris 287A (1978), 577–580.


%%%%%%%%%%%%%%%%%%%%%%%%%%%%%%%%%%%%%%%%%%%%%%%%%%
%		Y
%%%%%%%%%%%%%%%%%%%%%%%%%%%%%%%%%%%%%%%%%%%%%%%%%%

\bibitem[Ye]{Ye}
Zihao Ye, \emph{Hyperbolic area methods in meromorphic dynamics and elliptic polynomial skew products}, arXiv:2609.30067, 2026.

\end{thebibliography}
\end{document}